\documentclass[12pt,a4paper]{article}
\usepackage[english]{babel}

\usepackage[T1]{fontenc}
\usepackage[utf8]{inputenc}
\usepackage{lmodern}
\usepackage{parskip}

\usepackage{geometry}
\usepackage{amsmath}
\usepackage{amssymb}
\usepackage{amsfonts}
\usepackage{amsthm}
\usepackage{mathtools}
\usepackage{graphicx}
\usepackage{enumitem}
\usepackage{authblk}
\usepackage{booktabs}

\numberwithin{equation}{section}
\mathtoolsset{showonlyrefs=true}

\usepackage[font=small]{caption}
\usepackage{placeins}

\RequirePackage[authoryear]{natbib}

\RequirePackage[colorlinks,citecolor=blue,urlcolor=blue,hypertexnames=false]{hyperref}
\usepackage[dvipsnames]{xcolor}

\usepackage{tikz}
\usetikzlibrary{arrows.meta,calc,positioning}

\allowdisplaybreaks
\theoremstyle{plain}
\newtheorem{theorem}{Theorem}[section]
\newtheorem{lemma}[theorem]{Lemma}
\newtheorem{proposition}[theorem]{Proposition}
\newtheorem{corollary}[theorem]{Corollary}

\theoremstyle{definition}
\newtheorem{assumption}[theorem]{Assumption}
\newtheorem{remark}[theorem]{Remark}

\newcommand{\EE}{\mathbb{E}}
\newcommand{\PP}{\mathbb{P}}
\newcommand{\QQ}{\mathbb{Q}}
\newcommand{\RR}{\mathbb{R}}
\newcommand{\ZZ}{\mathbb{Z}}
\newcommand{\UD}{\mathbb{D}}
\newcommand{\ball}{\mathbb{B}}

\newcommand{\cA}{\mathcal{A}}
\newcommand{\cB}{\mathcal{B}}
\newcommand{\cC}{\mathcal{C}}
\newcommand{\cE}{\mathcal{E}}
\newcommand{\cF}{\mathcal{F}}
\newcommand{\cG}{\mathcal{G}}
\newcommand{\cH}{\mathcal{H}}
\newcommand{\cI}{\mathcal{I}}
\newcommand{\cJ}{\mathcal{J}}
\newcommand{\cK}{\mathcal{K}}
\newcommand{\cL}{\mathcal{L}}
\newcommand{\cM}{\mathcal{M}}
\newcommand{\cN}{\mathcal{N}}
\newcommand{\cP}{\mathcal{P}}
\newcommand{\cQ}{\mathcal{Q}}
\newcommand{\cR}{\mathcal{R}}
\newcommand{\cS}{\mathcal{S}}
\newcommand{\cT}{\mathcal{T}}
\newcommand{\cV}{\mathcal{V}}
\newcommand{\cX}{\mathcal{X}}
\newcommand{\cZ}{\mathcal{Z}}

\newcommand{\norm}[1]{\lVert #1\rVert}
\newcommand{\supp}{\mathop{\mathrm{supp}}}
\newcommand{\dd}{\mathrm{d}}
\newcommand{\ii}{\mathrm{i}}
\DeclareMathOperator{\Var}{\mathrm{Var}}
\DeclareMathOperator{\TV}{\mathrm{TV}}
\DeclareMathOperator{\KL}{\mathrm{KL}}
\DeclareMathOperator{\Hel}{Hel}
\DeclareMathOperator{\Lip}{Lip}
\DeclareMathOperator{\dist}{dist}
\DeclareMathOperator{\vol}{vol}
\DeclareMathOperator{\len}{len}
\DeclareMathOperator{\artanh}{artanh}
\DeclareMathOperator{\re}{Re}
\newcommand{\indep}{\perp\!\!\!\perp}
\newcommand{\1}{\mathbf{1}}

\newcommand{\risk}{\cR}
\newcommand{\Err}{\mathcal{W}}
\newcommand{\nn}{n_{\ast}}
\newcommand{\pr}{\PP_N}
\newcommand{\dn}{\delta_{N}}
\newcommand{\Lz}{\Lambda_{z}}
\newcommand{\hn}{h_{N}}
\newcommand{\coef}{\boldsymbol{c}}
\newcommand{\dir}{\boldsymbol{a}}
\newcommand{\bnu}{\boldsymbol{\nu}}
\newcommand{\yes}{\checkmark}

\definecolor{OVink}{HTML}{18283B}
\definecolor{OVedge}{HTML}{155780}
\definecolor{OVfine}{HTML}{576577}
\definecolor{OVtie}{HTML}{844064}
\definecolor{OVbase}{HTML}{FBE2D0}
\definecolor{OVdirect}{HTML}{DCE6FA}
\definecolor{OVjoint}{HTML}{CDEDE6}
\definecolor{OVerr}{HTML}{ECE4F4}
\definecolor{OVback}{HTML}{E4E7E9}
\definecolor{OVfront}{HTML}{EBF1D6}
\tikzset{
  OVplot/.style={draw=OVink,text=OVink,line join=round,
    every node/.style={inner sep=1pt,outer sep=0pt},
    font=\normalfont\fontsize{9}{11}\selectfont},
  OVaxis/.style={draw=OVink,line width=.62pt,-{Stealth[length=4pt,width=3.9pt]}},
  OVborder/.style={draw=OVfine!65,line width=.32pt},
  OVtick/.style={font=\normalfont\fontsize{9}{10}\selectfont},
  OVlabel/.style={font=\normalfont\fontsize{10}{12}\selectfont},
  OVname/.style={font=\normalfont\bfseries\fontsize{9}{11}\selectfont},
  OVtitle/.style={font=\normalfont\bfseries\fontsize{10}{12}\selectfont},
  OVformula/.style={font=\normalfont\fontsize{10.95}{13}\selectfont},
  OVcut/.style={draw=OVedge,line width=1.13pt},
  OVguide/.style={draw=OVfine,line width=.57pt,dash pattern=on 2.2pt off 2pt},
  OVtie/.style={draw=OVtie,line width=.95pt,dash pattern=on 4pt off 2.25pt},
  OVcutlabel/.style={text=OVedge,font=\normalfont\fontsize{9}{11}\selectfont}
}
\newcommand{\OVbottom}{%
  \draw[OVaxis] (0,0)--(1.055,0) node[right=1pt,OVformula] {$\beta$};
  \foreach \x/\lab in {0/0,.5/{1/2},1/1}{
    \draw[line width=.48pt] (\x,0)--++(0,-2.5pt) node[below=1.1pt,OVtick] {$\lab$};}}
\newcommand{\OverlapRatePlot}{%
\begin{tikzpicture}[OVplot,x=5.85cm,y=5.45cm]
  \node[OVtitle] at (.5,1.207) {(a) Fixed powers of $N$};
  \node[OVlabel] at (.5,1.109) {$Nq_N\asymp N^{2r}$};
  \fill[OVbase] (0,0)--(1,0)--(1,1)--cycle;
  \fill[OVdirect] (0,0)--(0,1)--(1,1)--cycle;
  \draw[OVborder] (0,1)--(1,1)--(1,0);
  \draw[OVcut] (0,0)--(1,1)
     node[pos=.52,sloped,above=2pt,OVcutlabel] {$r=\alpha\beta$};
  \node[OVname] at (.291,.790) {Direct comparison};
  \node[OVformula] at (.291,.689) {$N^{-r}$};
  \node[OVname] at (.688,.305) {Extrapolation};
  \node[OVformula] at (.688,.212) {$a_N$};
  \foreach \y/\lab in {0/0,.5/{\alpha/2},1/{\alpha}}{
    \draw[line width=.48pt] (0,\y)--++(-2.5pt,0) node[left=1.1pt,OVtick] {$\lab$};}
  \draw[OVaxis] (0,0)--(0,1.058) node[above=1pt,OVformula] {$r$};
  \OVbottom
  \begin{scope}[shift={(1.247,0)}]
    \node[OVtitle] at (.5,1.207) {(b) Logarithmic window};
    \node[OVlabel] at (.5,1.109) {$Nq_N\asymp N^{2\alpha\beta}L^t$};
    \fill[OVbase] (0,0)--(1,0)--(1,.5)--(0,1/6)--cycle;
    \fill[OVjoint] (0,1/6)--(1,.5)--(1,1)--(0,1)--cycle;
    \draw[OVborder] (0,1)--(1,1)--(1,0);
    \draw[OVcut] (0,1/6)--(1,.5)
      node[pos=.364,sloped,above=2pt,OVcutlabel] {$t=\beta$};
    \draw[OVtie] (0,.5)--(1,5/6)
      node[pos=.624,sloped,below=2pt,OVcutlabel,text=OVtie] {$t=\beta+1$};
    \node[OVname] at (.383,.882) {Joint estimation};
    \node[OVformula] at (.383,.775) {$N^{-\alpha\beta}L^{-(t+1)/2}$};
    \node[OVname] at (.623,.213) {Extrapolation};
    \node[OVformula] at (.623,.125) {$a_N$};
    \foreach \k in {0,1,2}{
      \draw[line width=.48pt] (0,{(\k+.5)/3})--++(-2.5pt,0) node[left=1.1pt,OVtick] {$\k$};}
    \draw[OVaxis] (0,0)--(0,1.058) node[above=1pt,OVformula] {$t$};
    \OVbottom
  \end{scope}
  \node[OVlabel] at (.540,-.181) {$L=\log N,\quad a_N=N^{-\alpha\beta}L^{-(1+\beta)/2}$};
  \draw[OVtie] (1.206,-.181)--(1.339,-.181)
    node[right=3pt,OVtick,text=OVtie] {Equal rates for separate estimators};
\end{tikzpicture}}

\newcommand{\OverlapPowerPlot}{%
\begin{tikzpicture}[OVplot,x=16.5cm,y=14.5cm]
  \def\OVb{.493994}
  \def\OVtop{.5}
  \def\OVend{.72}
  \pgfmathsetmacro{\OVexit}{\OVb/(4-2*\OVb)}
  \def\OVlow{plot[domain=0:.5,samples=125,variable=\u]
               (\u,{\OVb*2*\u/(1+2*\u)})}
  \def\OVmid{plot[domain=0:.5,samples=125,variable=\u]
               (\u,{2*\u/(1+2*\u)})}
  \def\OVhigh{plot[domain=0:\OVexit,samples=100,variable=\u]
               (\u,{2*\u/((1+2*\u)*\OVb)})}
  \node[OVlabel] at (.36,.552) {$\risk_N^{(r)}(\theta)=N^{-\nu+o(1)}
    ,\quad \alpha=\min\bigl\{1/2,2S/(2S+d)\bigr\}
    ,\quad \beta\simeq0.494$};
  \fill[OVfront] (0,0) rectangle (\OVend,.5);
  \fill[OVdirect] (0,0) \OVmid --(.5,.5)--(\OVend,.5)--(\OVend,0)--cycle;
  \fill[OVbase] (0,0) \OVlow --(.5,{.5*\OVb})--(\OVend,{.5*\OVb})--(\OVend,0)--cycle;
  \fill[OVback] (0,0) \OVhigh --(\OVexit,.5)--(0,.5)--cycle;
  \draw[OVborder] (0,.5)--(\OVend,.5)--(\OVend,0);
  \draw[OVguide] (.5,0)--(.5,.5);
  \draw[OVcut] (0,0) \OVlow --(.5,{.5*\OVb})--(\OVend,{.5*\OVb});
  \draw[OVcut] (0,0) \OVmid --(.5,.5);
  \draw[OVcut] (0,0) \OVhigh --(\OVexit,.5);
  \node[OVcutlabel,rotate=69] at (.124,.332) {$r=\alpha/\beta$};
  \node[OVcutlabel,rotate=33] at (.270,.372) {$r=\alpha$};
  \node[OVcutlabel,rotate=18] at (.325,.170) {$r=\alpha\beta$};
  \node[OVlabel] at (.065,.460) {$E\to D$};
  \node[OVformula] at (.057,.409) {$\nu=r\beta$};
  \node[OVname] at (.271,.457) {Adjustment on $D$};
  \node[OVformula] at (.238,.413) {$\nu=\alpha$};
  \node[OVname] at (.608,.392) {Direct comparison};
  \node[OVformula] at (.608,.343) {$\nu=r$};
  \node[OVname] at (.350,.105) {Extrapolation from $D$};
  \node[OVformula] at (.350,.060) {$\nu=\alpha\beta$};
  \foreach \u/\lab in {0/0,.25/{1/4},.5/{1/2}}{
    \draw[line width=.48pt] (\u,0)--++(0,-2.5pt) node[below=1pt,OVtick] {$\lab$};}
  \foreach \r/\lab in {.25/{1/4},.5/{1/2}}{
    \draw[line width=.48pt] (0,\r)--++(-2.5pt,0) node[left=1pt,OVtick] {$\lab$};}
  \draw[OVaxis] (0,0)--(.739,0) node[right=1pt,OVlabel] {$S/d$};
  \draw[OVaxis] (0,0)--(0,.522) node[above=1pt,OVformula] {$r$};
\end{tikzpicture}}

\newcommand{\OverlapErrorPlot}{%
\begin{tikzpicture}[OVplot,x=2.26cm,y=1.35cm]
  \node[OVlabel] at (.5,3.79)
    {$\mu_N=n_{\ast} L^\ell,\quad F(E)\epsilon_E=a_N L^{-p/2},\quad L=\log N$};
  \fill[OVerr] (-2,-2) rectangle (3,3.35);
  \fill[OVdirect] (-1,-2)--(3,2)--(3,-2)--cycle;
  \fill[OVbase] (-2,0)--(0,0)--(0,3.35)--(-2,3.35)--cycle;
  \fill[OVjoint] (0,0)--(3,3)--(3,3.35)--(0,3.35)--cycle;
  \draw[OVborder] (-2,3.35)--(3,3.35)--(3,-2);
  \draw[OVcut] (-2,0)--(0,0)--(3,3);
  \draw[OVcut] (0,0)--(0,3.35);
  \draw[OVcut] (-1,-2)--(3,2);
  \node[OVname] at (-1,2) {Extrapolation};
  \node[OVformula] at (-1,1.535) {$a_N$};
  \node[OVname] at (1.094,2.74) {Joint estimation};
  \node[OVformula] at (1.094,2.245) {$a_N L^{-\ell/2}$};
  \node[OVname] at (-1.185,-.584) {Model error};
  \node[OVformula] at (-1.185,-1.09) {$F(E)\epsilon_E$};
  \node[OVname] at (1.729,-.507) {Direct comparison};
  \node[OVformula] at (1.729,-1.03) {$a_N L^{(1-\ell)/2}$};
  \path (-2,0)--(0,0) node[pos=.42,above=2pt,OVcutlabel] {$p=0$};
  \path (0,0)--(3,3) node[pos=.36,sloped,above=2pt,OVcutlabel] {$p=\ell$};
  \path (-1,-2)--(3,2) node[pos=.715,sloped,below=2pt,OVcutlabel] {$p=\ell-1$};
  \foreach \k in {-2,-1,0,1,2,3}{
    \draw[line width=.48pt] (\k,-2)--++(0,-2.5pt) node[below=1.2pt,OVtick] {$\k$};
    \draw[line width=.48pt] (-2,\k)--++(-2.5pt,0) node[left=1.2pt,OVtick] {$\k$};}
  \draw[OVaxis] (-2,-2)--(3.15,-2) node[right=1pt,OVformula] {$\ell$};
  \draw[OVaxis] (-2,-2)--(-2,3.54) node[above=1pt,OVformula] {$p$};
\end{tikzpicture}}

\tikzset{
  rmnode/.style={draw=black!75,rectangle,rounded corners=1.5pt,align=center,inner sep=3pt,
    text width=3.4cm,minimum height=1.25cm,font=\footnotesize,line width=.4pt,fill=white,
    execute at begin node={\hyphenpenalty10000\relax\exhyphenpenalty10000\relax}},
  rmkey/.style={rmnode,line width=1.5pt},
  rmmain/.style={rmnode,fill=black!8},
  rmmainkey/.style={rmnode,fill=black!8,line width=1.5pt},
  rmthm/.style={rmnode,fill=black!20,font=\footnotesize\bfseries},
  rmto/.style={-{Stealth[length=5pt,width=4.5pt]},line width=.5pt,draw=black!75,shorten >=1.5pt,shorten <=1.5pt},
  rmtokey/.style={rmto,line width=1.4pt},
  rmline/.style={line width=.5pt,draw=black!75}
}
\newcommand{\LowerRoadmap}{%
\begin{tikzpicture}[x=1.04cm,y=1cm]
  \node[rmnode] (a221) at (5.55,0) {Lemma~\ref*{lem:coordinate}\\(change of variable)};
  \node[rmkey] (a222) at (9.25,0) {Lemma~\ref*{lem:phase}\\(oscillation on the boundary of the ellipse)};
  \node[rmkey] (a213) at (0,-2.1) {Lemma~\ref*{lem:mixture}\\(indistinguishable hypotheses)};
  \node[rmnode] (a231) at (3.7,-2.1) {Lemma~\ref*{lem:raretest}\\(constant treatment probability on $E$)};
  \node[rmnode] (a223) at (7.4,-2.1) {Lemma~\ref*{lem:direction}\\(least favorable effect)};
  \node[rmkey] (a241) at (11.1,-2.1) {Lemma~\ref*{lem:rarepoly}\\(polynomial on a set of fixed mass)};
  \node[rmmain] (m41) at (0,-4.2) {Lemma~\ref*{lem:hide}\\(testing under confounding)};
  \node[rmmain] (m43) at (3.7,-4.2) {Lemma~\ref*{lem:jointtest}\\(testing with rare treatment)};
  \node[rmmain] (m42) at (7.4,-4.2) {Lemma~\ref*{lem:extreme}\\(growth and concentration)};
  \node[rmmain] (m44) at (11.1,-4.2) {Lemma~\ref*{lem:plateau}\\(growth on a set of fixed mass)};
  \node[rmthm] (t1) at (1.85,-6.9) {Theorem~\ref*{thm:fixed}\\lower bound \eqref{lb:fixed}};
  \node[rmthm] (t3) at (5.55,-6.9) {Theorem~\ref*{thm:powers}(b),(c)\\lower bound \eqref{lb:counts}};
  \node[rmthm] (t2) at (9.25,-6.9) {Theorem~\ref*{thm:powers}(a)\\lower bound \eqref{lb:powers}};
  \node[rmnode] (a211) at (5.55,-9.0) {Lemma~\ref*{lem:testing}\\(reduction to testing)};
  \draw[rmto] (a221) -- (a223);
  \draw[rmtokey] (a222) -- (a223);
  \draw[rmtokey] (a223) -- (m42);
  \draw[rmtokey] (a213) -- (m41);
  \draw[rmto] (a213) -- (a231);
  \draw[rmto] (a231) -- (m43);
  \draw[rmtokey] (a241) -- (m44);
  \coordinate (t1l) at ($(t1.north)+(-.9,0)$);
  \coordinate (t1r) at ($(t1.north)+(.9,0)$);
  \coordinate (t3l) at ($(t3.north)+(-.9,0)$);
  \coordinate (t3r) at ($(t3.north)+(.9,0)$);
  \coordinate (t2l) at ($(t2.north)+(-.9,0)$);
  \coordinate (t2r) at ($(t2.north)+(.9,0)$);
  \draw[rmline] (m42.south) -- ++(0,-.9) coordinate (bus0);
  \draw[rmline] (bus0 -| t1r) -- (bus0 -| t2l);
  \draw[rmto] (bus0 -| t1r) -- (t1r);
  \draw[rmto] (bus0 -| t3r) -- (t3r);
  \draw[rmto] (bus0 -| t2l) -- (t2l);
  \draw[rmline] (m43.south) -- ++(0,-.45) coordinate (bus1);
  \draw[rmline] (bus1) -- (bus1 -| t2.north);
  \draw[rmto] (bus1 -| t3l) -- (t3l);
  \draw[rmto] (bus1 -| t2.north) -- (t2.north);
  \draw[rmto] (m41.south) -- (t1l);
  \draw[rmto] (m44.south) -- (t2r);
  \draw[rmto] (a211) -- (t1.south);
  \draw[rmto] (a211) -- (t3);
  \draw[rmto] (a211) -- (t2.south);
\end{tikzpicture}}
\newcommand{\UpperRoadmap}{%
\begin{tikzpicture}[x=1.04cm,y=1cm]
  \node[rmnode] (b251) at (-1.85,0) {Lemma~\ref*{lem:transfer}\\(approximation after the change of variable)};
  \node[rmnode] (b252) at (1.85,0) {Lemma~\ref*{lem:growth}\\(growth and integration)};
  \node[rmnode] (b261) at (5.55,0) {Lemma~\ref*{lem:moments}\\(moments of the estimating equations)};
  \node[rmnode] (b262) at (9.25,0) {Lemma~\ref*{lem:smoothmom}\\(local polynomial adjustment)};
  \node[rmkey] (b253) at (0,-2.1) {Lemma~\ref*{lem:boxgrowth}\\(approximation and growth for rectangles)};
  \node[rmkey] (b263) at (7.4,-2.1) {Lemma~\ref*{lem:directional}\\(linear functionals of the coefficients)};
  \node[rmkey] (b271) at (11.1,-2.1) {Lemma~\ref*{lem:windowweights}\\(weights for degrees near $M$)};
  \node[rmmain] (m45) at (0,-4.2) {Lemma~\ref*{lem:integrate}\\(approximation and integrated growth)};
  \node[rmmain] (m46) at (7.4,-4.2) {Lemma~\ref*{lem:dir}\\(directional error)};
  \node[rmmain] (m47) at (11.1,-4.2) {Lemma~\ref*{lem:weights}\\(projection weights)};
  \node[rmthm] (u1) at (3.7,-6.5) {Theorem~\ref*{thm:fixed}\\upper bound \eqref{ub:fixed}};
  \node[rmmain] (bdir) at (8.6,-6.5) {Lemma~\ref*{lem:direct}\\(direct comparison on $E$)};
  \node[rmthm] (u2) at (3.7,-8.8) {Theorem~\ref*{thm:powers}(a)\\upper bound \eqref{ub:powers}};
  \node[rmthm] (u3) at (11.1,-8.8) {Theorem~\ref*{thm:powers}(b),(c)\\upper bound \eqref{ub:counts}};
  \draw[rmto] (b251) -- (b253);
  \draw[rmto] (b252) -- (b253);
  \draw[rmto] (b261) -- (b263);
  \draw[rmto] (b262) -- (b263);
  \draw[rmtokey] (b253) -- (m45);
  \draw[rmtokey] (b263) -- (m46);
  \draw[rmtokey] (b271) -- (m47);
  \draw[rmtokey] (m45) -- (u1);
  \draw[rmto] (m46) -- (u1);
  \draw[rmto] (u1) -- (u2);
  \draw[rmto] (bdir) -- (u2);
  \draw[rmto] (u1.south east) -- (u3.north west);
  \coordinate (u3l) at ($(u3.north)+(-.6,0)$);
  \coordinate (u3r) at ($(u3.north)+(.6,0)$);
  \draw[rmto] (bdir.south) -- (u3l);
  \draw[rmtokey] (m47.south) -- (u3r);
\end{tikzpicture}}
\newcommand{\ExtensionRoadmap}{%
\begin{tikzpicture}[x=1.04cm,y=1cm]
  \node[rmnode] (c281) at (0,0) {Lemma~\ref*{lem:localgrowth}\\(propagation of smallness)};
  \node[rmkey] (c282) at (3.7,0) {Lemma~\ref*{lem:sign}\\(sign near a maximizer)};
  \node[rmnode] (c283) at (7.4,0) {Lemma~\ref*{lem:localtests}\\(local treatment comparisons)};
  \node[rmnode] (c264) at (11.1,0) {Lemma~\ref*{lem:upper}\\(risk of the estimator)};
  \node[rmnode] (c285) at (1.85,-2.2) {Lemma~\ref*{lem:genlfe}\\(effect with a large mean on $E$)};
  \node[rmnode] (c284) at (5.55,-2.2) {Lemma~\ref*{lem:genfit}\\(fit on a general region)};
  \node[rmthm] (p51) at (3.7,-4.4) {Proposition~\ref*{thm:general}\\(general overlap regions)};
  \node[rmnode] (c286) at (11.1,-4.4) {Propositions~\ref*{thm:rate} and~\ref*{thm:box}\\(interval and rectangle)};
  \node[rmthm] (p52) at (1.85,-7.5) {Proposition~\ref*{thm:density}\\(unknown covariate distribution)};
  \node[rmthm] (p53) at (5.55,-7.5) {Proposition~\ref*{thm:unknown}\\(unknown overlap region)};
  \node[rmnode] (c2111) at (9.25,-7.5) {Proposition~\ref*{prop:allsens}\\(sensitivity in the extended models)};
  \node[rmthm] (p61) at (12.95,-7.5) {Proposition~\ref*{thm:sensitivity}\\(sensitivity to model error)};
  \node[rmnode] (c291) at (1.85,-9.9) {Lemmas~\ref*{lem:densitythird} and~\ref*{lem:densitydiff}\\(moments without $F$)};
  \node[rmnode] (c2101) at (5.55,-9.9) {Lemmas~\ref*{lem:select} and~\ref*{lem:zeros}\\(selected region and zeros)};
  \node[rmnode] (c2112) at (9.25,-9.9) {Lemma~\ref*{lem:equivalent}\\(effects that vanish on $D$)};
  \node[rmkey] (cbl) at (3.7,-12.3) {Section~\ref*{proof:raresens}\\(constrained risk bound and block medians)};
  \node[rmthm] (t62) at (7.4,-12.3) {Theorem~\ref*{thm:raresens}\\(cost of adaptation)};
  \node[rmmain] (c32) at (11.1,-12.3) {Theorem~\ref*{thm:powers}\\(rates under the exact model)};
  \draw[rmto] (c281) -- (c282);
  \draw[rmto] (c282) -- (c285);
  \draw[rmtokey] (c282) -- (c284);
  \draw[rmto] (c283) -- (c284);
  \draw[rmto] (c285) -- (p51);
  \draw[rmtokey] (c284) -- (p51);
  \draw[rmto] (c264) -- (c286);
  \coordinate (bus) at (0,-6.0);
  \draw[rmline] (p51.south) -- (p51.south |- bus);
  \draw[rmline] (c286.south) -- (c286.south |- bus);
  \draw[rmline] (p52.north |- bus) -- (c286.south |- bus);
  \draw[rmto] (p52.north |- bus) -- (p52.north);
  \draw[rmto] (p53.north |- bus) -- (p53.north);
  \draw[rmto] (c2111.north |- bus) -- (c2111.north);
  \draw[rmto] (c2111) -- (p61);
  \draw[rmto] (c291) -- (p52);
  \draw[rmto] (c2101) -- (p53);
  \draw[rmto] (c2112) -- (c2111);
  \draw[rmtokey] (cbl) -- (t62);
  \draw[rmto] (c32) -- (t62);
\end{tikzpicture}}

\definecolor{SInk}{HTML}{18283B}
\definecolor{SCenter}{HTML}{155780}
\definecolor{SLeft}{HTML}{844064}
\definecolor{SFine}{HTML}{576577}
\tikzset{
Saxis/.style={draw=SInk,line width=.6pt,-{Stealth[length=4pt,width=3.9pt]}},
Sgrid/.style={draw=SFine!22,line width=.33pt},
Stick/.style={draw=SInk,line width=.45pt},
Sdash/.style={draw=SFine!90,line width=.59pt,dash pattern=on 1.1pt off 2.1pt},
Sone/.style={draw=SCenter,line width=1.15pt},
Stwo/.style={draw=SLeft,line width=1.15pt,dash pattern=on 4.5pt off 2.4pt},
Sboth/.style={draw=SInk,line width=1.25pt},
Stitle/.style={font=\normalfont\bfseries\fontsize{10}{12}\selectfont},
Slab/.style={font=\normalfont\fontsize{10}{12}\selectfont}
}

\newcommand{\PaperTitle}{Extrapolation beyond overlap: Minimax risk and model sensitivity}

\title{\bfseries \PaperTitle}
\author[1,2,$\ast$]{Shu Tamano}
\affil[1]{\small
Department of Multidisciplinary Sciences, Graduate School of Arts and Sciences, The University of Tokyo, 3-8-1 Komaba, Meguro-ku, Tokyo 153-8902, Japan
}
\affil[2]{
\small
Department of Epidemiology, National Institute of Infectious Diseases, Japan Institute for Health Security, 1-23-1 Toyama, Shinjuku-ku, Tokyo 162-0052, Japan
}
\affil[$\ast$]{\small
Email:
\href{mailto:tamano-shu212@g.ecc.u-tokyo.ac.jp}
{\texttt{tamano-shu212@g.ecc.u-tokyo.ac.jp}}
}
\date{}
\hypersetup{pdftitle={\PaperTitle},pdfauthor={Shu Tamano}}

\begin{document}
\maketitle

\begin{abstract}
    When some subjects are rarely or never treated, estimating a population average treatment effect requires extrapolation beyond the region of overlap.
    However, the accuracy of such extrapolation and the number of treated subjects needed to improve on it have not been characterized in a minimax sense.
    In this paper, we derive the minimax rate when the conditional effect has geometrically decaying polynomial approximation errors, a condition shown to be necessary for any polynomial rate.
    With sample size $2N$ and deterministic treatment outside a rectangle, the rate is $N^{-\alpha\beta}(\log N)^{-(1+\beta)/2}$, where $\alpha$ reflects adjustment for confounding and $\beta$ the stability of extrapolation.
    When treatment is instead rare outside the rectangle, the rate improves exactly when the expected number of treated subjects grows faster than $N^{2\alpha\beta}(\log N)^{\beta}$.
    We also quantify the cost of protecting against misspecification of the effect model.
\end{abstract}

\noindent
\textit{
MSC2020 subject classifications:
Primary 62G05, 62C20;
secondary 62D20, 30B40.
}

\section{Introduction}
\label{sec:intro}

Estimating the average effect of a treatment in a target population is a central task in causal inference, and under unconfoundedness, it relies on overlap, the requirement that every subject has a positive probability of receiving each treatment \citep{rosenbaum1983central,hernan2020causal}.
When the propensity score is bounded away from zero and one, average effects are regular parameters, and their minimax rates are determined by the smoothness of the propensity score and the outcome regressions \citep{robins2008higher,robins2009semiparametric,robins2017minimax}.
In many observational studies, however, overlap fails or nearly fails.
Treatment guidelines restrict treatment to subjects whose measurements fall in a prescribed range, and extreme propensity scores become unavoidable when many covariates are needed to adjust for confounding \citep{damour2021overlap}.
The average treatment effect then ceases to be regularly estimable \citep{khan2010irregular}, and the usual remedies, trimming and overlap weighting, replace the original population with the subjects for whom both treatments are well represented \citep{crump2009dealing,li2018balancing}.

When the target population is held fixed, the effect for subjects who are rarely or never treated has to be inferred from comparisons made elsewhere in the covariate space.
Existing proposals extrapolate an outcome regression fitted on the region of overlap \citep{nethery2019estimating} or combine the data with an external model \citep{zivich2025synthesis}, and both rely on a restriction that relates outcomes at different covariate values.
Such a restriction is often more credible for the conditional average treatment effect (CATE) than for the two outcome regressions, because a prognostic factor can affect both regressions in the same way and have little influence on their difference \citep{kennedy2024minimax}.
Extrapolation then combines two tasks.
The CATE is first estimated where both treatments are observed, which requires adjustment for confounding, and the estimate is then continued to the remaining subjects, where a small error can be amplified.

Despite these methodological developments, the accuracy with which a population average treatment effect can be estimated by extrapolation remains unknown.
As summarized in Table~\ref{tab:rates}, minimax rates under strong overlap are available for mean functionals \citep{robins2009semiparametric,robins2017minimax} and for the CATE at a point \citep{gao2020minimax,kennedy2024minimax}.
These rates reflect the smoothness of an unknown propensity score, but they involve no extrapolation.
Results that allow one treatment to be absent restrict both outcome regressions, either conditionally on the design \citep{armstrong2021finite} or in a reproducing kernel Hilbert space \citep{mou2023kernel}, and they involve no adjustment for an unknown propensity score.
Stability bounds for analytic continuation, in turn, concern deterministic errors \citep{demanet2019stable,trefethen2020quantifying}.
Consequently, none of these results treats an unknown propensity score together with a set of positive population mass on which one treatment is absent, and none indicates how many treated subjects on this set are needed before direct comparisons improve on extrapolation.
These questions matter in practice because an analyst has to choose between extrapolating, restricting the target population, and relying on scarce comparisons.
The marginal distribution of the propensity score cannot settle this choice, since two designs with the same distribution can require extrapolation over very different distances.

\begin{table}[t]
\caption{
Minimax results for average effects and the settings they cover.
ATE denotes the average treatment effect and $e$ the propensity score.
A check under ``Effect model'' means that the CATE is restricted separately from the outcome regressions, and under ``Unknown $e$'' that the rate depends on the smoothness of an unknown propensity score.
``No overlap'' means that one treatment may be absent or rare on a set of positive population mass, and ``Model error'' that the minimax risk is characterized under departures from the effect model.
}
\label{tab:rates}
\centering
\setlength{\tabcolsep}{3pt}
\renewcommand{\arraystretch}{1.2}
\footnotesize
\begin{tabular*}{\linewidth}{@{\extracolsep{\fill}}llcccc@{}}
    \toprule
    Reference & Estimand & Effect model & Unknown $e$ & No overlap & Model error\\
    \midrule
    \citet{robins2009semiparametric,robins2017minimax}
    & Mean response & & $\yes$ & & \\
    \citet{kennedy2024minimax}
    & CATE at a point & $\yes$ & $\yes$ & & \\
    \citet{armstrong2021finite}
    & ATE given the design & & & $\yes$ & \\
    \citet{mou2023kernel}
    & Linear functional & & & $\yes$ &\\
    \midrule
    Theorems~\ref{thm:fixed}, \ref{thm:powers}, and~\ref{thm:raresens}
    & Population ATE & $\yes$ & $\yes$ & $\yes$ & $\yes$\\
    \bottomrule
\end{tabular*}
\end{table}

In this paper, we derive the minimax rate for the population average treatment effect when treatment comparisons are frequent only on a rectangle and the CATE has geometrically decaying polynomial approximation errors.
With sample size $2N$ and deterministic treatment outside the rectangle, we show that the minimax root mean squared error (RMSE) is of order
\begin{equation}
\label{eq:headline}
    a_N
    =
    N^{-\alpha\beta}(\log N)^{-(1+\beta)/2}
    ,
\end{equation}
where $\alpha\in(0,1/2]$ is the exponent of the rate at which the CATE can be adjusted for confounding on the rectangle and $\beta\in(0,1)$ is a harmonic measure determined by the position of the rectangle.
When treatment instead occurs outside the rectangle with a constant small probability, the minimax RMSE is of smaller order than $a_N$ if and only if the expected number of treated subjects there grows faster than $N^{2\alpha\beta}(\log N)^{\beta}$.
Two implications follow.
First, the exponents multiply, so a propensity score that is difficult to estimate slows extrapolation by a power of $N$ and not merely by an additive term.
Second, rare comparisons begin to improve the rate when their number is smaller, by a factor $\log N$, than the number at which they alone are as accurate as extrapolation.

Our main contributions are summarized as follows.
\begin{itemize}
    \item \emph{Extrapolation across a fixed gap.}
    Theorem~\ref{thm:fixed} establishes the rate \eqref{eq:headline} with matching upper and lower bounds, including the logarithmic factor.
    Theorem~\ref{thm:criterion} shows that geometric decay of the approximation errors is necessary and sufficient for a polynomial rate.
    \item \emph{Phase transition under rare treatment.}
    Theorem~\ref{thm:powers} identifies the critical number of treated subjects.
    It also shows that, when direct comparison and extrapolation are equally accurate, combining them gains a factor $\sqrt{\log N}$ over either source.
    \item \emph{Geometry and design information.}
    Section~\ref{sec:extensions} determines the exponent of the minimax rate for general overlap regions and gives conditions under which the rates are attained without knowledge of the covariate distribution or of the overlap region.
    \item \emph{Model sensitivity.}
    Section~\ref{sec:sensitivity} derives the minimax rate when the effect model is misspecified and quantifies the cost of retaining the rate under the model while protecting against departures of unknown size.
\end{itemize}

\subsection{Related work}
\label{sec:related}
Our work draws on three lines of research, which concern the target population under limited overlap, adjustment for confounding, and the stability of extrapolation.

\subsubsection{Overlap and the target population}
The trimmed subpopulation of \citet{crump2009dealing} and the overlap weights of \citet{li2018balancing} are chosen for precision, so that the estimand itself depends on the propensity score.
For the original population, \citet{khan2010irregular} show that the attainable rate can be slower than the parametric rate and depends on the behavior of the propensity score near zero and one.
\citet{zhang2023decaying} study the corresponding loss of precision for a mean when the observation probabilities decrease with the sample size.
In these analyses, the probabilities remain positive for every subject.
When one treatment is absent over part of the covariate range, its mean outcome there is not identified without further restrictions.
Beyond the extrapolation methods of \citet{nethery2019estimating} and \citet{zivich2025synthesis}, smoothness restrictions on the outcome regression have been used to bound the target or to quantify its sensitivity to extrapolation \citep{khan2024beyond,pfister2026extra,ma2026sensitivity}.
In contrast to these works, we restrict the CATE alone and determine the minimax rate for the original population.

\subsubsection{Adjustment for confounding}
When outcomes are missing at random, the rate for estimating a mean can depend on the combined smoothness of the observation probability and the outcome regression \citep{robins2008higher,robins2009semiparametric,robins2017minimax}.
For conditional effects, the difference between the two outcome regressions may be smoother than either regression, and this distinction affects the minimax rates for estimating the difference at a point and over the covariate range \citep{gao2020minimax,kennedy2024minimax,liu2026global}.
A simpler structure for the difference can also aid estimation under weak overlap \citep{kim2026weak}.
The covariate distribution enters these problems through the weighting of local comparisons.
For pointwise estimation, \citet[Remark~11]{kennedy2024minimax} bound a remainder by a product of errors in the covariate density, the propensity score, and the control regression.
A rough design density can slow estimation of a conditional effect at a point \citep{hou2026design} or of an expected conditional covariance \citep{park2026conditional}.
For variance estimation under random design, in contrast, differences between nearby observations reduce the effect of an unknown regression function without requiring a density estimate \citep{shen2020optimal}.
Our lower bounds adapt the mixture constructions of this literature to a fixed covariate distribution, and our estimators use differences of the same kind.

\subsubsection{Optimal recovery and extrapolation}
A modulus of continuity measures how much a functional can change between two functions that are difficult to distinguish \citep{donoho1991geometrizing,donoho1994statistical}.
For average treatment effects, \citet{armstrong2021finite} study optimal estimation conditional on the covariates and treatment assignments.
Under random sampling, \citet{mou2023kernel} relate the risk of estimating a linear functional to the size of a regression perturbation under the sampling distribution.
If the target population assigns positive mass outside the support of the sampling distribution, the density ratio used in models of covariate shift \citep{ma2023optimally} need not exist.
In that case, the effect of a perturbation on the target depends on how much it can grow outside the observed region.
For analytic functions, this growth has been studied in Gaussian white noise \citep{ibragimov2000extrapolation} and through stability bounds for analytic continuation \citep{demanet2019stable,grabovsky2020explicit,trefethen2020quantifying}.
The class of effects used here is an approximability model in the sense of optimal recovery, which bounds the error of approximation by a sequence of subspaces \citep{foucart2021instances}.

\subsection{Organization}
\label{sec:organization}

The remainder of the paper is organized as follows.
Section~\ref{sec:setup} describes the observed data, the model assumptions, and the minimax risk.
Section~\ref{sec:main} presents the minimax rates for rectangular overlap regions, and Section~\ref{sec:proofs} proves the matching lower and upper bounds.
Section~\ref{sec:extensions} extends the results to other regions and examines the information required about the design.
Section~\ref{sec:sensitivity} studies sensitivity to the effect model, and Section~\ref{sec:discussion} concludes with a discussion.
Detailed proofs are provided in the Supplementary Material, and sections, results, and displays whose numbers begin with A or B belong to the supplement.

\section{Problem setup}
\label{sec:setup}

In this section, we formulate the estimation of a population average treatment effect when frequent treatment comparisons are available only on part of the covariate space.
Since the observed distribution alone does not determine the target in this case, the formulation combines the standard causal model with a restriction on the CATE, and the minimax risk is defined over the resulting class of distributions.

\subsection{Observed data and estimand}
\label{sec:data}

We begin with the sampling model, the causal assumptions, and the estimand.
We observe independent copies $O_1,\ldots,O_{2N}$ of $O=(X,A,Y)$, where $X$ is a vector of $d$ covariates, $A\in\{0,1\}$ is a treatment indicator, and $Y\in\RR$ is an outcome.
This is the standard sampling model for average and conditional effects \citep{robins2009semiparametric,kennedy2024minimax}.
The dimension $d$ is fixed and, after an affine change of scale, $X$ takes values in the cube $J=[-1,1]^d$.
We write $F$ for the distribution of $X$ and $Fg=\int_J g(x)\,F(\dd x)$ for the mean of a function $g$ under $F$.
For a set $H\subseteq J$, we write $\1_H$ for its indicator and $|g|_H=\sup_{x\in H}|g(x)|$.

We define causal effects through potential outcomes \citep{rubin1974estimating}.
Let $\xi$ denote the joint distribution of $X$, $A$, and the integrable potential outcomes $Y(0),Y(1)$.
We assume consistency, $Y=Y(A)$, and conditional exchangeability, $(Y(0),Y(1))\indep A\mid X$ \citep{rosenbaum1983central,hernan2020causal}.
The propensity score $e$, the control regression $b$, and the CATE $\tau$ are defined by $e(x)=\PP_\xi(A=1\mid X=x)$, $b(x)=\EE_\xi[Y(0)\mid X=x]$, and $\tau(x)=\EE_\xi[Y(1)-Y(0)\mid X=x]$.
Under these two assumptions, $\EE_\xi[Y\mid X,A]=b(X)+A\tau(X)$ almost surely.

Our target is the population average treatment effect, denoted by $\theta$.
To separate the subjects with frequent treatment comparisons from the others, let $D\subseteq J$ denote the region of overlap, which is specified in Assumption~\ref{ass:design} below, and put $E=J\setminus D$.
With $\theta_H=F[\1_H\tau]$ for measurable $H\subseteq J$, the target and its decomposition into the contributions of the two regions are
\begin{equation}
\label{eq:targets}
    \theta
    =
    F\tau
    =
    \theta_D+\theta_E
    .
\end{equation}
The contribution $\theta_E$ is the part of the average that requires extrapolation.
It includes the mass $F(E)$, so that $\theta_E/F(E)$ is the average effect among the subjects in $E$.

Without a restriction on the CATE, the observed distribution does not determine $\theta_E$.
Indeed, when treatment is deterministic on $E$, every bounded $g$ vanishing on $D$ satisfies $(A-e(X))g(X)=0$ almost surely.
Replacing $Y(a)$ with $Y(a)+(a-e(X))g(X)$ for $a=0,1$ therefore preserves the distribution of $O$, while it changes $\tau$ to $\tau+g$ and $\theta_E$ to $\theta_E+Fg$.
A restriction on how $\tau$ varies across the two regions is thus needed to identify $\theta$.

\subsection{Model assumptions}
\label{sec:conditions}

To state our theoretical results rigorously, we impose the following conditions on the treatment design, on the CATE, and on the nuisance functions.
The first condition specifies the covariate distribution and two treatment designs, which share frequent comparisons on a known rectangle $D$ and differ in the treatment assignments on $E$.
Throughout, $0<\eta<1/2$, $L_b>1$, and $\sigma\ge1$ are fixed constants.

\begin{assumption}[Covariates and treatment assignment]
\label{ass:design}
    The distribution $F$ has a density that is bounded above and away from zero on $J$.
    The set $D=\prod_{i=1}^d I_i$ is a product of nondegenerate closed subintervals of $[-1,1]$, at least one of which is a proper subinterval.
    On $D$, the propensity score and the control regression satisfy $\eta\le e\le 1-\eta$ and $|b|_D\le L_b$.
    Throughout $J$, $\Var_\xi[Y\mid X,A]\le\sigma^2$ almost surely.
    On $E$, one of the following holds.
    \begin{enumerate}[label=(\roman*),nosep]
        \item In the fixed-gap experiment, $e(x)\in\{0,1\}$ for $F$-almost every $x\in E$.
        \item In the rare-treatment experiment, $e(x)=q_N$ for $F$-almost every $x\in E$, where $0\le q_N\le1/2$, and $|b|_E\le L_b$.
    \end{enumerate}
\end{assumption}

The density bounds and the strong-overlap condition are standard for average and conditional effects \citep{robins2009semiparametric,kennedy2024minimax}, and here strong overlap is required only on $D$.
Design (i) describes a complete failure of overlap on a set of positive population mass, on which the treatment received can differ across parts of $E$.
Design (ii) lets the treatment probability on $E$ decrease with the sample size, in the spirit of the decaying overlap studied by \citet{zhang2023decaying}.
For $q_N>0$, the two treatment groups on $E$ have the same covariate distribution $F(\cdot\mid E)$, and their means can therefore be compared without adjustment.
We keep $D$ fixed as $q_N$ varies so that the two terms in \eqref{eq:targets} always refer to the same subjects.
A rectangle allows several covariates to determine where comparisons are frequent.

The second condition restricts the CATE through its polynomial approximation errors on the full cube, as in the approximability models of optimal recovery \citep{foucart2021instances}.
For $g\in C(J)$, write
\begin{equation*}
    E_0(g)
    =
    |g|_J
    ,\quad
    E_j(g)
    =
    \inf_{\deg P<j}|g-P|_J
    \quad(j\ge1)
    ,
\end{equation*}
where $P$ ranges over real polynomials of total degree less than $j$.
The approximation error $E_j(\cdot)$ always carries a subscript and an argument, which distinguishes it from the region $E$.
For a nonincreasing sequence $u=(u_j)_{j\ge0}$ of nonnegative numbers with $0<u_0<\infty$, define
\begin{equation}
\label{eq:class}
    \cT(u)
    =
    \{g\in C(J):E_j(g)\le u_j\text{ for all }j\ge0\}
    .
\end{equation}
The bound $u_1$ controls the departure from a constant effect, $u_2$ controls the departure from an affine effect, and the higher orders allow progressively richer effects.
Most of our results concern geometric bounds, for which we write
\begin{equation}
\label{eq:geomclass}
    \cT(B,\rho)
    =
    \{g\in C(J):E_j(g)\le B\rho^{-j}\text{ for all }j\ge0\}
    ,\quad
    B>0
    ,\quad
    \rho>1
    .
\end{equation}

We assume that the approximation errors of the CATE decay geometrically.

\begin{assumption}[Conditional effect]
\label{ass:effect}
    The CATE agrees $F$-almost everywhere with a function in $\cT(B,\rho)$.
\end{assumption}

We use this version of $\tau$ throughout $J$.
The constants $B$ and $\rho$ specify the size of the class and the rate of approximation, and a given effect may satisfy several such bounds.
In one dimension, geometric approximation is equivalent to the existence of a holomorphic extension to the open ellipse $\cE_\rho$ with foci $\pm1$ and semiaxes $(\rho+\rho^{-1})/2$ and $(\rho-\rho^{-1})/2$ \citep[Theorems~8.2 and~8.3]{trefethen2013approximation}.
In $d$ dimensions, the extension is holomorphic on $\cE_\rho^d$.
Strong overlap identifies $\tau$ almost everywhere on $D$, and continuity together with the density bound determines it throughout $D$.
Two effects in $\cT(B,\rho)$ that agree on the interior of $D$ agree on $J$, by the identity theorem applied in each coordinate.
Assumption~\ref{ass:effect} therefore identifies $\theta$, although it gives no bound on the amplification of an estimation error.

The third condition concerns the nuisance functions when the propensity score is unknown on $D$.
Comparisons between nearby subjects then depend on the local variation of both $e$ and $b$, and we allow their smoothness to differ from that of the CATE, as in \citet{kennedy2024minimax}.
For $s>0$, let $k_s=\lceil s\rceil-1$ and let $C^s(J,L_b)$ denote the class of functions on $J$ whose partial derivatives of order at most $k_s$ are bounded by $L_b$ in absolute value and whose partial derivatives of order $k_s$ are H\"older continuous with exponent $s-k_s$ and constant $L_b$ with respect to the Euclidean norm $\norm{\cdot}_2$.
We write $C^s(D,L_b)$ for the class of restrictions to $D$ of functions in $C^s(J,L_b)$.

Both nuisance functions are assumed to be H\"older smooth on $D$, with orders that may differ.

\begin{assumption}[Nuisance smoothness]
\label{ass:nuisance}
    For fixed $s_b,s_e>0$, $b|_D\in C^{s_b}(D,L_b)$ and $e|_D\in C^{s_e}(D,L_b)$.
\end{assumption}

This is the H\"older model of \citet{robins2009semiparametric} and \citet{kennedy2024minimax}, imposed only on $D$.
The smooth extensions used to define these classes need not agree with the actual regressions on $E$.
In particular, when every subject in part of $E$ receives treatment, the condition on $b|_D$ provides no continuation of the missing control mean to that part of $E$.

\subsection{Minimax risk}
\label{sec:risk}

We now define the minimax risk and the scale at which adjustment for confounding enters our rates.
We consider two experiments on $D$.
In the first, an admissible propensity score on $D$ is fixed and supplied to the estimator.
In the second, the propensity score on $D$ is unknown and varies subject to Assumption~\ref{ass:nuisance}.
For fixed $F$, $D$, and a class $\cT'$ of effects, let $\cM_F(\cT')$ denote the set of distributions $\xi$ that satisfy the design and outcome conditions of the experiment under consideration and whose CATE has a version in $\cT'$.
For an estimator $\hat{\theta}$ based on all $2N$ observations, define
\begin{equation}
\label{eq:risk}
    \Err_H(\hat{\theta})
    =
    \sup_{\xi\in\cM_F(\cT')}
    \Bigl\{
        \EE_\xi[(\hat{\theta}-\theta_H(\xi))^2]
    \Bigr\}^{1/2}
    ,
    \quad
    \risk_N(\theta_H;\cT')
    =
    \inf_{\hat{\theta}}\Err_H(\hat{\theta})
    ,
    \quad
    H\in\{J,D,E\}
    .
\end{equation}
Here, $\EE_\xi$ also denotes expectation under independent sampling from $\xi$.
We suppress $\cT'$ when $\cT'=\cT(B,\rho)$, and we omit the subscript $F$ on $\cM_F$ when the covariate distribution is clear from the context.
Since $F$ is fixed in \eqref{eq:risk}, the infimum includes estimators that use $F$.

When $e$ is unknown, the accuracy of adjustment depends on the sum $S=s_b+s_e$.
As in the estimation of nonlinear functionals under strong overlap \citep{robins2009semiparametric,robins2017minimax}, the threshold for the parametric rate is $S=d/2$.
We write
\begin{equation}
\label{eq:alpha}
    \dn
    =
    N^{-\alpha}
    ,\quad
    \alpha
    =
    \begin{cases}
        1/2 & \text{for known }e\text{ on }D,\\
        \min\{1/2,2S/(2S+d)\} & \text{for unknown }e\text{ on }D .
    \end{cases}
\end{equation}

Unless otherwise stated, limits are taken as $N\to\infty$, logarithms are natural, and $L=\log N$.
For positive sequences, we write $x_N\lesssim y_N$ if $x_N\le Cy_N$ for a constant $C>0$, and $x_N\asymp y_N$ if both $x_N\lesssim y_N$ and $y_N\lesssim x_N$.
Positive constants $c,C$ may change from line to line.
They may depend on the fixed model parameters, the covariate distribution, and the region $D$, but not on the sample size or on any approximation order or tolerance that is allowed to vary.

\section{Main results}
\label{sec:main}

In this section, we establish the minimax rates for the population average treatment effect under the two designs of Assumption~\ref{ass:design}.
The rate under a fixed gap measures the accuracy of extrapolation alone, and it is the benchmark against which the treated subjects available under rare treatment are valued.
We also show that the geometric bounds of Assumption~\ref{ass:effect} cannot be weakened if the risk is to decrease polynomially in $N$.

\subsection{Extrapolation across a fixed gap}
\label{sec:fixed}

We begin with the fixed-gap experiment of Assumption~\ref{ass:design}(i).
The amplification of an error on $D$ depends on the position of each interval $I_i$, which we describe by a harmonic measure.
For a proper closed subinterval $I$ of $[-1,1]$ and the ellipse $\cE_\rho$ of Section~\ref{sec:conditions}, let $\beta_I$ denote the harmonic function on $\cE_\rho\setminus I$ with boundary values one on $I$ and zero on $\partial\cE_\rho$, extended by one to $I$.
This function is the harmonic measure of the slit $I$ \citep[Section~4.3]{ransford1995potential}.
Its role is seen from the two-constants inequality.
Suppose that a function $g$ is holomorphic on $\cE_\rho$, bounded there by $B$, and bounded on $I$ by $0<\delta<B$.
By the maximum principle for subharmonic functions, comparing $\log|g|$ with the harmonic function $\log B+\beta_I\log(\delta/B)$ gives
\begin{equation}
\label{eq:two}
    |g(x_1)|
    \le
    B(\delta/B)^{\beta_I(x_1)}
    ,\quad
    x_1\in[-1,1]
    .
\end{equation}
Thus the smaller the harmonic measure at a point, the larger the possible error at that point.
On each side of $I$, the harmonic measure decreases strictly with the distance from $I$, so that its minimum over $[-1,1]$ is attained at an endpoint of $[-1,1]$.

For an unrestricted coordinate, we set $\beta_{[-1,1]}=1$.
The smallest value over all coordinates,
\begin{equation}
\label{eq:beta}
    \beta
    =
    \min_{1\le i\le d}\min_{x_i\in[-1,1]}\beta_{I_i}(x_i)
    \in(0,1)
    ,
\end{equation}
measures the stability of extrapolation from $D$ to $J$.
It tends to one as $D$ expands to $J$ or as $\rho\to\infty$, and to zero as a proper side of $D$ shrinks to a point or as $\rho\downarrow1$.
Combining this exponent with the adjustment scale in \eqref{eq:alpha} yields the minimax rate under a fixed gap.

\begin{theorem}[Extrapolation across a fixed gap]
\label{thm:fixed}
    Suppose that Assumptions~\ref{ass:design}(i) and~\ref{ass:effect} hold, together with Assumption~\ref{ass:nuisance} if $e$ is unknown on $D$.
    Then
    \begin{equation}
    \label{eq:fixed}
        \risk_N(\theta)
        \asymp
        \risk_N(\theta_E)
        \asymp
        a_N
        =
        N^{-\alpha\beta}L^{-(1+\beta)/2}
        ,\quad
        \risk_N(\theta_D)
        \asymp
        \dn
        .
    \end{equation}
\end{theorem}

Theorem~\ref{thm:fixed} shows that the two contributions in \eqref{eq:targets} are estimated at different rates.
The contribution of the region of overlap is estimated at the adjustment rate $\dn$, whereas the contribution $\theta_E$ of the remaining subjects, and hence $\theta$ itself, is estimated at the slower rate $a_N$.
We make three comments on the rate $a_N$.
First, the exponents $\alpha$ and $\beta$ multiply.
When $e$ is unknown and $S<d/2$, the exponent $\alpha\beta$ is strictly smaller than both $\alpha$ and $\beta/2$, so that the minimax RMSE exceeds, by a power of $N$, both the rate for $\theta_D$ and the rate for $\theta$ with known $e$.
Second, the dimension $d$ enters only through $\alpha$, that is, through the covariates needed for adjustment.
Even when several coordinates restrict treatment, a change in the effect along a single coordinate attaining \eqref{eq:beta} suffices for the lower bound.
For example, with Lipschitz nuisance functions and $d=8$ ($s_b=s_e=1$, so that $S=2$ and $\alpha=1/3$), the exponent decreases from $\beta/2$ to $\beta/3$.
Third, the logarithmic factor is part of the minimax rate, and Remark~\ref{rem:log} explains its origin.

\begin{remark}[A known average on $D$]
\label{rem:mean}
    The rate for $\theta$ remains $a_N$ if $\theta_D$ is known to be zero.
    Indeed, a least favorable effect can be centered on $D$ at a cost of order $\dn=o(a_N)$ in its mean over $E$, as shown in Section~\ref{proof:remarks} of the supplement.
    Knowing the average over $D$ therefore leaves the shape of the effect on $D$ undetermined, and it is this shape that governs extrapolation.
\end{remark}

\begin{remark}[Origin of the logarithmic factor]
\label{rem:log}
    Let $T_j$ denote the Chebyshev polynomial of degree $j$, defined by $T_j(\cos t)=\cos(jt)$.
    A small multiple of $\sum_{j=0}^{\infty}\rho^{-j}T_j(x_1)$ belongs to $\cT(B,\rho)$, yet it diverges as $x_1$ approaches the right vertex of the ellipse.
    The approximation bounds thus allow an unbounded extension to the open ellipse and, relative to \eqref{eq:two}, they permit an additional factor $L^{(1-\beta)/2}$ at the most difficult endpoint.
    Averaging over the population gives a factor $L^{-1}$, because the largest errors are concentrated within a distance of order $1/L$ of that endpoint.
    Together these two contributions give $L^{-(1+\beta)/2}$, even when several coordinates attain the minimum in \eqref{eq:beta}.
\end{remark}

\subsection{Phase transitions under rare treatment}
\label{sec:rare}

We now turn to the rare-treatment experiment of Assumption~\ref{ass:design}(ii), in which direct comparisons on $E$ become available.
Of the $2N$ subjects, the expected number treated on $E$ is $2NF(E)q_N$.
Since assignment on $E$ is independent of the covariates, the difference between the two sample means on $E$, multiplied by the estimated mass of $E$, estimates $\theta_E$ with RMSE of order at most $(Nq_N)^{-1/2}$ when $Nq_N$ grows.
This direct estimate is as accurate as extrapolation when $Nq_N\asymp a_N^{-2}$.
The largest extrapolation errors, however, occur near the endpoints attaining \eqref{eq:beta}, and a direct comparison restricted to that part of $E$ can improve the rate at smaller counts.

To locate the transition, we consider two parametrizations of the treatment probability.
We first take a fixed exponent $r$ with
\begin{equation}
\label{eq:rareprob}
    c_q N^{2r}
    \le
    N q_N
    \le
    C_q N^{2r}
    ,\quad
    0\le r\le1/2
    ,
\end{equation}
for fixed $0<c_q\le\min\{C_q,1/2\}$, and write $\risk_N^{(r)}$ for the corresponding minimax risk.
We then allow arbitrary sequences $0\le\mu_N\le N/2$ with $c_q\mu_N\le Nq_N\le C_q\mu_N$ and $0<c_q\le1\le C_q$, and write $\risk_N^{[\mu]}$ for this risk.
The estimator is given $r$ or $\mu_N$, respectively, and need not know $q_N$.
We use the same superscripts on $\Err_H$ and reserve $\Err_H^0$ for the fixed-gap experiment.
The case $r=0$ allows a bounded expected number of treated subjects and therefore differs from deterministic treatment, although Theorem~\ref{thm:powers}(a) below shows that the two designs have the same minimax rate $a_N$.

The transition is governed by the critical count $\nn$, and the rate in the second parametrization involves the factor $\chi_N$, where
\begin{equation}
\label{eq:criticalcount}
    \nn
    =
    \frac{1}{a_N^2L}
    =
    N^{2\alpha\beta}L^\beta
    ,\quad
    \chi_N
    =
    \Biggl(
        1+\frac{\mu_N}{\nn}
    \Biggr)^{-1/2}
    .
\end{equation}
The following theorem locates the transition, first for fixed powers of $N$ and then at the finer scale of powers of $\log N$.

\begin{theorem}[Rare treatment and the critical count]
\label{thm:powers}
    Suppose that Assumptions~\ref{ass:design}(ii) and~\ref{ass:effect} hold, together with Assumption~\ref{ass:nuisance} if $e$ is unknown on $D$.
    Then the following hold for $H\in\{J,E\}$.
    \begin{enumerate}[label=(\alph*),nosep]
        \item For fixed $0\le r\le\alpha$ in \eqref{eq:rareprob},
        \begin{equation}
        \label{eq:rareexact}
            \risk_N^{(r)}(\theta_H)
            \asymp
            \begin{cases}
                a_N & \text{if }0\le r\le\alpha\beta,\\
                N^{-r} & \text{if }\alpha\beta<r\le\alpha .
            \end{cases}
        \end{equation}
        \item For sequences $0\le\mu_N\le N/2$ with $c_q\mu_N\le Nq_N\le C_q\mu_N$,
        \begin{equation}
        \label{eq:threshold}
            \begin{split}
                \risk_N^{[\mu]}(\theta_H)
                \asymp
                a_N
                &\quad\Longleftrightarrow\quad
                \mu_N
                =
                O(\nn)
                ,
                \\
                \risk_N^{[\mu]}(\theta_H)
                =
                o(a_N)
                &\quad\Longleftrightarrow\quad
                \nn
                =
                o(\mu_N)
                .
            \end{split}
        \end{equation}
        \item For every fixed $\ell_0>0$, uniformly over sequences with $\mu_N\le\nn L^{\ell_0}$,
        \begin{equation}
        \label{eq:window}
            \risk_N^{[\mu]}(\theta_H)
            \asymp
            a_N\chi_N
            .
        \end{equation}
    \end{enumerate}
\end{theorem}

Part (a) covers the exponents $0\le r\le\alpha$.
In the remaining regime $\alpha<r\le1/2$, which arises only when $\alpha<1/2$, direct comparison on $E$ is more accurate than adjustment for confounding on $D$ and can remain so after extrapolation to $D$.
This regime is analyzed in Section~\ref{sec:general}.

\begin{figure}[htbp]
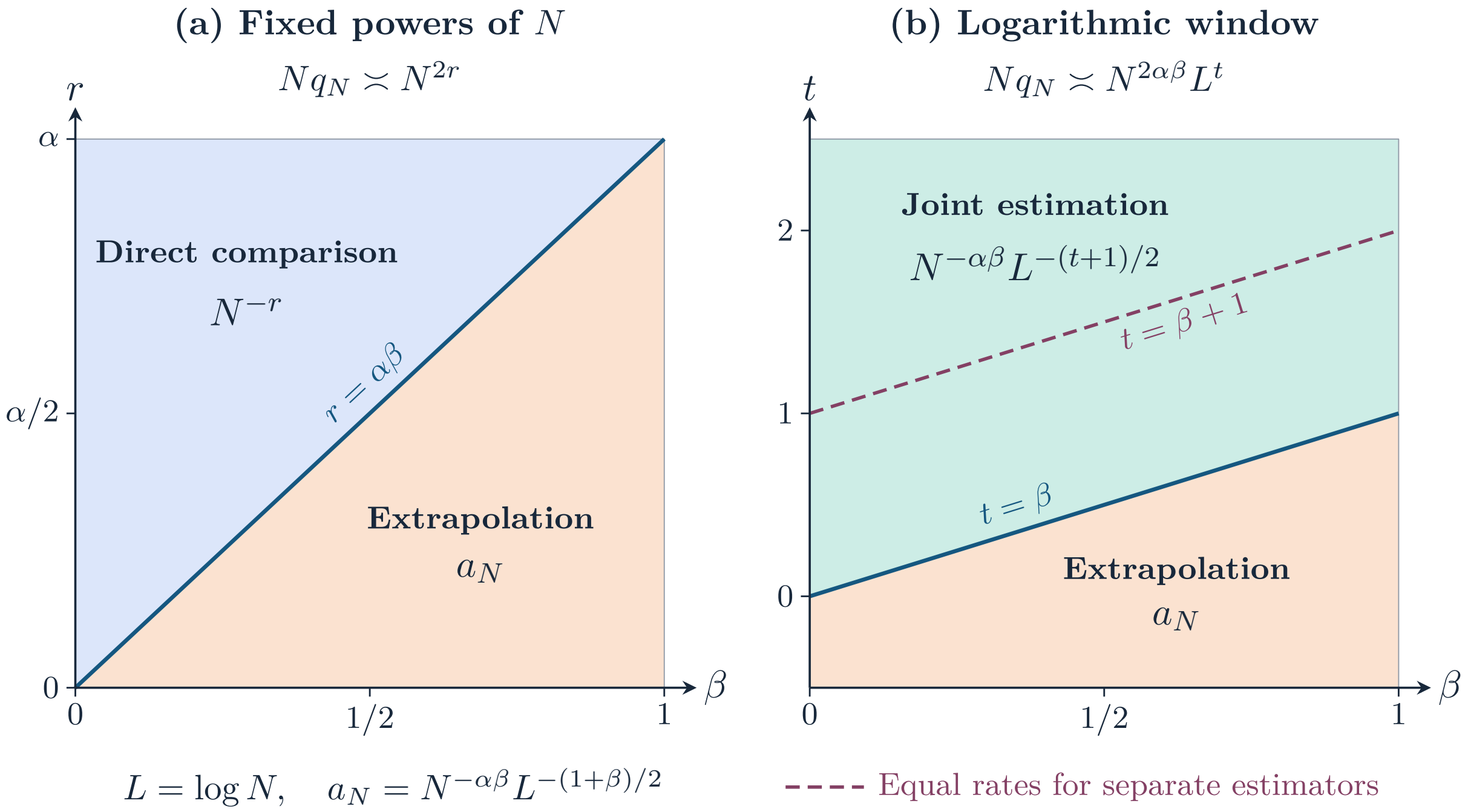

\centering
\resizebox{\linewidth}{!}{\OverlapRatePlot}
\caption{Minimax RMSE for $\theta$ and $\theta_E$ on a rectangle.
    The solid lines mark changes in the optimal rate.
    On the dashed line, the two sources alone give the same rate for $\theta_E$.}
\label{fig:overlap-rates}
\end{figure}

Figure~\ref{fig:overlap-rates} depicts the regimes identified by Theorem~\ref{thm:powers}, which are defined by the source of information that determines the minimax rate.
Panel~(a) shows why a growing number of treated subjects can leave the rate unchanged.
For $r\le\alpha\beta$, the rate remains $a_N$, and at the boundary $r=\alpha\beta$, direct comparison alone still loses a factor $L^{(1+\beta)/2}$ relative to extrapolation.
Panel~(b) examines this boundary at the logarithmic scale by setting $\mu_N=\nn L^\ell$ for fixed real $\ell$, or equivalently $\mu_N=N^{2\alpha\beta}L^t$ with $t=\beta+\ell$.
The rate first improves for $t>\beta$.
It is then of order $(Nq_N L)^{-1/2}$, which is smaller than both $a_N$ and the rate $(Nq_N)^{-1/2}$ of direct comparison.
In this regime, neither source suffices alone.
The rate is attained by using the direct comparisons for the part of the average that is concentrated near the most difficult endpoints and extrapolation for the remainder.

\begin{remark}[Equal accuracy of the two sources]
\label{rem:tie}
    At $\mu_N\asymp a_N^{-2}$, consider estimating $\theta_E$ when all covariates and treatment indicators are available.
    If outcomes are observed only on $D$, or only on $E$, the minimax RMSE is of order $a_N$ in either experiment.
    With both sets of outcomes, it is of order $a_N/\sqrt{L}$.
    The same gain over extrapolation holds for $\theta$, since $\theta_D$ is estimated at the rate $\dn=o(a_N)$.
    These claims are proved in Section~\ref{proof:remarks} of the supplement.
\end{remark}

The transition depends on the position of $D$ and not only on the distribution of the propensity score.
To illustrate, take a single covariate that is uniformly distributed on $[-1,1]$, $\rho=2$, known $e=1/2$ on $D$, and $q_N=N^{-0.92}/4$ on $E$, so that $r=0.04$.
The regions $D=[-1/2,1/2]$ and $D=[-1,0]$ have the same mass and induce the same distribution of the propensity score, but the respective values of $\beta/2$ are approximately $0.059$ and $0.018$ (Figure~\ref{fig:geometry-supp} of the supplement).
By Theorem~\ref{thm:powers}(a), the rare comparisons improve the rate for the second region and not for the first.

\subsection{Necessity of geometric approximation}
\label{sec:necessity}

The preceding rates rely on the geometric bounds in Assumption~\ref{ass:effect}.
To determine how much regularity extrapolation across a fixed gap requires, we return to Assumption~\ref{ass:design}(i) and replace Assumption~\ref{ass:effect} with the condition that $\tau$ agrees $F$-almost everywhere with a function in $\cT(u)$, for a general sequence $u$ as in \eqref{eq:class}.
Let $\cT^{\mathrm{pol}}(u)$ denote the set of polynomials in $\cT(u)$, and call a rate polynomial if it is $O(N^{-c})$ for some $c>0$.
The following result gives a lower bound that applies even when every candidate effect is a polynomial, and it characterizes the sequences $u$ that admit a polynomial rate.

\begin{theorem}[Geometric approximation]
\label{thm:criterion}
    Suppose that Assumption~\ref{ass:design}(i) holds, together with Assumption~\ref{ass:nuisance} if $e$ is unknown on $D$.
    Then there are constants $c,C>0$ such that, for all sufficiently large $N$,
    \begin{equation}
    \label{eq:obstruction}
        \risk_N(\theta;\cT(u))
        \ge
        \risk_N(\theta;\cT^{\mathrm{pol}}(u))
        \ge
        c\,u_{\lceil C\log N\rceil}
        .
    \end{equation}
    Moreover, each of the two risks in \eqref{eq:obstruction} decreases at a polynomial rate if and only if $\limsup_{j\to\infty}u_j^{1/j}<1$.
\end{theorem}

\begin{remark}[Identification and estimation]
\label{rem:id}
    Theorem~\ref{thm:criterion} separates identification from estimation.
    If $u_j=\exp(-\sqrt{j})$, every polynomial in the class is determined by its restriction to $D$, yet the lower bound in \eqref{eq:obstruction} decreases more slowly than every negative power of $N$.
    On the full class, even identification can fail.
    For example, if $\inf_{j\ge1}j^s u_j>0$ for some $s>0$, the class contains a nonzero smooth function supported in $E$ with positive mean (Section~\ref{proof:remarks} of the supplement).
    The theorem concerns the full class of effects allowed by the bounds.
    In contrast, a one-parameter family $\{cg:|c|\le1\}$ with a known continuous function $g$ satisfying $F[\1_Dg^2]>0$ admits the rate $N^{-1/2}$ when $e$ is known, whether or not $g$ is analytic.
\end{remark}

\section{Proofs}
\label{sec:proofs}

In this section, we prove Theorems~\ref{thm:fixed} and~\ref{thm:powers}.
The comparisons on $D$ constrain the size of a change in the CATE, whereas the target depends on the integral of this change over $J$.
The lower bounds therefore rest on changes with a large integral that are difficult to detect, and the upper bounds on an estimate of the integral in a polynomial basis adapted to $D$.
In each subsection, we first state the lemmas on which the bounds rest, then prove the bounds given these lemmas, and finally comment on the steps that require new arguments.
The lemmas are proved in Sections~\ref{proof:hide}--\ref{proof:weights} of the supplement, and Section~\ref{sec:roadmap} of the supplement gives a roadmap of the proofs.
Theorem~\ref{thm:criterion} rests on a separate comparison of two effects and is proved in Section~\ref{proof:criterion} of the supplement.

\subsection{Lower bounds}
\label{sec:lower}

We use the method of two fuzzy hypotheses \citep[Section~2.7.4]{tsybakov2009introduction}, with a common covariate distribution $F$ and with effects $0$ and $g$.
For a function $g$, a mixture with effect $g$ is a mixture of distributions of $(O_1,\ldots,O_{2N})$ under elements of the model whose CATE is $g$.
Let $\QQ_0$ and $\QQ_1$ be mixtures with effects $0$ and $g$, respectively, and write $\TV$ for the total variation distance and $\KL$ for the Kullback--Leibler divergence.
Lemma~\ref{lem:testing} of the supplement shows that, for $H\in\{J,D,E\}$ and every estimator $\hat{\theta}$,
\begin{equation}
\label{eq:testmain}
    \Err_H(\hat{\theta})^2
    \ge
    \frac{\{F[\1_H g]\}^2}{8}
    \{1-\TV(\QQ_0,\QQ_1)\}
    .
\end{equation}
The lower bounds therefore require changes $g$ for which $F[\1_Hg]$ is large while the two mixtures remain close.
Lemmas~\ref{lem:hide} and~\ref{lem:jointtest} bound the distance between the mixtures, and Lemmas~\ref{lem:extreme} and~\ref{lem:plateau} provide the changes.

\subsubsection{Testing bounds}
We first describe the changes $g$ that the observations cannot detect in the fixed-gap experiment.
These are the functions $g\in\cT(B,\rho)$ satisfying
\begin{equation}
\label{eq:hideconditions}
    |g|_J
    \le
    \frac{1}{8}
    ,\quad
    |g|_D
    \le
    c_1\dn
\end{equation}
for a small constant $c_1>0$.
When $e$ is unknown and $S<d/2$, a derivative condition is also needed.
For a multi-index $\bnu=(\nu_1,\ldots,\nu_d)$, write $|\bnu|=\sum_{i=1}^d\nu_i$ and denote the corresponding partial derivative by $\partial^{\bnu}$.
Let $\hn=1/\lceil N^{\max\{1/d,2/(2S+d)\}}\rceil$ and $D_{\hn}=\{x\in J:\dist(x,D)\le\hn\}$.
The mesh $\hn$ equals $1/\lceil N^{2/(2S+d)}\rceil$ when $S<d/2$, and it reduces to $1/\lceil N^{1/d}\rceil$ when $S\ge d/2$, a case that enters only the upper bounds of Section~\ref{sec:upper}.
The condition is
\begin{equation}
\label{eq:hidederiv}
    |\partial^{\bnu}g|_{D_{\hn}}
    \le
    c_1\dn\hn^{-|\bnu|}
    ,\quad
    0\le|\bnu|\le\lceil s_b\rceil
    .
\end{equation}
These derivative bounds allow the control regression to vary with the shape of $g$ while retaining its prescribed smoothness.
Under these conditions, the two hypotheses cannot be distinguished, even though the covariate distribution is the same under both.

\begin{lemma}[Testing under confounding]
\label{lem:hide}
    Suppose that the conditions of Theorem~\ref{thm:fixed} hold and that $g\in\cT(B,\rho)$ satisfies \eqref{eq:hideconditions} and, when $e$ is unknown and $S<d/2$, also \eqref{eq:hidederiv}.
    If $c_1$ is sufficiently small, then for all sufficiently large $N$ there exist mixtures $\QQ_0$ and $\QQ_1$ with effects $0$ and $g$, respectively, such that $\TV(\QQ_0,\QQ_1)\le1/2$.
\end{lemma}

We next consider the rare-treatment experiment, in which the treated outcomes on $E$ can also distinguish the two hypotheses.
We retain the mixtures of Lemma~\ref{lem:hide} on $D$ and take a common control mean $1/2$ on $E$, so that only the treated mean on $E$ changes by $g$.
Conditionally on the covariates and the treatment assignments, each treated observation on $E$ then contributes at most $4g(X)^2$ to the Kullback--Leibler divergence.
With $\norm{g}_F^2=F[g^2]$, summing these contributions gives the following bound for the full sample.

\begin{lemma}[Testing with rare treatment]
\label{lem:jointtest}
    Suppose that the conditions of Theorem~\ref{thm:powers} hold and that $g$ satisfies the conditions of Lemma~\ref{lem:hide}.
    Then, for all sufficiently large $N$, there exist mixtures $\QQ_0$ and $\QQ_1$ with effects $0$ and $g$, respectively, and with the constant treatment probability $q_N$ on $E$, such that
    \begin{equation*}
        \TV(\QQ_0,\QQ_1)
        \le
        \frac{1}{2}+2\sqrt{Nq_N}\norm{\1_Eg}_F
        .
    \end{equation*}
\end{lemma}

\subsubsection{Least favorable effects}
To apply Lemma~\ref{lem:hide}, we construct a function that is small on $D$ and grows away from a side of $D$ attaining $\beta$.
For each proper subinterval $I_i$, Lemma~\ref{lem:coordinate} of the supplement provides a conformal map $z_i$ from $\cE_\rho$ onto $\cE_{\lambda_i}$, with $\lambda_i>\rho$, that maps $I_i$ increasingly onto $[-1,1]$.
For real $y$, write $\Lambda(y)=1$ if $|y|\le1$ and $\Lambda(y)=|y|+\sqrt{y^2-1}$ otherwise.
The relation
\begin{equation}
\label{eq:mainmap}
    \log\Lambda(z_i(x_i))
    =
    \{1-\beta_{I_i}(x_i)\}\log\lambda_i
    ,\quad
    -1\le x_i\le1
    ,
\end{equation}
expresses the growth of a Chebyshev polynomial in the transformed coordinate in terms of the harmonic measure, because $|T_n(y)|=\{\Lambda(y)^n+\Lambda(y)^{-n}\}/2$ for $|y|\ge1$.

Choose a coordinate $i$ attaining the minimum in \eqref{eq:beta}, write $I_i=[\iota_0,\iota_1]$, and take $n$ such that $B\sqrt{1+2n}\lambda_i^{-2n}\asymp\dn$.
We consider the effect
\begin{equation}
\label{eq:extrememain}
    g_N(x)
    =
    c\,\dn(x_i-\iota_0)^2(x_i-\iota_1)^2q_\ast(x_i)T_n(z_i(x_i))^2
    ,
\end{equation}
where $c>0$ is a constant and $q_\ast$ is a fixed polynomial that is positive on $[-1,1]$.
The next lemma shows that $g_N$ satisfies the conditions of Lemma~\ref{lem:hide} and bounds its first two moments over $E$.

\begin{lemma}[Growth and concentration]
\label{lem:extreme}
    Suppose that the conditions of Theorem~\ref{thm:fixed} hold.
    Then $c$ and $q_\ast$ in \eqref{eq:extrememain} can be chosen such that $g_N$ is nonnegative, belongs to $\cT(B,\rho)$, satisfies the conditions of Lemma~\ref{lem:hide} and
    \begin{equation*}
        F[\1_Eg_N]
        \gtrsim
        a_N
        ,\quad
        F[\1_Eg_N^2]
        \lesssim
        a_N^2L
        .
    \end{equation*}
\end{lemma}

The effect of Lemma~\ref{lem:extreme} is concentrated near an endpoint, which the bound of Lemma~\ref{lem:jointtest} penalizes when $r>\alpha\beta$.
For this range, we need a change of the mean of order $N^{-r}$ whose $L^2(F)$ norm is of the same order, and such a change has to be spread over a set of fixed positive mass.
When $r<\alpha$, the strict inequality $\beta<r/\alpha$ provides the room to do so, which leads to the following lemma.

\begin{lemma}[Growth on a set of fixed mass]
\label{lem:plateau}
    Suppose that the conditions of Theorem~\ref{thm:powers}(a) hold with $\alpha\beta<r<\alpha$.
    Then, for every sufficiently small fixed $c>0$, there is a nonnegative polynomial $g_N\in\cT(B,\rho)$ that satisfies the conditions of Lemma~\ref{lem:hide} and
    \begin{equation*}
        |g_N|_J
        \le
        cN^{-r}
        ,\quad
        F[\1_Eg_N]
        \gtrsim
        N^{-r}
        .
    \end{equation*}
\end{lemma}

\subsubsection{Proofs of the lower bounds}
We now combine \eqref{eq:testmain} with the four lemmas.

\begin{proof}[Proof of the lower bounds in Theorem~\ref{thm:fixed}]
    Let $g_N$ be the effect of Lemma~\ref{lem:extreme}, and let $\QQ_0$ and $\QQ_1$ be the mixtures of Lemma~\ref{lem:hide} with effects $0$ and $g_N$.
    For $H\in\{J,E\}$ and every estimator $\hat{\theta}$,
    \begin{equation*}
        \Err_H^0(\hat{\theta})^2
        \ge
        \frac{\{F[\1_Hg_N]\}^2}{8}
        \{1-\TV(\QQ_0,\QQ_1)\}
        \ge
        \frac{\{F[\1_Eg_N]\}^2}{16}
        \ge
        c\,a_N^2
        ,
    \end{equation*}
    where the first inequality is \eqref{eq:testmain}, the second follows from Lemma~\ref{lem:hide} and from $Fg_N\ge F[\1_Eg_N]$ for the nonnegative function $g_N$, and the third follows from Lemma~\ref{lem:extreme}.
    Hence
    \begin{equation}
    \label{lb:fixed}
        \Err_H^0(\hat{\theta})
        \ge
        c\,a_N
        \quad
        \text{for every }\hat{\theta},\quad H\in\{J,E\}
        .
    \end{equation}
    For $H=D$, the constant function $g=c_1\dn$ belongs to $\cT(B,\rho)$ for large $N$ and satisfies \eqref{eq:hideconditions} and \eqref{eq:hidederiv}.
    Since $F[\1_Dg]=c_1F(D)\dn$, the same two steps give $\Err_D^0(\hat{\theta})\ge c\,\dn$ for every $\hat{\theta}$.
\end{proof}

\begin{proof}[Proof of the lower bounds in Theorem~\ref{thm:powers}(a)]
    We choose the change $g$ according to the value of $r$.
    For $0\le r\le\alpha\beta$, let $g=g_N$ be the effect of Lemma~\ref{lem:extreme}.
    Then
    \begin{equation*}
        Nq_NF[\1_Eg_N^2]
        \lesssim
        N^{2r}a_N^2L
        =
        N^{2(r-\alpha\beta)}L^{-\beta}
        =
        o(1)
        ,
    \end{equation*}
    where the first step follows from \eqref{eq:rareprob} and Lemma~\ref{lem:extreme}, and the second from the definition of $a_N$ in \eqref{eq:fixed}.
    For $\alpha\beta<r<\alpha$, let $g=g_N$ be the polynomial of Lemma~\ref{lem:plateau}, for which $Nq_NF[\1_Eg_N^2]\le C_qc^2$.
    For $r=\alpha$, the constant $g=c\,\dn$ satisfies the same bound.
    In each case, $g$ is nonnegative, and Lemma~\ref{lem:jointtest} gives $\TV(\QQ_0,\QQ_1)\le3/4$ when $c$ is sufficiently small and $N$ is sufficiently large.
    Moreover, $Fg\ge F[\1_Eg]\gtrsim\min\{a_N,N^{-r}\}$ in each case.
    Therefore \eqref{eq:testmain} yields
    \begin{equation}
    \label{lb:powers}
        \Err_H^{(r)}(\hat{\theta})
        \ge
        c\min\{a_N,N^{-r}\}
        \quad
        \text{for every }\hat{\theta},\quad H\in\{J,E\}
        .
    \end{equation}
\end{proof}

\begin{proof}[Proof of the lower bounds in Theorem~\ref{thm:powers}(b) and (c)]
    Let $g_N$ be the effect of Lemma~\ref{lem:extreme} and put $g=c\chi_Ng_N$ for a constant $0<c\le1$.
    Since $\chi_N\le1$, the function $g$ satisfies the conditions of Lemma~\ref{lem:hide}.
    Moreover,
    \begin{equation*}
        Nq_NF[\1_Eg^2]
        \lesssim
        c^2\mu_N\chi_N^2a_N^2L
        =
        c^2\frac{\mu_N/\nn}{1+\mu_N/\nn}
        \le
        c^2
        ,
    \end{equation*}
    where the first step follows from $Nq_N\le C_q\mu_N$ and Lemma~\ref{lem:extreme}, and the second from $\nn a_N^2L=1$ and the definition of $\chi_N$.
    For $c$ sufficiently small, Lemma~\ref{lem:jointtest} gives $\TV(\QQ_0,\QQ_1)\le3/4$.
    Since $Fg\ge F[\1_Eg]\gtrsim c\chi_Na_N$, the bound \eqref{eq:testmain} implies
    \begin{equation}
    \label{lb:counts}
        \Err_H^{[\mu]}(\hat{\theta})
        \ge
        c\,a_N\chi_N
        \quad
        \text{for every }\hat{\theta},\quad H\in\{J,E\}
        .
    \end{equation}
\end{proof}

\begin{remark}[Mixtures under confounding]
\label{rem:separate}
    The mixtures of Lemma~\ref{lem:hide} use Bernoulli potential outcomes with means $b_j$ and $b_j+jg$ under hypothesis $j\in\{0,1\}$.
    On $E$, we set $b_j=1/2-jeg$, so that the observed outcome has mean $1/2$ under either hypothesis.
    If $\alpha=1/2$, taking $b_j=1/2$ on $D$ and a common propensity score gives $\KL(\QQ_0,\QQ_1)\le 8NF[\1_Deg^2]\le 8c_1^2$, which suffices by Pinsker's inequality \citep[Lemma~2.5]{tsybakov2009introduction}.
    If $\alpha<1/2$, the bound $8c_1^2N\dn^2$ diverges, and we vary both nuisance functions on $D$, following the mixture approach of \citet{robins2009semiparametric} and \citet{kennedy2024minimax}.
    Independent random signs on a grid of mesh $\hn$ generate a smooth random function $\Xi$ with $\EE_\Xi[\Xi(x)]=0$ and $\EE_\Xi[\Xi(x)^2]=1$ at every $x$, where $\EE_\Xi$ denotes expectation with respect to the signs.
    For $e_0=1/2$ and a small multiple $\varsigma$ of $\hn^{s_e}$, we set
    \begin{equation}
    \label{eq:priorsmain}
        e
        =
        e_0+e_0(1-e_0)\varsigma\Xi
        ,\quad
        b_j
        =
        \frac{1}{2}-je_0g+(-1)^j\frac{g}{2\varsigma}\Xi
        .
    \end{equation}
    Since $\hn^S\asymp\dn$, the random terms are of order at most $\hn^{s_e}$ and $\hn^{s_b}$, respectively, and their covariance cancels the change in the treated mean.
    Indeed, the three moments that determine the conditional distribution of $(A,Y)$ given $X$ after mixing are
    \begin{equation*}
        \EE_\Xi[e]
        =
        e_0
        ,\quad
        \EE_\Xi[b_j+jeg]
        =
        \frac{1}{2}
        ,\quad
        \EE_\Xi[e(b_j+jg)]
        =
        \frac{e_0}{2}+\frac{e_0(1-e_0)g}{2}
        ,
    \end{equation*}
    and none of them depends on $j$.
    A single observation thus has the same distribution under both mixtures, and only groups of observations that share signs can distinguish them.
    Section~\ref{proof:hide} of the supplement bounds the total contribution of these groups to the squared Hellinger distance by a small multiple of $N^2\hn^{d+2S}\le1$.
    Because these mixtures conceal the very change in shape that grows fastest outside $D$, the exponents multiply in \eqref{lb:fixed}.
    The two difficulties therefore cannot be treated separately, since the larger of the rate for adjustment alone and the rate for extrapolation with known $e$ satisfies $\max\{\dn,N^{-\beta/2}L^{-(1+\beta)/2}\}=o(a_N)$ when $\alpha<1/2$.
\end{remark}

\begin{remark}[Least favorable effects]
\label{rem:concentrated}
    In \eqref{eq:extrememain}, the Chebyshev polynomial is squared to prevent cancellation between the two ends of the range, and the two quadratic factors make the effect vanish at the endpoints of $I_i$.
    The polynomial $q_\ast$ has zeros at selected points of the boundary of the ellipse.
    These zeros allow us to apply van der Corput's lemma \citep[Chapter~VIII]{stein1993harmonic} uniformly over the Chebyshev coefficients of $g_N$, which retains the factor $\sqrt{1+2n}$ that a bound on the supremum over the ellipse would lose.
    The second moment in Lemma~\ref{lem:extreme} determines the critical count $\nn$, because the information in the treated outcomes on $E$ depends on the square of the change before averaging.
    For $r>\alpha\beta$, rescaling this effect so that $\norm{\1_Eg}_F\lesssim N^{-r}$ only guarantees a mean of order $N^{-r}/\sqrt{L}$, because the effect is concentrated near the endpoints.
    Lemma~\ref{lem:plateau} avoids the loss of the factor $\sqrt{L}$ in the range $\alpha\beta<r<\alpha$.
    Its polynomial is the probability that at most a small fixed fraction of $k\asymp L$ Bernoulli trials fail, where the success probability is $P(x)^2/|P|_J^2$ for a polynomial $P$ obtained from $\lambda_i^{-n_0}T_{n_0}\circ z_i$ with a large fixed degree $n_0$.
    This probability approaches one on a fixed neighborhood of a maximizer of $|P|$ and decays exponentially in $k$ on $D$.
\end{remark}

\subsection{Upper bounds}
\label{sec:upper}

We now construct estimators that attain the lower bounds of Section~\ref{sec:lower}.
The first $N$ observations are used to fit a polynomial to the CATE on $D$, and the last $N$ observations determine how this fit is averaged over the target population.
Under rare treatment, the outcomes on $E$ in the second half of the sample are also used for the part of the average that is most sensitive to extrapolation.
The estimators use $D$, the constants $B$ and $\rho$, and the applicable smoothness indices, and they serve to establish the minimax rates.

\subsubsection{Estimators}
We first describe the polynomial spaces in which the CATE is fitted.
Use the maps $z_i$ of \eqref{eq:mainmap}, with $z_i(x_i)=x_i$ and $\lambda_i=\rho$ for each unrestricted coordinate.
Then $Z(x)=(z_1(x_1),\ldots,z_d(x_d))$ maps $D$ onto $J$.
As the transformed ellipses have different sizes, the approximation spaces are defined through the weighted degree
\begin{equation*}
    l(\bnu)
    =
    \sum_{i=1}^d\nu_i\frac{\log\lambda_i}{\log\rho}
    ,\quad
    \cP_j
    =
    \operatorname{span}\{y^{\bnu}:\bnu\in\{0,1,\ldots\}^d,\ l(\bnu)<j+1\}
    ,
\end{equation*}
where $y^{\bnu}=\prod_{i=1}^dy_i^{\nu_i}$ for $y\in J$.
Write $U$ for the uniform distribution on $J$, $\norm{P}_U^2=U[P^2]$, and $Q_j$ for the $L^2(U)$ projection of $\tau\circ Z^{-1}$ onto $\cP_j$, with $\cP_{-1}=\{0\}$ and $Q_{-1}=0$.
To compare the approximation on $D$ with the growth on the full cube, define
\begin{equation*}
    \omega_j
    =
    B\sqrt{1+j}\,\rho^{-j}
    ,\quad
    K_j
    =
    \frac{\rho^{(1-\beta)j}}{1+j}
    ,\quad
    M
    =
    \max\{j\ge0:\omega_j\ge\dn\}
    ,
\end{equation*}
where $j\ge0$ and the degree $M$ of the fit is defined for $\dn<B$.
Choose an orthonormal basis $\phi$ of $\cP_M$ in $L^2(U)$, ordered so that its first $\dim\cP_j$ elements span $\cP_j$ for every $0\le j\le M$.
A subscript $[j]$ on a vector selects the coordinates added in passing from $\cP_{j-1}$ to $\cP_j$.
Write $W=Z(X)$ and $W_i=Z(X_i)$, so that $W_i\in J$ precisely when $X_i\in D$, and let $\coef_M$ denote the coefficient vector of $Q_M$, that is, $Q_M=\coef_M^\top\phi$.

To estimate $\coef_M$, we use treatment comparisons among the subjects in $D$.
For a polynomial $P\in\cP_M$ and responses $\boldsymbol{R}=(R_1,\ldots,R_N)^\top$, let $\hat{\Gamma}(P,\boldsymbol{R})$ denote the empirical moment used in the fit, which depends on the available information as summarized in Table~\ref{tab:info}.
When the propensity score is known, we use
\begin{equation}
\label{eq:knownmoment}
    \hat{\Gamma}(P,\boldsymbol{R})
    =
    \frac{1}{N}\sum_{i=1}^N
    \1_J(W_i)P(W_i)\{A_i-e(X_i)\}R_i
    .
\end{equation}
Centering the treatment as in \citet{robinson1988root} gives a moment with mean zero at $R_i=Y_i-A_i\tau(X_i)$.

When $e$ is unknown, we compare nearby subjects, as in difference-based variance estimation \citep{shen2020optimal}.
Partition $J$ into cubes of side $2\hn$ and write $y\sim y'$ if the points $y$ and $y'$ lie in the same cube of this partition.
When $\max\{s_b,s_e\}\le1$, we use
\begin{equation}
\label{eq:pairmoment}
    \hat{\Gamma}(P,\boldsymbol{R})
    =
    \frac{\hn^{-d}}{N(N-1)}
    \sum_{1\le i\ne i'\le N}
    \1\{W_i\sim W_{i'}\}P(W_i)(A_i-A_{i'})(R_i-R_{i'})
    .
\end{equation}
At $R_i=Y_i-A_i\tau(X_i)$, the conditional mean of $(A_i-A_{i'})(R_i-R_{i'})$ given $(X_i,X_{i'})$ is $\{e(X_i)-e(X_{i'})\}\{b(X_i)-b(X_{i'})\}$ by independence of the observations.
Within a cube, this product is $O(\hn^S)$, and for $\norm{P}_U=1$, the standard deviation of \eqref{eq:pairmoment} is $O(N^{-1/2}+N^{-1}\hn^{-d/2})$.
Both bounds are $O(\dn)$ by the choice of $\hn$.
When $\max\{s_b,s_e\}>1$, first differences can leave a larger bias.
If $S\ge d/2$, we remove local polynomial trends from the treatment indicators and the responses within tuples of observations in the same cube, using the moment \eqref{eq:tuplemoment} of the supplement.
If $S<d/2$, such tuples can be too rare, and we use $F|_D$ to form a projection kernel for pairs, as in \eqref{eq:projectmoment} of the supplement.
Section~\ref{proof:dir} of the supplement gives these two constructions and their moment bounds.

\begin{table}[htbp]
\centering
\caption{Moments used to fit the CATE on a known rectangle.
    The last two moments are defined in Section~\ref{proof:dir} of the supplement.}
\label{tab:info}
\small
\begin{tabular*}{\linewidth}{@{\extracolsep{\fill}}lll@{}}
\toprule
Propensity score on $D$ & Comparison & Use of $F$\\
\midrule
Known & Centered treatment \eqref{eq:knownmoment} & None\\
Unknown, $\max\{s_b,s_e\}\le1$ & Differences within cubes \eqref{eq:pairmoment} & None\\
Unknown, $\max\{s_b,s_e\}>1$, $S\ge d/2$ & Local polynomial residuals \eqref{eq:tuplemoment} & None\\
Unknown, $\max\{s_b,s_e\}>1$, $S<d/2$ & Projected pairs \eqref{eq:projectmoment} & $F|_D$\\
\bottomrule
\end{tabular*}
\end{table}

With the responses evaluated componentwise, each moment leads to the estimating equations $\hat{\Gamma}(P,Y-A\hat{\coef}^{\top}\phi(W))=0$ for all $P\in\cP_M$.
These equations are linear in $\hat{\coef}$.
Let $\hat{G}$ be the matrix and $\hat{\Gamma}(\phi,Y)$ the vector defined by
\begin{equation}
\label{eq:normal}
    \dir^\top\hat{G}\dir'
    =
    \hat{\Gamma}(\dir^\top\phi,A(\dir')^\top\phi(W))
    ,
    \quad
    \dir^\top\hat{\Gamma}(\phi,Y)
    =
    \hat{\Gamma}(\dir^\top\phi,Y)
\end{equation}
for all coefficient vectors $\dir$ and $\dir'$, and set $\hat{\coef}=\hat{G}^{-1}\hat{\Gamma}(\phi,Y)$ if $\hat{G}$ is invertible and $\hat{\coef}=0$ otherwise.

The fit is averaged over the second half of the sample.
Write $\pr$ for the empirical average over the last $N$ observations and $\boldsymbol{X}=(X_{N+1},\ldots,X_{2N})$ for their covariates, and set
\begin{equation}
\label{eq:phibar}
    \bar{\phi}_H
    =
    \pr[\1_H(X)\phi(W)]
    =
    \frac{1}{N}\sum_{i=N+1}^{2N}\1_H(X_i)\phi(W_i)
    .
\end{equation}
For $c\ge0$, let $[x]_c=\max\{-c,\min\{c,x\}\}$ denote the value of $x$ clipped to $[-c,c]$.
With the constant $C_\ast$ of Lemma~\ref{lem:integrate} below, we estimate the contributions of the two regions by
\begin{equation}
\label{eq:thetaD}
    \hat{\theta}_D
    =
    \bigl[
        \bar{\phi}_D^\top\hat{\coef}
    \bigr]_{2B}
\end{equation}
and
\begin{equation}
\label{eq:thetahat}
    \hat{\theta}_H
    =
    \Biggl[\sum_{j=0}^{M}
        \bigl[
            \bar{\phi}_{H,[j]}^\top\hat{\coef}_{[j]}
        \bigr]_{C_\ast\omega_j\norm{\bar{\phi}_{H,[j]}}_2}
    \Biggr]_{2B}
    ,\quad
    H\in\{J,E\}
    .
\end{equation}
Both estimators are set to zero if $\dn\ge B$ or if the first half of the sample contains too few observations to form the required moment.
In \eqref{eq:thetahat}, the contribution of each block $[j]$ is clipped at the level implied by the approximation bound of Lemma~\ref{lem:integrate}.

Under rare treatment with $q_N>0$, the second half of the sample also provides direct comparisons on $E$.
Write $N_E$ for the number of subjects in the second half with $X_i\in E$ and $N_{E,j}$ for the number of these subjects with $A_i=j$.
Let $w=(w_{N+1},\ldots,w_{2N})$ be weights that depend only on $\boldsymbol{X}$ and satisfy $w_i=0$ for $X_i\in D$, and put $\norm{w}_N^2=\pr[w^2]$.
When $N_{E,0}$ and $N_{E,1}$ are positive, we estimate $\pr[w\tau]$ by
\begin{equation}
\label{eq:weightedmeans}
    \hat{\theta}_w
    =
    \frac{N_E}{N}
    \sum_{j=0}^1\frac{2j-1}{N_{E,j}}
    \sum_{\substack{N<i\le2N\\ X_i\in E,\ A_i=j}}
    w_iY_i
    ,
\end{equation}
and we set $\hat{\theta}_w=0$ otherwise.
The remaining part $\pr[(\1_H-w)\tau]$ of the empirical target $\pr[\1_H\tau]$ is estimated by applying the linear functional $L_H(P)=\pr[(\1_H-w)(P\circ Z)]$ to the fit.
For fixed powers, we use $\hat{\theta}_H^{(r)}=\hat{\theta}_H$ from \eqref{eq:thetahat} if $0\le r\le\alpha\beta$, and the weights $w=\1_E$ with $\hat{\theta}_E^{(r)}=\hat{\theta}_{\1_E}$ and $\hat{\theta}_J^{(r)}=\hat{\theta}_D+\hat{\theta}_{\1_E}$ if $\alpha\beta<r\le\alpha$.
For general counts, we use $\hat{\theta}_H^{[\mu]}=\hat{\theta}_H$ if $\mu_N\le\nn$ and, for $\mu_N>\nn$ and a fixed $\ell_0>0$,
\begin{equation}
\label{eq:jointestimate}
    \hat{\theta}_H^{[\mu]}
    =
    \bigl[
        \hat{\theta}_w+L_H(\hat{\coef}^{\top}\phi)
    \bigr]_B
    ,\quad
    H\in\{J,E\}
    ,
\end{equation}
where $w$ denotes the weights of Lemma~\ref{lem:weights} below with $\ell_1>1+\ell_0/2$, with the convention of \eqref{eq:thetahat} when the fit cannot be formed.

\subsubsection{Error bounds}
The analysis of these estimators rests on four lemmas.
The first bounds the approximation errors of the projections $Q_j$ by multiples of $\omega_j$ and the integrated growth of polynomials in $\cP_j$ by multiples of $K_j$.

\begin{lemma}[Approximation and integrated growth]
\label{lem:integrate}
    Suppose that the conditions of Theorem~\ref{thm:fixed} hold.
    Then there is a constant $C_\ast\ge1$ depending only on $d$ and $\rho$ such that, for every $j\ge0$,
    \begin{equation*}
        \norm{\tau\circ Z^{-1}-Q_{j-1}}_U
        \le
        C_\ast\omega_j
        ,\quad
        \tau
        =
        \sum_{k=0}^{\infty}(Q_k-Q_{k-1})\circ Z
        ,
    \end{equation*}
    where the series converges uniformly on $J$.
    Moreover, every $P\in\cP_j$ with $\norm{P}_U\le1$ satisfies
    \begin{equation*}
        F[|P\circ Z|]
        \lesssim
        K_j
        ,\quad
        |P\circ Z|_J
        \lesssim
        (1+j)^C\rho^{(1-\beta)j}
        .
    \end{equation*}
\end{lemma}

The second lemma controls a linear functional of the fitted coefficients, which is what each block in \eqref{eq:thetahat} involves conditionally on $\boldsymbol{X}$.
Write $G=\EE_\xi[\hat{G}]$ and $\cG=\{\norm{\hat{G}-G}\le\dn^{1/4}\}$, where $\norm{\cdot}$ is the operator norm.

\begin{lemma}[Directional error]
\label{lem:dir}
    Suppose that the conditions of Theorem~\ref{thm:fixed} hold.
    Then, for all sufficiently large $N$, $\hat{G}$ is invertible on $\cG$, $\PP_\xi(\cG^c)\lesssim(1+M)^C\dn^3$, and every deterministic vector $\dir$ satisfies
    \begin{equation*}
        \EE_\xi\bigl[
            \1_{\cG}\{\dir^\top(\hat{\coef}-\coef_M)\}^2
        \bigr]
        \lesssim
        \dn^2\norm{\dir}_2^2
        .
    \end{equation*}
\end{lemma}

The third lemma bounds the error of the direct estimate \eqref{eq:weightedmeans} for arbitrary weights.

\begin{lemma}[Direct comparison]
\label{lem:direct}
    Suppose that Assumptions~\ref{ass:design}(ii) and~\ref{ass:effect} hold with $q_N>0$.
    Then all weights $w$ that depend only on $\boldsymbol{X}$ and vanish on $D$ satisfy
    \begin{equation}
    \label{eq:directweight}
        \EE_\xi[(\hat{\theta}_w-\pr[w\tau])^2]
        \lesssim
        \frac{\EE_{F^N}[\norm{w}_N^2]}{Nq_N}
        .
    \end{equation}
\end{lemma}

The fourth lemma provides weights for which the direct estimate has a small variance, while $\1_H-w$ is nearly orthogonal to the polynomials whose averages are most amplified by extrapolation.
Denote by $\norm{L_H}_j$ the supremum of $|L_H(P)|$ over $P\in\cP_j$ with $\norm{P}_U\le1$.

\begin{lemma}[Projection weights]
\label{lem:weights}
    Suppose that the conditions of Theorem~\ref{thm:powers} hold and let $\ell_1>0$ be fixed.
    Then, for all sufficiently large $N$, there exist weights $w$ that depend only on $\boldsymbol{X}$ and on the specified model parameters, vanish on $D$, and satisfy $\norm{w}_N\le1$ and $\EE_{F^N}[\norm{w}_N^2]\lesssim M^{-1}$.
    Moreover, for $H\in\{J,E\}$, almost surely,
    \begin{equation*}
        \dn\norm{L_H}_M
        +
        \sum_{j=M+1}^{\infty}\omega_j\norm{L_H}_j
        \lesssim
        \dn\rho^{(1-\beta)M}M^{-\ell_1}
        .
    \end{equation*}
\end{lemma}

\subsubsection{Proofs of the upper bounds}
We now derive the upper bounds from the four lemmas and combine them with the lower bounds of Section~\ref{sec:lower}.

\begin{proof}[Proof of the upper bounds in Theorem~\ref{thm:fixed}]
    Let $H\in\{J,E\}$.
    Since $Q_j-Q_{j-1}$ is the projection of $\tau\circ Z^{-1}-Q_{j-1}$ onto $\cP_j$, Lemma~\ref{lem:integrate} gives
    \begin{equation}
    \label{eq:mainblocknorm}
        \norm{Q_j-Q_{j-1}}_U
        \le
        C_\ast\omega_j
        \quad
        (j\ge0)
        ,\quad
        \norm{\coef_{M,[j]}}_2
        =
        \norm{Q_j-Q_{j-1}}_U
        \quad
        (0\le j\le M)
        .
    \end{equation}
    By the Cauchy--Schwarz inequality, the clipping interval of block $[j]$ in \eqref{eq:thetahat} thus contains $\bar{\phi}_{H,[j]}^\top\coef_{M,[j]}$.
    Let $\Delta_j$ denote the difference between the clipped estimate of block $[j]$ and $\bar{\phi}_{H,[j]}^\top\coef_{M,[j]}$.
    Then
    \begin{equation}
    \label{eq:mainblockerror}
        \bigl\{
            \EE_\xi[\1_{\cG}\Delta_j^2\mid\boldsymbol{X}]
        \bigr\}^{1/2}
        \lesssim
        \min\{\dn,\omega_j\}\norm{\bar{\phi}_{H,[j]}}_2
        .
    \end{equation}
    Here, the bound with $\dn$ follows from Lemma~\ref{lem:dir}, applied conditionally on $\boldsymbol{X}$ to the vector $\bar{\phi}_{H,[j]}$ padded with zeros outside the block, because clipping to an interval that contains the target does not increase the error.
    The bound with $\omega_j$ follows from the length $2C_\ast\omega_j\norm{\bar{\phi}_{H,[j]}}_2$ of the clipping interval.

    We next bound the second moment of $\bar{\phi}_{H,[j]}$.
    For a unit vector $\dir$ supported on the block $[j]$, the polynomial $\dir^\top\phi$ belongs to $\cP_j$ and has unit norm, so that Lemma~\ref{lem:integrate} bounds $|\EE_\xi[\dir^\top\bar{\phi}_H]|$ by a multiple of $K_j$ and $|\dir^\top\phi\circ Z|_J$ by a multiple of $(1+M)^C\rho^{(1-\beta)M}$.
    Hence
    \begin{equation}
    \label{eq:mainblockmoment}
        \bigl\{
            \EE_\xi[\norm{\bar{\phi}_{H,[j]}}_2^2]
        \bigr\}^{1/2}
        \lesssim
        K_j+(1+M)^CN^{-1/2}\rho^{(1-\beta)M}
        \lesssim
        K_j
        ,
    \end{equation}
    where the second step uses $\inf_{j\ge0}K_j>0$ and $N^{-1/2}\rho^{(1-\beta)M}\lesssim\dn^\beta(1+M)^{(1-\beta)/2}$, which follows from $\omega_M\ge\dn\ge N^{-1/2}$.

    Since $\sum_{j=0}^{M}\bar{\phi}_{H,[j]}^\top\coef_{M,[j]}=\pr[\1_H(Q_M\circ Z)]$ and $|\theta_H|\le B$, the expansion of Lemma~\ref{lem:integrate} gives, whenever the fit is formed,
    \begin{equation*}
        |\hat{\theta}_H-\theta_H|
        \le
        \sum_{j=0}^{M}|\Delta_j|
        +
        \bigl|
            (\pr-F)[\1_H(Q_M\circ Z)]
        \bigr|
        +
        \sum_{j=M+1}^{\infty}\bigl|
            F[\1_H(Q_j-Q_{j-1})\circ Z]
        \bigr|
        .
    \end{equation*}
    By Lemma~\ref{lem:integrate} and \eqref{eq:mainblocknorm}, the terms of the last sum are at most $C\omega_jK_j$.
    The same lemma and $\rho^{-\beta}<1$ give $|Q_M\circ Z|_J\lesssim1$, so that the second term has root mean square $O(N^{-1/2})$.
    On $\cG^c$, the clipping at $2B$ bounds the error by $3B$, and the contribution of this event to the RMSE is $O(\PP_\xi(\cG^c)^{1/2})=o(\dn)$.
    Combining these bounds with \eqref{eq:mainblockerror} and \eqref{eq:mainblockmoment}, we obtain
    \begin{equation}
    \label{ub:fixed}
        \Err_H^0(\hat{\theta}_H)
        \lesssim
        \sum_{j=0}^{\infty}\min\{\dn,\omega_j\}K_j
        \asymp
        \dn K_M
        \asymp
        a_N
        ,\quad
        H\in\{J,E\}
        .
    \end{equation}
    The first comparison of orders uses $K_j/K_M\le(1+M-j)\rho^{-(1-\beta)(M-j)}$ for $j\le M$ and $\omega_jK_j/(\omega_MK_M)\le\rho^{-\beta(j-M)}$ for $j>M$.
    The second follows from $\omega_M\asymp\dn$ and $M\asymp L$.

    For $H=D$, the density of $W$ restricted to $J$ is bounded.
    Bessel's inequality and the variance of an empirical mean therefore give $\EE_\xi[\norm{\bar{\phi}_D}_2^2]\lesssim1+N^{-1}\dim\cP_M$.
    Applying Lemma~\ref{lem:dir} to $\bar{\phi}_D$ conditionally on $\boldsymbol{X}$ and using $\norm{\tau\circ Z^{-1}-Q_M}_U\lesssim\dn$, we obtain $\Err_D^0(\hat{\theta}_D)\lesssim\dn$.
\end{proof}

\begin{proof}[Proof of the upper bounds in Theorem~\ref{thm:powers}(a)]
    For $0\le r\le\alpha\beta$, the estimator $\hat{\theta}_H^{(r)}=\hat{\theta}_H$ ignores the outcomes on $E$, and the bound \eqref{ub:fixed} still holds because the fit uses only comparisons on $D$.
    For $\alpha\beta<r\le\alpha$,
    \begin{equation*}
        \begin{split}
            \bigl\{
                \EE_\xi[(\hat{\theta}_{\1_E}-\theta_E)^2]
            \bigr\}^{1/2}
            &\le
            \bigl\{
                \EE_\xi[(\hat{\theta}_{\1_E}-\pr[\1_E\tau])^2]
            \bigr\}^{1/2}
            +
            \bigl\{
                \EE_\xi[(\pr[\1_E\tau]-\theta_E)^2]
            \bigr\}^{1/2}
            \\
            &\lesssim
            (Nq_N)^{-1/2}+N^{-1/2}
            \\
            &\lesssim
            N^{-r}
            ,
        \end{split}
    \end{equation*}
    where the second line follows from Lemma~\ref{lem:direct} with $w=\1_E$ and from $|\tau|_J\le B$, and the third from \eqref{eq:rareprob} and $r\le1/2$.
    For $H=J$, the estimator $\hat{\theta}_D$ of \eqref{eq:thetaD} has RMSE $O(\dn)=O(N^{-r})$, since $r\le\alpha$.
    Combining the two ranges of $r$, we obtain
    \begin{equation}
    \label{ub:powers}
        \Err_H^{(r)}(\hat{\theta}_H^{(r)})
        \le
        C\min\{a_N,N^{-r}\}
        ,\quad
        0\le r\le\alpha
        ,\quad
        H\in\{J,E\}
        .
    \end{equation}
\end{proof}

\begin{proof}[Proof of the upper bounds in Theorem~\ref{thm:powers}(b) and (c)]
    For $\mu_N\le\nn$, we have $\chi_N\ge2^{-1/2}$, and the bound \eqref{ub:fixed} suffices.
    Let $\mu_N>\nn$.
    For the direct estimate,
    \begin{equation*}
        \EE_\xi[(\hat{\theta}_w-\pr[w\tau])^2]
        \lesssim
        \frac{1}{Nq_NM}
        \asymp
        a_N^2\frac{\nn}{\mu_N}
        \lesssim
        a_N^2\chi_N^2
        ,
    \end{equation*}
    where the first step follows from Lemmas~\ref{lem:direct} and~\ref{lem:weights}, the second from $M\asymp L$ and $\nn a_N^2L=1$, and the third from $\mu_N>\nn$.
    For the extrapolated term, the expansion of Lemma~\ref{lem:integrate} gives
    \begin{equation*}
        L_H(\hat{\coef}^{\top}\phi)-\pr[(\1_H-w)\tau]
        =
        L_H(\phi)^\top(\hat{\coef}-\coef_M)
        -
        \sum_{j=M+1}^{\infty}L_H(Q_j-Q_{j-1})
        ,
    \end{equation*}
    where $L_H(\phi)$ denotes the vector obtained by applying $L_H$ to each element of the basis.
    Orthonormality gives $\norm{L_H(\phi)}_2=\norm{L_H}_M$, and $|L_H(Q_j-Q_{j-1})|\le C_\ast\omega_j\norm{L_H}_j$ by Lemma~\ref{lem:integrate}.
    Applying Lemma~\ref{lem:dir} conditionally on $\boldsymbol{X}$, we therefore obtain
    \begin{equation*}
        \begin{split}
            \bigl\{
                \EE_\xi\bigl[
                    \1_{\cG}
                    \{L_H(\hat{\coef}^{\top}\phi)-\pr[(\1_H-w)\tau]\}^2
                    \mid\boldsymbol{X}
                \bigr]
            \bigr\}^{1/2}
            &\lesssim
            \dn\norm{L_H}_M
            +
            \sum_{j=M+1}^{\infty}\omega_j\norm{L_H}_j
            \\
            &\lesssim
            \dn\rho^{(1-\beta)M}M^{-\ell_1}
            \\
            &=
            o(a_NL^{-\ell_0/2})
            ,
        \end{split}
    \end{equation*}
    where the second line follows from Lemma~\ref{lem:weights} and the third from $\dn\rho^{(1-\beta)M}\asymp Ma_N$ and $\ell_1>1+\ell_0/2$.
    The empirical target $\pr[\1_H\tau]$ estimates $\theta_H$ with RMSE $O(N^{-1/2})$, and on $\cG^c$, the clipping in \eqref{eq:jointestimate} bounds the squared error by $4B^2$.
    Since $\beta<1$, both $N^{-1}$ and $\PP_\xi(\cG^c)$ are $o(a_N^2L^{-\ell_0})$.
    Combining the two cases for $\mu_N$, we obtain
    \begin{equation}
    \label{ub:counts}
        \Err_H^{[\mu]}(\hat{\theta}_H^{[\mu]})
        \le
        C\,a_N(\chi_N+L^{-\ell_0/2})
        ,\quad
        H\in\{J,E\}
        ,
    \end{equation}
    where $C$ depends on $\ell_0$.
\end{proof}

\begin{proof}[Proof of Theorems~\ref{thm:fixed} and~\ref{thm:powers}]
    Taking the infimum over $\hat{\theta}$ in \eqref{lb:fixed} and applying \eqref{ub:fixed} gives the rate $a_N$ in \eqref{eq:fixed}, and the two bounds for $H=D$ give the rate $\dn$.
    In the same way, \eqref{lb:powers} and \eqref{ub:powers} give \eqref{eq:rareexact}, because $\min\{a_N,N^{-r}\}$ equals $a_N$ for $r\le\alpha\beta$ and $N^{-r}$ for $r>\alpha\beta$ when $N$ is large.
    For sequences with $\mu_N\le\nn L^{\ell_0}$, we have $L^{-\ell_0/2}\lesssim\chi_N$, so that \eqref{lb:counts} and \eqref{ub:counts} give \eqref{eq:window}.
    For arbitrary sequences $\mu_N$, we apply \eqref{ub:counts} with a fixed $\ell_0>0$, say $\ell_0=1$, for which $L^{-\ell_0/2}=o(1)$.
    Together with \eqref{lb:counts}, this bound shows that the minimax risk is of order $a_N$ along every subsequence on which $\mu_N/\nn$ is bounded, since $\chi_N$ is then bounded below.
    It also shows that the risk is $o(a_N)$ along every subsequence on which $\mu_N/\nn$ tends to infinity, since $\chi_N$ then tends to zero.
    An unbounded ratio has a subsequence tending to infinity, and a ratio that does not tend to infinity has a bounded subsequence.
    This proves the two equivalences in \eqref{eq:threshold}.
\end{proof}

\begin{remark}[Directional errors]
\label{rem:dimension}
    Summing the mean squared errors of all coefficients before averaging would introduce a factor $\sqrt{\dim\cP_M}$ in the error bound, which can change the power of $\log N$ in \eqref{ub:fixed}.
    Conditioning on the second half of the sample avoids this loss, because only one direction per block then matters.
    For the residual vector $\hat{\Delta}=\hat{\Gamma}(\phi,Y)-\hat{G}\coef_M$, inversion on $\cG$ gives $\hat{\coef}-\coef_M=G^{-1}\hat{\Delta}+\hat{G}^{-1}(G-\hat{G})G^{-1}\hat{\Delta}$.
    In a direction $\dir$, the first term involves only the moment in the direction $(G^{-1})^\top\dir$, and the second term gains a factor $\dn^{1/4}$, which absorbs the polynomial growth of $\dim\cP_M$ in $M\asymp L$.
\end{remark}

\begin{remark}[Integration near the endpoints]
\label{rem:endpoint}
    The factor $(1+j)^{-1}$ in $K_j$ comes from integration near an endpoint.
    When several coordinates attain $\beta$, many allocations of the degree among them give the same exponential growth, and the integral in coordinate $i$ contributes a factor $(1+\nu_i)^{-1}$.
    Summing the squares of these factors within $\cP_j$ retains the gain in the presence of such ties, as shown in Section~\ref{proof:integrate} of the supplement.
\end{remark}

\begin{remark}[Construction of the weights]
\label{rem:projection}
    The weights of Lemma~\ref{lem:weights} are fitted values from a least squares projection of the constant function one onto finitely many functions concentrated near the endpoints that attain \eqref{eq:beta}.
    After normalization by $\rho^{(1-\beta)M}$, a polynomial of weighted degree within $O(\log M)$ of $M$ decays exponentially in $M$ times the excess of the harmonic measure over $\beta$.
    Its average is therefore determined by a neighborhood of these endpoints of width of order $1/M$, on which all such polynomials are approximated simultaneously by finitely many exponential profiles.
    The projection onto these profiles makes $\1_H-w$ nearly orthogonal to the polynomials, while the weights carry mass of order $1/M$.
    Section~\ref{proof:weights} of the supplement specifies the profiles and the cells on which the projection is carried out, including the case of several minimizing coordinates.
\end{remark}

\section{Extensions}
\label{sec:extensions}

The rates of Section~\ref{sec:main} were derived for a known rectangle, with estimators that may use the covariate distribution.
In this section, we show that these restrictions can be relaxed.
For a general overlap region, the exponent $\beta$ is replaced with an exponent that compares the sizes of polynomials on the region and on the support of the covariates, and we give conditions under which the covariate distribution and the overlap region need not be known.
The proofs are given in Sections~\ref{proof:general}--\ref{proof:unknown} of the supplement.

\subsection{General overlap regions}
\label{sec:general}

We first replace the rectangle of Assumption~\ref{ass:design} with a general region, and we then make the dependence of the rate on the covariate distribution explicit for a single interval.

\subsubsection{Exponent for general regions}
A general overlap region is defined through the treatment variation.
In the fixed-gap experiment, let $\cX=\supp(F)$ and $v^2=e(1-e)$, and define the overlap region as $D=\supp(v^2F)$, where $v^2F$ denotes the measure with density $v^2$ relative to $F$.
Every neighborhood of a point of $D$ then contains subjects with both treatments, although $v$ may vanish at the point itself.
Write $\ball(x,\varrho)$ for the Euclidean ball with center $x$ and radius $\varrho$.
The design is required to place enough mass and enough treatment variation near every point of $D$, in the sense that, for fixed constants $c_F,c_v>0$, $\gamma\ge0$, and $0<\varrho_0\le1$,
\begin{equation}
\label{eq:thickness}
    F(D\cap\ball(x,\varrho))
    \ge
    c_F\varrho^d
    ,\quad
    \int_{D\cap\ball(x,\varrho)}v^2\,\dd F
    \ge
    c_v\varrho^{d+\gamma}
    ,\quad
    x\in D
    ,\quad
    0<\varrho\le\varrho_0
    .
\end{equation}
Assumptions~\ref{ass:mass} and~\ref{ass:overlap} in Section~\ref{sec:symbols} of the supplement combine these two bounds with a bounded density of $F|_D$ and with one of three specifications of the propensity score on $D$, namely strong overlap, limited overlap around a reference probability, or no restriction beyond \eqref{eq:thickness}.
The distribution $F|_E$ is unrestricted and may have atoms.
The outcome and smoothness conditions on $D$ are those of Section~\ref{sec:conditions}.

The exponent of the rate is governed by a comparison of polynomials on two sets.
For a closed set $H\subseteq\cX$, define
\begin{equation}
\label{eq:vartheta}
    \vartheta(H,\cX)
    =
    \inf_{P}
    \frac{\log(1/|P|_{\cX})}{\log(1/|P|_H)}
    ,
\end{equation}
where the infimum is taken over all real polynomials $P$ that are bounded by one on $\overline{\cE_\rho}^{\,d}$ and satisfy $0<|P|_H<1$.
Thus $\vartheta(H,\cX)$ is the largest exponent $\vartheta$ for which $|P|_{\cX}\le|P|_H^{\vartheta}$ holds for all such polynomials.
Although \eqref{eq:vartheta} compares suprema, it also determines the power of $N$ in the estimation of an average.

For rare treatment, we retain the density and treatment conditions of Assumption~\ref{ass:design}(ii) and allow $D$ to be any closed set such that $D$ and $E$ have positive mass and their common boundary is a Lebesgue null set.
We impose the first bound in \eqref{eq:thickness} on the closures of both regions, with $F|_D$ and $F|_E$, respectively.
Comparisons on either region can now inform the mean on the other.
With $\vartheta_H=\vartheta(\overline{H},J)$ for $H\in\{D,E\}$, define the exponents
\begin{equation*}
    \nu_D
    =
    \max\{\alpha,r\vartheta_E\}
    ,\quad
    \nu_E
    =
    \max\{r,\alpha\vartheta_D\}
    .
\end{equation*}
The exponents $\vartheta(D,\cX)$, $\nu_D$, and $\nu_E$ determine the minimax rates for the two designs up to factors of order $N^{o(1)}$.

\begin{proposition}[General overlap regions]
\label{thm:general}
    Suppose that Assumption~\ref{ass:effect} holds, together with Assumption~\ref{ass:nuisance} if $e$ is unknown on $D$.
    \begin{enumerate}[label=(\alph*),nosep]
        \item In the fixed-gap experiment, under Assumptions~\ref{ass:mass} and~\ref{ass:overlap} of the supplement,
        \begin{equation}
        \label{eq:generalrate}
            \risk_N(\theta)
            =
            N^{-\alpha\vartheta(D,\cX)+o(1)}
            .
        \end{equation}
        Moreover, $\vartheta(D,\cX)=1$ if $D=\cX$, and $0<\vartheta(D,\cX)<1$ if $D\subsetneq\cX$, in which case \eqref{eq:generalrate} also holds for $\theta_E$.
        \item In the rare-treatment experiment described above, under \eqref{eq:rareprob} with $0\le r\le1/2$,
        \begin{equation}
        \label{eq:rareexp}
            \risk_N^{(r)}(\theta_H)
            =
            N^{-\nu_H+o(1)}
            \quad
            (H\in\{D,E\})
            ,\quad
            \risk_N^{(r)}(\theta)
            =
            N^{-\min\{\nu_D,\nu_E\}+o(1)}
            .
        \end{equation}
    \end{enumerate}
\end{proposition}

\begin{figure}[htbp]
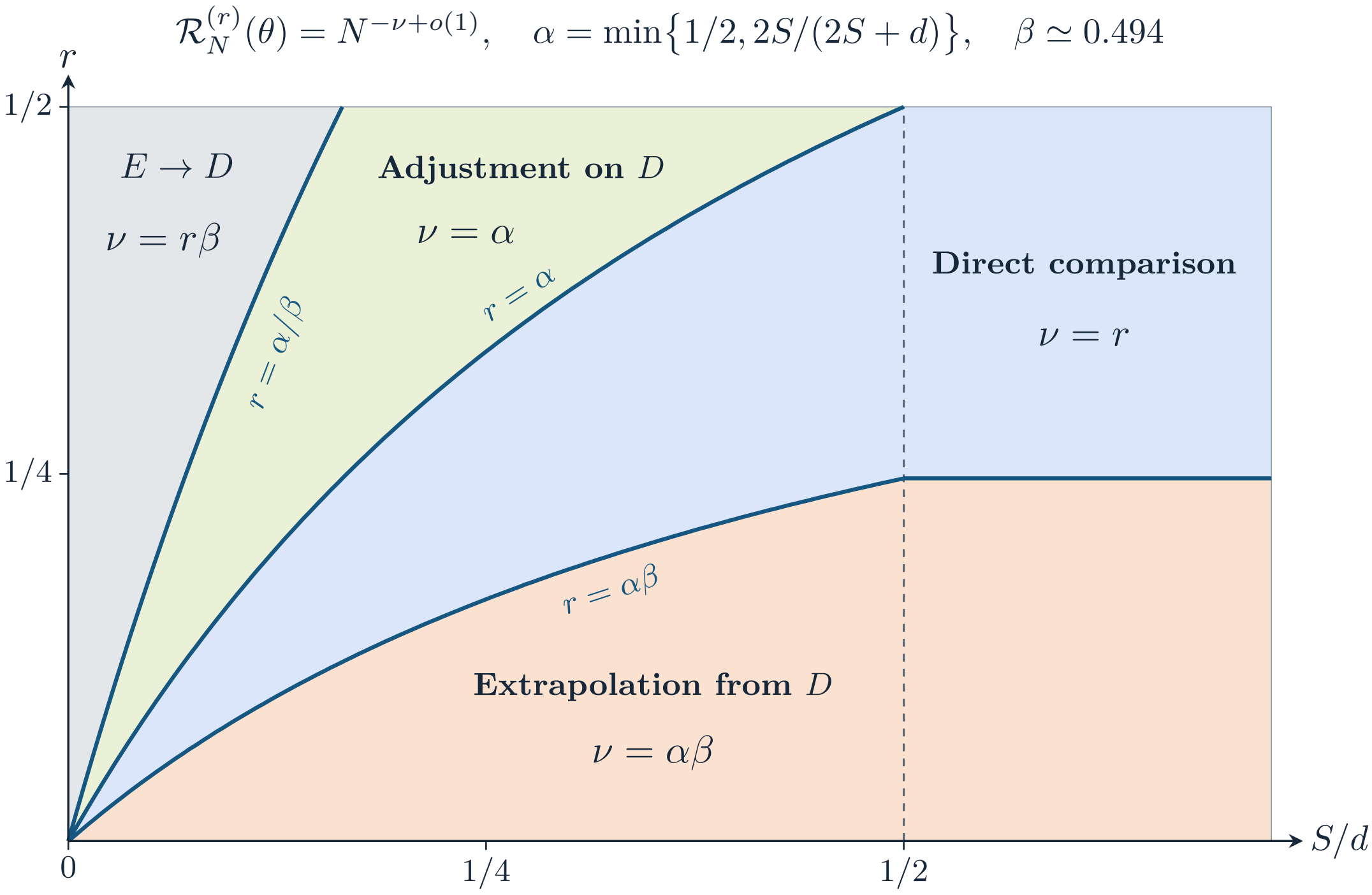

\centering
\resizebox{.89\linewidth}{!}{\OverlapPowerPlot}
\caption{Exponent $\nu=\min\{\nu_D,\nu_E\}$ of the minimax RMSE for $\theta$, with $F$ uniform on $J$, $D=\{x\in J:x_1\le0\}$, unknown $e$ on $D$, and $\rho=16$.
    The three curves separate the four formulas for $\nu$.}
\label{fig:overlap-powers}
\end{figure}

For a rectangle and a density bounded above and away from zero on $J$, comparing \eqref{eq:generalrate} with \eqref{eq:fixed} gives $\vartheta(D,J)=\beta$.
To illustrate the two directions of extrapolation in part (b), take $F$ uniform on $J$ and $D=\{x\in J:x_1\le0\}$.
Reflection of the first coordinate gives $\vartheta_E=\vartheta_D=\beta$.
Figure~\ref{fig:overlap-powers} depicts the resulting exponent $\nu=\min\{\nu_D,\nu_E\}$ as a function of the nuisance smoothness and of $r$.
There are transitions at $r=\alpha\beta$, $r=\alpha$, and $r=\alpha/\beta$.

\begin{remark}[Extrapolation from the region of rare treatment]
\label{rem:reverse}
    For $r>\alpha$, direct comparison on $E$ is more accurate than adjustment on $D$.
    When $r\vartheta_E>\alpha$, it remains more accurate even after extrapolation to $D$.
    The constant treatment probability on $E$ makes this possible, because it removes the need to adjust for confounding there.
\end{remark}

\subsubsection{Population mass near the endpoints}
The logarithmic factor in \eqref{eq:fixed} depends on the population mass near the points of greatest amplification.
To make this dependence explicit, let $D=\{x\in J:x_1\in I\}$ for a proper closed subinterval $I$ of $[-1,1]$, and let $F_1$ denote the marginal distribution of the first coordinate of $X$.
For $0<\delta\le B$, put $\cL(\delta)=1+\log(B/\delta)$ and define
\begin{equation}
\label{eq:profile}
    \Psi(\delta)
    =
    B\int_{[-1,1]}(\delta/B)^{\beta_I(x_1)}
    \cL(\delta)^{\{1-\beta_I(x_1)\}/2}\,F_1(\dd x_1)
    .
\end{equation}
Suppose that the density of $F|_D$ is bounded above and away from zero on $D$, that $F_1$ assigns positive mass to a set at a positive distance from $I$, and that strong overlap holds on $D$.
Proposition~\ref{thm:rate} of the supplement then shows that
\begin{equation*}
    \risk_N(\theta)
    \asymp
    \Psi(\dn)
    ,
\end{equation*}
without further conditions on $F_1$ outside $I$.
If $F_1$ has an atom at an endpoint of $[-1,1]$ at which $\beta_I$ attains its minimum, the rate is $N^{-\alpha\beta}L^{(1-\beta)/2}$ by Corollary~\ref{cor:explicit} of the supplement.
Relative to \eqref{eq:fixed}, the atom removes the gain from integrating over a neighborhood of width $1/L$.

The same analysis allows the probability of one treatment to vanish on $D$ like $|x_1-\iota_\ast|^\gamma$, with $\iota_\ast\in I$ and $\gamma\ge1$.
The reciprocal of this probability is then not integrable on $D$.
If the conditional second moment of the outcome under that treatment is bounded below by a positive constant near $\iota_\ast$, the untrimmed inverse-probability-weighted summand has infinite variance.
Under the conditions of Section~\ref{sec:symbols} of the supplement, Propositions~\ref{thm:rate} and~\ref{thm:box} there show that such a zero changes neither the power of $N$ nor the logarithmic factor in the rates for $\theta$ and $\theta_E$.

\subsection{Unknown covariate distribution}
\label{sec:density}

The last row of Table~\ref{tab:info} uses $F|_D$ to remove local polynomial trends from pairs of observations.
To examine whether this information is needed, we consider estimators that do not depend on $F$ and measure their risk uniformly over a nonempty family $\cF$ of covariate distributions with common supports, geometry, and model bounds.
The corresponding minimax risk is
\begin{equation}
\label{eq:familyrisk}
    \risk_N(\theta_H;\cT',\cF)
    =
    \inf_{\hat{\theta}}\sup_{F\in\cF}
    \sup_{\xi\in\cM_F(\cT')}
    \bigl\{
        \EE_\xi[(\hat{\theta}-\theta_H(\xi))^2]
    \bigr\}^{1/2}
    .
\end{equation}
We retain a known region $D$ and consider an unknown propensity score on $D$ with $S<d/2$ and $\max\{s_b,s_e\}>1$, which is the case of the last row of Table~\ref{tab:info}.

Suppose that, for every $F\in\cF$, the density $f$ of $F|_D$ belongs to $C^{s_f}(D,L_b)$ for a fixed $s_f>0$ and is bounded above and away from zero by known constants.
We consider two conditions on the smoothness $s_f$ of the density, namely
\begin{equation}
\label{eq:thirdcondition}
    \frac{s_f}{2s_f+d}+\frac{s_b}{2s_b+d}+\frac{s_e}{2s_e+d}
    \ge
    \alpha
\end{equation}
and
\begin{equation}
\label{eq:diffcondition}
    s_f
    \ge
    \max\{s_b,s_e\}-1
    .
\end{equation}
Condition \eqref{eq:thirdcondition} controls a product of three preliminary estimation errors, as in \citet[Remark~11]{kennedy2024minimax}.
Condition \eqref{eq:diffcondition} controls the error incurred when a projection under the design density is replaced with a projection of differences under Lebesgue measure.
Either condition suffices to attain the fixed-gap rates without knowledge of $F$.

\begin{proposition}[Unknown covariate distribution]
\label{thm:density}
    Suppose that the conditions of this subsection hold and that \eqref{eq:thirdcondition} or \eqref{eq:diffcondition} is satisfied.
    Then there is an estimator that does not use $F$ and attains, uniformly over $\cF$, the fixed-gap upper bounds of Theorem~\ref{thm:fixed} and of Propositions~\ref{thm:general}(a) and~\ref{thm:sensitivity}, as well as those of Propositions~\ref{thm:rate} and~\ref{thm:box} of the supplement.
    Under \eqref{eq:diffcondition}, this estimator requires no estimate of the density.
\end{proposition}

For example, writing $\Psi_F$ for \eqref{eq:profile} under $F$, we obtain
\begin{equation}
\label{eq:familyprofile}
    \risk_N(\theta;\cT(B,\rho),\cF)
    \asymp
    \sup_{F\in\cF}\Psi_F(\dn)
\end{equation}
in the interval model of Assumption~\ref{ass:interval} of the supplement, when the bounds of that assumption hold uniformly over $\cF$.
The same estimators can be used for the fit on $D$ in Theorem~\ref{thm:powers}.

\begin{remark}[Two sufficient conditions]
\label{rem:density}
    Neither of the two conditions implies the other.
    For $d=8$ and $s_b=s_e=3/2$, condition \eqref{eq:thirdcondition} requires $s_f\ge96/53$, whereas \eqref{eq:diffcondition} requires only $s_f\ge1/2$.
    Conversely, for $(d,s_b,s_e,s_f)=(37,12,6,10)$, the sum $12/61+6/49+10/57$ exceeds $\alpha=36/73$, so that \eqref{eq:thirdcondition} holds, but \eqref{eq:diffcondition} fails because $10<11$.
\end{remark}

\subsection{Unknown overlap region}
\label{sec:unknown}

In observational studies, the region on which treatment comparisons are possible may itself be unknown.
A treated and a control subject with similar covariates may both lie near the overlap region, but they may also lie on opposite sides of a boundary between two deterministic treatment rules.
These two possibilities can be distinguished only by examining comparisons throughout a neighborhood, which requires local conditions on the two regions.

Consider the experiment with unknown propensity score and deterministic treatment on $E$.
For fixed constants $c_\kappa,\varrho_\kappa>0$ and $\kappa\ge1$, we impose the following two conditions for all $0<\varrho\le\varrho_\kappa$.
For every $x\in D$, the set $D\cap\ball(x,\varrho)$ contains a ball of radius $c_\kappa\varrho$.
For every $x\in E$, there exist $x'\in E$ and $j\in\{0,1\}$ such that
\begin{equation}
\label{eq:pure}
    \ball(x',c_\kappa\varrho^\kappa)
    \subseteq
    E\cap\ball(x,\varrho)
    ,\quad
    e=j\ \ F\text{-almost everywhere on }\ball(x',c_\kappa\varrho^\kappa)
    .
\end{equation}
The second condition allows the treatment received to switch within a connected component of $E$.
For example, if a ball in $E$ of radius proportional to $\varrho$ is divided by a hyperplane, one side contains a ball of at least half that radius.

For the sharp bounds, we specify the interval or rectangular form of $D$, whereas its endpoints and the restricted coordinates are unknown.
Under limited overlap, we retain the form \eqref{eq:powerzero} or \eqref{eq:boxzero} of the supplement for the reference probability and allow the coordinates with zeros, their locations, and their finite orders to be unknown.
The estimator uses the information on the covariate distribution specified in Table~\ref{tab:info} or in Proposition~\ref{thm:density}, with $F$ supplied on $J$ when the construction uses the true distribution.
The following proposition concerns the population average $\theta$, which is the same target for every possible region.

\begin{proposition}[Unknown overlap region]
\label{thm:unknown}
    Suppose that the conditions of this subsection hold.
    Then, in each of the settings of Theorem~\ref{thm:fixed}, of Propositions~\ref{thm:general}(a) and~\ref{thm:sensitivity}, and of Propositions~\ref{thm:rate} and~\ref{thm:box} of the supplement, there is an estimator of $\theta$ that attains the corresponding upper bound without knowledge of $D$ or of the locations and orders of the zeros of the reference probability.
    Without the condition \eqref{eq:pure}, uniform consistency can fail even when $D$ is one of two given intervals, $F$ is the uniform distribution, and the effect is constant.
\end{proposition}

Only a subset of $D$ is needed to fit the effect.
The estimator selects such a subset and averages the extrapolated effect over all subjects in an independent sample.
Estimating $\theta_D$ and $\theta_E$ separately would require, in addition, control of the error in deciding which subjects belong to each region.

\section{Model sensitivity}
\label{sec:sensitivity}

An extrapolation uses the effect model twice, to interpret the comparisons on $D$ and to predict the effect on $E$.
In this section, we keep the class $\cT(B,\rho)$ as a reference and allow the CATE to depart from it by different amounts on the two regions.
We determine the minimax rate as a function of these departures and, under rare treatment, the cost of protecting an estimator against departures of unknown size by direct comparisons.
The proofs are given in Sections~\ref{proof:sensitivity} and~\ref{proof:raresens} of the supplement.

\subsection{Misspecification under a fixed gap}
\label{sec:errors}

We relax the model \eqref{eq:geomclass} in two ways.
The bounds on the approximation errors are imposed only up to an order $m\in\{1,2,\ldots\}\cup\{\infty\}$, and the CATE may deviate from a function satisfying these bounds by at most $\epsilon_D$ on $D$ and by at most $\epsilon_E$ on $E$, where $0\le\epsilon_D,\epsilon_E\le B$.
Formally, a measurable function $\tau$ on $J$ belongs to $\cT_m(\epsilon_D,\epsilon_E)$ if there exists $g\in C(J)$ such that
\begin{equation}
\label{eq:relax}
    E_j(g)
    \le
    B\rho^{-j}
    \ \text{for all integers }0\le j\le m
    ,\quad
    |\tau-g|_D
    \le
    \epsilon_D
    ,\quad
    |\tau-g|_E
    \le
    \epsilon_E
    .
\end{equation}
The estimand remains $\theta=F\tau$, which includes the contribution $F[\tau-g]$ of the deviation.
For finite $m$, a best approximation of $g$ by a polynomial of degree less than $m$ is within $B\rho^{-m}+\epsilon_D$ of $\tau$ on $D$.
We therefore define the tolerance on $D$ and the resulting accuracy on $D$ as
\begin{equation}
\label{eq:tolerance}
    \epsilon_m
    =
    B\rho^{-m}+\epsilon_D
    ,\quad
    \bar{\delta}
    =
    \dn+\epsilon_m
    ,
\end{equation}
with $\rho^{-\infty}=0$, so that the model \eqref{eq:geomclass} corresponds to $m=\infty$ and $\epsilon_D=\epsilon_E=0$.
Recall that $\cL(\delta)=1+\log(B/\delta)$.
For a rectangle with strong overlap on $D$, the next proposition gives the minimax rate as a function of $\bar{\delta}$ and $\epsilon_E$.

\begin{proposition}[Sensitivity to model error]
\label{thm:sensitivity}
    Suppose that Assumption~\ref{ass:design}(i) holds, together with Assumption~\ref{ass:nuisance} if $e$ is unknown on $D$.
    Then there is a constant $\delta_0>0$ such that, for $H\in\{J,E\}$ and uniformly over $N$, $m$, $\epsilon_D$, and $\epsilon_E$ with $\bar{\delta}\le\delta_0$,
    \begin{equation}
    \label{eq:boxsens}
        \risk_N(\theta_H;\cT_m(\epsilon_D,\epsilon_E))
        \asymp
        \bar{\delta}^{\beta}\cL(\bar{\delta})^{-(1+\beta)/2}+F(E)\epsilon_E
        .
    \end{equation}
    The estimator $\hat{\theta}_H$ of \eqref{eq:thetahat} attains the upper bound without knowledge of $m$, $\epsilon_D$, or $\epsilon_E$.
\end{proposition}

The two tolerances enter \eqref{eq:boxsens} differently.
An error on $D$ can cancel a small change in the fitted effect whose continuation has a large mean on $E$, and it is therefore amplified in the same way as the statistical error.
An error confined to $E$ changes the target directly and enters linearly.
In particular, the rate $a_N$ is retained if and only if
\begin{equation}
\label{eq:retain}
    \epsilon_m
    \lesssim
    \dn
    ,\quad
    F(E)\epsilon_E
    \lesssim
    a_N
    .
\end{equation}
For an interval with arbitrary mass outside $D$, the corresponding rate is $\Psi(\bar{\delta})+F(E)\epsilon_E$.
Proposition~\ref{prop:allsens} of the supplement gives the bounds for this and more general regions.

\begin{remark}[Number of approximation bounds]
\label{rem:orders}
    Suppose that both tolerances are zero and that the order $m=m_N$ may depend on $N$.
    Then consistency holds if and only if $m_N\to\infty$, and a polynomial rate is possible precisely when $\liminf_{N\to\infty}m_N/\log N>0$.
    Retaining the rate $a_N$ requires $m_N\ge\alpha\log N/\log\rho-O(1)$, which also suffices.
    These conclusions follow from \eqref{eq:boxsens} and the nesting of the classes, as detailed in Corollary~\ref{cor:orders} of the supplement.
\end{remark}

The constants $B$ and $\rho$ play different roles in this analysis.
If $\rho$ is fixed and $B$ is replaced with a known upper bound, the order in $N$ is preserved by class inclusion.
Choosing a smaller $\rho$ also enlarges the class, but it can change $\beta$ itself, because $\rho$ controls every successive approximation error.

\subsection{Misspecification under rare treatment}
\label{sec:raresens}

When treatment is rare on $E$, direct comparison can limit the impact of an erroneous prediction there.
We retain Assumption~\ref{ass:design}(ii) and impose Assumption~\ref{ass:nuisance} when $e$ is unknown on $D$.
To isolate errors on $E$, we consider the class $\cT_\infty(0,\epsilon_E)$ with $0\le\epsilon_E\le B$, in which the CATE agrees with an element of $\cT(B,\rho)$ on $D$.
We compare the best accuracy for a given tolerance with the accuracy attainable by a single estimator over all tolerances.

Fix $F$.
In addition to the rate $a_N$ of extrapolation, let $b_N$ denote the rate of direct comparison on $E$ and $c_N$ the minimax rate under the exact effect model.
In the two parametrizations of Theorem~\ref{thm:powers}, these rates are
\begin{equation*}
    (b_N,c_N)
    =
    \begin{cases}
        (N^{-r},\min\{a_N,N^{-r}\}) & \text{under \eqref{eq:rareprob} with }0<r\le\alpha,\\
        (a_NL^{(1-\ell)/2},a_NL^{-\max\{\ell,0\}/2})
        & \text{for }\mu_N=\nn L^\ell\text{ with }\ell\in\RR\text{ fixed}.
    \end{cases}
\end{equation*}
In both cases, $b_N\asymp(Nq_N)^{-1/2}$.
The estimators may use the specified exponents and bounds, including positive lower bounds on $F(E)$ and $Nq_Nb_N^2$.
For an estimator $\hat{\theta}$ of $\theta$, write $\Err(\hat{\theta},\epsilon_E)$ for its worst-case RMSE over the distributions whose CATE belongs to $\cT_\infty(0,\epsilon_E)$.
When $c_N=o(b_N)$, define, for large $N$,
\begin{equation*}
    t_N
    =
    b_N\sqrt{\log(b_N/c_N)}
    .
\end{equation*}
The following theorem gives the minimax rate for a given tolerance and quantifies the cost of retaining the rate $c_N$ under the exact model while protecting against departures of unknown size.

\begin{theorem}[Protection and the cost of adaptation]
\label{thm:raresens}
    Suppose that the conditions of this subsection hold.
    Then, uniformly over $0\le\epsilon_E\le B$,
    \begin{equation}
    \label{eq:oracleE}
        \inf_{\hat{\theta}}\Err(\hat{\theta},\epsilon_E)
        \asymp
        \min\{c_N+F(E)\epsilon_E,b_N\}
        .
    \end{equation}
    If $c_N=o(b_N)$, then for every sufficiently large fixed $C_0$, uniformly over $0\le\epsilon_E\le B$,
    \begin{equation}
    \label{eq:adaptiveE}
        \inf_{\hat{\theta}:\,\Err(\hat{\theta},0)\le C_0c_N}\Err(\hat{\theta},\epsilon_E)
        \asymp
        \min\{c_N+F(E)\epsilon_E,t_N\}
        ,
    \end{equation}
    and a single estimator that does not depend on $\epsilon_E$ attains the upper bound in \eqref{eq:adaptiveE} simultaneously for all tolerances.
\end{theorem}

\begin{figure}[htbp]
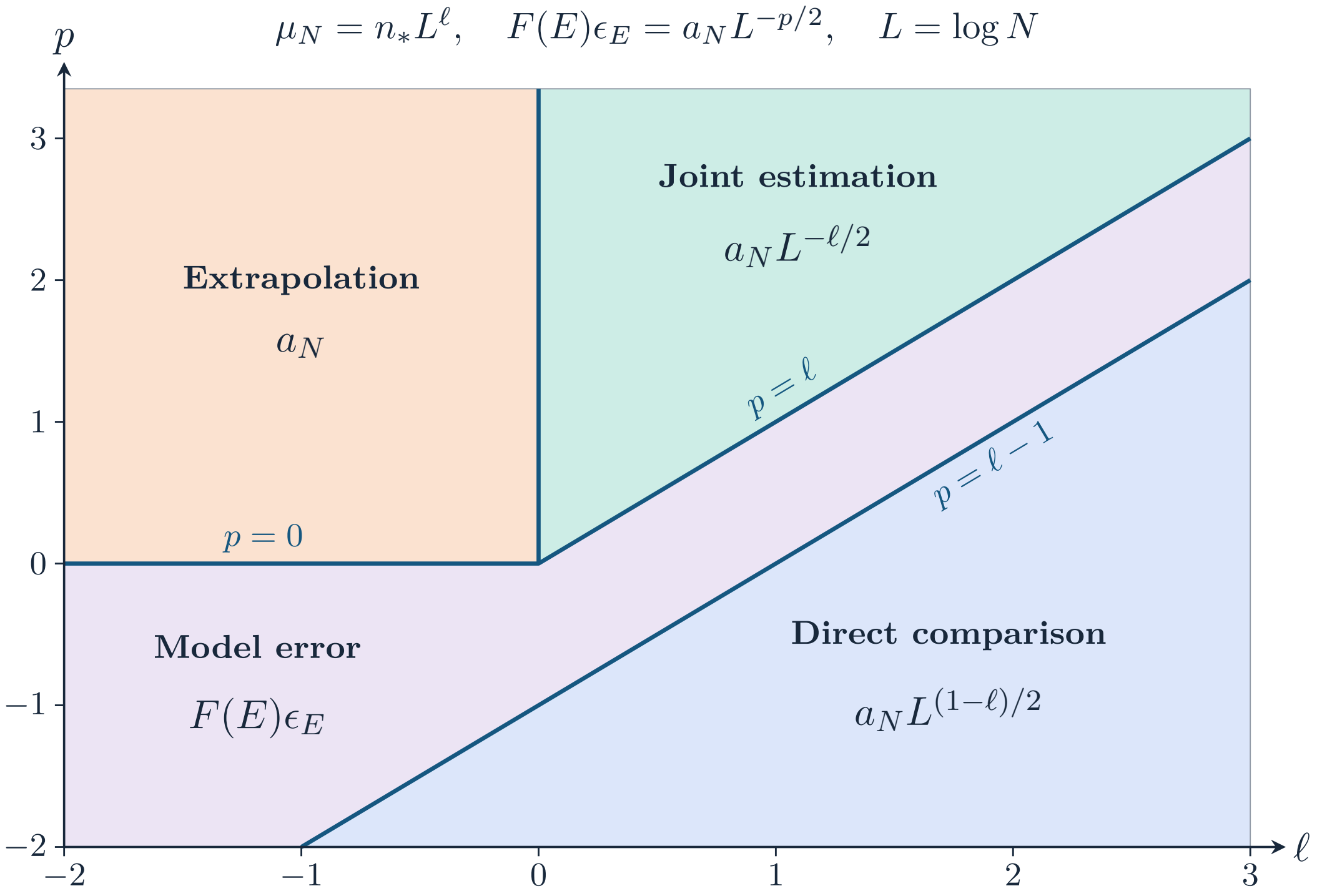

\centering
\resizebox{.87\linewidth}{!}{\OverlapErrorPlot}
\caption{Minimax RMSE for $\theta$ when the tolerance $\epsilon_E$ is given.
    Larger $p$ corresponds to a smaller deviation from the reference class.}
\label{fig:overlap-error}
\end{figure}

Figure~\ref{fig:overlap-error} depicts the regimes of \eqref{eq:oracleE} in the second parametrization, with $F(E)\epsilon_E=a_NL^{-p/2}$ for fixed $p$.
There are transitions at $p=\max\{0,\ell\}$ and at $p=\ell-1$.
For $p\ge\max\{0,\ell\}$, the error allowed by the model is no larger than the rate under the exact model.
For $p\le\ell-1$, direct comparison attains the optimal rate regardless of the extrapolation error.
Between these boundaries, the deviation on $E$ determines the rate.

\begin{remark}[Cost of adaptation]
\label{rem:cost}
    The constrained rate \eqref{eq:adaptiveE} exceeds the unconstrained rate \eqref{eq:oracleE} by the factor $t_N/b_N$ when the tolerance is large.
    For a fixed positive $\epsilon_E$ and $0<r<\alpha\beta$, retaining the faster rate at $\epsilon_E=0$ thus costs a factor of order $\sqrt{\log N}$ relative to direct comparison.
    At $r=\alpha\beta$ and for every fixed $\ell$ in the second parametrization, the factor is of order $\sqrt{\log\log N}$.
    If $\alpha\beta<r\le\alpha$, then $c_N\asymp b_N$ and direct estimates of both contributions attain \eqref{eq:oracleE} for every tolerance.
\end{remark}

\FloatBarrier
\section{Discussion}
\label{sec:discussion}

In this paper, we characterized the minimax rate for estimating a population average treatment effect when overlap holds only on part of the covariate space.
The rate has two important features.
First, it depends on where extrapolation is least accurate and on the population mass there, so that two treatment guidelines with the same distribution of treatment probabilities can differ in whether rare comparisons improve estimation.
Second, the number of comparisons needed to improve on extrapolation is smaller by a logarithmic factor than the number needed to replace it, because they are best used for the contribution concentrated near the most difficult endpoints.

The value of direct comparisons also depends on the credibility of the effect model.
Even below the critical count in \eqref{eq:threshold}, a diverging number of treated subjects on $E$ restores consistency under a fixed deviation on $E$.
Retaining the optimal rate when the model is correct entails a cost for this protection, which Theorem~\ref{thm:raresens} determines.

Our results have several limitations.
First, the approximation bounds refer to a specified scale of the covariates, and a nonlinear transformation of the covariates can change the resulting exponent.
Second, the rate-optimal estimators are designed to establish the minimax upper bounds and require the decay rate $\rho$.
Third, the logarithmic factor is determined only for intervals and rectangles, and the treatment probability on $E$ is assumed not to vary with the covariates.
We leave adaptation to the decay rate under confounding, sharp rates for general regions, and designs in which both regions require adjustment for future work.

\section*{Declaration of the use of generative AI and AI-assisted technologies}

During the preparation of this work, the author used ChatGPT 6.2 Astra to assist with literature searches, figure preparation, and the mathematical verification of proofs.
Claude Fable 5.2 was used for language editing and English proofreading.
After using these tools the author reviewed and edited the content as necessary and takes full responsibility for the content of the publication.

\section*{Supplementary Material}
\textbf{Supplement to ``\PaperTitle''.}
The supplement contains roadmaps of the proofs, additional notation and results, and the proofs omitted from the main text.

\bibliographystyle{apalike}
\bibliography{bibliography}

\clearpage
\setcounter{section}{0}
\renewcommand{\thesection}{\Alph{section}}
\makeatletter
\@addtoreset{equation}{section}
\@addtoreset{table}{section}
\@addtoreset{figure}{section}
\setcounter{equation}{0}
\setcounter{table}{0}
\setcounter{figure}{0}
\renewcommand{\theequation}{\thesection.\arabic{equation}}
\renewcommand{\thetable}{\thesection.\arabic{table}}
\renewcommand{\thefigure}{\thesection.\arabic{figure}}
\def\supp@numbercounter#1{%
    \@ifundefined{c@#1}{}{%
        \@addtoreset{#1}{section}%
        \setcounter{#1}{0}%
        \expandafter\gdef\csname the#1\endcsname{\thesection.\arabic{#1}}%
    }%
}
\supp@numbercounter{theorem}
\let\supp@numbercounter\relax
\makeatother
\begin{center}
{\Large\bfseries Supplement to ``\PaperTitle''}
\end{center}

\section{Roadmap, additional notation, and additional results}
\label{app:map}

\subsection{Roadmap of the proofs}
\label{sec:roadmap}

\begin{figure}[htbp]
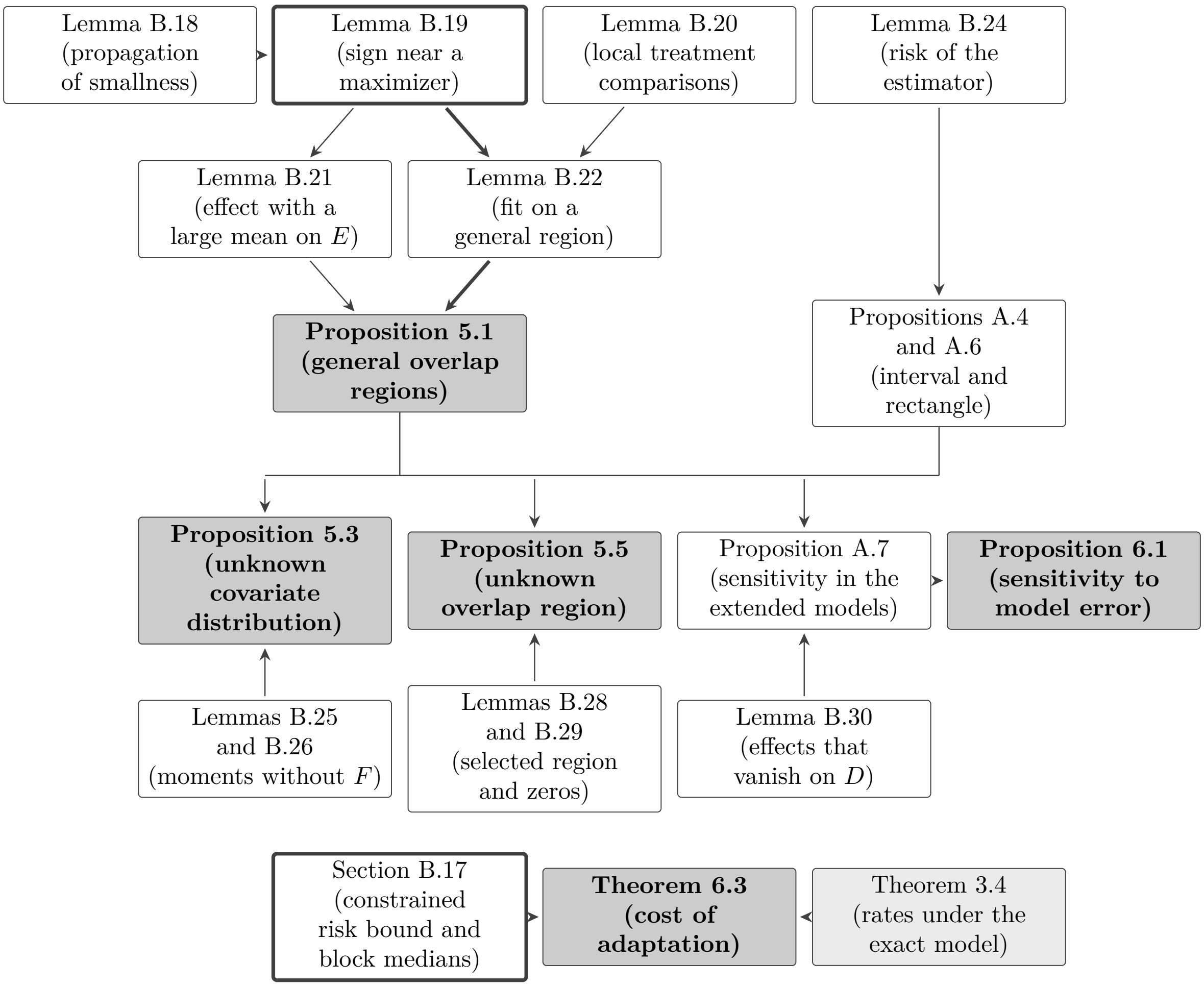

\centering
\resizebox{.97\linewidth}{!}{\ExtensionRoadmap}
\caption{Roadmap of the results of Sections~\ref{sec:extensions} and~\ref{sec:sensitivity}.}
\label{fig:map-e}
\end{figure}

This section summarizes how the results of the main text follow from the lemmas.
In Figures~\ref{fig:map-l}--\ref{fig:map-e}, an arrow from one result to another indicates that the first is used in the proof of the second.
Lemmas stated in the main text are shaded in light gray, and the theorems and propositions of the main text are shaded in dark gray.
A thick frame marks a step that requires a new argument, and thick arrows mark the implications through which this step enters.
Corollaries and the claims made in remarks are omitted.

\begin{figure}[htbp]
\centering
\resizebox{.97\linewidth}{!}{\LowerRoadmap}
\caption{Roadmap of the lower bounds \eqref{lb:fixed}, \eqref{lb:powers}, and \eqref{lb:counts}.}
\label{fig:map-l}
\end{figure}

Figure~\ref{fig:map-l} shows the proof of the lower bounds of Section~\ref{sec:lower}, which hold for every estimator, including procedures that use the covariate distribution.
Three steps are new.
In Lemma~\ref{lem:phase}, cancellation in an oscillatory integral keeps the effect \eqref{eq:extrememain} in the class $\cT(B,\rho)$ with an amplitude that a bound on its supremum over the ellipse would not allow, which yields the logarithmic factor of the rate.
In Lemma~\ref{lem:mixture}, random signs shared by neighboring observations conceal this effect under confounding without changing the covariate distribution.
In Lemma~\ref{lem:rarepoly}, an effect concentrated near an endpoint, which the treated outcomes on $E$ would detect above the transition, is replaced with a polynomial that is large on a set of fixed positive mass.
All three bounds use the reduction to testing of Lemma~\ref{lem:testing}.

\begin{figure}[htbp]
\centering
\resizebox{.97\linewidth}{!}{\UpperRoadmap}
\caption{Roadmap of the upper bounds \eqref{ub:fixed}, \eqref{ub:powers}, and \eqref{ub:counts}.}
\label{fig:map-u}
\end{figure}

Figure~\ref{fig:map-u} shows the proof of the upper bounds of Section~\ref{sec:upper}, which use the same fit on $D$ and different averages of this fit.
Again three steps are new.
Lemma~\ref{lem:boxgrowth} accounts for the integration of the fit over the population when several coordinates attain the minimum in \eqref{eq:beta}.
Lemma~\ref{lem:directional} controls the error of the fitted coefficients in the direction of the average, which avoids a factor depending on the dimension of the polynomial space.
Lemma~\ref{lem:windowweights} constructs the empirical projection that reduces the variance of the direct comparison and removes the most amplified terms from the extrapolated average.
Lemma~\ref{lem:direct} and Theorem~\ref{thm:criterion} are proved in Sections~\ref{proof:direct} and~\ref{proof:criterion} without auxiliary lemmas.

Figure~\ref{fig:map-e} shows the proofs of the extensions and of the sensitivity results, including the propositions of Section~\ref{sec:additional}, which are given in Sections~\ref{proof:general}--\ref{proof:raresens}.
For general regions, Lemma~\ref{lem:sign} replaces the explicit conformal maps of the rectangular case.
It shows that a polynomial near its maximum on $D$ retains its sign on a ball that carries enough treatment variation for the local comparisons of Lemma~\ref{lem:localtests}.
Lemma~\ref{lem:genfit} combines these two lemmas into a bound for the fitted effect on $D$, and Lemma~\ref{lem:genlfe} provides the effect used in the lower bound.
Lemma~\ref{lem:upper} bounds the risk of the estimator for an interval with arbitrary mass outside $D$.
Lemmas~\ref{lem:densitythird} and~\ref{lem:densitydiff} control the moments that do not use $F$, and Lemmas~\ref{lem:select} and~\ref{lem:zeros} control the selection of the region of the fit and of the zeros of the reference probability.
Lemma~\ref{lem:equivalent} accounts for a departure on $E$ in Proposition~\ref{prop:allsens}, which contains Proposition~\ref{thm:sensitivity}.
For Theorem~\ref{thm:raresens}, the new step is the combination in Section~\ref{proof:raresens} of a constrained risk bound with a median of block estimates, which gives matching bounds for the cost of adaptation.

\subsection{Additional notation}
\label{sec:symbols}

This subsection collects the notation and the assumptions that are used only in the supplement.
Unless a proof states otherwise, symbols introduced in the main text keep their meaning, and auxiliary symbols introduced within a proof are local to that proof.

\subsubsection{Norms, maps, and distributions}
Write $\norm{g}_\mu^2=\int g^2\,\dd\mu$ for a function $g$ and a finite measure $\mu$, and $\norm{\cdot}$ for the operator norm of a matrix.
Write $\UD$ for the open unit disk, $\cJ(\zeta)=(\zeta+\zeta^{-1})/2$ for complex $\zeta\ne0$, and $\cE=\overline{\cE_\rho}^{\,d}$ for the closed product of ellipses.
We write $\Lip_H(g)$ for the Lipschitz constant of a function $g$ on a set $H\subseteq J$ with respect to the Euclidean distance.
For probability distributions $\QQ$ and $\QQ'$ with densities relative to a common measure $\mu$, the total variation and Hellinger distances are
\begin{equation*}
    \TV(\QQ,\QQ')
    =
    \frac{1}{2}\int\Biggl|
        \frac{\dd\QQ}{\dd\mu}-\frac{\dd\QQ'}{\dd\mu}
    \Biggr|\dd\mu
    ,\quad
    \Hel^2(\QQ,\QQ')
    =
    \int\Biggl(
        \sqrt{\frac{\dd\QQ}{\dd\mu}}-\sqrt{\frac{\dd\QQ'}{\dd\mu}}
    \Biggr)^2\dd\mu
    .
\end{equation*}
The Kullback--Leibler divergence is $\KL(\QQ,\QQ')=\int\log(\dd\QQ/\dd\QQ')\,\dd\QQ$ when $\QQ$ is absolutely continuous with respect to $\QQ'$, and $+\infty$ otherwise.
For $\bnu\in\{0,1,\ldots\}^d$, write $T_{\bnu}(x)=\prod_{i=1}^dT_{\nu_i}(x_i)$, and for a continuous function $g$ on $J$, let
\begin{equation*}
    c_{\bnu}(g)
    =
    2^{|\{i:\,\nu_i\ge1\}|}
    \int_{[0,1]^d}g(\cos\pi x_1,\ldots,\cos\pi x_d)
    \prod_{i=1}^d\cos(\pi\nu_ix_i)\,\dd x
\end{equation*}
denote its tensor Chebyshev coefficient at $\bnu$, so that $P=\sum_{\bnu:\,|\bnu|\le j}c_{\bnu}(P)T_{\bnu}$ for every polynomial $P$ of degree at most $j$.
The functional $c_{\bnu}$ vanishes on polynomials of degree less than $|\bnu|$ and is bounded by $2^d$ times the supremum on $J$.
For a polynomial $g$, the substitution $x_i=\cJ(\zeta_i)$ identifies $c_{\bnu}(g)$ with a multiple of at most $2^d$ of a Laurent coefficient, which Cauchy's formula on the circles $|\zeta_i|=\rho$ bounds by $|g|_{\cE}\rho^{-|\bnu|}$.
Finally, $T_j(\cJ(\zeta))=(\zeta^j+\zeta^{-j})/2$ and the maximum principle bound $T_{\bnu}$ on $\cE$.
In summary,
\begin{equation}
\label{eq:chebcoef}
    |c_{\bnu}(g)|
    \le
    2^dE_{|\bnu|}(g)
    ,\quad
    |c_{\bnu}(g)|
    \le
    2^d|g|_{\cE}\rho^{-|\bnu|}
    ,\quad
    |T_{\bnu}|_{\cE}
    \le
    \rho^{|\bnu|}
    ,
\end{equation}
where the second bound is used for polynomials only.

\subsubsection{General regions}
We next state the conditions for the extension in Section~\ref{sec:general}, in which we retain the outcome bounds of Assumption~\ref{ass:design} and the smoothness classes of Section~\ref{sec:conditions}.
Recall that $\cX=\supp(F)$ and that the bounds \eqref{eq:thickness} involve fixed constants $c_F,c_v>0$, $\gamma\ge0$, and $0<\varrho_0\le1$.
The first assumption concerns the covariate distribution.

\begin{assumption}[Covariate distribution]
\label{ass:mass}
    The set $D$ is nonempty and closed.
    The restriction $F|_D$ has a bounded Lebesgue density and satisfies the first bound in \eqref{eq:thickness}.
\end{assumption}

This condition requires no smoothness of the density, and it places no restriction on $F|_E$, which may have atoms or be singular.
It allows $D=\cX$.
A nonempty fixed gap corresponds to $D\subsetneq\cX$, and since $D$ is closed, some set at a positive distance from $D$ then has positive population mass.

We allow the propensity score to approach zero or one inside $D$ and use the following three specifications of the assignment mechanism.
The reference probability $e_0$ in the second specification is a fixed function on $D$, and the third specification imposes only a lower bound on the local treatment variation.

\begin{assumption}[Overlap]
\label{ass:overlap}
    The propensity score takes values in $\{0,1\}$ on $E$.
    The second bound in \eqref{eq:thickness} holds with $0<c_v\le c_F/16$.
    On $D$, one of the following conditions holds.
    \begin{enumerate}[label=(\roman*),nosep]
        \item Strong overlap holds with $\eta\le e\le1-\eta$ for some $0<\eta<1/2$.
        \item Under limited overlap, $e_0/2\le e\le3e_0/2$ and $(1-e_0)/2\le1-e\le3(1-e_0)/2$, and the second bound in \eqref{eq:thickness} holds with $e_0(1-e_0)$ and $4c_v$ in place of $v^2$ and $c_v$.
        \item No further restriction is imposed on $e$.
    \end{enumerate}
\end{assumption}

In case (i), we take $\gamma=0$ and $c_v\le c_F\eta(1-\eta)$, and in case (ii), we have $v^2\ge e_0(1-e_0)/4$, so that both specifications imply the second bound in \eqref{eq:thickness}.
In case (iii), a single class allows different locations and orders of vanishing of the treatment variance.
The lower mass bounds ensure that the specified set $D$ is indeed $\supp(v^2F)$.
The role of the measure $v^2F$ also follows from residualizing the treatment \citep{robinson1988root,nie2021quasi}, because the difference $\EE_\xi[Y\mid X,A]-\EE_\xi[Y\mid X]$ equals $(A-e(X))\tau(X)$ and has second moment $\norm{v\tau}_F^2$.

For unknown $e$, we impose Assumption~\ref{ass:nuisance} on the region considered.
In case (ii) of Assumption~\ref{ass:overlap} with unknown $e$, we also require that $e_0$ belongs to $C^{s_e}(D,L_b)$ with a H\"older constant strictly smaller than $L_b$.
If in addition $S<d/2$, we assume that there is a fixed nonnegative polynomial $R_\ast$, positive $F$-almost everywhere, such that $R_\ast e_0\in C^{s_b}(D,C)$ for some finite $C$.
This last condition is used to construct the control regression in the lower bound, and one can take $R_\ast=1$ when $e_0$ is at least as smooth as $b$.

\subsubsection{Intervals and rectangles with limited overlap}
We finally specialize these conditions to intervals and rectangles.
In the setting of a single interval, let $F_1$ be the marginal distribution of the first coordinate under $F$, and write $I=[\iota_0,\iota_1]\subsetneq[-1,1]$ with $\iota_0<\iota_1$.
For a specified $\iota_\ast\in I$, $0<c_0\le1/2$, and $\gamma\ge1$, we allow the probability of either treatment under the reference assignment to be a power function,
\begin{equation}
\label{eq:powerzero}
    \min\{e_0(x),1-e_0(x)\}
    =
    c_0\Biggl(
        \frac{|x_1-\iota_\ast|}{2}
    \Biggr)^\gamma
    .
\end{equation}
Here and below, the same treatment attains the minimum throughout $D$.
For this setting, we specialize the preceding assumptions as follows.

\begin{assumption}[Interval]
\label{ass:interval}
    The overlap region is $D=\{x\in J:x_1\in I\}$.
    The density of $F|_D$ is bounded above and away from zero on $D$, and $F_1\{x_1:\dist(x_1,I)\ge\varrho_0\}\ge p_0$ for some $\varrho_0,p_0>0$.
    The assignment satisfies Assumption~\ref{ass:overlap}(i), or Assumption~\ref{ass:overlap}(ii) with \eqref{eq:powerzero}.
\end{assumption}

We refer to the bound on $F_1$ in Assumption~\ref{ass:interval} as the separated-mass condition.
Assumption~\ref{ass:interval} implies \eqref{eq:thickness}.
Indeed, for small $\varrho$, a ball of radius $\varrho$ centered in $D$ contains a box in $D$ with side lengths of order $\varrho$ at distance at least $c\varrho$ from the hyperplane $\{x_1=\iota_\ast\}$, and integrating the treatment variance over this box gives a lower bound of order $\varrho^{d+\gamma}$.
For the condition on $R_\ast e_0$ above, one can use $R_\ast(x)=(x_1-\iota_\ast)^{2\lceil s_b\rceil}$, since $F_1$ has no atom at $\iota_\ast$.

The model also allows either treatment to become rare near several coordinate hyperplanes.
For a nonempty subset $\cA$ of $\{1,\ldots,d\}$, take $\iota_{\ast i}\in I_i$ and $\gamma_i\ge1$ for $i\in\cA$ and $0<c_0\le1/2$, and define the reference probability by
\begin{equation}
\label{eq:boxzero}
    \min\{e_0(x),1-e_0(x)\}
    =
    c_0\prod_{i\in\cA}\Biggl(
        \frac{|x_i-\iota_{\ast i}|}{2}
    \Biggr)^{\gamma_i}
    ,\quad
    \gamma
    =
    \sum_{i\in\cA}\gamma_i
    .
\end{equation}
As in \eqref{eq:powerzero}, the same treatment attains the minimum throughout $D$.
A subrectangle separated from all the specified hyperplanes gives the second bound in \eqref{eq:thickness} as in the interval case, and the product of the factors $(x_i-\iota_{\ast i})^{2\lceil s_b\rceil}$ over $i\in\cA$ satisfies the condition on $R_\ast e_0$.
For the results under rare treatment, the conditions on $D$ and $E$ are those of Section~\ref{sec:general}, with strong overlap on $D$.
The preceding specifications of limited overlap apply to the fixed-gap experiment.

\subsection{Additional results}
\label{sec:additional}

This subsection states the results for intervals, for rectangles with limited overlap, and for misspecified effect models to which Sections~\ref{sec:extensions} and~\ref{sec:sensitivity} refer.
They are proved in Sections~\ref{proof:rate}, \ref{proof:box}, and~\ref{proof:sensitivity}.

\subsubsection{Minimax rates for intervals and rectangles}
Under Assumption~\ref{ass:interval}, the minimax rate is given by the integral $\Psi$ in \eqref{eq:profile}, as stated in the following proposition.

\begin{proposition}[Minimax risk of extrapolation]
\label{thm:rate}
    Suppose that Assumption~\ref{ass:interval} holds, together with Assumption~\ref{ass:nuisance} if the propensity score is unknown.
    Then
    \begin{equation}
    \label{eq:sharp}
        \risk_N(\theta)
        \asymp
        \risk_N(\theta_E)
        \asymp
        \Psi(\dn)
        .
    \end{equation}
    Under Assumption~\ref{ass:overlap}(i), moreover,
    \begin{equation}
    \label{eq:inrate}
        \risk_N(\theta_D)
        \asymp
        \dn
        .
    \end{equation}
    The lower bounds in \eqref{eq:sharp} and \eqref{eq:inrate} remain valid when $F$ is known and $\tau$ is known to depend on $x$ only through $x_1$.
\end{proposition}

Under strong overlap on $D$, the contribution $\theta_D$ can be estimated more accurately than $\theta$, since $\Psi(\dn)/\dn\to\infty$.
The rate depends on the covariate distribution only through the distribution $F_1$ of the first covariate, and no regularity of $F_1$ outside $I$ is required.
The next corollary evaluates $\Psi(\dn)$ in two cases that differ in the mass that $F_1$ places near the point where $\beta_I$ is smallest.

\begin{corollary}[Explicit rates]
\label{cor:explicit}
    Suppose that the conditions of Proposition~\ref{thm:rate} hold.
    \begin{enumerate}[label=(\alph*),nosep]
        \item If $F_1$ has a Lebesgue density that is bounded above and below by positive constants on $[-1,1]$, then
        \begin{equation}
        \label{eq:fullrate}
            \risk_N(\theta)
            \asymp
            N^{-\alpha\beta}(\log N)^{-(1+\beta)/2}
            .
        \end{equation}
        \item If $F_1$ has an atom at a point of $[-1,1]$ where $\beta_I$ attains its minimum, then
        \begin{equation}
        \label{eq:atomrate}
            \risk_N(\theta)
            \asymp
            N^{-\alpha\beta}(\log N)^{(1-\beta)/2}
            .
        \end{equation}
    \end{enumerate}
\end{corollary}

We next impose the fixed-gap design on a rectangle $D=\prod_{i=1}^dI_i$ with at least one proper side, allowing the reference probability in \eqref{eq:boxzero}.
This setting includes Assumption~\ref{ass:design}(i) and the case of a single restricted coordinate.
The rate of Theorem~\ref{thm:fixed} is retained in this setting.

\begin{proposition}[Rectangular overlap regions]
\label{thm:box}
    Suppose that $D$ is a rectangle with at least one proper side, that $F$ has a density bounded above and away from zero on $J$, and that Assumption~\ref{ass:overlap}(i) holds or Assumption~\ref{ass:overlap}(ii) holds with \eqref{eq:boxzero}.
    If $e$ is unknown, suppose also that Assumption~\ref{ass:nuisance} holds.
    Then $\vartheta(D,J)=\beta$ and
    \begin{equation}
    \label{eq:boxrate}
        \risk_N(\theta)
        \asymp
        \risk_N(\theta_E)
        \asymp
        N^{-\alpha\beta}(\log N)^{-(1+\beta)/2}
        .
    \end{equation}
    Under Assumption~\ref{ass:overlap}(i), \eqref{eq:inrate} also holds.
\end{proposition}

\subsubsection{Misspecified effect models}
Proposition~\ref{thm:sensitivity} has analogues for the settings of Section~\ref{sec:general}.
In each setting, the condition on the effect is replaced with \eqref{eq:relax} and the other conditions of the indicated proposition are retained.
For general regions, we write $\vartheta=\vartheta(D,\cX)$, and for a rectangle with limited overlap, the reference probability is \eqref{eq:boxzero}.
Under these conventions, the following proposition extends Proposition~\ref{thm:sensitivity} to the three settings.

\begin{proposition}[Sensitivity in the extended models]
\label{prop:allsens}
    The following bounds hold for $H\in\{J,E\}$, with $\bar{\delta}=\dn+\epsilon_m$ as in Section~\ref{sec:errors}.
    \begin{enumerate}[label=(\roman*),nosep]
        \item Under the fixed-gap conditions of Proposition~\ref{thm:general}(a) with $D\subsetneq\cX$, for every $\varepsilon>0$, there is $\delta_0>0$ such that, uniformly in $\bar{\delta}\le\delta_0$,
        \begin{equation}
        \label{eq:generalsens}
            c_\varepsilon\bar{\delta}^{\vartheta+\varepsilon}+c\,F(E)\epsilon_E
            \le
            \risk_N(\theta_H;\cT_m(\epsilon_D,\epsilon_E))
            \le
            C\bar{\delta}^{\vartheta}\cL(\bar{\delta})^C+F(E)\epsilon_E
            .
        \end{equation}
        \item Under the conditions of Proposition~\ref{thm:rate}, there is $\delta_0>0$ such that, uniformly in $\bar{\delta}\le\delta_0$,
        \begin{equation}
        \label{eq:sens}
            \risk_N(\theta_H;\cT_m(\epsilon_D,\epsilon_E))
            \asymp
            \Psi(\bar{\delta})+F(E)\epsilon_E
            .
        \end{equation}
        \item Under the conditions of Proposition~\ref{thm:box}, there is $\delta_0>0$ such that \eqref{eq:boxsens} holds uniformly in $\bar{\delta}\le\delta_0$.
    \end{enumerate}
    In each case, the upper bound is attained by an estimator that uses neither $m$ nor the tolerances.
\end{proposition}

For a single interval and a density bounded above and below on $[-1,1]$, evaluating $\Psi$ gives three different requirements on the number of imposed approximation bounds, which are stated in the following corollary.

\begin{corollary}[Number of restricted approximation errors]
\label{cor:orders}
    Under the design and assignment conditions of Proposition~\ref{thm:rate} with effect class $\cT_{m_N}(0,0)$, suppose $F_1$ has a density bounded above and away from zero on $[-1,1]$.
    Then
    \begin{equation}
    \label{eq:orderprofile}
        \risk_N(\theta;\cT_{m_N}(0,0))
        \asymp
        \max\{N^{-\alpha},\rho^{-m_N}\}^{\beta}
        \bigl(
            1+\min\{\log N,m_N\}
        \bigr)^{-(1+\beta)/2}
        .
    \end{equation}
    Moreover, the following equivalences hold.
    \begin{enumerate}[label=(\roman*),nosep]
        \item $\risk_N(\theta;\cT_{m_N}(0,0))\to0$ if and only if $m_N\to\infty$.
        \item $\risk_N(\theta;\cT_{m_N}(0,0))=O(N^{-c})$ for some $c>0$ if and only if $\liminf_{N\to\infty}m_N/\log N>0$.
        \item $\risk_N(\theta;\cT_{m_N}(0,0))\asymp\Psi(\dn)$ if and only if $\sup_{N\ge1}\{\alpha\log N/\log\rho-m_N\}<\infty$.
    \end{enumerate}
\end{corollary}

\subsubsection{Location of the overlap interval}
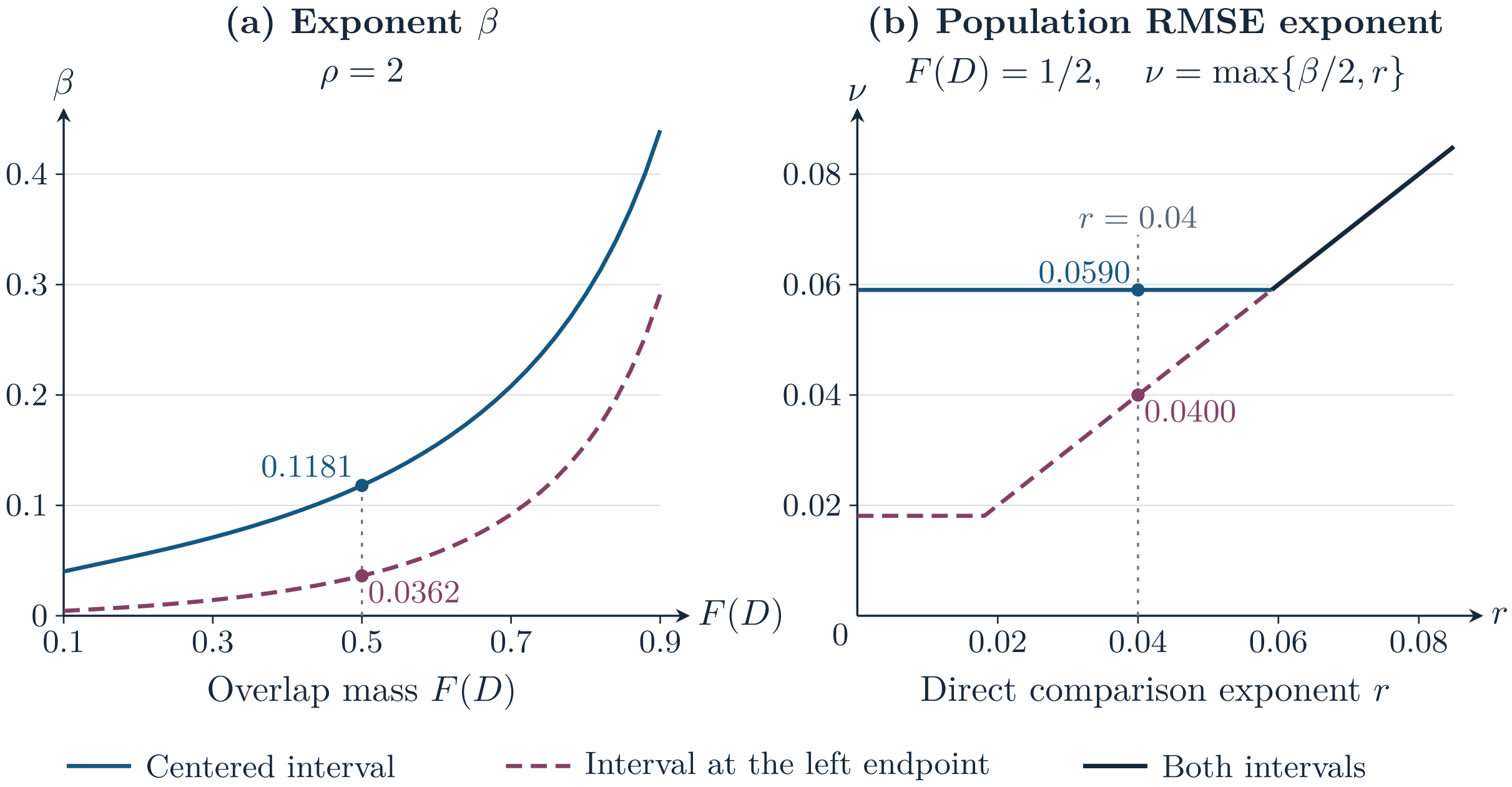
\begin{figure}[htbp]
\centering
\resizebox{\linewidth}{!}{\begin{tikzpicture}[x=1cm,y=1cm,line join=round,text=SInk,
font=\normalfont\fontsize{9}{11}\selectfont,
every node/.style={inner sep=1pt,outer sep=0pt}]
\begin{scope}[x=7.30cm,y=10.8cm]
\node[Stitle] at (.5,.536) {(a) Exponent $\beta$};
\node[Slab] at (.5,.491) {$\rho=2$};
\foreach \y in {.1,.2,.3,.4}{
 \draw[Sgrid] (.1,\y)--(.9,\y);
 \draw[Stick] (.1,\y)--++(-2.2pt,0) node[left=1.2pt] {$0\y$};}
\draw[Stick] (.1,0)--++(-2.2pt,0) node[left=1.2pt] {$0$};
\foreach \x in {.1,.3,.5,.7,.9}{
 \draw[Stick] (\x,0)--++(0,-2.2pt) node[below=1.2pt] {$0\x$};}
\draw[Saxis] (.1,0)--(.1,.46) node[above=1pt,Slab] {$\beta$};
\draw[Saxis] (.1,0)--(.94,0) node[right=1.2pt,Slab] {$F(D)$};
\draw[Sdash] (.5,0)--(.5,.11806);
\draw[Sone] plot coordinates {
(0.10,0.04011) (0.12,0.04305) (0.14,0.04594) (0.16,0.04883) (0.18,0.05174)
(0.20,0.05471) (0.22,0.05775) (0.24,0.06089) (0.26,0.06413) (0.28,0.06750)
(0.30,0.07102) (0.32,0.07469) (0.34,0.07854) (0.36,0.08259) (0.38,0.08684)
(0.40,0.09133) (0.42,0.09607) (0.44,0.10109) (0.46,0.10640) (0.48,0.11205)
(0.50,0.11806) (0.52,0.12446) (0.54,0.13129) (0.56,0.13859) (0.58,0.14642)
(0.60,0.15482) (0.62,0.16386) (0.64,0.17361) (0.66,0.18415) (0.68,0.19559)
(0.70,0.20802) (0.72,0.22159) (0.74,0.23646) (0.76,0.25282) (0.78,0.27090)
(0.80,0.29101) (0.82,0.31350) (0.84,0.33886) (0.86,0.36773) (0.88,0.40096)
(0.90,0.43979)};
\draw[Stwo] plot coordinates {
(0.10,0.00443) (0.12,0.00512) (0.14,0.00586) (0.16,0.00665) (0.18,0.00751)
(0.20,0.00843) (0.22,0.00942) (0.24,0.01049) (0.26,0.01165) (0.28,0.01290)
(0.30,0.01425) (0.32,0.01572) (0.34,0.01731) (0.36,0.01904) (0.38,0.02091)
(0.40,0.02295) (0.42,0.02516) (0.44,0.02757) (0.46,0.03020) (0.48,0.03307)
(0.50,0.03621) (0.52,0.03964) (0.54,0.04341) (0.56,0.04755) (0.58,0.05210)
(0.60,0.05713) (0.62,0.06268) (0.64,0.06884) (0.66,0.07569) (0.68,0.08332)
(0.70,0.09188) (0.72,0.10149) (0.74,0.11235) (0.76,0.12467) (0.78,0.13874)
(0.80,0.15493) (0.82,0.17368) (0.84,0.19564) (0.86,0.22163) (0.88,0.25284)
(0.90,0.29102)};
\fill[SCenter] (.5,.11806) circle[radius=1.85pt];
\fill[SLeft] (.5,.03621) circle[radius=1.85pt];
\node[text=SCenter,above left=2pt] at (.5,.11806) {$0.1181$};
\node[text=SLeft,below right=1pt] at (.5,.03621) {$0.0362$};
\node[Slab] at (.50,-.069) {Overlap mass $F(D)$};
\end{scope}
\begin{scope}[shift={(8.5,0)},x=68.705882cm,y=54cm]
\node[Stitle] at (.0425,.1072) {(b) Population RMSE exponent};
\node[Slab] at (.0425,.0982) {$F(D)=1/2,\quad \nu=\max\{\beta/2,r\}$};
\foreach \y in {.02,.04,.06,.08}{
 \draw[Sgrid] (0,\y)--(.085,\y);
 \draw[Stick] (0,\y)--++(-2.2pt,0) node[left=1.2pt] {$0\y$};
 \draw[Stick] (\y,0)--++(0,-2.2pt) node[below=1.2pt] {$0\y$};}
\node[below left=2pt] at (0,0) {$0$};
\draw[Saxis] (0,0)--(0,.092) node[above=1pt,Slab] {$\nu$};
\draw[Saxis] (0,0)--(.0892,0) node[right=1.2pt,Slab] {$r$};
\draw[Sdash] (.04,0)--(.04,.069);
\draw[Sone] (0,.05903)--(.05903,.05903);
\draw[Stwo] (0,.018105)--(.018105,.018105)--(.05903,.05903);
\draw[Sboth] (.05903,.05903)--(.085,.085);
\fill[SCenter] (.04,.05903) circle[radius=1.85pt];
\fill[SLeft] (.04,.04) circle[radius=1.85pt];
\node[above=1pt,text=SFine] at (.04,.069) {$r=0.04$};
\node[above left=1.5pt,text=SCenter] at (.04,.05903) {$0.0590$};
\node[below right=1pt,text=SLeft] at (.04,.04) {$0.0400$};
\node[Slab] at (.0425,-.0138) {Direct comparison exponent $r$};
\end{scope}
\draw[Sone] (.76,-1.47)--(1.39,-1.47) node[right=3pt] {Centered interval};
\draw[Stwo] (5.06,-1.47)--(5.69,-1.47) node[right=3pt] {Interval at the left endpoint};
\draw[Sboth] (10.71,-1.47)--(11.34,-1.47) node[right=3pt] {Both intervals};
\end{tikzpicture}}
\caption{Two overlap intervals of equal mass under a uniform distribution.
    Panel (a) gives $\beta$ for $\rho=2$.
    Panel (b) gives the exponent $\nu$ of the minimax RMSE at $F(D)=1/2$ with known propensity score.}
\label{fig:geometry-supp}
\end{figure}

Figure~\ref{fig:geometry-supp} illustrates the dependence of the exponent on the location of the overlap interval in the two examples of Section~\ref{sec:rare}.
For a uniformly distributed covariate and $\rho=2$, we evaluate the coordinate map of Lemma~\ref{lem:coordinate} at the two endpoints and use \eqref{eq:beta}.
The right panel uses the values at $F(D)=1/2$.

\section{Omitted proofs}
\label{app:proofs}

This section contains the proofs omitted from the main text.
Sections~\ref{proof:testing}--\ref{proof:plateau} prove the reduction \eqref{eq:testmain} and the lemmas of Section~\ref{sec:lower}, and Sections~\ref{proof:integrate}--\ref{proof:weights} prove the lemmas of Section~\ref{sec:upper}.
Section~\ref{proof:criterion} proves Theorem~\ref{thm:criterion}, Sections~\ref{proof:general}--\ref{proof:raresens} prove the results of Sections~\ref{sec:extensions}, \ref{sec:sensitivity}, and~\ref{sec:additional}, and Section~\ref{proof:remarks} proves the claims made in the remarks of Section~\ref{sec:main}.
Each subsection states and proves its auxiliary lemmas before the result named in its title, and remarks are placed at its end.
The auxiliary lemmas are numbered in the order of Figures~\ref{fig:map-l}--\ref{fig:map-e}, so that Lemmas~\ref{lem:testing}--\ref{lem:rarepoly} serve the lower bounds, Lemmas~\ref{lem:transfer}--\ref{lem:windowweights} the upper bounds, and Lemmas~\ref{lem:localgrowth}--\ref{lem:equivalent} the extensions.
Where an argument also applies to the extensions of Section~\ref{sec:extensions}, the auxiliary lemma is stated in the more general form.

\subsection{Proof of the reduction to testing}
\label{proof:testing}
The reduction \eqref{eq:testmain} is the method of two fuzzy hypotheses \citep[Theorem~2.15(i)]{tsybakov2009introduction} for squared error.
We state it for a general model, since the proofs of the extensions use it in this form.
For $H\in\{J,D,E\}$, let $\theta_H$ be constant on each of two subsets $\cM_0,\cM_1$ of a model $\cM$.
Write $\theta_H(\cM_j)$ for this common value and $\QQ_j$ for any mixture of sample distributions over $\cM_j$, $j=0,1$.
The following lemma holds for every choice of the two mixing distributions.

\begin{lemma}[Reduction to testing]
\label{lem:testing}
    For every estimator $\hat{\theta}$,
    \begin{equation*}
        \sup_{\xi\in\cM}
        \EE_\xi\bigl[
            \{\hat{\theta}-\theta_H(\xi)\}^2
        \bigr]
        \ge
        \frac{\{\theta_H(\cM_1)-\theta_H(\cM_0)\}^2}{8}
        \bigl\{
            1-\TV(\QQ_0,\QQ_1)
        \bigr\}
        .
    \end{equation*}
\end{lemma}

\begin{proof}[Proof of Lemma~\ref{lem:testing}]
    Let $\cV$ be the event that $\hat{\theta}$ is strictly closer to $\theta_H(\cM_1)$ than to $\theta_H(\cM_0)$.
    On $\cV$, the error at $\theta_H(\cM_0)$ is at least half the separation.
    On $\cV^c$, the same holds for the error at $\theta_H(\cM_1)$.
    Since the maximal risk dominates the average of the risks under the two mixtures,
    \begin{equation*}
        \begin{split}
            \sup_{\xi\in\cM}
            \EE_\xi\Bigl[
                \{\hat{\theta}-\theta_H(\xi)\}^2
            \Bigr]
            &\ge
            \frac{1}{2}\EE_{\QQ_0}\Bigl[
                \{\hat{\theta}-\theta_H(\cM_0)\}^2
            \Bigr]
            +
            \frac{1}{2}\EE_{\QQ_1}\Bigl[
                \{\hat{\theta}-\theta_H(\cM_1)\}^2
            \Bigr]
            \\
            &\ge
            \frac{\{\theta_H(\cM_1)-\theta_H(\cM_0)\}^2}{8}
            \bigl\{
                \QQ_0(\cV)+\QQ_1(\cV^{c})
            \bigr\}
            \\
            &\ge
            \frac{\{\theta_H(\cM_1)-\theta_H(\cM_0)\}^2}{8}
            \bigl\{
                1-\TV(\QQ_0,\QQ_1)
            \bigr\}
            ,
        \end{split}
    \end{equation*}
    where the last line uses $\QQ_0(\cV)+\QQ_1(\cV^{c})=1-\{\QQ_1(\cV)-\QQ_0(\cV)\}$.
\end{proof}

The bound \eqref{eq:testmain} is the case in which $\cM_0$ and $\cM_1$ consist of the distributions with effects $0$ and $g$, respectively, and with the same $F$, for which $\theta_H(\cM_1)-\theta_H(\cM_0)=F[\1_Hg]$.

\subsection{Proof of Lemma~\ref{lem:hide}}
\label{proof:hide}
We prove the lemma in a form that also applies to the general regions of Section~\ref{sec:general}.
We first state the conditions on the alternative, then construct the mixtures in Lemma~\ref{lem:mixture}, and finally verify these conditions under those of Lemma~\ref{lem:hide}.

Let $\cT'$ be a class of effects containing zero, and let $\tau_1\in\cT'$ be continuous.
We require, for a constant $c_1>0$,
\begin{equation}
\label{eq:dirsize}
    |\tau_1|_J
    \le
    \frac{1}{8}
    ,\quad
    |\tau_1|_D
    \le
    c_1\dn
    .
\end{equation}
When $e$ is unknown and $S<d/2$, in which case $\hn=1/\lceil N^{2/(2S+d)}\rceil$, we vary the two nuisance functions around a reference probability $e_0$ as in \citet{robins2009semiparametric} and \citet{kennedy2024minimax}, keeping $F$ fixed.
We take $e_0=1/2$ under strong overlap and in case (iii) of Assumption~\ref{ass:overlap}, and the specified $e_0$ in case (ii).
Recall that $D_{\hn}=\{x\in J:\dist(x,D)\le\hn\}$.
For each of the functions $\tau_1$ and $e_0\tau_1$ on $D$, we require an extension $\check{\tau}$ to $D_{\hn}$ whose derivatives through order $k_{s_b}$ satisfy
\begin{equation}
\label{eq:dirlip}
    \begin{split}
        |\partial^{\bnu}\check{\tau}|_{D_{\hn}}
        &\le
        c_1\dn\hn^{-|\bnu|}
        \quad(0\le|\bnu|\le k_{s_b})
        ,\\
        |\partial^{\bnu}\check{\tau}(x)-\partial^{\bnu}\check{\tau}(x')|
        &\le
        c_1\dn\hn^{-s_b}\norm{x-x'}_2^{s_b-k_{s_b}}
        \quad(x,x'\in D_{\hn},\ |\bnu|=k_{s_b})
        .
    \end{split}
\end{equation}
These bounds control the smoothness of a control regression that can conceal the effect.
Under these conditions, the following lemma constructs mixtures of the two hypotheses that are close in total variation.

\begin{lemma}[Indistinguishable hypotheses]
\label{lem:mixture}
    Suppose that the conditions of Lemma~\ref{lem:hide} or the fixed-gap conditions of Section~\ref{sec:general} hold, and that $\tau_1\in\cT'$ satisfies \eqref{eq:dirsize} and, when $e$ is unknown and $S<d/2$, also \eqref{eq:dirlip}.
    If $c_1$ is sufficiently small, then for all sufficiently large $N$ there exist mixtures $\QQ_0$ and $\QQ_1$ of sample distributions in $\cM(\cT')$ with effects $0$ and $\tau_1$, respectively, and with the same $F$, such that $\TV(\QQ_0,\QQ_1)\le1/2$.
\end{lemma}

\begin{proof}[Proof of Lemma~\ref{lem:mixture}]
    Given $X$, draw $Y(0)$ and $Y(1)$ independently as Bernoulli variables of means $b(X)$ and $b(X)+\tau(X)$ and draw $A$ independently of both.
    We use a common deterministic assignment $e_{\mathrm{ext}}$ on $E$, equal to the specified propensity score there if it is known.
    For $j=0,1$, the effect is $j\tau_1$, and on $E$, we set $b_j=1/2-je_{\mathrm{ext}}\tau_1$.
    By \eqref{eq:dirsize}, both potential outcome means on $E$ lie in $[3/8,5/8]$.
    The observed outcome has mean $1/2$ there under both hypotheses, regardless of which treatment is observed.
    We specify the regression $b_j$ on $D$ separately, as smoothness is required only on this set.

    \emph{Case 1. Known propensity score, or unknown propensity score with $S\ge d/2$.}
    Take $b_0=b_1=1/2$ on $D$ and a common admissible propensity score, using the supplied score when it is known.
    Each $\cM_j$ consists of this single distribution with effect $j\tau_1$ and regression $b_j$.
    Only the outcomes of treated observations in $D$ distinguish the two sample distributions.
    Using $-\log(1-y)\le2y$ for $0\le y\le1/2$, we obtain
    \begin{equation*}
        \begin{split}
            \KL(\QQ_0,\QQ_1)
            &=
            -N\int_D e(x)\log\{1-4\tau_1(x)^2\}\,F(\dd x)
            \\
            &\le
            8N\int_D e(x)\tau_1(x)^2\,F(\dd x)
            \le
            8c_1^2
            ,
        \end{split}
    \end{equation*}
    where the last step uses \eqref{eq:dirsize} and $N\dn^2=1$.
    Pinsker's inequality \citep[Lemma~2.5(i)]{tsybakov2009introduction} gives $\TV(\QQ_0,\QQ_1)\le2c_1\le1/2$ for $c_1\le1/4$.

    \emph{Case 2. Unknown propensity score with $S<d/2$.}
    Here, $\dn=N^{-2S/(2S+d)}$ and the choice of $\hn$ gives
    \begin{equation}
    \label{eq:hrel}
        \hn^{S}
        \le
        \dn
        \le
        2^S\hn^{S}
        ,\quad
        N^2\hn^{d+2S}
        \le
        1
        ,\quad
        N\hn^{d}
        \longrightarrow
        0
        .
    \end{equation}

    \emph{Step 1. A random function.}
    For $\cZ=\hn\ZZ^d\cap J$, take independent uniform signs $(\Xi_\upsilon)_{\upsilon\in\cZ}$, and write $\EE_\Xi$ for expectation with respect to these signs.
    Choose a smooth function $\psi_0$ supported in $(-1,1)^d$ and positive on $[-1/2,1/2]^d$.
    To keep the pointwise variance constant while allowing derivatives of arbitrary order, define
    \begin{equation*}
        \psi_\upsilon(x)
        =
        \frac{\psi_0((x-\upsilon)/\hn)}
        {\bigl\{
            \sum_{\upsilon'\in\cZ}\psi_0((x-\upsilon')/\hn)^2
        \bigr\}^{1/2}}
        ,\quad
        \Xi(x)
        =
        \sum_{\upsilon\in\cZ}\Xi_\upsilon \psi_\upsilon(x)
        .
    \end{equation*}
    A nearest vertex bounds the denominator away from zero since $1/\hn$ is an integer.
    At most $2^d$ terms are nonzero at each point, all from vertices at distance less than $\hn$ in supremum norm.
    The normalization gives $\sum_{\upsilon\in\cZ}\psi_\upsilon(x)^2=1$.
    By independence and differentiation of the quotient, for every fixed multi-index $\bnu$,
    \begin{equation}
    \label{eq:xi}
        \EE_\Xi[\Xi(x)]
        =
        0
        ,\quad
        \EE_\Xi[\Xi(x)^2]
        =
        1
        ,\quad
        |\Xi|_J
        \le
        2^{d/2}
        ,\quad
        |\partial^{\bnu}\Xi|_J
        \le
        C_{\bnu}\hn^{-|\bnu|}
        .
    \end{equation}

    \emph{Step 2. The hypotheses.}
    Let $\varsigma=c_e\hn^{s_e}$ with $0<c_e<1$.
    On $D$, use the reference propensity score $e_0$ and define
    \begin{equation}
    \label{eq:mixpriors}
        \begin{split}
            e
            &=
            e_0+e_0(1-e_0)\varsigma\Xi
            ,\\
            b_0
            &=
            \frac{1}{2}+\frac{\tau_1}{2\varsigma}\,\Xi
            ,\quad
            b_1
            =
            \frac{1}{2}-e_0\tau_1-\frac{\tau_1}{2\varsigma}\,\Xi
            .
        \end{split}
    \end{equation}
    For $j=0,1$, let $\cM_j$ consist of the distributions obtained by varying the signs with effect $j\tau_1$ and regression $b_j$.
    Write $\QQ_j$ for the sample distribution averaged over the signs.

    We verify the smoothness conditions for every realization.
    Let $s>0$, and let $g$ be a function on $J$ such that $|\partial^{\bnu}g|_J\le C_{\bnu}\bar{c}\,\hn^{-|\bnu|}$ for all $|\bnu|\le k_s+1$ and some $\bar{c}>0$.
    Then, for $|\bnu|=k_s$ and $x,x'\in J$, the mean value theorem gives
    \begin{equation}
    \label{eq:interp}
        \begin{split}
            |\partial^{\bnu}g(x)-\partial^{\bnu}g(x')|
            &\le
            C\bar{c}\,\hn^{-k_s}\min\{1,\norm{x-x'}_2/\hn\}
            \\
            &\le
            C\bar{c}\,\hn^{-s}\norm{x-x'}_2^{s-k_s}
            .
        \end{split}
    \end{equation}
    Thus $\varsigma\Xi$ has H\"older norm of order $s_e$ at most $Cc_e$.
    The product rule and the H\"older bound for an extension of $e_0$ give the same estimate for $e-e_0$ on $D$.
    For a sufficiently small $c_e$, the strict upper bound on the norm of the reference function leaves room for this perturbation.
    In case (ii), $|\varsigma\Xi|\le1/2$ implies $|e-e_0|\le\min(e_0,1-e_0)/2$.
    In cases (i) and (iii), $e$ converges uniformly to $1/2$.
    In particular, for large $N$, we have $\eta\le e\le1-\eta$ and $v^2\ge1/8$, which imply the local variance bound.

    For the two control regressions, we use \eqref{eq:dirlip} to extend both $\tau_1$ and $e_0\tau_1$ from $D$ to $J$ with small derivatives.
    Multiply the local extensions by a smooth cutoff equal to one on $D$ and supported within distance $\hn/2$ of $D$.
    Such a cutoff is obtained by convolving the indicator of the $\hn/4$ neighborhood of $D$ in $\RR^d$ with a smooth probability density supported in a ball of radius $\hn/8$, rescaled from the unit ball.
    The $L^1$ norms of the derivatives of the density bound each derivative of order $i$ of the cutoff by $C_i\hn^{-i}$.

    Write $\check{\tau}$ for either resulting extension.
    For $\check{g}=\check{\tau}$ and for $\check{g}=\check{\tau}\,\Xi$, the product rule, \eqref{eq:xi}, and \eqref{eq:dirlip} give
    \begin{equation*}
        \begin{split}
            |\partial^{\bnu}\check{g}|_J
            &\le
            Cc_1\dn\hn^{-|\bnu|}
            \quad(|\bnu|\le k_{s_b})
            ,\\
            |\partial^{\bnu}\check{g}(x)-\partial^{\bnu}\check{g}(x')|
            &\le
            Cc_1\dn\hn^{-s_b}\norm{x-x'}_2^{s_b-k_{s_b}}
            \quad(|\bnu|=k_{s_b})
            .
        \end{split}
    \end{equation*}
    Indeed, the supremum bounds suffice for $\norm{x-x'}_2\ge\hn/4$.
    For closer pairs with at least one point in the support of the cutoff, the segment lies in the $\hn$ neighborhood.
    In each product of derivatives of total order $k_{s_b}$, \eqref{eq:dirlip} controls the increments of the highest derivative of the local extension.
    For each other factor, the bound on the next derivative gives the factor $\norm{x-x'}_2/\hn\le(\norm{x-x'}_2/\hn)^{s_b-k_{s_b}}$ relative to its supremum bound.
    By \eqref{eq:hrel}, the resulting H\"older norms of $b_j-1/2$ on $D$ are bounded by $Cc_1\dn\hn^{-s_b}(1+\varsigma^{-1})\le C'c_1/c_e$.
    Choosing $c_1$ sufficiently small after fixing $c_e$ ensures admissibility and puts both potential outcome means in $[1/4,3/4]$.
    In particular, $|b_j|_J\le1<L_b$ and the conditional variance bound holds.

    \emph{Step 3. A single observation.}
    For $x\in D$, consider the reference distribution under which $A$ and $Y$ are independent Bernoulli variables with means $e_0(x)$ and $1/2$.
    For an observation $O=(X,A,Y)$ with $X\in D$, define
    \begin{equation*}
        \begin{split}
            \varkappa_1(O)
            &=
            A-e_0(X)
            ,\quad
            \varkappa_2(O)
            =
            (2Y-1)\frac{\tau_1(X)}{\varsigma}
            ,\\
            \varkappa_3(O)
            &=
            2(2Y-1)\{A-e_0(X)\}\tau_1(X)
            .
        \end{split}
    \end{equation*}
    A direct computation from \eqref{eq:mixpriors} shows that, given the signs and $X\in D$, the conditional distribution of $(A,Y)$ given $X$ has the density
    \begin{equation}
    \label{eq:ratio}
        \begin{split}
            &\{1+\varsigma\varkappa_1(O)\Xi(X)\}\{1+\varkappa_2(O)\Xi(X)\}
            \quad\text{under the elements of }\cM_0
            ,\\
            &\{1+\varsigma\varkappa_1(O)\Xi(X)\}\{1-\varkappa_2(O)\Xi(X)+\varkappa_3(O)\}
            \quad\text{under the elements of }\cM_1
        \end{split}
    \end{equation}
    with respect to the reference distribution.
    We have $|\varkappa_1|\le1$ since $0\le e_0\le1$, $|\varkappa_2\Xi(X)|\le C(c_1/c_e)\hn^{s_b}$, and $|\varkappa_3|\le Cc_1\hn^{S}$, so that all factors in \eqref{eq:ratio} take values in $[1/2,3/2]$ for small $c_e$ and $c_1$.
    Since $\varsigma\varkappa_1\varkappa_2=\varkappa_3/2$, the moments in \eqref{eq:xi} give
    \begin{equation}
    \label{eq:single}
        \begin{split}
            &\EE_\Xi\bigl[
                \{1+\varsigma\varkappa_1(O)\Xi(X)\}\{1+\varkappa_2(O)\Xi(X)\}
            \bigr]
            \\
            &\quad=
            \EE_\Xi\bigl[
                \{1+\varsigma\varkappa_1(O)\Xi(X)\}\{1-\varkappa_2(O)\Xi(X)+\varkappa_3(O)\}
            \bigr]
            \\
            &\quad=
            1+\frac{\varkappa_3(O)}{2}
            .
        \end{split}
    \end{equation}
    A single observation therefore has the same distribution under $\QQ_0$ and $\QQ_1$.

    \emph{Step 4. Groups of observations.}
    We condition on the covariates $X_1,\ldots,X_{2N}$, which have the same distribution under both mixtures.
    Use the indices with $X_i\in D$ as vertices of a graph.
    Join vertices $i\ne i'$ if the distance between $X_i$ and $X_{i'}$ in the supremum norm is less than $2\hn$.
    By Step 1, observations in different components depend on disjoint sets of signs, and the observations with $X_i\in E$ do not depend on the signs.
    Hence, conditionally on the covariates, the components are independent under each mixture.
    Fix a component $\cC$ with $k$ elements and define
    \begin{equation*}
        \begin{split}
            \zeta_{\cC}
            &=
            \prod_{i\in\cC}\{1+\varsigma\varkappa_1(O_i)\Xi(X_i)\}
            ,\quad
            \zeta_0
            =
            \prod_{i\in\cC}\{1+\varkappa_2(O_i)\Xi(X_i)\}
            ,\\
            \zeta_0'
            &=
            \prod_{i\in\cC}\{1-\varkappa_2(O_i)\Xi(X_i)\}
            ,\quad
            \zeta_1
            =
            \prod_{i\in\cC}\{1-\varkappa_2(O_i)\Xi(X_i)+\varkappa_3(O_i)\}
            .
        \end{split}
    \end{equation*}
    Take the product of the reference distributions on $\cC$ as dominating measure.
    By \eqref{eq:ratio}, the conditional density of $(A_i,Y_i)_{i\in\cC}$ under $\QQ_j$ is $\bar{\zeta}_j=\EE_\Xi[\zeta_{\cC}\zeta_j]$ for $j=0,1$.
    Reversing all signs shows that $\EE_\Xi[\zeta_0]=\EE_\Xi[\zeta_0']$, and therefore
    \begin{equation*}
        \bar{\zeta}_0-\bar{\zeta}_1
        =
        \EE_\Xi\bigl[
            (\zeta_{\cC}-1)(\zeta_0-\zeta_0')
        \bigr]
        +
        \EE_\Xi\bigl[
            \zeta_{\cC}(\zeta_0'-\zeta_1)
        \bigr]
        .
    \end{equation*}
    All factors of the four products lie in $[1/2,3/2]$, and two products of $k$ such factors differ by at most $k(3/2)^{k-1}$ times the largest difference between corresponding factors.
    Thus $|\zeta_{\cC}-1|\le C^k\varsigma$, $|\zeta_0-\zeta_0'|\le C^k(c_1/c_e)\hn^{s_b}$, and $|\zeta_0'-\zeta_1|\le C^kc_1\hn^{S}$, which yields
    \begin{equation*}
        |\bar{\zeta}_0-\bar{\zeta}_1|
        \le
        C^k\Biggl\{
            c_e\hn^{s_e}\frac{c_1}{c_e}\hn^{s_b}+c_1\hn^{S}
        \Biggr\}
        \le
        C^kc_1\hn^{S}
        .
    \end{equation*}
    Since $\bar{\zeta}_0$ and $\bar{\zeta}_1$ are at least $4^{-k}$, we get
    \begin{equation*}
        \Bigl(
            \sqrt{\bar{\zeta}_0}-\sqrt{\bar{\zeta}_1}
        \Bigr)^2
        \le
        \frac{(\bar{\zeta}_0-\bar{\zeta}_1)^2}{\bar{\zeta}_0+\bar{\zeta}_1}
        \le
        C^kc_1^2\hn^{2S}
        .
    \end{equation*}
    Integration against the reference distribution bounds the conditional squared Hellinger distance on this component by $C^kc_1^2\hn^{2S}$.
    For $k=1$, the distance is zero by \eqref{eq:single}.

    \emph{Step 5. Counting.}
    Each connected component with $k\ge2$ vertices contains a spanning tree.
    There are at most $k^{k-1}$ trees on $k$ labeled vertices, since orienting every edge toward vertex 1 assigns a parent to each of the other $k-1$ vertices.
    For fixed indices and a fixed tree, integrate successively over the leaves, requiring each to be in $D$ and within $2\hn$ of its parent in supremum norm.
    The density bound on $D$ makes the resulting probability at most $(C\hn^d)^{k-1}$.
    The expected number of components with $k$ elements is therefore at most
    \begin{equation*}
        \binom{2N}{k}k^{k-1}(C\hn^{d})^{k-1}
        \le
        C^kN(N\hn^{d})^{k-1}
        ,
    \end{equation*}
    where the inequality uses $k!\ge(k/\exp(1))^{k}$.
    Conditional on the covariates the Hellinger affinities of the independent components multiply.
    For numbers $y_1,\ldots,y_i$ in $[0,1]$, we have $1-\prod_{j=1}^{i}y_j\le\sum_{j=1}^{i}(1-y_j)$, and we apply this inequality to the affinities of the components.
    This bounds the conditional squared Hellinger distance by the sum of the component distances squared.
    Averaging over the common covariate distribution gives the unconditional squared Hellinger distance.
    By Step 4 and \eqref{eq:hrel}, for all sufficiently large $N$,
    \begin{equation*}
        \begin{split}
            \TV(\QQ_0,\QQ_1)^2
            &\le
            \Hel^2(\QQ_0,\QQ_1)
            \\
            &\le
            c_1^2\hn^{2S}\sum_{k=2}^{2N}C^kN(N\hn^{d})^{k-1}
            \\
            &\le
            Cc_1^2N^2\hn^{d+2S}
            \\
            &\le
            Cc_1^2
            ,
        \end{split}
    \end{equation*}
    where the third line sums a geometric series with ratio $CN\hn^{d}\to0$.
    Choosing $c_1$ sufficiently small completes the proof.
\end{proof}

\begin{proof}[Proof of Lemma~\ref{lem:hide}]
    Take $\tau_1=g$ and $\cT'=\cT(B,\rho)$ in Lemma~\ref{lem:mixture}.
    For unknown $e$ and $S<d/2$, the rectangle $D$ and its neighborhood $D_{\hn}$ are convex.
    Thus the mean value bound in \eqref{eq:interp} holds on $D_{\hn}$ as well as on $J$.
    Applying it to $g$ and $g/2$ shows that the derivative bounds of Lemma~\ref{lem:hide} imply \eqref{eq:dirlip} after decreasing the constant in those bounds.
    In every other case, \eqref{eq:dirsize} suffices.
    The asserted mixtures now follow.
\end{proof}

\subsection{Proof of Lemma~\ref{lem:jointtest}}
\label{proof:jointtest}
We prove the lemma for a general region, since the observations on $E$ enter the testing distance in the same way for every geometry.
The following lemma adds the comparisons on $E$ to the mixtures of Lemma~\ref{lem:mixture}.

\begin{lemma}[Testing with a constant treatment probability on $E$]
\label{lem:raretest}
    Suppose that the conditions on $D$ and $F$ of Section~\ref{sec:general} for rare treatment hold, and that $g_N\in\cT(B,\rho)$ satisfies \eqref{eq:dirsize} with $\tau_1=g_N$ and, when $e$ is unknown on $D$ and $S<d/2$, also \eqref{eq:dirlip} with $\tau_1=g_N$ and $e_0=1/2$.
    If $c_1$ is sufficiently small, then for every $0\le q_N\le1/2$ and all sufficiently large $N$ there exist mixtures $\QQ_0$ and $\QQ_1$ with effects $0$ and $g_N$, respectively, with the same $F$ and the same treatment probability $q_N$ on $E$, such that
    \begin{equation}
    \label{eq:raretv}
        \TV(\QQ_0,\QQ_1)
        \le
        \frac{1}{2}+2\sqrt{Nq_N}\,\norm{\1_Eg_N}_F
        .
    \end{equation}
\end{lemma}

\begin{proof}[Proof of Lemma~\ref{lem:raretest}]
    First, apply Lemma~\ref{lem:mixture} with deterministic assignment on $E$, keeping the specified propensity score on $D$ when it is known.
    Retain the covariates and all observations on $D$ under each mixture.
    On $E$, draw the treatment with probability $q_N$ and, independently, Bernoulli potential outcomes with means $1/2$ and $1/2+jg_N(X)$ under hypothesis $j\in\{0,1\}$, independently across subjects given the covariates.
    This gives admissible mixtures $\QQ_0$ and $\QQ_1$, since the control regression need only be smooth on $D$ and $|g_N|_J\le1/8$.

    Let $\QQ'$ denote the distribution that uses the alternative on $D$ and the null sampling rule on $E$.
    Both $\QQ_0$ and $\QQ'$ are obtained from the mixtures of Lemma~\ref{lem:mixture} by the same random replacement on $E$, so that $\TV(\QQ_0,\QQ')\le1/2$ by the contraction property of the total variation distance.
    Under $\QQ'$ and $\QQ_1$, the joint distribution of the covariates, of all observations on $D$, and of the treatment indicators on $E$ is the same.
    Conditionally on these data, only the independent treated outcomes on $E$ differ.
    The chain rule for the Kullback--Leibler divergence and $-\log(1-y)\le2y$ for $0\le y\le1/2$ give
    \begin{equation*}
        \begin{split}
            \KL(\QQ',\QQ_1)
            &=
            -Nq_N\int_E\log\{1-4g_N(x)^2\}\,F(\dd x)
            \\
            &\le
            8Nq_NF[\1_Eg_N^2]
            .
        \end{split}
    \end{equation*}
    Therefore
    \begin{equation*}
        \begin{split}
            \TV(\QQ_0,\QQ_1)
            &\le
            \TV(\QQ_0,\QQ')+\TV(\QQ',\QQ_1)
            \\
            &\le
            \frac{1}{2}+\Biggl\{
                \frac{\KL(\QQ',\QQ_1)}{2}
            \Biggr\}^{1/2}
            \\
            &\le
            \frac{1}{2}+2\sqrt{Nq_N}\,\norm{\1_Eg_N}_F
            ,
        \end{split}
    \end{equation*}
    where the first line is the triangle inequality and the second follows from Pinsker's inequality \citep[Lemma~2.5(i)]{tsybakov2009introduction}.
\end{proof}

\begin{proof}[Proof of Lemma~\ref{lem:jointtest}]
    As in the proof of Lemma~\ref{lem:hide}, the condition \eqref{eq:hidederiv} implies \eqref{eq:dirlip} for $g$ and $g/2$ when these bounds are required.
    Taking $g_N=g$ in Lemma~\ref{lem:raretest} gives the result.
\end{proof}

\subsection{Proof of Lemma~\ref{lem:extreme}}
\label{proof:extreme}
We construct the effect in a single coordinate, for an interval $I$ and a marginal distribution that is arbitrary outside $I$, which is the form used in Section~\ref{sec:general}.
Lemma~\ref{lem:coordinate} provides the change of variable, Lemma~\ref{lem:phase} bounds the Chebyshev coefficients, and Lemma~\ref{lem:direction} gives the properties of the effect.
Lemma~\ref{lem:extreme} then follows for a coordinate that attains the minimum in \eqref{eq:beta}.

\subsubsection{Conformal change of variable}
Throughout this construction, fix a nondegenerate proper interval $I=[\iota_0,\iota_1]$ of $[-1,1]$.
In this construction, $\beta=\min_{x_1\in[-1,1]}\beta_I(x_1)$ refers to this interval.
The next change of variable connects the growth of Chebyshev polynomials to harmonic measure.

\begin{lemma}[Change of variable]
\label{lem:coordinate}
    There exist a number $\lambda>\rho$ and a conformal bijection $z$ from $\cE_\rho$ onto $\cE_\lambda$ that is real and strictly increasing on the real axis and satisfies $z(I)=[-1,1]$.
    The derivative of $z$ is bounded above and below by positive constants on $[-1,1]$, and
    \begin{equation}
    \label{eq:planar}
        \beta_I(x_1)
        =
        1-\frac{\log\Lambda(z(x_1))}{\log\lambda}
        ,\quad
        x_1\in[-1,1]
        .
    \end{equation}
    On either component of $[-1,1]\setminus I$, $\beta_I$ decreases strictly with distance from $I$.
    Its derivative there is continuous and bounded away from zero in absolute value, and $0<\beta<1$.
\end{lemma}

\begin{proof}[Proof of Lemma~\ref{lem:coordinate}]
    For $\rho_1>1$, let $\varphi_{\rho_1}$ denote the conformal bijection from $\cE_{\rho_1}$ onto $\UD$ with $\varphi_{\rho_1}(0)=0$ and $\varphi_{\rho_1}'(0)>0$, which exists and is unique by the Riemann mapping theorem.

    \emph{Step 1. A formula for $\varphi_{\rho_1}$.}
    We show that, for $x\in\cE_{\rho_1}$,
    \begin{equation}
    \label{eq:diskmap}
        \varphi_{\rho_1}(x)
        =
        \frac{2x}{\rho_1}
        \exp\Biggl\{
            -2\sum_{j=1}^{\infty}
            \frac{(-1)^{j-1}T_{2j}(x)}{j(\rho_1^{4j}+1)}
        \Biggr\}
        .
    \end{equation}
    Denote the right-hand side by $\varphi(x)$.
    Since $|T_{2j}(\cJ(\zeta))|\le|\zeta|^{2j}$ for $|\zeta|\ge1$, the series converges uniformly on $\overline{\cE_{\rho_2}}$ for every $1<\rho_2<\rho_1^2$, so that $\varphi$ is holomorphic on a neighborhood of $\overline{\cE_{\rho_1}}$.
    For $|\zeta|=\rho_1$, we have $\re(\zeta^{2j})=\rho_1^{4j}\re(\zeta^{-2j})$, and therefore
    \begin{equation*}
        \begin{split}
            2\re\sum_{j=1}^{\infty}
            \frac{(-1)^{j-1}T_{2j}(\cJ(\zeta))}{j(\rho_1^{4j}+1)}
            &=
            \re\sum_{j=1}^{\infty}
            \frac{(-1)^{j-1}\zeta^{-2j}}{j}
            \\
            &=
            \log|1+\zeta^{-2}|
            .
        \end{split}
    \end{equation*}
    Since $|2\cJ(\zeta)/\rho_1|=|1+\zeta^{-2}|$ on the same circle, we obtain $|\varphi|=1$ on $\partial\cE_{\rho_1}$.
    The function $\varphi$ has a single zero in $\overline{\cE_{\rho_1}}$, which is simple and located at the origin, and $\varphi'(0)>0$.
    By the maximum principle, $|\varphi|<1$ on $\cE_{\rho_1}$, and by the argument principle, $\varphi$ takes every value of $\UD$ exactly once in $\cE_{\rho_1}$.
    Hence $\varphi$ is a conformal bijection from $\cE_{\rho_1}$ onto $\UD$ with the normalization of $\varphi_{\rho_1}$, which proves \eqref{eq:diskmap}.
    In particular, $\varphi_{\rho_1}$ is odd, real on the real axis, and strictly increasing there, because its derivative is real, does not vanish, and is positive at the origin.

    \emph{Step 2. Dependence on $\rho_1$.}
    For $\rho_2>\rho_1$, the map $\varphi_{\rho_2}\circ\varphi_{\rho_1}^{-1}$ sends $\UD$ into $\UD$, fixes the origin, and is not surjective.
    The Schwarz lemma gives $\varphi_{\rho_2}(1)<\varphi_{\rho_1}(1)$.
    Formula \eqref{eq:diskmap} shows that $\rho_1\mapsto\varphi_{\rho_1}(1)$ is continuous on $(1,\infty)$ and tends to zero as $\rho_1\to\infty$.
    At $x=1$, the series in \eqref{eq:diskmap} is alternating with terms that decrease in absolute value, so that its remainder after $j$ terms is at most $1/(j+1)$ uniformly in $\rho_1>1$.
    Letting $\rho_1\downarrow1$ term by term, we obtain
    \begin{equation*}
        \lim_{\rho_1\downarrow1}\varphi_{\rho_1}(1)
        =
        2\exp\Biggl\{
            -\sum_{j=1}^{\infty}\frac{(-1)^{j-1}}{j}
        \Biggr\}
        =
        2\exp(-\log2)
        =
        1
        .
    \end{equation*}
    Thus $\rho_1\mapsto\varphi_{\rho_1}(1)$ is a continuous strictly decreasing bijection from $(1,\infty)$ onto $(0,1)$.

    \emph{Step 3. Construction of $z$.}
    Let $\varkappa_0=\artanh(\varphi_\rho(\iota_0))$ and $\varkappa_1=\artanh(\varphi_\rho(\iota_1))$, and consider the automorphism of $\UD$
    \begin{equation*}
        \Upsilon(y)
        =
        \frac{y-\tanh\{(\varkappa_0+\varkappa_1)/2\}}{1-y\tanh\{(\varkappa_0+\varkappa_1)/2\}}
        .
    \end{equation*}
    The addition formula gives $\Upsilon(\tanh t)=\tanh\{t-(\varkappa_0+\varkappa_1)/2\}$ for real $t$.
    Hence $\Upsilon$ maps $\varphi_\rho(I)=[\tanh\varkappa_0,\tanh\varkappa_1]$ increasingly onto $[-\varkappa_I,\varkappa_I]$ with $\varkappa_I=\tanh\{(\varkappa_1-\varkappa_0)/2\}$.
    Since $I\subsetneq[-1,1]$ and $\varphi_\rho$ is odd and strictly increasing, $\varkappa_1-\varkappa_0<2\artanh(\varphi_\rho(1))$ and hence $0<\varkappa_I<\varphi_\rho(1)$.
    By Step 2, there is a unique $\lambda>\rho$ with $\varphi_\lambda(1)=\varkappa_I$.
    Define
    \begin{equation*}
        z
        =
        \varphi_\lambda^{-1}\circ\Upsilon\circ\varphi_\rho
        .
    \end{equation*}
    Then $z$ is a conformal bijection from $\cE_\rho$ onto $\cE_\lambda$ that is real and strictly increasing on the real axis, and $z(I)=\varphi_\lambda^{-1}([-\varkappa_I,\varkappa_I])=[-1,1]$.
    Its derivative is continuous and positive on the compact set $[-1,1]\subset\cE_\rho$, which gives the bounds on $z'$.

    \emph{Step 4. Harmonic measure.}
    The map $\cJ$ is a conformal bijection from the annulus $\{1<|\zeta|<\lambda\}$ onto $\cE_\lambda\setminus[-1,1]$, and its inverse satisfies $|\cJ^{-1}(y)|=\Lambda(y)$ for real $y$ with $|y|>1$.
    The function $\zeta\mapsto1-\log|\zeta|/\log\lambda$ is harmonic on this annulus, with boundary values one on the inner circle and zero on the outer circle.
    Consequently, the function
    \begin{equation*}
        x
        \mapsto
        1-\frac{\log|\cJ^{-1}(z(x))|}{\log\lambda}
    \end{equation*}
    is harmonic on $\cE_\rho\setminus I$, tends to one at $I$, and tends to zero at $\partial\cE_\rho$, because $z(x)$ leaves every compact subset of $\cE_\lambda$ as $x$ approaches $\partial\cE_\rho$.
    By the uniqueness of the solution of the Dirichlet problem, it coincides with $\beta_I$, which gives \eqref{eq:planar} on $[-1,1]\setminus I$, and both sides of \eqref{eq:planar} equal one on $I$.
    The remaining assertions follow from \eqref{eq:planar}, the monotonicity of $z$, the lower bound on $z'$, and the identity $\{\log\Lambda(y)\}'=(y^2-1)^{-1/2}$ for $y>1$, whose right-hand side is bounded away from zero on bounded sets.
\end{proof}

\subsubsection{An interval and the degree of the fit}
For the single-coordinate calculation, take $D=\{x\in J:x_1\in I\}$.
We allow the marginal distribution $F_1$ to be arbitrary outside $I$, subject to the separated-mass condition $F_1\{x_1:\dist(x_1,I)\ge\varrho_0\}\ge p_0$ of Assumption~\ref{ass:interval}.
This includes the marginals used below for a rectangle.
We use the function $\Psi$ of \eqref{eq:profile} with this $I$ and $F_1$.
We write $Z(x)=(z(x_1),x_2,\ldots,x_d)$, so that $Z(D)=J$, and $\Lz(x)=\Lambda(z(x_1))$ for $x\in J$.
For this calculation, we count degrees in units of $\log\lambda$, the growth scale in the transformed coordinate.
In place of the rectangular convention of Section~\ref{sec:upper}, use
\begin{equation}
\label{eq:omega}
    \omega_j
    =
    B\sqrt{1+j}\,\lambda^{-j}
    \quad(j\ge0)
    ,\quad
    j_\delta
    =
    \max\{j\ge0:\omega_j\ge\delta\}
    \quad(0<\delta\le B)
    .
\end{equation}
Lemma~\ref{lem:coordinate} has the following three consequences.
First, since $[-1,1]$ is a compact subset of $\cE_\rho$ and $I\subsetneq[-1,1]$,
\begin{equation}
\label{eq:lambdabar}
    \bar{\lambda}
    =
    \max_{x_1\in[-1,1]}\Lambda(z(x_1))
    \quad\text{satisfies}\quad
    1<\bar{\lambda}<\lambda
    .
\end{equation}
Second, the ratios $\omega_{j+1}/\omega_j$ decrease to $1/\lambda$ and $\omega_0=B$, so that, for $0<\delta\le B$,
\begin{equation}
\label{eq:jdelta}
    \omega_j\ge\delta
    \ \text{if and only if}\
    j\le j_\delta
    ,\quad
    \delta
    \le
    \omega_{j_\delta}
    <
    \lambda\delta
    ,\quad
    1+j_\delta
    \asymp
    \cL(\delta)
    ,
\end{equation}
where the last relation follows by taking logarithms in $\delta\le B\sqrt{1+j_\delta}\,\lambda^{-j_\delta}<\lambda\delta$.
Third, \eqref{eq:planar} gives $\Lz^{j}=\lambda^{j(1-\beta_I)}$, and combining this identity with \eqref{eq:jdelta} we obtain, uniformly in $x\in J$ and $0<\delta\le B$,
\begin{equation}
\label{eq:analyticcomparison}
    \delta\,\Lz(x)^{j_\delta}
    \asymp
    B\Biggl(
        \frac{\delta}{B}
    \Biggr)^{\beta_I(x_1)}
    \cL(\delta)^{\{1-\beta_I(x_1)\}/2}
    .
\end{equation}
Integrating \eqref{eq:analyticcomparison} with respect to $F$ yields $\delta\,F[\Lz^{j_\delta}]\asymp\Psi(\delta)$.

The function $\Psi$ has the following two properties.
For $0<\delta\le\delta'\le B$, the identity $\cL(\delta)=\cL(\delta')+\log(\delta'/\delta)$ gives $1\le\cL(\delta)/\cL(\delta')\le1+\log(\delta'/\delta)$.
Comparing the integrands in \eqref{eq:profile} and using $\beta\le\beta_I\le1$ yields
\begin{equation}
\label{eq:psiratio}
    \Biggl(
        \frac{\delta'}{\delta}
    \Biggr)^{\beta}
    \Biggl\{
        1+\log\frac{\delta'}{\delta}
    \Biggr\}^{-1/2}
    \le
    \frac{\Psi(\delta')}{\Psi(\delta)}
    \le
    \frac{\delta'}{\delta}
    .
\end{equation}
In particular, $\Psi(\delta')\asymp\Psi(\delta)$ whenever $\delta'/\delta$ is bounded, and $\Psi(\delta+\delta')\asymp\max\{\Psi(\delta),\Psi(\delta')\}$ for $\delta,\delta'>0$ with $\delta+\delta'\le B$.
The separated-mass condition, with $\beta_0=\max\{\beta_I(x_1):\dist(x_1,I)\ge\varrho_0\}<1$, gives
\begin{equation}
\label{eq:gain}
    \Psi(\delta)
    \ge
    p_0B\Biggl(
        \frac{\delta}{B}
    \Biggr)^{\beta_0}
    ,\quad\text{so that}\quad
    \frac{\Psi(\delta)}{\delta}
    \longrightarrow
    \infty
    \quad(\delta\downarrow0)
    .
\end{equation}

\subsubsection{A least favorable effect}
The square of $T_n\circ z$ grows at the desired rate while retaining the same sign on both sides of $I$.
The full approximation class allows an additional factor of order $\sqrt{n}$ in its amplitude, which we obtain by bounding the Chebyshev coefficients separately.
In this section, $E_i$ also denotes the best approximation error on $[-1,1]$ by univariate polynomials of degree less than $i$.
For a function of $x_1$ alone, the two definitions agree, because a univariate approximation is also an approximation on $J$ and every approximation on $J$ can be restricted to the line $x_2=\cdots=x_d=0$.
For a real polynomial $q_\ast$, write $g_n(x)=\lambda^{-2n}q_\ast(x)T_n(z(x))^2$.
The following bound results from choosing zeros of $q_\ast$ at certain points on the boundary of the ellipse.

\begin{lemma}[Oscillation on the boundary of the ellipse]
\label{lem:phase}
    There exists a real univariate polynomial $q_\ast$ that is positive on $[-1,1]$ and such that, for all $n\ge1$ and $i\ge0$,
    \begin{equation}
    \label{eq:phasebound}
        E_i(g_n)
        \le
        Cn^{-1/2}\rho^{-i}
        .
    \end{equation}
\end{lemma}

\begin{proof}[Proof of Lemma~\ref{lem:phase}]

    \emph{Step 1. The boundary phase.}
    For $1<|\zeta|<\rho$, the point $\cJ(\zeta)$ lies in $\cE_\rho\setminus[-1,1]$, so that $z(\cJ(\zeta))\in\cE_\lambda\setminus[-1,1]$ and $\Phi(\zeta)=\cJ^{-1}(z(\cJ(\zeta)))$ is well defined, where $\cJ^{-1}$ denotes the inverse of $\cJ$ with values in $\{|\zeta|>1\}$.
    The map $\Phi$ is holomorphic and injective, takes values in $\{1<|\zeta|<\lambda\}$, and $|\Phi(\zeta)|\to\lambda$ uniformly as $|\zeta|\uparrow\rho$.
    By the Schwarz reflection principle applied to the harmonic function $\log|\Phi|-\log\lambda$, which tends to zero at the circle $|\zeta|=\rho$, the map $\Phi$ extends holomorphically to a neighborhood of this circle.
    Hence there is a real analytic function $\Theta$ on $\RR$ with $2\pi$-periodic derivative such that
    \begin{equation}
    \label{eq:theta}
        \Phi\bigl(
            \rho\exp(\ii t)
        \bigr)
        =
        \lambda\exp\{\ii\Theta(t)\}
        ,\quad
        t\in\RR
        .
    \end{equation}
    We show that $\Theta''$ does not vanish identically.
    Otherwise, $\Theta(t)=\Theta(0)+jt$ for an integer $j$, and the identity theorem gives $\Phi(\zeta)=\lambda\exp\{\ii\Theta(0)\}(\zeta/\rho)^j$ for $1<|\zeta|<\rho$.
    Since $\Phi$ is injective and $|\Phi|<\lambda$, we have $j=1$, and therefore
    \begin{equation*}
        z(\cJ(\zeta))
        =
        \cJ\bigl(
            \exp\{\ii\Theta(0)\}\lambda\zeta/\rho
        \bigr)
        ,\quad
        1<|\zeta|<\rho
        .
    \end{equation*}
    Both sides are holomorphic on $\{\rho^{-1}<|\zeta|<\rho\}$, so that the identity extends to this annulus.
    The left-hand side is invariant under $\zeta\mapsto1/\zeta$, and $\cJ(\zeta_1)=\cJ(\zeta_2)$ only if $\zeta_1=\zeta_2$ or $\zeta_1\zeta_2=1$.
    Hence $(\exp\{\ii\Theta(0)\}\lambda/\rho)^2=1$, which contradicts $\lambda>\rho$.

    \emph{Step 2. The polynomial $q_\ast$.}
    Since $\Theta''$ is real analytic, periodic, and not identically zero, it has finitely many zeros $t_1,\ldots,t_{i_0}$ in $[0,2\pi)$, with finite orders $\upsilon_1,\ldots,\upsilon_{i_0}$.
    Write $x(t)=\cJ(\rho\exp(\ii t))$ and define
    \begin{equation*}
        q_\ast(x)
        =
        \prod_{i=1}^{i_0}
        \bigl\{
            (x-x(t_i))(x-\overline{x(t_i)})
        \bigr\}^{\upsilon_i}
        ,
    \end{equation*}
    with $q_\ast=1$ if $\Theta''$ has no zeros.
    All roots of $q_\ast$ lie on $\partial\cE_\rho$, so that $q_\ast$ is a real polynomial that is positive on $[-1,1]$.
    At $t_i$, the smooth function $t\mapsto q_\ast(x(t))$ vanishes to order at least $\upsilon_i$.
    Thus for $t$ near $t_i$,
    \begin{equation}
    \label{eq:ampbound}
        |q_\ast(x(t))|
        +|t-t_i|\Biggl|
            \frac{\dd}{\dd t}q_\ast(x(t))
        \Biggr|
        \le
        C|t-t_i|^{\upsilon_i}
        .
    \end{equation}

    \emph{Step 3. Oscillatory integrals.}
    We measure $|t-t_i|$ on the circle modulo $2\pi$ and split arcs crossing zero when integrating over $[0,2\pi]$.
    Let $j$ be an integer and let $[t',t'']$ be an interval on which $\Theta''$ does not vanish.
    The second derivative of the phase $2n\Theta(t)-jt$ is $2n\Theta''(t)$, which does not depend on $j$, and van der Corput's lemma \citep[Chapter~VIII, Proposition~2 and its corollary]{stein1993harmonic} gives
    \begin{equation}
    \label{eq:vdc}
        \begin{split}
            &\Biggl|
                \int_{t'}^{t''}q_\ast(x(t))\exp\{\ii(2n\Theta(t)-jt)\}\,\dd t
            \Biggr|
            \\
            &\quad\le
            8\Bigl\{
                2n\inf_{t'\le t\le t''}|\Theta''(t)|
            \Bigr\}^{-1/2}
            \Biggl\{
                \sup_{t'\le t\le t''}|q_\ast(x(t))|
                +\int_{t'}^{t''}\Biggl|
                    \frac{\dd}{\dd t}q_\ast(x(t))
                \Biggr|\dd t
            \Biggr\}
            .
        \end{split}
    \end{equation}
    Fix a small constant $c_\Theta>0$.
    Outside the intervals $|t-t_i|<c_\Theta$, the function $|\Theta''|$ is bounded below by a positive constant, and the corresponding part of $[0,2\pi]$ consists of finitely many intervals, each of which contributes at most $Cn^{-1/2}$ by \eqref{eq:vdc}.
    On each of the two intervals where $2^{-j'-1}c_\Theta\le|t-t_i|\le2^{-j'}c_\Theta$, with $j'\ge0$ an integer, we have $|\Theta''|\ge c(2^{-j'}c_\Theta)^{\upsilon_i}$, and \eqref{eq:ampbound} bounds the last factor in \eqref{eq:vdc} by $C(2^{-j'}c_\Theta)^{\upsilon_i}$.
    Such an interval therefore contributes at most $Cn^{-1/2}(2^{-j'}c_\Theta)^{\upsilon_i/2}$, and these bounds are summable over $j'\ge0$.
    Consequently,
    \begin{equation}
    \label{eq:fourier}
        \sup_{j\in\ZZ}
        \Biggl|
            \int_0^{2\pi}q_\ast(x(t))\exp\{\ii(2n\Theta(t)-jt)\}\,\dd t
        \Biggr|
        \le
        Cn^{-1/2}
        .
    \end{equation}

    \emph{Step 4. Chebyshev coefficients.}
    By \eqref{eq:theta} and $T_n(\cJ(\zeta))=(\zeta^n+\zeta^{-n})/2$, squaring at $x(t)=\cJ(\rho\exp(\ii t))$ gives
    \begin{equation}
    \label{eq:phasemain}
        g_n(x(t))
        =
        \frac{q_\ast(x(t))}{4}
        \bigl[
            \exp\{2\ii n\Theta(t)\}
            +2\lambda^{-2n}
            +\lambda^{-4n}\exp\{-2\ii n\Theta(t)\}
        \bigr]
        .
    \end{equation}
    Since $\Phi$ extends across the circle $|\zeta|=\rho$, the function $g_n$ is holomorphic on a neighborhood of $\overline{\cE_\rho}$.
    Write $\tilde{c}_i(g_n)$ for its coefficients in the Chebyshev basis $\tilde{T}_0=1$, $\tilde{T}_i=\sqrt{2}T_i$ for $i\ge1$, orthonormal under the arcsine distribution.
    Then $g_n(\cJ(\zeta))=\tilde{c}_0(g_n)+\sum_{i=1}^{\infty}\tilde{c}_i(g_n)(\zeta^i+\zeta^{-i})/\sqrt{2}$ for $\rho^{-1}\le|\zeta|\le\rho$, and for $i\ge1$
    \begin{equation*}
        \frac{\rho^{i}\tilde{c}_i(g_n)}{\sqrt{2}}
        =
        \frac{1}{2\pi}\int_0^{2\pi}g_n(x(t))\exp(-\ii it)\,\dd t
        .
    \end{equation*}
    For $i=0$, the same formula holds without the factor $1/\sqrt{2}$ on the left.
    In \eqref{eq:phasemain}, the first term contributes at most $Cn^{-1/2}$ by \eqref{eq:fourier}, uniformly in $i$.
    The other terms contribute at most $C\lambda^{-2n}$, so $\rho^i|\tilde{c}_i(g_n)|\le Cn^{-1/2}$ for all $i\ge0$.
    Truncating the expansion of $g_n$ on $[-1,1]$, we conclude that
    \begin{equation*}
        E_i(g_n)
        \le
        \sqrt{2}\sum_{j=i}^{\infty}|\tilde{c}_j(g_n)|
        \le
        Cn^{-1/2}\rho^{-i}
        ,
    \end{equation*}
    which is \eqref{eq:phasebound}.
\end{proof}

With $q_\ast$ as in Lemma~\ref{lem:phase}, $n=\lfloor j_\delta/2\rfloor$, and $c_\ast>0$, define
\begin{equation}
\label{eq:lfe}
    \tau_\delta(x)
    =
    c_\ast\,\delta\,q_I(x_1)q_\ast(x_1)T_n(z(x_1))^2
    ,\quad
    q_I(x_1)
    =
    (x_1-\iota_0)^2(x_1-\iota_1)^2
    .
\end{equation}
The polynomial $q_I$ makes this function vanish at the endpoints of $I$.
We reserve half of each approximation bound for perturbations of the effect in Section~\ref{sec:errors}.
The following lemma collects the properties of $\tau_\delta$.

\begin{lemma}[Least favorable effect]
\label{lem:direction}
    Under the separated-mass condition, for a sufficiently small fixed $c_\ast$ and all sufficiently small $\delta>0$, $\tau_\delta$ is nonnegative and satisfies
    \begin{equation}
    \label{eq:lfelist}
        \begin{split}
            E_i(\tau_\delta)
            &\le
            \frac{B}{2}\rho^{-i}
            \quad(i\ge0)
            ,\quad
            |\tau_\delta|_D
            \le
            \delta
            ,\quad
            \Lip_D(\tau_\delta)
            \le
            C\delta\,\cL(\delta)^2
            ,\\
            |\tau_\delta|_J
            &\le
            C\sqrt{\cL(\delta)}\Biggl(
                \frac{\bar{\lambda}}{\lambda}
            \Biggr)^{2n}
            ,\quad
            F\tau_\delta
            \ge
            c\,\Psi(\delta)
            .
        \end{split}
    \end{equation}
\end{lemma}

\begin{proof}[Proof of Lemma~\ref{lem:direction}]
    By \eqref{eq:jdelta}, $2n\le j_\delta\le2n+1$, $\delta\le\omega_{2n}$, and $n\asymp\cL(\delta)$, and $n\ge1$ for small $\delta$.
    Nonnegativity and the zeros of $\tau_\delta$ are clear from \eqref{eq:lfe}.

    \emph{Approximation errors.}
    We have $\tau_\delta=c_\ast\delta\lambda^{2n}q_Ig_n$.
    If $P$ is a polynomial of degree less than $i-4$, then $q_IP$ has degree less than $i$ and $|q_Ig_n-q_IP|_J\le|q_I|_J|g_n-P|_{[-1,1]}$.
    Hence Lemma~\ref{lem:phase} and $\delta\lambda^{2n}\le B\sqrt{1+2n}$ give
    \begin{equation*}
        \begin{split}
            E_i(\tau_\delta)
            &\le
            c_\ast\delta\lambda^{2n}|q_I|_J\,E_{\max\{0,i-4\}}(g_n)
            \\
            &\le
            c_\ast C\rho^{4}B\sqrt{\frac{1+2n}{n}}\,\rho^{-i}
            \\
            &\le
            \frac{B}{2}\rho^{-i}
        \end{split}
    \end{equation*}
    for a sufficiently small constant $c_\ast$.

    \emph{Size and regularity.}
    On $D$, we have $|T_n\circ z|\le1$ and $|T_n'\circ z|\le n^2$.
    Thus $|\tau_\delta|_D\le c_\ast\delta|q_Iq_\ast|_J\le\delta$ for small $c_\ast$.
    The product rule and the bound on $z'$ give $\Lip_D(\tau_\delta)\le C\delta n^2\le C\delta\,\cL(\delta)^2$.
    On $J$, we use $|T_n(y)|\le\Lambda(y)^n$ and \eqref{eq:lambdabar} to get $|\tau_\delta|_J\le C\delta\bar{\lambda}^{2n}\le CB\sqrt{1+2n}\,(\bar{\lambda}/\lambda)^{2n}$.

    \emph{Average over the population.}
    By the separated-mass condition and the monotonicity of $z$, there are $1<\lambda_\ast<\lambda^\ast$ with $F\{\Lz\ge \lambda^\ast\}\ge p_0$.
    On the set $\{\Lz\ge \lambda_\ast\}$, the polynomial $q_Iq_\ast$ is bounded below by a positive constant and $T_n(z(x_1))^2\ge\Lz(x)^{2n}/4$, whereas
    \begin{equation*}
        F\bigl[
            \1\{\Lz<\lambda_\ast\}\Lz^{2n}
        \bigr]
        \le
        \lambda_\ast^{2n}
        \le
        \frac{1}{p_0}F\bigl[
            \1\{\Lz\ge \lambda_\ast\}\Lz^{2n}
        \bigr]
        .
    \end{equation*}
    Since $\tau_\delta\ge0$, it follows that
    \begin{equation*}
        F\tau_\delta
        \ge
        c\,\delta\,F\bigl[
            \1\{\Lz\ge \lambda_\ast\}\Lz^{2n}
        \bigr]
        \ge
        c\,\delta\,F[\Lz^{2n}]
        \ge
        \frac{c\,\delta}{\bar{\lambda}}\,F[\Lz^{j_\delta}]
        ,
    \end{equation*}
    where the last expression is at least $c\,\Psi(\delta)$ by \eqref{eq:analyticcomparison}.
\end{proof}

\subsubsection{Completion of the proof}
We apply the preceding construction to a coordinate that attains the minimum in \eqref{eq:beta}.

\begin{proof}[Proof of Lemma~\ref{lem:extreme}]
    \emph{Step 1. Construction.}
    Choose a coordinate $i$ attaining the minimum in \eqref{eq:beta} and set $I=I_i$.
    Relabel this coordinate as the first one, so its marginal density on $[-1,1]$ is bounded above and away from zero.
    Take $\delta=c_1\dn$ and $g_N=\tau_\delta$ from \eqref{eq:lfe}.
    This gives \eqref{eq:extrememain} with $c=c_\ast c_1$ and $B\sqrt{1+2n}\lambda^{-2n}\asymp\dn$ by \eqref{eq:jdelta}.
    The bounds on the slab $\{x:x_1\in I\}$ also hold on the rectangle $D$.
    By \eqref{eq:lfelist}, we have $g_N\in\cT(B,\rho)$ and $|g_N|_J=o(1)$.

    \emph{Step 2. Derivatives near $D$.}
    For unknown $e$ with $S<d/2$, we have $|z(x_1)|\le1+C\hn$ on $D_{\hn}$, whence $|T_n|_{[-1-C\hn,1+C\hn]}\le\exp(C'n\sqrt{\hn})=O(1)$, because $n=O(\log N)$ by \eqref{eq:jdelta}.
    Repeated application of Markov's polynomial inequality on this interval bounds the derivative of order $i$ by $C_i(1+n)^{2i}$.
    The fixed factors in \eqref{eq:lfe} and $z$ have bounded derivatives of each fixed order on $[-1,1]$.
    Thus
    \begin{equation*}
        |\partial^{\bnu} g_N|_{D_{\hn}}
        \le
        C_{\bnu} c_\ast\delta(1+n)^{2|\bnu|}
        \quad(0\le|\bnu|\le\lceil s_b\rceil)
        .
    \end{equation*}
    Since $\hn(1+n)^2\to0$, a sufficiently small $c_\ast$ gives \eqref{eq:hidederiv}.

    \emph{Step 3. The two moments.}
    Near an endpoint of $[-1,1]$ at which $\beta_I$ attains its minimum, the derivative bound of Lemma~\ref{lem:coordinate} shows that $\beta_I(x_1)-\beta$ is comparable to the distance from $x_1$ to this endpoint.
    Away from these endpoints, $\beta_I-\beta$ has a positive minimum.
    For $j\in\{1,2\}$, integration over the endpoint intervals and over their complement therefore gives
    \begin{equation*}
        \int_{[-1,1]}
        \exp\Biggl\{
            -j\{\beta_I(x_1)-\beta\}\Biggl[
                \log(B/\delta)+\frac{\log\cL(\delta)}{2}
            \Biggr]
        \Biggr\}
        F_1(\dd x_1)
        \asymp
        \frac{1}{\cL(\delta)}
        .
    \end{equation*}
    By \eqref{eq:analyticcomparison}, $\delta F[\Lz^{j_\delta}]\asymp a_N$ and $\delta^2 F[\Lz^{2j_\delta}]\asymp a_N^2 L$.
    The first moment bound in \eqref{eq:lfelist} and $g_N\le C\delta\Lz^{j_\delta}$ therefore yield
    \begin{equation*}
        F[\1_Eg_N]
        \ge
        Fg_N-\delta
        \gtrsim
        a_N
        ,\quad
        F[\1_Eg_N^2]
        \le
        C\delta^2 F[\Lz^{2j_\delta}]
        \lesssim
        a_N^2 L
        ,
    \end{equation*}
    where $\delta=o(a_N)$ since $\beta<1$.
\end{proof}

\subsection{Proof of Lemma~\ref{lem:plateau}}
\label{proof:plateau}
Raising a polynomial to a large power concentrates the change in the effect near isolated maximizers.
Lemma~\ref{lem:rarepoly} modifies this construction so that the change remains large over a set of fixed mass, for either region.
Lemma~\ref{lem:plateau} then follows by exhibiting the required polynomial for every $r$ strictly between $\alpha\beta$ and $\alpha$.

Let $H$ be one of the regions $D$ and $E$, and let $H'=J\setminus H$.
Assume that $F$ has a density bounded above and away from zero on $J$ and that both regions have positive mass.
For fixed exponents $0<r'<r''$, suppose that a real polynomial $P$ satisfies $|P|_{\cE}\le1$ and
\begin{equation}
\label{eq:strictpoly}
    0
    <
    |P|_{\overline{H}}
    <
    |P|_J
    <
    1
    ,\quad
    \frac{\log(1/|P|_J)}{\log(1/|P|_{\overline{H}})}
    <
    \frac{r'}{r''}
    .
\end{equation}
For general regions, such a polynomial exists when $r''\vartheta_H<r'$, by \eqref{eq:vartheta} and the maximum modulus principle.
The following lemma uses only \eqref{eq:strictpoly}.

\begin{lemma}[A polynomial on a set of fixed mass]
\label{lem:rarepoly}
    Suppose that the conditions above hold.
    Then there exist a constant $\varepsilon>0$, a complex neighborhood $\cN$ of $\overline{H}$, and nonnegative polynomials $\tilde{g}_N\in\cT(B,\rho)$ of degree $O(\log N)$ such that, for all sufficiently large $N$,
    \begin{equation*}
        |\tilde{g}_N|_J
        \le
        N^{-r'}
        ,\quad
        F[\1_{H'}\tilde{g}_N]
        \gtrsim
        N^{-r'}
        ,\quad
        |\tilde{g}_N|_{\cN}
        \lesssim
        N^{-r''-\varepsilon}
        .
    \end{equation*}
\end{lemma}

\begin{proof}[Proof of Lemma~\ref{lem:rarepoly}]
    The strict inequality in \eqref{eq:strictpoly} implies $(r''-r')\log(1/|P|_J)<r'\log(|P|_J/|P|_{\overline{H}})$.
    By the continuity of $P$, we can therefore choose a complex neighborhood $\cN$ of $\overline{H}$ with $|P|_{\cN}<|P|_J$ and a constant $c_k>0$ such that
    \begin{equation}
    \label{eq:rareslack}
        2c_k\log(1/|P|_J)
        <
        r'
        ,\quad
        2c_k\log(|P|_J/|P|_{\cN})
        >
        r''-r'
        .
    \end{equation}
    Write $\operatorname{ent}(\upsilon)=-\upsilon\log\upsilon-(1-\upsilon)\log(1-\upsilon)$ and $\bar{y}=(|P|_{\cN}/|P|_J)^2<1$.
    As $\upsilon\downarrow0$, both $\operatorname{ent}(\upsilon)+\upsilon\log(1+|P|_J^2)$ and $\operatorname{ent}(\upsilon)+\upsilon\log(2/\bar{y})$ tend to zero.
    By \eqref{eq:rareslack} and $|P|_{\overline{H}}<|P|_J$, we can therefore fix $0<\upsilon<1/2$ and $\varepsilon>0$ such that the set $\{x\in J:P(x)^2>(1-\upsilon/2)|P|_J^2\}$ lies in $H'$ and
    \begin{equation}
    \label{eq:rarechoice}
        \begin{split}
            c_k\bigl\{
                2\log(1/|P|_J)+\operatorname{ent}(\upsilon)+\upsilon\log(1+|P|_J^2)
            \bigr\}
            &\le
            r'-\varepsilon
            ,
            \\
            c_k\bigl\{
                \log(1/\bar{y})-\operatorname{ent}(\upsilon)-\upsilon\log(2/\bar{y})
            \bigr\}
            &\ge
            r''-r'+\varepsilon
            .
        \end{split}
    \end{equation}
    For $k=\lfloor c_k\log N\rfloor$, define
    \begin{equation*}
        \Sigma_k(y)
        =
        \sum_{j=0}^{\lfloor\upsilon k\rfloor}
        \binom{k}{j}y^{k-j}(1-y)^j
        ,\quad
        \tilde{g}_N
        =
        N^{-r'}\Sigma_k\bigl(
            P^2/|P|_J^2
        \bigr)
        .
    \end{equation*}

    \emph{Step 1. Size and mean on $J$.}
    For $x\in J$, the argument $y=P(x)^2/|P|_J^2$ lies in $[0,1]$, and $\Sigma_k(y)$ is the probability of at most $\upsilon k$ failures in $k$ independent Bernoulli trials with success probability $y$.
    Hence $0\le\tilde{g}_N\le N^{-r'}$ on $J$.
    Where $y>1-\upsilon/2$, the number of failures has mean at most $k\upsilon/2$ and variance at most $k/4$, so that Chebyshev's inequality gives $\Sigma_k(y)\ge1-1/(k\upsilon^2)$.
    By the choice of $\upsilon$, the relatively open subset $\{x\in J:P(x)^2>(1-\upsilon/2)|P|_J^2\}$ of $J$ lies in $H'$.
    It has positive mass, because it contains a maximizer of $|P|$ on $J$.
    This proves the lower bound on $F[\1_{H'}\tilde{g}_N]$.

    \emph{Step 2. Size on $\cN$ and approximation errors.}
    Since $\upsilon^j(1-\upsilon)^{k-j}\ge\exp\{-k\operatorname{ent}(\upsilon)\}$ for $j\le\upsilon k$, the sum of the binomial coefficients in $\Sigma_k$ is at most $\exp\{k\operatorname{ent}(\upsilon)\}$.
    On $\cE$, the argument satisfies $|y|\le|P|_J^{-2}$, and on $\cN$, it satisfies $|y|\le\bar{y}$.
    Using $|1-y|\le1+|y|$ on each set, we obtain
    \begin{equation*}
        \begin{split}
            \bigl|
                \Sigma_k\bigl(
                    P^2/|P|_J^2
                \bigr)
            \bigr|_{\cE}
            &\le
            |P|_J^{-2k}\exp\{k[\operatorname{ent}(\upsilon)+\upsilon\log(1+|P|_J^2)]\}
            ,
            \\
            \bigl|
                \Sigma_k\bigl(
                    P^2/|P|_J^2
                \bigr)
            \bigr|_{\cN}
            &\le
            \bar{y}^k\exp\{k[\operatorname{ent}(\upsilon)+\upsilon\log(2/\bar{y})]\}
            .
        \end{split}
    \end{equation*}
    Since $c_k\log N-1<k\le c_k\log N$, the two inequalities in \eqref{eq:rarechoice} give $|\tilde{g}_N|_{\cE}\le N^{-\varepsilon}$ and $|\tilde{g}_N|_{\cN}\lesssim N^{-r''-\varepsilon}$.
    The degree of $\tilde{g}_N$ is at most $2k\deg P$.
    By the second bound in \eqref{eq:chebcoef}, the tensor Chebyshev coefficient of $\tilde{g}_N$ at $\bnu$ is at most $2^d|\tilde{g}_N|_{\cE}\rho^{-|\bnu|}$.
    Truncating the $O((1+\log N)^d)$ terms before total degree $j$ gives
    \begin{equation*}
        \sup_{j\ge0}\rho^jE_j(\tilde{g}_N)
        \lesssim
        N^{-\varepsilon}(1+\log N)^d
        \longrightarrow
        0
        ,
    \end{equation*}
    so that $\tilde{g}_N\in\cT(B,\rho)$ for all sufficiently large $N$.
\end{proof}

In the setting of Lemma~\ref{lem:plateau}, a polynomial satisfying \eqref{eq:strictpoly} is obtained from a Chebyshev polynomial in the transformed coordinate.

\begin{proof}[Proof of Lemma~\ref{lem:plateau}]
    Fix a coordinate $i$ attaining the minimum in \eqref{eq:beta}, and apply the preceding construction with $H=D$, $r'=r$, and $r''=\alpha$.
    For an integer $n\ge1$, consider the function $\tilde{P}_n(x)=\lambda_i^{-n}T_n(z_i(x_i))$.
    It is bounded by one on $\cE_\rho^d$, since $z_i$ maps $\cE_\rho$ onto $\cE_{\lambda_i}$ and $T_n(\cJ(\zeta))=(\zeta^n+\zeta^{-n})/2$.
    On the real sets, \eqref{eq:mainmap} gives
    \begin{equation*}
        |\tilde{P}_n|_D
        =
        \lambda_i^{-n}
        ,\quad
        \frac{\lambda_i^{-n\beta}}{2}
        \le
        |\tilde{P}_n|_J
        \le
        \lambda_i^{-n\beta}
        .
    \end{equation*}
    It follows that $\log(1/|\tilde{P}_n|_J)/\log(1/|\tilde{P}_n|_D)\to\beta$ as $n\to\infty$, and we can fix $n=n_0$ so large that this ratio is strictly less than $r/\alpha$.
    Replacing $x$ with $(1-\varepsilon')x$ for a sufficiently small $\varepsilon'>0$ preserves the strict inequalities in \eqref{eq:strictpoly} and gives a function that is bounded by one on $\cE$ and, as a function of $x_i$, holomorphic on a larger ellipse.
    Its Chebyshev series therefore converges uniformly on $\overline{\cE_\rho}$, by the Laurent coefficient bound on an intermediate ellipse.
    For a truncation of this series with uniform error at most $\varepsilon'$ on $\cE$, division by $1+\varepsilon'$ gives a polynomial $P$ that is bounded by one on $\cE$.
    For $\varepsilon'$ small enough, $P$ satisfies \eqref{eq:strictpoly} by continuity of the two suprema.

    Apply Lemma~\ref{lem:rarepoly} to this polynomial and set $g_N=c\,\tilde{g}_N$ with $0<c\le1$.
    Then $g_N$ is a nonnegative polynomial in $\cT(B,\rho)$ with $|g_N|_J\le cN^{-r}$ and $F[\1_Eg_N]\gtrsim cN^{-r}$.
    The bound on $\cN$ gives $|g_N|_D\lesssim N^{-\alpha-\varepsilon}=o(\dn)$, which implies \eqref{eq:hideconditions} for large $N$.
    Since $\cN$ is a fixed complex neighborhood of the compact set $D$, Cauchy's estimates give, for all sufficiently large $N$,
    \begin{equation*}
        |\partial^{\bnu}g_N|_{D_{\hn}}
        \le
        C_{\bnu}cN^{-\alpha-\varepsilon}
        ,\quad
        0\le|\bnu|\le\lceil s_b\rceil
        ,
    \end{equation*}
    which implies \eqref{eq:hidederiv} when this condition is required.
\end{proof}

\subsection{Proof of Lemma~\ref{lem:integrate}}
\label{proof:integrate}
Lemmas~\ref{lem:transfer} and~\ref{lem:growth} give the approximation and integration estimates for a single transformed coordinate, which also apply when the covariate distribution outside the interval has atoms.
Lemma~\ref{lem:boxgrowth} applies the same analytic bound one coordinate at a time for rectangles and controls the sum over multivariate degrees, and it contains Lemma~\ref{lem:integrate}.

\subsubsection{Approximation in one transformed coordinate}
Use the notation of \eqref{eq:omega} with $Z(x)=(z(x_1),x_2,\ldots,x_d)$.
Let $U$ denote the uniform distribution on $J$, with the norm $\norm{\cdot}_U$ of Section~\ref{sec:upper}, and let $\varkappa=\log\rho/\log\lambda$.
For $j\ge0$, let $\cP_j$ be the space of polynomials spanned by the monomials $y_1^{\nu_1}\cdots y_d^{\nu_d}$ whose exponents satisfy
\begin{equation}
\label{eq:indices}
    \nu_1+\varkappa\sum_{i=2}^d\nu_i
    <
    j+1
    ,
\end{equation}
and let $\cP_{-1}=\{0\}$.
The weight $\varkappa<1$ accounts for the fact that only the first coordinate gains the larger ellipse $\cE_\lambda$.
To obtain the bounds for both \eqref{eq:relax} and the exact model, we first approximate the reference function in the original coordinates.
Let $m\in\{1,2,\ldots\}\cup\{\infty\}$ and let $g\in C(J)$ satisfy $E_j(g)\le B\rho^{-j}$ for all integers $0\le j\le m$.
If $m$ is finite, let $P_m$ be a best uniform approximation of $g$ on $J$ by a polynomial of degree less than $m$, which exists by compactness, and let $P_\infty=g$.
Define the constants
\begin{equation*}
    C_\rho
    =
    \Biggl\{
        \frac{1+\varphi_\rho(1)}{1-\varphi_\rho(1)}
    \Biggr\}^2
    ,\quad
    C_\ast
    =
    2+4(\pi C_\rho)^{d/2}\sqrt{1+\frac{1}{\varkappa}}
    .
\end{equation*}
Write $\tilde{g}=P_m\circ Z^{-1}$.
The next lemma bounds its approximation error on $Z(D)=J$.

\begin{lemma}[Approximation after the change of variable]
\label{lem:transfer}
    The functions $P_m$ and $\tilde{g}$ defined above extend holomorphically to $\cE_\rho^d$ and $\cE_\lambda\times\cE_\rho^{d-1}$, respectively.
    Moreover,
    \begin{equation}
    \label{eq:transfer}
        \inf_{Q\in\cP_{j-1}}\norm{\tilde{g}-Q}_U
        \le
        C_\ast\omega_j
        \quad(j\ge0)
        .
    \end{equation}
\end{lemma}

\begin{proof}[Proof of Lemma~\ref{lem:transfer}]
    Let $\mu$ be the product of $d$ arcsine distributions on $[-1,1]$, let $\tilde{T}_0=1$ and $\tilde{T}_i=\sqrt{2}\,T_i$ for $i\ge1$, and let $\tilde{T}_{\bnu}(x)=\prod_{i=1}^d\tilde{T}_{\nu_i}(x_i)$ for $\bnu\in\{0,1,\ldots\}^d$.
    The functions $\tilde{T}_{\bnu}$ form an orthonormal basis of $L^2(\mu)$.
    For $\check{g}\in L^2(\mu)$, we write $\norm{\check{g}}_\mu=(\mu[\check{g}^2])^{1/2}$, $\tilde{c}_{\bnu}(\check{g})=\mu[\check{g}\tilde{T}_{\bnu}]$, and $|\bnu|=\sum_{i=1}^d\nu_i$, and for $\rho_1\in\{\rho,\lambda\}$, we use the weighted norm
    \begin{equation*}
        \norm{\check{g}}_{(\rho_1)}^2
        =
        \sum_{\bnu\in\{0,1,\ldots\}^d}
        \rho_1^{2\nu_1}\rho^{2(|\bnu|-\nu_1)}
        \tilde{c}_{\bnu}(\check{g})^2
        .
    \end{equation*}

    \emph{Step 1. Coefficients of a given degree.}
    Let $\check{g}\in C(J)$ and $i\ge0$.
    For every polynomial $P$ of degree less than $i$, we have $\tilde{c}_{\bnu}(P)=0$ whenever $|\bnu|=i$, so that Bessel's inequality gives
    \begin{equation*}
        \sum_{|\bnu|=i}\tilde{c}_{\bnu}(\check{g})^2
        =
        \sum_{|\bnu|=i}\tilde{c}_{\bnu}(\check{g}-P)^2
        \le
        \norm{\check{g}-P}_\mu^2
        \le
        |\check{g}-P|_J^2
        .
    \end{equation*}
    Taking the infimum over $P$, and $P=0$ if $i=0$, we obtain
    \begin{equation}
    \label{eq:bydegree}
        \sum_{|\bnu|=i}\tilde{c}_{\bnu}(\check{g})^2
        \le
        E_i(\check{g})^2
        \quad(i\ge0)
        .
    \end{equation}
    Moreover, $E_i(P_m)\le E_i(g)+|g-P_m|_J\le2B\rho^{-i}$ for $i<m$ and $E_i(P_m)=0$ for finite $m\le i$, so that
    \begin{equation}
    \label{eq:pmbound}
        E_i(P_m)
        \le
        2B\rho^{-i}
        \quad(i\ge0)
        .
    \end{equation}

    \emph{Step 2. Holomorphic extension.}
    Let $1<\rho_1<\rho$.
    Since $|\tilde{T}_{\bnu}|\le2^{d/2}\rho_1^{|\bnu|}$ on $\overline{\cE_{\rho_1}}^{\,d}$ and there are at most $(i+1)^{d-1}$ indices with $|\bnu|=i$, the Cauchy--Schwarz inequality, \eqref{eq:bydegree}, and \eqref{eq:pmbound} give, for $x\in\overline{\cE_{\rho_1}}^{\,d}$,
    \begin{equation*}
        \sum_{|\bnu|=i}|\tilde{c}_{\bnu}(P_m)\tilde{T}_{\bnu}(x)|
        \le
        2^{1+d/2}B(i+1)^{(d-1)/2}\Biggl(
            \frac{\rho_1}{\rho}
        \Biggr)^{i}
        .
    \end{equation*}
    The right-hand side is summable over $i$, so that the expansion of $P_m$ converges uniformly on $\overline{\cE_{\rho_1}}^{\,d}$ to a holomorphic function that agrees with $P_m$ on $J$.
    Since $\rho_1<\rho$ is arbitrary, $P_m$ extends holomorphically to $\cE_\rho^d$, and $\tilde{g}=P_m\circ Z^{-1}$ is holomorphic on $\cE_\lambda\times\cE_\rho^{d-1}$ because $z^{-1}$ maps $\cE_\lambda$ onto $\cE_\rho$.

    \emph{Step 3. The change of variable in weighted norms.}
    We show that, for every polynomial $P$,
    \begin{equation}
    \label{eq:tensor}
        \norm{P\circ Z^{-1}}_{(\lambda)}^2
        \le
        2C_\rho\norm{P}_{(\rho)}^2
        .
    \end{equation}
    Consider first a univariate polynomial $P$, whose coefficients in the basis $\tilde{T}_i$ are $\tilde{c}_i(P)$, and let $\cH$ be the function that is continuous on $\overline{\cE_\rho}$, harmonic on $\cE_\rho$, and equal to $|P|^2$ on $\partial\cE_\rho$.
    Since $|P|^2$ is subharmonic, $|P|^2\le\cH$ on $\cE_\rho$.
    The function $\cH\circ\cJ$ is harmonic on the annulus $\{\rho^{-1}<|\zeta|<\rho\}$ and invariant under $\zeta\mapsto1/\zeta$.
    Its mean over the circle $|\zeta|=\rho_1$ is an affine function of $\log \rho_1$, which is even in $\log \rho_1$ by this invariance and hence constant.
    Comparing the circles of radius $1$ and of radius tending to $\rho$, and using $P(\cJ(\zeta))=\tilde{c}_0(P)+\sum_{i=1}^{\infty}\tilde{c}_i(P)(\zeta^i+\zeta^{-i})/\sqrt{2}$ with Parseval's identity, we obtain
    \begin{equation}
    \label{eq:meanvalue}
        \begin{split}
            \frac{1}{2\pi}\int_0^{2\pi}\cH(\cos t)\,\dd t
            &=
            \frac{1}{2\pi}\int_0^{2\pi}
            \bigl|
                P\bigl(
                    \cJ(\rho\exp(\ii t))
                \bigr)
            \bigr|^2\,\dd t
            \\
            &=
            \tilde{c}_0(P)^2+\frac{1}{2}\sum_{i=1}^{\infty}
            \bigl(
                \rho^{2i}+\rho^{-2i}
            \bigr)\tilde{c}_i(P)^2
            \\
            &\le
            \sum_{i=0}^{\infty}\rho^{2i}\tilde{c}_i(P)^2
            .
        \end{split}
    \end{equation}
    The function $\cH\circ\varphi_\rho^{-1}$ is nonnegative and harmonic on $\UD$.
    For points of modulus at most $\varphi_\rho(1)$, the Poisson kernel of $\UD$ lies between $C_\rho^{-1/2}$ and $C_\rho^{1/2}$, so that $\cH(x)\le C_\rho\cH(x')$ for all $x,x'\in[-1,1]$.
    Averaging over $x'=\cos t$ and using \eqref{eq:meanvalue}, we get
    \begin{equation}
    \label{eq:harnack}
        \sup_{x\in[-1,1]}\cH(x)
        \le
        C_\rho\sum_{i=0}^{\infty}\rho^{2i}\tilde{c}_i(P)^2
        .
    \end{equation}
    The function $\cH\circ z^{-1}$ is harmonic on $\cE_\lambda$ and dominates $|P\circ z^{-1}|^2$, and the means of $\cH\circ z^{-1}\circ\cJ$ over the circles $|\zeta|=\rho_1$ with $\lambda^{-1}<\rho_1<\lambda$ are again constant.
    For $1<\rho_1<\lambda$, Parseval's identity on the circle $|\zeta|=\rho_1$, the constancy of the means, the inclusion $z^{-1}([-1,1])=I\subseteq[-1,1]$, and \eqref{eq:harnack} give
    \begin{equation*}
        \begin{split}
            \tilde{c}_0(P\circ z^{-1})^2+\frac{1}{2}\sum_{i=1}^{\infty}
            \bigl(
                \rho_1^{2i}+\rho_1^{-2i}
            \bigr)\tilde{c}_i(P\circ z^{-1})^2
            &\le
            \frac{1}{2\pi}\int_0^{2\pi}
            \cH\bigl(
                z^{-1}\bigl(
                    \cJ(\rho_1\exp(\ii t))
                \bigr)
            \bigr)\dd t
            \\
            &=
            \frac{1}{2\pi}\int_0^{2\pi}
            \cH\bigl(
                z^{-1}(\cos t)
            \bigr)\dd t
            \\
            &\le
            C_\rho\sum_{i=0}^{\infty}\rho^{2i}\tilde{c}_i(P)^2
            .
        \end{split}
    \end{equation*}
    Letting $\rho_1\uparrow\lambda$ yields $\sum_{i=0}^{\infty}\lambda^{2i}\tilde{c}_i(P\circ z^{-1})^2\le2C_\rho\sum_{i=0}^{\infty}\rho^{2i}\tilde{c}_i(P)^2$, which is \eqref{eq:tensor} for $d=1$.
    For general $d$, we expand $P$ in the basis $\tilde{T}_{\nu_2}(x_2)\cdots\tilde{T}_{\nu_d}(x_d)$ with coefficients that are polynomials in $x_1$, apply the univariate inequality to each coefficient, multiply by $\rho^{2(|\bnu|-\nu_1)}$, and sum.

    \emph{Step 4. Conclusion.}
    For $j=0$, we have $\norm{\tilde{g}}_U\le|P_m|_J\le2B\le C_\ast\omega_0$.
    Let $j\ge1$ and $j_\varkappa=\lceil j/\varkappa\rceil$, so that $\rho^{-j_\varkappa}\le\lambda^{-j}$, and let $P$ be a best uniform approximation of $P_m$ on $J$ by a polynomial of degree less than $j_\varkappa$.
    By \eqref{eq:pmbound}, $|P_m-P|_J\le2B\rho^{-j_\varkappa}$ and $E_i(P)\le E_i(P_m)+|P_m-P|_J\le4B\rho^{-i}$ for $i<j_\varkappa$, whereas $\tilde{c}_{\bnu}(P)=0$ for $|\bnu|\ge j_\varkappa$.
    Hence \eqref{eq:bydegree} gives
    \begin{equation*}
        \norm{P}_{(\rho)}^2
        =
        \sum_{i=0}^{j_\varkappa-1}\rho^{2i}\sum_{|\bnu|=i}\tilde{c}_{\bnu}(P)^2
        \le
        \sum_{i=0}^{j_\varkappa-1}\rho^{2i}E_i(P)^2
        \le
        16B^2j_\varkappa
        .
    \end{equation*}
    Let $Q$ be the sum of the terms $\tilde{c}_{\bnu}(P\circ Z^{-1})\tilde{T}_{\bnu}$ over the indices with $\nu_1+\varkappa(|\bnu|-\nu_1)<j$.
    This set of indices is closed under decreasing any coordinate, so that $Q\in\cP_{j-1}$.
    Every other index satisfies $\lambda^{\nu_1}\rho^{|\bnu|-\nu_1}=\lambda^{\nu_1+\varkappa(|\bnu|-\nu_1)}\ge\lambda^{j}$.
    Since the density of $U$ with respect to $\mu$ is at most $(\pi/2)^d$, we obtain from \eqref{eq:tensor}
    \begin{equation*}
        \begin{split}
            \norm{P\circ Z^{-1}-Q}_U^2
            &\le
            \Biggl(
                \frac{\pi}{2}
            \Biggr)^{d}\lambda^{-2j}
            \norm{P\circ Z^{-1}}_{(\lambda)}^2
            \\
            &\le
            32\Biggl(
                \frac{\pi}{2}
            \Biggr)^{d}C_\rho B^2j_\varkappa\,\lambda^{-2j}
            .
        \end{split}
    \end{equation*}
    Since $Z^{-1}(J)=D\subseteq J$, we also have $\norm{\tilde{g}-P\circ Z^{-1}}_U\le|P_m-P|_J\le2B\lambda^{-j}$.
    The triangle inequality, the bound $j_\varkappa\le(1+j)(1+1/\varkappa)$, and $(\pi/2)^{d/2}(2C_\rho)^{1/2}\le(\pi C_\rho)^{d/2}$ give
    \begin{equation*}
        \inf_{Q\in\cP_{j-1}}\norm{\tilde{g}-Q}_U
        \le
        2B\lambda^{-j}+4B\sqrt{j_\varkappa}\,(\pi C_\rho)^{d/2}\lambda^{-j}
        \le
        C_\ast\omega_j
        ,
    \end{equation*}
    which is \eqref{eq:transfer}.
\end{proof}

\subsubsection{Growth of polynomials outside the overlap region}
The integration of the fit over $J$ requires a bound on the growth of polynomials on $Z(J)$.
The data on $D$ yield a bound in a weighted norm on $Z(D)=J$.
Take $\varpi=1$ under strong overlap.
For a power zero as in \eqref{eq:powerzero}, take $\varpi(y)=\{(y_1-z(\iota_\ast))/2\}^{2\lceil\gamma\rceil}$.
In both cases, $0\le\varpi\le1$ on $J$.
For the function $\tilde{g}$ of Lemma~\ref{lem:transfer}, let $Q_j$ denote its projection onto $\cP_j$ in $L^2(U)$, with $Q_{-1}=0$.
The following lemma keeps track of the distribution of the covariates outside the overlap region through the moments $F[\Lz^{j}]$.

\begin{lemma}[Growth and integration]
\label{lem:growth}
    Suppose that the separated-mass condition of Assumption~\ref{ass:interval} holds.
    \begin{enumerate}[label=(\roman*),nosep]
        \item For $j\ge0$, every $P\in\cP_j$ with $\norm{\varpi P}_U\le1$ satisfies $|P(Z(x))|\le C(1+j)^{C}\Lz(x)^{j}$ for all $x\in J$.
        \item For $j\ge0$,
        \begin{equation}
        \label{eq:envelope}
            F\bigl[
                \sup\bigl\{
                    |P\circ Z|:P\in\cP_j,\ \norm{\varpi P}_U\le1
                \bigr\}
            \bigr]
            \le
            C\,F[\Lz^{j}]
            .
        \end{equation}
        \item For $j\ge0$ we have $\norm{Q_j-Q_{j-1}}_U\le C_\ast\omega_j$, and $\sum_{j=0}^{\infty}(Q_j-Q_{j-1})=\tilde{g}$ uniformly on $Z(J)$.
        \item Uniformly in $0<\delta\le B$,
        \begin{equation}
        \label{eq:integratedsum}
            \sum_{j=0}^{\infty}\min\{\delta,\omega_j\}\,F[\Lz^{j}]
            \asymp
            \delta\,F[\Lz^{j_\delta}]
            \asymp
            \Psi(\delta)
            .
        \end{equation}
    \end{enumerate}
\end{lemma}

\begin{proof}[Proof of Lemma~\ref{lem:growth}]
    Let $\psi_i$ denote the Legendre polynomial of degree $i$, normalized to have unit norm under the uniform distribution on $[-1,1]$, and let $\psi_{\bnu}(y)=\prod_{i=1}^d\psi_{\nu_i}(y_i)$.
    Let $1<\lambda_\ast<\lambda^\ast$ be the numbers from the proof of Lemma~\ref{lem:direction}, so that $F[\Lz^{j}]\ge p_0(\lambda^\ast)^{j}$.

    \emph{Step 1. Bounds for Legendre polynomials.}
    By Laplace's integral representation \citep[Section~4.8]{szego1975orthogonal}, for real $y$,
    \begin{equation*}
        \psi_i(y)
        =
        \frac{\sqrt{2i+1}}{\pi}
        \int_0^{\pi}\Bigl(
            y+\sqrt{y^2-1}\cos t
        \Bigr)^{i}\,\dd t
        ,
    \end{equation*}
    where $\sqrt{y^2-1}=\ii\sqrt{1-y^2}$ for $|y|<1$.
    The base has modulus at most $\Lambda(y)$, which gives
    \begin{equation}
    \label{eq:legendre}
        |\psi_i(y)|
        \le
        \sqrt{2i+1}\,\Lambda(y)^{i}
        .
    \end{equation}
    If $\lambda_\ast\le\Lambda(y)\le\bar{\lambda}$ and $y>0$, the base divided by $\Lambda(y)$ equals $1-\{\sqrt{y^2-1}/\Lambda(y)\}(1-\cos t)$, which lies in $(0,1]$ and is at most $\exp(-ct^2)$ because $1-\cos t\ge2t^2/\pi^2$ on $[0,\pi]$.
    Integrating and using the parity of $\psi_i$, we obtain
    \begin{equation}
    \label{eq:legendreouter}
        |\psi_i(y)|
        \le
        C\Lambda(y)^{i}
        \quad\text{whenever }\lambda_\ast\le\Lambda(y)\le\bar{\lambda}
        .
    \end{equation}

    \emph{Step 2. Weighted and unweighted norms.}
    We show that, for $P\in\cP_j$,
    \begin{equation}
    \label{eq:remez}
        \norm{P}_U
        \le
        C(1+j)^{4\lceil\gamma\rceil}\norm{\varpi P}_U
        .
    \end{equation}
    This is trivial if $\varpi=1$.
    Otherwise, fix $y'=(y_2,\ldots,y_d)$ and expand $P(\cdot,y')$ in $\psi_0,\ldots,\psi_j$.
    By Cauchy--Schwarz and \eqref{eq:legendre},
    \begin{equation*}
        \sup_{|y_1|\le1}P(y_1,y')^2
        \le
        \sum_{i=0}^{j}(2i+1)
        \int_{-1}^{1}P(y_1,y')^2\,\frac{\dd y_1}{2}
        =
        (j+1)^2\int_{-1}^{1}P(y_1,y')^2\,\frac{\dd y_1}{2}
        .
    \end{equation*}
    Let $\cN=\{y\in J:|y_1-z(\iota_\ast)|\le1/\{2(j+1)^2\}\}$.
    Then $U[\1_{\cN}P^2]\le\norm{P}_U^2/2$, whereas $\varpi\ge\{4(j+1)^2\}^{-2\lceil\gamma\rceil}$ on $J\setminus \cN$, so that
    \begin{equation*}
        \norm{P}_U^2
        \le
        2\,U[\1_{J\setminus \cN}P^2]
        \le
        2\{4(j+1)^2\}^{4\lceil\gamma\rceil}\norm{\varpi P}_U^2
        .
    \end{equation*}

    \emph{Step 3. Proof of (i).}
    The set of indices in \eqref{eq:indices} is closed under decreasing any coordinate, so that $\cP_j$ is spanned by the polynomials $\psi_{\bnu}$ with $\bnu$ satisfying \eqref{eq:indices}.
    There are at most $C(1+j)^{d}$ such indices, and each of their coordinates is at most $C(1+j)$.
    For $y=Z(x)$ with $x\in J$, we have $|y_i|\le1$ for $i\ge2$, and the Cauchy--Schwarz inequality with \eqref{eq:legendre} gives
    \begin{equation*}
        |P(y)|
        \le
        \norm{P}_U\Biggl\{
            \sum_{\bnu:\,\nu_1+\varkappa(|\bnu|-\nu_1)<j+1}\psi_{\bnu}(y)^2
        \Biggr\}^{1/2}
        \le
        C(1+j)^{C}\Lambda(y_1)^{j}\norm{P}_U
        ,
    \end{equation*}
    where $|\bnu|=\sum_{i=1}^d\nu_i$ and the sum is over the indices satisfying \eqref{eq:indices}.
    Assertion (i) follows from \eqref{eq:remez}.

    \emph{Step 4. Proof of (ii).}
    Let $P\in\cP_j$ with $\norm{\varpi P}_U\le1$, and let $x\in J$ with $\Lz(x)\ge \lambda_\ast$ and $y=Z(x)$.
    Then $|y_1-z(\iota_\ast)|$ is bounded below by a positive constant, so that $\varpi(y)\ge c$, and $\varpi P$ belongs to $\cP_{j'}$ with $j'=j+2\lceil\gamma\rceil$.
    Expanding $\varpi P$ in the polynomials $\psi_{\bnu}$, we find
    \begin{equation*}
        \begin{split}
            |P(y)|^2
            &\le
            C\,|(\varpi P)(y)|^2
            \\
            &\le
            C\sum_{\bnu:\,\nu_1+\varkappa(|\bnu|-\nu_1)<j'+1}\psi_{\bnu}(y)^2
            \\
            &\le
            C\Lambda(y_1)^{2j'+2}
            \Biggl\{
                \sum_{k=0}^{\infty}(2k+1)\lambda_\ast^{-2\varkappa k}
            \Biggr\}^{d-1}
            \\
            &\le
            C\Lambda(y_1)^{2j}
            ,
        \end{split}
    \end{equation*}
    where the sum in the second line is over the indices that satisfy \eqref{eq:indices} with $j'$ in place of $j$.
    For the third line, we first sum over $\nu_1$ using \eqref{eq:legendreouter}.
    When $\sum_{i=2}^{d}\nu_i=k$, we have $\nu_1<j'+1-\varkappa k$.
    We can then sum over the other coordinates using \eqref{eq:legendre} and $\Lambda(y_1)^{-2\varkappa k}\le \lambda_\ast^{-2\varkappa k}$.
    The last line uses $\Lambda(y_1)\le\bar{\lambda}$.
    For $x\in J$ with $\Lz(x)<\lambda_\ast$, assertion (i) gives $|P(Z(x))|\le C(1+j)^{C}\lambda_\ast^{j}$.
    Hence, for all $x\in J$,
    \begin{equation*}
        \sup\bigl\{
            |P(Z(x))|:P\in\cP_j,\ \norm{\varpi P}_U\le1
        \bigr\}
        \le
        C\Lz(x)^{j}+C(1+j)^{C}\lambda_\ast^{j}
        .
    \end{equation*}
    Integrating with respect to $F$ and using $(1+j)^{C}\lambda_\ast^{j}\le C(\lambda^\ast)^{j}\le CF[\Lz^{j}]$ proves \eqref{eq:envelope}.

    \emph{Step 5. Proof of (iii).}
    Since the spaces $\cP_j$ are nested, $Q_j-Q_{j-1}$ is the projection of $\tilde{g}-Q_{j-1}$ onto $\cP_j$, and \eqref{eq:transfer} gives
    \begin{equation*}
        \norm{Q_j-Q_{j-1}}_U
        \le
        \norm{\tilde{g}-Q_{j-1}}_U
        \le
        C_\ast\omega_j
        .
    \end{equation*}
    Fix $\lambda'\in(\bar{\lambda},\lambda)$ and let $\rho'=(\lambda')^{\varkappa}$, so that $1<\rho'<\rho$.
    Consider $\tilde{T}_{\bnu}$ from Lemma~\ref{lem:transfer} with $\bnu$ satisfying \eqref{eq:indices}.
    On $\overline{\cE_{\lambda'}}\times\overline{\cE_{\rho'}}^{\,d-1}$, we have
    \begin{equation*}
        |\tilde{T}_{\bnu}(y)|
        \le
        2^{d/2}(\lambda')^{\nu_1+\varkappa(|\bnu|-\nu_1)}
        \le
        2^{d/2}(\lambda')^{j+1}
        .
    \end{equation*}
    The coefficients of $Q_j-Q_{j-1}$ in the basis $\tilde{T}_{\bnu}$ are bounded by $2^{d/2}$ times its supremum on $J$, which is at most $C(1+j)^{C}\omega_j$ by (i) with $\varpi=1$.
    Therefore
    \begin{equation*}
        \sup_{y\in\overline{\cE_{\lambda'}}\times\overline{\cE_{\rho'}}^{\,d-1}}
        |Q_j(y)-Q_{j-1}(y)|
        \le
        C(1+j)^{C}\omega_j(\lambda')^{j}
        ,
    \end{equation*}
    which is summable over $j$ because $\lambda'<\lambda$.
    The series $\sum_{j=0}^{\infty}(Q_j-Q_{j-1})$ thus converges uniformly on this set to a function that is holomorphic in its interior.
    The limit equals $\tilde{g}$ on $J$ because $Q_j\to\tilde{g}$ in $L^2(U)$ as $j\to\infty$, and hence on $\cE_{\lambda'}\times\cE_{\rho'}^{d-1}$ by the identity theorem.
    This set contains $Z(J)$ because $\bar{\lambda}<\lambda'$.

    \emph{Step 6. Proof of (iv).}
    By the Cauchy--Schwarz inequality, the ratios $F[\Lz^{j+1}]/F[\Lz^{j}]$ are nondecreasing in $j$.
    They are at least $F[\Lz]\ge1+p_0(\lambda^\ast-1)$ and at most $\bar{\lambda}$.
    By \eqref{eq:jdelta}, $\min\{\delta,\omega_j\}=\delta$ for $j\le j_\delta$, and the terms with $j\le j_\delta$ are dominated by a geometric series with largest term $\delta F[\Lz^{j_\delta}]$.
    For $i\ge1$,
    \begin{equation*}
        \omega_{j_\delta+i}\,F[\Lz^{j_\delta+i}]
        \le
        \omega_{j_\delta}\sqrt{1+i}\Biggl(
            \frac{\bar{\lambda}}{\lambda}
        \Biggr)^{i}F[\Lz^{j_\delta}]
        \le
        \lambda\delta\sqrt{1+i}\Biggl(
            \frac{\bar{\lambda}}{\lambda}
        \Biggr)^{i}F[\Lz^{j_\delta}]
        ,
    \end{equation*}
    which is summable over $i$.
    The sum in \eqref{eq:integratedsum} is therefore at most $C\delta F[\Lz^{j_\delta}]$, and it is at least its term at $j=j_\delta$.
    The second equivalence in \eqref{eq:integratedsum} was noted after \eqref{eq:analyticcomparison}.
\end{proof}

\subsubsection{Several transformed coordinates}
For rectangles, including a rectangle with a single proper side, we use the weighted degree $l(\bnu)$, the spaces $\cP_j$, and the quantities $\omega_j$ and $K_j$ of Section~\ref{sec:upper}.
For each proper side $I_i$, we use the map $z_i$ and the parameter $\lambda_i$ of Lemma~\ref{lem:coordinate} with $I=I_i$, and for $I_i=[-1,1]$, we take $z_i$ to be the identity, $\lambda_i=\rho$, and $\beta_{I_i}=1$.
Let $Z(x)=(z_1(x_1),\ldots,z_d(x_d))$, and for $0<\delta\le B$, put $j_\delta=\max\{j\ge0:\omega_j\ge\delta\}$.
To cover the models of Sections~\ref{sec:general} and~\ref{sec:errors}, we allow a finite order $m$, with $P_m$ as in Lemma~\ref{lem:transfer}, $\tilde{g}=P_m\circ Z^{-1}$, and $Q_j$ the projection of $\tilde{g}$ onto $\cP_j$ in $L^2(U)$, so that $m=\infty$ and $P_\infty=\tau$ in the exact model.
We also allow the reference probability \eqref{eq:boxzero}, in which $\cA$ is the set of the coordinates with a zero, and we use the weight
\begin{equation*}
    \varpi(y)
    =
    \prod_{i=1}^d\varpi_i(y_i)
    ,\quad
    \varpi_i(y_i)
    =
    \Biggl(
        \frac{y_i-z_i(\iota_{\ast i})}{2}
    \Biggr)^{2\lceil\gamma_i\rceil}
    \quad(i\in\cA)
    ,
\end{equation*}
with $\varpi_i=1$ for $i\notin\cA$, and with $\cA=\varnothing$ under strong overlap.
Then $0\le\varpi\le1$ on $J$, and the bounds on $z_i'$ and \eqref{eq:boxzero} give $v^2\gtrsim\varpi\circ Z$ on $D$, whichever treatment has the smaller probability.
With this notation and $C_\ast=2+4(\pi C_\rho)^{d/2}$, the following lemma reduces to Lemma~\ref{lem:integrate} for $m=\infty$ and $\cA=\varnothing$.

\begin{lemma}[Approximation and growth for rectangles]
\label{lem:boxgrowth}
    Suppose that $D$ is a rectangle with at least one proper side and that $F$ has a density bounded above and away from zero on $J$.
    Then, for every $j\ge0$,
    \begin{equation}
    \label{eq:boxapprox}
        \norm{\tilde{g}-Q_{j-1}}_U
        \le
        C_\ast\omega_j
        ,\quad
        \norm{Q_j-Q_{j-1}}_U
        \le
        C_\ast\omega_j
        ,
    \end{equation}
    and the series $\sum_{j=0}^{\infty}(Q_j-Q_{j-1})$ converges to $\tilde{g}$ uniformly on $Z(J)$.
    Moreover, every $P\in\cP_j$ with $\norm{\varpi P}_U\le1$ satisfies
    \begin{equation}
    \label{eq:boxgrowth}
        |P|_J
        \le
        C(1+j)^C
        ,\quad
        |P|_{Z(J)}
        \le
        C(1+j)^C\rho^{(1-\beta)j}
        ,\quad
        F[|P\circ Z|]
        \le
        CK_j
        .
    \end{equation}
\end{lemma}

\begin{proof}[Proof of Lemma~\ref{lem:boxgrowth}]
    We use the measure $\mu$, the functions $\tilde{T}_{\bnu}$ and the coefficients $\tilde{c}_{\bnu}$ of the proof of Lemma~\ref{lem:transfer}, and the Legendre polynomials $\psi_i$ of the proof of Lemma~\ref{lem:growth}.

    \emph{Step 1. Approximation.}
    For every polynomial $P$,
    \begin{equation}
    \label{eq:boxtensor}
        \sum_{\bnu\in\{0,1,\ldots\}^d}
        \rho^{2l(\bnu)}\tilde{c}_{\bnu}(P\circ Z^{-1})^2
        \le
        (2C_\rho)^d
        \sum_{\bnu\in\{0,1,\ldots\}^d}
        \rho^{2|\bnu|}\tilde{c}_{\bnu}(P)^2
        .
    \end{equation}
    Indeed, $\rho^{l(\bnu)}=\prod_{i=1}^d\lambda_i^{\nu_i}$, and by the univariate case of \eqref{eq:tensor}, composition with $z_i^{-1}$ in the $i$th coordinate changes the weight of this coordinate from $\rho^{\nu_i}$ to $\lambda_i^{\nu_i}$ at the cost of a factor of at most $2C_\rho$.
    For each fixed set of the other indices, the function of the $i$th coordinate is a polynomial, because the earlier compositions changed only the other coordinates, so that the argument can be applied to one coordinate at a time.

    Let $j\ge1$, and let $P$ be a best uniform approximation of $P_m$ on $J$ among the polynomials of degree less than $j$.
    By \eqref{eq:pmbound}, $|P_m-P|_J\le2B\rho^{-j}$ and $E_i(P)\le E_i(P_m)+|P_m-P|_J\le4B\rho^{-i}$ for $i<j$, whereas $\tilde{c}_{\bnu}(P)=0$ for $|\bnu|\ge j$.
    Hence \eqref{eq:bydegree} gives
    \begin{equation*}
        \sum_{\bnu\in\{0,1,\ldots\}^d}\rho^{2|\bnu|}\tilde{c}_{\bnu}(P)^2
        \le
        \sum_{i=0}^{j-1}\rho^{2i}E_i(P)^2
        \le
        16B^2j
        .
    \end{equation*}
    Let $Q$ be the sum of the terms $\tilde{c}_{\bnu}(P\circ Z^{-1})\tilde{T}_{\bnu}$ over the indices with $l(\bnu)<j$, which belongs to $\cP_{j-1}$.
    Since $\dd U/\dd\mu\le(\pi/2)^d$, Parseval's identity and \eqref{eq:boxtensor} yield
    \begin{equation*}
        \begin{split}
            \norm{P\circ Z^{-1}-Q}_U^2
            &\le
            \Biggl(
                \frac{\pi}{2}
            \Biggr)^{d}
            \sum_{\bnu:\,l(\bnu)\ge j}\tilde{c}_{\bnu}(P\circ Z^{-1})^2
            \\
            &\le
            \Biggl(
                \frac{\pi}{2}
            \Biggr)^{d}\rho^{-2j}
            \sum_{\bnu\in\{0,1,\ldots\}^d}\rho^{2l(\bnu)}\tilde{c}_{\bnu}(P\circ Z^{-1})^2
            \\
            &\le
            16B^2j\,(\pi C_\rho)^{d}\rho^{-2j}
            .
        \end{split}
    \end{equation*}
    Since $\tilde{g}-P\circ Z^{-1}=(P_m-P)\circ Z^{-1}$ is bounded by $2B\rho^{-j}$ on $J=Z(D)$, the triangle inequality gives
    \begin{equation*}
        \norm{\tilde{g}-Q_{j-1}}_U
        \le
        \norm{\tilde{g}-Q}_U
        \le
        2B\rho^{-j}+4B\sqrt{j}\,(\pi C_\rho)^{d/2}\rho^{-j}
        \le
        C_\ast\omega_j
        .
    \end{equation*}
    For $j=0$, we have $Q_{-1}=0$ and $\norm{\tilde{g}}_U\le|P_m|_J\le2B\le C_\ast\omega_0$.
    This proves the first bound in \eqref{eq:boxapprox}, and the second follows because $Q_j-Q_{j-1}$ is the projection of $\tilde{g}-Q_{j-1}$ onto $\cP_j$.

    \emph{Step 2. Pointwise growth.}
    Let $\phi_{i,n}$ be the polynomial of degree $n$ with positive leading coefficient in the orthonormal sequence for the distribution with density $\varpi_i(y_i)^2/2$ on $[-1,1]$.
    The set of the indices with $l(\bnu)<j+1$ is closed under decreasing any coordinate, so that the products $\phi_{\bnu}(y)=\prod_{i=1}^d\phi_{i,\nu_i}(y_i)$ with $l(\bnu)<j+1$ form an orthonormal basis of $\cP_j$ in $L^2(\varpi^2\,\dd U)$.
    The argument for \eqref{eq:remez} in one coordinate bounds the norm of $\phi_{i,n}$ under the uniform distribution on $[-1,1]$ by $C(1+n)^C$, uniformly in the location of the zero.
    Expanding $\phi_{i,n}$ in the polynomials $\psi_0,\ldots,\psi_n$ and using the Cauchy--Schwarz inequality and \eqref{eq:legendre}, we obtain
    \begin{equation}
    \label{eq:boxbasis}
        |\phi_{i,n}(y_i)|
        \le
        C(1+n)^C\Lambda(y_i)^n
        \quad(y_i\in\RR)
        .
    \end{equation}
    Let $P=\sum_{\bnu:\,l(\bnu)<j+1}c_{\bnu}\phi_{\bnu}$ with $\sum_{\bnu:\,l(\bnu)<j+1}c_{\bnu}^2=\norm{\varpi P}_U^2\le1$.
    Since $|\bnu|\le l(\bnu)<j+1$, the number of terms is at most $(1+j)^d$, and the Cauchy--Schwarz inequality and \eqref{eq:boxbasis} give
    \begin{equation*}
        |P(y)|
        \le
        \Biggl\{
            \sum_{\bnu:\,l(\bnu)<j+1}\phi_{\bnu}(y)^2
        \Biggr\}^{1/2}
        \le
        C(1+j)^C\max_{\bnu:\,l(\bnu)<j+1}\prod_{i=1}^d\Lambda(y_i)^{\nu_i}
        \quad(y\in\RR^d)
        .
    \end{equation*}
    On $J$, the last product equals one, which is the first bound in \eqref{eq:boxgrowth}.
    For $y=Z(x)$ with $x\in J$, \eqref{eq:planar} and $\beta_{I_i}\ge\beta$ give $\Lambda(z_i(x_i))\le\lambda_i^{1-\beta}$, and therefore
    \begin{equation*}
        \prod_{i=1}^d\Lambda(z_i(x_i))^{\nu_i}
        \le
        \prod_{i=1}^d\lambda_i^{(1-\beta)\nu_i}
        =
        \rho^{(1-\beta)l(\bnu)}
        \le
        \rho^{(1-\beta)(j+1)}
        ,
    \end{equation*}
    which is the second bound in \eqref{eq:boxgrowth}.

    \emph{Step 3. Convergence of the series.}
    Let $1-\beta<\upsilon<1$.
    On $\prod_{i=1}^d\overline{\cE_{\lambda_i^{\upsilon}}}$, each $\tilde{T}_{\bnu}$ with $l(\bnu)<j+1$ is bounded by $2^{d/2}\prod_{i=1}^d\lambda_i^{\upsilon\nu_i}\le2^{d/2}\rho^{\upsilon(j+1)}$.
    The coefficients of $Q_j-Q_{j-1}$ in the basis $\tilde{T}_{\bnu}$ are bounded by its supremum on $J$, which is at most $C(1+j)^C\omega_j$ by the first bound in \eqref{eq:boxgrowth}, \eqref{eq:boxapprox}, and $0\le\varpi\le1$.
    Consequently,
    \begin{equation*}
        \sup_{y\in\prod_{i=1}^d\overline{\cE_{\lambda_i^{\upsilon}}}}
        |Q_j(y)-Q_{j-1}(y)|
        \le
        C(1+j)^C\omega_j\rho^{\upsilon j}
        \le
        C(1+j)^C\rho^{-(1-\upsilon)j}
        ,
    \end{equation*}
    and the series $\sum_{j=0}^{\infty}(Q_j-Q_{j-1})$ converges uniformly on this set.
    Its limit equals $\tilde{g}$ on $J$, because $Q_j\to\tilde{g}$ in $L^2(U)$ as $j\to\infty$ by Step 1, and hence on the whole set by the identity theorem applied in each coordinate.
    Since $\Lambda(z_i(x_i))\le\lambda_i^{1-\beta}<\lambda_i^{\upsilon}$ for $x_i\in[-1,1]$, the set contains $Z(J)$.

    \emph{Step 4. Integrals in one coordinate.}
    We show that, for every coordinate $i$ and every $n\ge0$,
    \begin{equation}
    \label{eq:boxone}
        \int_{-1}^1|\phi_{i,n}(z_i(x_i))|\,\dd x_i
        \le
        C\frac{\lambda_i^{(1-\beta)n}}{1+n}
        .
    \end{equation}
    On the set where $\Lambda(z_i(x_i))\le\lambda_i^{(1-\beta)/2}$, the bound \eqref{eq:boxbasis} gives $|\phi_{i,n}(z_i(x_i))|\le C(1+n)^C\lambda_i^{(1-\beta)n/2}$, which is at most a constant multiple of the right-hand side of \eqref{eq:boxone}.
    On the complement, which is empty for an unrestricted coordinate, $y_i=z_i(x_i)$ lies at a positive distance from $[-1,1]$, so that $\varpi_i(y_i)$ is bounded below.
    The polynomial $\varpi_i\phi_{i,n}$ has degree $n+\deg\varpi_i$ and unit norm under the uniform distribution on $[-1,1]$.
    Expanding it in Legendre polynomials and using the argument for \eqref{eq:legendreouter}, which applies whenever $\Lambda(y_i)$ lies in a compact subinterval of $(1,\infty)$, we obtain
    \begin{equation*}
        |\phi_{i,n}(y_i)|
        \le
        C\Biggl\{
            \sum_{k=0}^{n+\deg\varpi_i}\psi_k(y_i)^2
        \Biggr\}^{1/2}
        \le
        C\Lambda(y_i)^n
        .
    \end{equation*}
    On each of the at most two intervals of the complement, the variable $\zeta=\log\Lambda(z_i(x_i))$ has a derivative of absolute value $z_i'(x_i)/\sqrt{z_i(x_i)^2-1}$, which is bounded below by a positive constant.
    A change of variable therefore bounds the integral over this interval by
    \begin{equation*}
        C\int_0^{(1-\beta)\log\lambda_i}\exp(n\zeta)\,\dd\zeta
        \le
        C\frac{\lambda_i^{(1-\beta)n}}{1+n}
        .
    \end{equation*}

    \emph{Step 5. Integrated growth.}
    Let $P$ be as in Step 2.
    The upper bound on the density of $F$, \eqref{eq:boxone}, and the Cauchy--Schwarz inequality give
    \begin{equation*}
        \begin{split}
            F[|P\circ Z|]^2
            &\le
            C\Biggl\{
                \sum_{\bnu:\,l(\bnu)<j+1}|c_{\bnu}|\prod_{i=1}^d\int_{-1}^1|\phi_{i,\nu_i}(z_i(x_i))|\,\dd x_i
            \Biggr\}^2
            \\
            &\le
            C\sum_{\bnu:\,l(\bnu)<j+1}
            \rho^{2(1-\beta)l(\bnu)}
            \prod_{i=1}^d(1+\nu_i)^{-2}
            \\
            &\le
            C\sum_{k=0}^j
            \frac{\rho^{2(1-\beta)k}}{(1+k)^2}
            \\
            &\le
            CK_j^2
            .
        \end{split}
    \end{equation*}
    For the third line, consider the indices with $k\le l(\bnu)<k+1$.
    A largest coordinate $\nu_i$ of such an index satisfies $1+\nu_i\ge c(1+k)$, and for a given position $i$ of this coordinate and given values of the other coordinates, at most one value of $\nu_i$ is possible, because the weight $\log\lambda_i/\log\rho$ is at least one.
    The remaining factors sum to at most $(\pi^2/6)^{d-1}$ for each of the $d$ positions.
    The last line uses $(1+j)/(1+k)\le1+j-k$ and the convergence of $\sum_{k=0}^{\infty}(1+k)^2\rho^{-2(1-\beta)k}$.
    This proves the third bound in \eqref{eq:boxgrowth}, without assuming that the minimum in \eqref{eq:beta} is attained in a single coordinate.
\end{proof}

\begin{proof}[Proof of Lemma~\ref{lem:integrate}]
    Under the conditions of Theorem~\ref{thm:fixed}, we have $\cA=\varnothing$, $\varpi=1$, $m=\infty$, and $\tilde{g}=\tau\circ Z^{-1}$ in Lemma~\ref{lem:boxgrowth}.
    The first assertion of the lemma is \eqref{eq:boxapprox}, the expansion of $\tau$ follows from the convergence of the series because $\tilde{g}\circ Z=\tau$ on $J$, and the two bounds on $P\circ Z$ are contained in \eqref{eq:boxgrowth}.
\end{proof}

\begin{remark}[Several coordinates attaining the exponent]
\label{rem:boxties}
    The factor $(1+j)^{-1}$ in $K_j$ would be lost if the supremum in the second bound of \eqref{eq:boxgrowth} were integrated directly.
    It is retained in Step 5 of the proof of Lemma~\ref{lem:boxgrowth} because each coordinate contributes a factor $(1+\nu_i)^{-1}$ in \eqref{eq:boxone}, and the squares of these factors are summable over the allocations of the degree among the coordinates.
\end{remark}

\subsection{Proof of Lemma~\ref{lem:dir}}
\label{proof:dir}
We prove the lemma for both choices of degree in Section~\ref{proof:integrate} and for the class $\cT_m(\epsilon_D,\epsilon_E)$ of Section~\ref{sec:errors}, since Sections~\ref{proof:rate}--\ref{proof:sensitivity} use it in this form.
Lemmas~\ref{lem:moments} and~\ref{lem:smoothmom} bound the moments of the estimating equations, and Lemma~\ref{lem:directional} converts these bounds into a bound for a linear functional of the fitted coefficients, which contains Lemma~\ref{lem:dir}.

\subsubsection{Setting and preliminary bounds}
For the rectangular convention, we assume a density bounded above and away from zero on $J$.
For the single-interval convention, these bounds are required only on $D$.
In both cases, we assume strong overlap on $D$ or the corresponding power condition in \eqref{eq:powerzero} or \eqref{eq:boxzero}, and impose Assumption~\ref{ass:nuisance} when the propensity score is unknown.
Use the weights $\varpi$ of Section~\ref{proof:integrate}, which are identically one under strong overlap.
Throughout this section, the empirical moments \eqref{eq:knownmoment} and \eqref{eq:pairmoment} are used with $(\varpi P)(W_i)$ in place of the factor $P(W_i)$, which leaves them unchanged under strong overlap.
Take $M=j_{\dn}=\max\{j\ge0:\omega_j\ge\dn\}$ and $W_i=Z(X_i)$ in the chosen convention.
We use an orthonormal basis $\phi$ of $\cP_M$ in $L^2(\varpi^2\,\dd U)$, ordered in blocks as in Section~\ref{sec:upper}.

We analyze the first half of the sample for a CATE in the class $\cT_m(\epsilon_D,\epsilon_E)$ of Section~\ref{sec:errors}.
For the reference function $g$ in \eqref{eq:relax}, take $P_m$, $\tilde{g}$, and $Q_j$ as in Section~\ref{proof:integrate}.
In the exact model, take $m=\infty$ and $\epsilon_D=\epsilon_E=0$.
To include both models, write $\epsilon_m=B\rho^{-m}+\epsilon_D$ and $\bar{\delta}=\dn+\epsilon_m$.
The empirical moments in \eqref{eq:knownmoment} and \eqref{eq:pairmoment} give the matrix $\hat{G}$ in \eqref{eq:normal}.
Write $\coef_M$ for the coefficient vector of $Q_M$ in the basis $\phi$, and put $\hat{\Delta}=\hat{\Gamma}(\phi,Y)-\hat{G}\coef_M$ and $G=\EE_\xi[\hat{G}]$.
For a vector $\dir$, we write $P_{\dir}=\dir^\top\phi$, so that $\norm{\varpi P_{\dir}}_U=\norm{\dir}_2$ and, by linearity, $\dir^\top\hat{\Delta}=\hat{\Gamma}(P_{\dir},Y-AQ_M(W))$.
We use the following preliminary bounds, which hold for all sufficiently large $N$.
First, Lemma~\ref{lem:coordinate} bounds the Jacobian determinant of $Z$ above and away from zero on $D$.
The density bounds on $D$ therefore give, for every measurable $\check{g}\ge0$ on $J$,
\begin{equation}
\label{eq:wdensity}
    c\,U[\check{g}]
    \le
    \EE_\xi[\1_J(W)\check{g}(W)]
    \le
    C\,U[\check{g}]
    .
\end{equation}
Second, $|\tau-P_m|_D\le\epsilon_m$ and $P_m=\tilde{g}\circ Z$ on $D$, so that \eqref{eq:wdensity}, the approximation bound \eqref{eq:transfer} or \eqref{eq:boxapprox}, and $\omega_{M+1}<\dn$ give
\begin{equation}
\label{eq:fiterror}
    \norm{\1_D(\tau-Q_M\circ Z)}_F
    \le
    \epsilon_m+C\norm{\tilde{g}-Q_M}_U
    \le
    C\bar{\delta}
    .
\end{equation}
Third, the series of projection increments converges absolutely and uniformly on $Z(J)$ by Lemma~\ref{lem:growth} or Lemma~\ref{lem:boxgrowth}.
In particular $|Q_M|_{Z(J)}\le C$, and we also have $|\tau|_J\le2B$.
With the conditions on $b$ and on the conditional variance, the response $R_i=Y_i-A_iQ_M(W_i)$ satisfies
\begin{equation}
\label{eq:rbound}
    \EE_\xi[R_i^2\mid X_i,A_i]
    \le
    C
    \quad\text{on }\{X_i\in D\}
    .
\end{equation}
Fourth, apply Markov's polynomial inequality in each coordinate and bound the unweighted norm by successive applications of \eqref{eq:remez}.
Since every degree is $O(1+M)$, for each unit vector $\dir$ this gives
\begin{equation}
\label{eq:polybounds}
    |P_{\dir}|_J+|\varpi P_{\dir}|_J+\Lip_J(P_{\dir})
    \le
    C(1+M)^{C}
    .
\end{equation}
Fifth, the treatment variation satisfies
\begin{equation}
\label{eq:vweight}
    v^2
    \ge
    c\,\varpi\circ Z
    \quad\text{on }D
    .
\end{equation}
Under strong overlap, this holds because $v^2\ge\eta(1-\eta)$ and $\varpi=1$.
Under limited overlap, $v^2\ge\min\{e_0,1-e_0\}/8$.
The derivative bound in Lemma~\ref{lem:coordinate} gives
\begin{equation*}
    \Biggl|
        \frac{z_i(x_i)-z_i(\iota_{\ast i})}{2}
    \Biggr|^{2\lceil\gamma_i\rceil}
    \lesssim
    \Biggl|
        \frac{x_i-\iota_{\ast i}}{2}
    \Biggr|^{\gamma_i}
    .
\end{equation*}
Taking the product over the coordinates with a zero gives \eqref{eq:vweight}, including the case of a single zero.

\subsubsection{Moments of the estimating equations}
The preliminary bounds control the means and the fluctuations of the estimating equations, as the following lemma shows.

\begin{lemma}[Moments of the estimating equations]
\label{lem:moments}
    In either degree convention, suppose that the propensity score is known or that $\max\{s_b,s_e\}\le1$.
    Then, for all sufficiently large $N$, every $\tau\in\cT_m(\epsilon_D,\epsilon_E)$ and every unit vector $\dir$,
    \begin{equation}
    \label{eq:momentbounds}
        \dir^\top G\dir
        \ge
        c
        ,\quad
        \bigl|
            \EE_\xi[\dir^\top\hat{\Delta}]
        \bigr|
        \le
        C\bar{\delta}
        ,\quad
        \Var_\xi[\dir^\top\hat{\Delta}]
        \le
        C\dn^2
        ,
    \end{equation}
    and
    \begin{equation}
    \label{eq:fourth}
        \EE_\xi\bigl[
            \norm{\hat{G}-G}^4
        \bigr]
        \le
        C(1+M)^{C}\dn^4
        .
    \end{equation}
\end{lemma}

\begin{proof}[Proof of Lemma~\ref{lem:moments}]
    Fix a unit vector $\dir$ and write $P=P_{\dir}$.
    On $\{X\in D\}$, we have $Y-AQ_M(W)=\{Y-A\tau(X)\}+A\,(\tau-Q_M\circ Z)(X)$, and $\EE_\xi[Y-A\tau(X)\mid X,A]=b(X)$.

    \emph{Known propensity score.}
    Conditioning on $X$ in \eqref{eq:knownmoment} and using \eqref{eq:vweight}, \eqref{eq:wdensity}, and $0\le\varpi\le1$, we obtain
    \begin{equation*}
        \begin{split}
            \dir^\top G\dir
            &=
            F\bigl[
                \1_D\,(\varpi\circ Z)\,v^2(P\circ Z)^2
            \bigr]
            \\
            &\ge
            c\,F\bigl[
                \1_D\,(\varpi\circ Z)^2(P\circ Z)^2
            \bigr]
            \\
            &\ge
            c\norm{\varpi P}_U^2
            \\
            &=
            c
            .
        \end{split}
    \end{equation*}
    Since the moment \eqref{eq:knownmoment} has mean zero at the response $Y-A\tau(X)$, the Cauchy--Schwarz inequality, \eqref{eq:wdensity}, and \eqref{eq:fiterror} give
    \begin{equation*}
        \begin{split}
            \bigl|
                \EE_\xi[\dir^\top\hat{\Delta}]
            \bigr|
            &=
            \bigl|
                F\bigl[
                    \1_D\,\{(\varpi P)\circ Z\}\,v^2\,(\tau-Q_M\circ Z)
                \bigr]
            \bigr|
            \\
            &\le
            C\norm{\varpi P}_U\norm{\1_D(\tau-Q_M\circ Z)}_F
            \\
            &\le
            C\bar{\delta}
            .
        \end{split}
    \end{equation*}
    By independence, \eqref{eq:rbound}, and \eqref{eq:wdensity},
    \begin{equation*}
        \Var_\xi[\dir^\top\hat{\Delta}]
        \le
        \frac{1}{N}\EE_\xi\bigl[
            \1_J(W_1)(\varpi P)(W_1)^2R_1^2
        \bigr]
        \le
        \frac{C}{N}\norm{\varpi P}_U^2
        =
        C\dn^2
        .
    \end{equation*}
    Each entry of $\hat{G}$ in the basis $\phi$ is an average of $N$ independent summands that are bounded by $C(1+M)^{C}$ by \eqref{eq:polybounds}, so that its fourth central moment is at most $C(1+M)^{C}N^{-2}$.
    Bounding the operator norm by the Frobenius norm and using $\dim\cP_M\le C(1+M)^{d}$, we obtain \eqref{eq:fourth}.

    \emph{Unknown propensity score, means.}
    By \eqref{eq:wdensity}, for $W_i\in J$ and $i'\ne i$,
    \begin{equation}
    \label{eq:cellprob}
        c\hn^{d}
        \le
        \PP_\xi(W_{i'}\sim W_i\mid W_i)
        \le
        C\hn^{d}
        .
    \end{equation}
    For a response of the form $R_i=A_i \check{g}(X_i)$, conditioning on $(X_1,X_2)$ gives
    \begin{equation}
    \label{eq:paircond}
        \EE_\xi[(A_1-A_2)(R_1-R_2)\mid X_1,X_2]
        =
        e(X_1)\{1-e(X_2)\}\check{g}(X_1)+e(X_2)\{1-e(X_1)\}\check{g}(X_2)
        ,
    \end{equation}
    and for $R_i=Y_i-A_i\tau(X_i)$, the conditional expectation equals $\{e(X_1)-e(X_2)\}\{b(X_1)-b(X_2)\}$.
    Applying \eqref{eq:paircond} with $\check{g}=P\circ Z$, we find
    \begin{equation*}
        \begin{split}
            \dir^\top G\dir
            &=
            \hn^{-d}\,\EE_\xi\bigl[
                \1\{W_1\sim W_2\}(\varpi P)(W_1)e(X_1)\{1-e(X_2)\}P(W_1)
            \bigr]
            \\
            &\quad
            +\hn^{-d}\,\EE_\xi\bigl[
                \1\{W_1\sim W_2\}(\varpi P)(W_1)e(X_2)\{1-e(X_1)\}P(W_2)
            \bigr]
            \\
            &\ge
            \hn^{-d}\,\EE_\xi\bigl[
                \1\{W_1\sim W_2\}\varpi(W_1)P(W_1)^2v(X_1)^2
            \bigr]
            -C\hn(1+M)^{C}
            \\
            &\ge
            c\,F\bigl[
                \1_D\,(\varpi\circ Z)\,v^2(P\circ Z)^2
            \bigr]
            -C\hn(1+M)^{C}
            \\
            &\ge
            c
            .
        \end{split}
    \end{equation*}
    Here, the inequality in the third line replaces $P(W_2)$ with $P(W_1)$ at a cost $C\hn(1+M)^{C}$ by \eqref{eq:polybounds} and \eqref{eq:cellprob} and uses the identity
    \begin{equation*}
        e(X_1)\{1-e(X_2)\}+e(X_2)\{1-e(X_1)\}
        =
        v(X_1)^2+v(X_2)^2+\{e(X_1)-e(X_2)\}^2
        .
    \end{equation*}
    The fourth line uses the lower bound in \eqref{eq:cellprob}, and the last line follows as in the case of a known propensity score because $\hn(1+M)^{C}\to0$.
    For the residual moment, \eqref{eq:paircond} gives
    \begin{equation*}
        \begin{split}
            \EE_\xi[\dir^\top\hat{\Delta}]
            &=
            \hn^{-d}\,\EE_\xi\bigl[
                \1\{W_1\sim W_2\}(\varpi P)(W_1)
                \{e(X_1)-e(X_2)\}\{b(X_1)-b(X_2)\}
            \bigr]
            \\
            &\quad
            +\hn^{-d}\,\EE_\xi\bigl[
                \1\{W_1\sim W_2\}(\varpi P)(W_1)
                e(X_1)\{1-e(X_2)\}(\tau-Q_M\circ Z)(X_1)
            \bigr]
            \\
            &\quad
            +\hn^{-d}\,\EE_\xi\bigl[
                \1\{W_1\sim W_2\}(\varpi P)(W_1)
                e(X_2)\{1-e(X_1)\}(\tau-Q_M\circ Z)(X_2)
            \bigr]
            .
        \end{split}
    \end{equation*}
    Two points in a common cell satisfy $\norm{X_1-X_2}_2\le C\hn$ by the derivative bounds for $Z^{-1}$, so that $|\{e(X_1)-e(X_2)\}\{b(X_1)-b(X_2)\}|\le C\hn^{S}$ by Assumption~\ref{ass:nuisance}.
    By the Cauchy--Schwarz inequality, \eqref{eq:cellprob} applied conditionally on either observation, \eqref{eq:wdensity}, and \eqref{eq:fiterror},
    \begin{equation*}
        \bigl|
            \EE_\xi[\dir^\top\hat{\Delta}]
        \bigr|
        \le
        C\hn^{S}\norm{\varpi P}_U
        +C\norm{\varpi P}_U\norm{\1_D(\tau-Q_M\circ Z)}_F
        \le
        C\bar{\delta}
        ,
    \end{equation*}
    because $\hn^{S}\le\dn$ by the choice of $\hn$.

    \emph{Unknown propensity score, fluctuations.}
    For a response vector $\boldsymbol{R}$ and indices $i\ne i'$, let
    \begin{equation*}
        \Gamma_{ii'}
        =
        \hn^{-d}\1\{W_i\sim W_{i'}\}(\varpi P)(W_i)(A_i-A_{i'})(R_i-R_{i'})
        ,
    \end{equation*}
    so that $\hat{\Gamma}(P,\boldsymbol{R})$ is the average of $\Gamma_{ii'}$ over the ordered pairs of distinct indices.
    For $R_i=Y_i-A_i Q_M(W_i)$, \eqref{eq:rbound}, \eqref{eq:cellprob}, and \eqref{eq:wdensity} give
    \begin{equation*}
        \EE_\xi[\Gamma_{12}^2]
        \le
        C\hn^{-2d}\,\EE_\xi\bigl[
            \1\{W_1\sim W_2\}(\varpi P)(W_1)^2
        \bigr]
        \le
        C\hn^{-d}
        .
    \end{equation*}
    Two terms that share exactly one index require three observations in a common cell.
    Bounding the product of the two weights by the sum of their squares and applying \eqref{eq:cellprob} to the two other observations, we see that the expected absolute product of two such terms is at most $C$, and $|\EE_\xi[\Gamma_{12}]|\le C$ in the same way.
    Terms with disjoint index sets are independent.
    At most $4N^3$ ordered pairs of terms share exactly one index and at most $2N^2$ share both.
    Consequently,
    \begin{equation*}
        \Var_\xi[\dir^\top\hat{\Delta}]
        \le
        \frac{C(N^3+N^2\hn^{-d})}{N^2(N-1)^2}
        \le
        C\bigl(
            N^{-1}+N^{-2}\hn^{-d}
        \bigr)
        \le
        C\dn^2
        ,
    \end{equation*}
    where the last step uses the choice of $\hn$.

    For \eqref{eq:fourth}, consider an entry of $\hat{G}$ in the basis $\phi$, which is an average of terms $\Gamma_{ii'}$ with a response of the form $AP_{\dir'}(W)$ for a unit vector $\dir'$.
    By \eqref{eq:polybounds}, these terms are bounded by $C(1+M)^{C}\hn^{-d}\1\{W_i\sim W_{i'}\}$.
    The fourth central moment of the entry is a normalized sum of expectations of products of four centered terms, and we represent each product by a graph with four edges joining the corresponding indices.
    The expectation vanishes if some edge shares no index with the others.
    Each remaining graph has $j$ vertices and $j'\le2$ components with $j\ge2j'$.
    For the product of uncentered terms to be nonzero, all observations in a component must fall in a common cell.
    The probability is at most $C\hn^{d(j-j')}$ by \eqref{eq:cellprob}, so the expectation of the absolute product is at most $C(1+M)^C\hn^{d(j-j'-4)}$.
    Replacing a term with its expectation costs at most $C(1+M)^C$ and removes one edge.
    Counting isolated vertices as components, deletion of an edge increases the component count by at most one.
    The factor $\hn^{-d}$ saved on that edge thus offsets any increase in the probability bound.
    Hence the same bound holds for the centered products.
    There are at most $N^{j}$ choices of indices for a given graph, and
    \begin{equation*}
        N^{j-8}\hn^{d(j-j'-4)}
        =
        \bigl(
            N^{-2}\hn^{-d}
        \bigr)^{4-j'}\bigl(
            N\hn^{d}
        \bigr)^{j-2j'}
        \le
        C\dn^4
        ,
    \end{equation*}
    because $N\hn^{d}\le1$ and $N^{-2}\hn^{-d}\le C\dn^2$.
    Summing over the finitely many graphs and over the entries as in the case of a known propensity score proves \eqref{eq:fourth}.
\end{proof}

\subsubsection{Local polynomial adjustment}
For an unknown propensity score, a first difference no longer uses all the available smoothness if $s_b>1$ or $s_e>1$.
We give two replacements for \eqref{eq:pairmoment} that remove local polynomial trends before treatments are compared.
Both use the partition of $J$ into cubes of side $2\hn$ in the transformed coordinates and the test function $\psi=\varpi P$ for $P\in\cP_M$.
Let $\mu$ denote the distribution of $W$ restricted to $J$, without renormalization, and $\langle\cdot,\cdot\rangle_\mu$ the inner product of $L^2(\mu)$.
In this part, functions of $X$ are regarded as functions of $W$ by composition with $Z^{-1}$.
Since $Z^{-1}$ is analytic on a neighborhood of $J$, the chain rule shows that $e$ and $b$ retain their smoothness orders, with H\"older constants that change by constant factors.

When $F|_D$ is supplied and $S<d/2$, let $\Pi_{\hn}$ be the orthogonal projection in $L^2(\mu)$ onto the functions that are polynomials of degree at most $2\lceil S\rceil$ on each cell.
Write $\Pi_{\hn}(y,y')$ for its kernel with respect to $\mu$, which vanishes unless $y$ and $y'$ belong to the same cell.
The moment is
\begin{equation}
\label{eq:projectmoment}
    \begin{split}
        \hat{\Gamma}(P,\boldsymbol{R})
        &=
        \frac{1}{N}\sum_{i=1}^N\1_J(W_i)\psi(W_i)A_iR_i
        \\
        &\quad-
        \frac{1}{N(N-1)}
        \sum_{1\le i\ne i'\le N}\psi(W_i)A_i\Pi_{\hn}(W_i,W_{i'})R_{i'}
        .
    \end{split}
\end{equation}

When $S\ge d/2$, a projection on the observed covariates within a cell suffices.
Let $\bar{k}=\max\{k_{s_b},k_{s_e}\}$ and $\bar{d}=1+\binom{\bar{k}+d}{d}$, and let $\cI$ be the set of ordered tuples $\boldsymbol{i}=(i_1,\ldots,i_{\bar{d}})$ of distinct indices in $\{1,\ldots,N\}$.
For $\boldsymbol{i}\in\cI$, let $\1_{\boldsymbol{i}}$ be the indicator of the event that all $W_{i_j}$, $1\le j\le\bar{d}$, belong to the same cell of $J$.
On this event, let $\Pi^{\perp}_{\boldsymbol{i}}$ be the orthogonal projection in $\RR^{\bar{d}}$ onto the orthogonal complement of the vectors of values of polynomials of degree at most $\bar{k}$ at these $\bar{d}$ points.
This projection is measurable, for example as the limit of the residual matrices of ridge regression when the penalty decreases to zero.
With $\boldsymbol{A}_{\boldsymbol{i}}$ and $\boldsymbol{R}_{\boldsymbol{i}}$ denoting the corresponding subvectors of treatments and responses, define, for $N\ge\bar{d}$,
\begin{equation}
\label{eq:tuplemoment}
    \hat{\Gamma}(P,\boldsymbol{R})
    =
    \frac{\hn^{-d(\bar{d}-1)}}{|\cI|}
    \sum_{\boldsymbol{i}\in\cI}
    \1_{\boldsymbol{i}}\psi(W_{i_1})
    \boldsymbol{A}_{\boldsymbol{i}}^\top
    \Pi^{\perp}_{\boldsymbol{i}}\boldsymbol{R}_{\boldsymbol{i}}
    .
\end{equation}
The following lemma shows that either moment can be used in the analysis of the fitted coefficients.

\begin{lemma}[Local polynomial adjustment]
\label{lem:smoothmom}
    Suppose that $e$ is unknown and that $\tau\in\cT_m(\epsilon_D,\epsilon_E)$.
    Then, in either degree convention, the bounds \eqref{eq:momentbounds} and \eqref{eq:fourth} hold for the moment \eqref{eq:projectmoment} if $S<d/2$ and $F|_D$ is supplied, and for the moment \eqref{eq:tuplemoment} if $S\ge d/2$.
\end{lemma}

\begin{proof}[Proof of Lemma~\ref{lem:smoothmom}]
    Fix a unit vector $\dir$, write $P=P_{\dir}$ and $\psi=\varpi P$, and let $\bar{g}=\tau\circ Z^{-1}-Q_M$ on $J$.
    By \eqref{eq:wdensity}, \eqref{eq:fiterror}, and $\norm{\varpi P}_U=1$,
    \begin{equation}
    \label{eq:adjustprelim}
        \norm{\bar{g}}_\mu
        \le
        C\bar{\delta}
        ,\quad
        c
        \le
        \norm{\psi}_\mu
        \le
        C
        .
    \end{equation}
    By \eqref{eq:polybounds} and Markov's polynomial inequality, the derivatives of $P$ and $\psi$ of every fixed order are bounded on $J$ by $C(1+M)^C$.
    As in the proof of Lemma~\ref{lem:moments}, $Y-AQ_M(W)=\{Y-A\tau(X)\}+A\bar{g}(W)$ on $\{X\in D\}$, and $\EE_\xi[Y-A\tau(X)\mid X,A]=b(X)$.

    \emph{Step 1. Projection under the supplied distribution, means.}
    For each cell $\cK$, let $\boldsymbol{p}_{\cK}$ be the vector of the monomials of degree at most $2\lceil S\rceil$ in coordinates that map $\cK$ affinely onto $J$.
    The Gram matrix $\Sigma_{\cK}$ obtained by integrating $\boldsymbol{p}_{\cK}\boldsymbol{p}_{\cK}^\top$ over $\cK$ with respect to $\mu$ has eigenvalues comparable to $\hn^d$, by \eqref{eq:wdensity} and the linear independence of the monomials on $J$.
    The kernel of the projection within $\cK$ is $\Pi_{\hn}(y,y')=\boldsymbol{p}_{\cK}(y)^\top\Sigma_{\cK}^{-1}\boldsymbol{p}_{\cK}(y')$, and therefore
    \begin{equation}
    \label{eq:adjustkernel}
        |\Pi_{\hn}(y,y')|
        \le
        C\hn^{-d}
        .
    \end{equation}
    Denote the residual of a function from its projection $\Pi_{\hn}$ by a superscript $\perp$.
    Conditioning on the covariates in \eqref{eq:projectmoment} and using the independence of distinct observations and the orthogonality of the projection, we obtain
    \begin{equation*}
        \begin{split}
            \EE_\xi[\dir^\top\hat{\Delta}]
            &=
            \langle\psi e,b\rangle_\mu-\langle\psi e,\Pi_{\hn}b\rangle_\mu
            +\langle\psi,e\bar{g}\rangle_\mu-\langle\psi e,\Pi_{\hn}(e\bar{g})\rangle_\mu
            \\
            &=
            \langle(\psi e)^\perp,b^\perp\rangle_\mu
            +\langle\psi,e\bar{g}\rangle_\mu-\langle\psi e,\Pi_{\hn}(e\bar{g})\rangle_\mu
            ,
            \\
            \dir^\top G\dir
            &=
            \langle\psi,eP\rangle_\mu-\langle\psi e,\Pi_{\hn}(eP)\rangle_\mu
            \\
            &=
            \langle\psi,v^2P\rangle_\mu+\langle(\psi e)^\perp,(eP)^\perp\rangle_\mu
            .
        \end{split}
    \end{equation*}
    The Taylor polynomial of $b$ of degree $k_{s_b}$ at the center of each cell gives $\norm{b^\perp}_\mu\le C\hn^{s_b}$.
    For $\psi e$, let $\tilde{e}$ and $\tilde{\psi}$ be the functions that on each cell equal the Taylor polynomials at its center of $e$ of degree $k_{s_e}$ and of $\psi$ of degree $\lceil s_e\rceil$.
    The product $\tilde{\psi}\tilde{e}$ belongs to the range of $\Pi_{\hn}$, and $\tilde{e}$ is uniformly bounded, so that
    \begin{equation*}
        \begin{split}
            \norm{(\psi e)^\perp}_\mu
            &\le
            \norm{\psi(e-\tilde{e})}_\mu+\norm{(\psi-\tilde{\psi})\tilde{e}}_\mu
            \\
            &\le
            C\hn^{s_e}\norm{\psi}_\mu+C\hn^{\lceil s_e\rceil+1}(1+M)^C
            \\
            &\le
            C\hn^{s_e}
            ,
        \end{split}
    \end{equation*}
    where the last line uses that $M=O(\log N)$ whereas $\hn$ decreases polynomially.
    Since $\Pi_{\hn}$ is a contraction in $L^2(\mu)$ and $\hn^S\asymp\dn$ for $S<d/2$, these bounds and \eqref{eq:adjustprelim} give
    \begin{equation*}
        \bigl|
            \EE_\xi[\dir^\top\hat{\Delta}]
        \bigr|
        \le
        C\hn^{s_e}\hn^{s_b}+C\norm{\psi}_\mu\norm{\bar{g}}_\mu
        \le
        C\bar{\delta}
        .
    \end{equation*}
    For the quadratic form, \eqref{eq:vweight} and \eqref{eq:wdensity} give $\langle\psi,v^2P\rangle_\mu\ge c\norm{\varpi P}_U^2=c$, whereas $|\langle(\psi e)^\perp,(eP)^\perp\rangle_\mu|\le C\hn^{s_e}\norm{P}_\mu=o(1)$.
    Hence $\dir^\top G\dir\ge c$ for large $N$, also when the weight $\varpi$ vanishes at some points.

    \emph{Step 2. Projection under the supplied distribution, fluctuations.}
    Let $R_i=Y_i-A_iQ_M(W_i)$.
    By \eqref{eq:rbound}, the first average in \eqref{eq:projectmoment} has variance at most $C/N$.
    By \eqref{eq:adjustkernel}, the summands of the second average are bounded in absolute value by $C\hn^{-d}\1\{W_i\sim W_{i'}\}|\psi(W_i)R_{i'}|$.
    By \eqref{eq:cellprob} and \eqref{eq:rbound}, a squared summand has expectation at most $C\hn^{-d}$, and the product of two summands that share one index has an expected absolute value of at most $C$, as in the proof of Lemma~\ref{lem:moments}.
    Summands with disjoint pairs of indices are independent, and therefore
    \begin{equation*}
        \Var_\xi[\dir^\top\hat{\Delta}]
        \le
        C\Biggl(
            \frac{1}{N}+\frac{1}{N^2\hn^d}
        \Biggr)
        \le
        C\dn^2
        .
    \end{equation*}
    For the entries of $\hat{G}$, the summands of the two averages are bounded by $C(1+M)^C$ and by $C(1+M)^C\hn^{-d}\1\{W_i\sim W_{i'}\}$, respectively.
    The fourth moment calculations in the proof of Lemma~\ref{lem:moments} apply to each average, and the convexity of the fourth power gives \eqref{eq:fourth}.

    \emph{Step 3. Projection on a tuple, means.}
    Let $S\ge d/2$, so that $\hn^d\asymp N^{-1}$ and $\dn=N^{-1/2}$.
    By exchangeability it suffices to consider the tuple $(1,\ldots,\bar{d})$, and we suppress its index on $\Pi^{\perp}_{\boldsymbol{i}}$ and on the vectors of observations.
    For the normalized expectation on the event that the covariates of this tuple belong to one cell, write $\mu_{\bar{d}}[\,\cdot\,]=\hn^{-d(\bar{d}-1)}\EE_\xi[\1_{\boldsymbol{i}}\,\cdot\,]$.
    By \eqref{eq:cellprob}, $\mu_{\bar{d}}[g(W_j)^2]\asymp\norm{g}_\mu^2$ for every function $g$ on $J$ and $1\le j\le\bar{d}$.
    The projection annihilates the vectors of values of the Taylor polynomials of $e$ and $b$ of degree $\bar{k}$ at the center of the cell, so that, on the event that the covariates of the tuple belong to one cell,
    \begin{equation*}
        \norm{\Pi^{\perp}\boldsymbol{e}}_2
        \le
        C\hn^{s_e}
        ,\quad
        \norm{\Pi^{\perp}\boldsymbol{b}}_2
        \le
        C\hn^{s_b}
        .
    \end{equation*}
    For the response $Y-A\tau(X)$, the conditional mean of $\boldsymbol{A}^\top\Pi^{\perp}\boldsymbol{R}$ given the covariates is $\boldsymbol{e}^\top\Pi^{\perp}\boldsymbol{b}$, which is at most $C\hn^S$ in absolute value.
    For the response $A\bar{g}(W)$, it is at most $C\sum_{j=1}^{\bar{d}}|\bar{g}(W_j)|$, because $\norm{\Pi^{\perp}\boldsymbol{A}}_2\le\sqrt{\bar{d}}$.
    The Cauchy--Schwarz inequality and \eqref{eq:adjustprelim} therefore give
    \begin{equation*}
        \begin{split}
            \bigl|
                \EE_\xi[\dir^\top\hat{\Delta}]
            \bigr|
            &\le
            C\hn^S\mu_{\bar{d}}[|\psi(W_1)|]
            +C\sum_{j=1}^{\bar{d}}\mu_{\bar{d}}[|\psi(W_1)\bar{g}(W_j)|]
            \\
            &\le
            C\hn^S+C\norm{\psi}_\mu\norm{\bar{g}}_\mu
            \\
            &\le
            C\bar{\delta}
            ,
        \end{split}
    \end{equation*}
    where the last line uses $\hn^S\le C\hn^{d/2}\le C\dn$.

    For the quadratic form, the response is $AP(W)$.
    Replacing each $P(W_j)$ with $P(W_1)$ changes the moment by $O(\hn(1+M)^C)=o(1)$, by \eqref{eq:polybounds}.
    Since the treatments are conditionally independent with variances $v(X_j)^2$, the conditional mean of $\boldsymbol{A}^\top\Pi^{\perp}\boldsymbol{A}$ equals $\sum_{j=1}^{\bar{d}}\Pi^{\perp}_{jj}v(X_j)^2+\norm{\Pi^{\perp}\boldsymbol{e}}_2^2$, and hence
    \begin{equation*}
        \begin{split}
            \dir^\top G\dir
            &=
            \mu_{\bar{d}}\Biggl[
                \psi(W_1)P(W_1)
                \Biggl\{
                    \sum_{j=1}^{\bar{d}}\Pi^{\perp}_{jj}v(X_j)^2+\norm{\Pi^{\perp}\boldsymbol{e}}_2^2
                \Biggr\}
            \Biggr]+o(1)
            \\
            &\ge
            \mu_{\bar{d}}\bigl[
                \psi(W_1)P(W_1)v(X_1)^2
            \bigr]-o(1)
            \\
            &\ge
            c-o(1)
            .
        \end{split}
    \end{equation*}
    The second line uses $\psi P=\varpi P^2\ge0$, the fact that $\Pi^{\perp}$ has nonnegative diagonal entries and trace at least one, because the space of polynomials has dimension $\bar{d}-1$, and the bound $|v(X_j)^2-v(X_1)^2|\le C\hn^{\min\{1,s_e\}}$ within a cell, multiplied by $|\psi P|_J\le C(1+M)^C$.
    The third line follows from \eqref{eq:cellprob}, \eqref{eq:vweight}, and \eqref{eq:wdensity}.

    \emph{Step 4. Projection on a tuple, fluctuations.}
    Let $R_i=Y_i-A_iQ_M(W_i)$.
    If two tuples share $j\ge1$ indices, both summands vanish unless all $2\bar{d}-j$ covariates belong to one cell, which, given any one of these covariates, has probability at most $C\hn^{d(2\bar{d}-j-1)}$.
    The conditional second moment of $\boldsymbol{A}^\top\Pi^{\perp}\boldsymbol{R}$ is bounded by \eqref{eq:rbound}.
    Bounding the product of the two values of $\psi$ by half the sum of their squares and conditioning on the corresponding covariate, we find that the expected absolute product of the two summands, before normalization, is at most $C\hn^{d(2\bar{d}-j-1)}$.
    The product of their means is $O(\hn^{2d(\bar{d}-1)})$.
    Tuples without a common index are independent, and there are $O(N^{2\bar{d}-j})$ pairs of tuples that share $j$ indices.
    Consequently,
    \begin{equation*}
        \Var_\xi[\dir^\top\hat{\Delta}]
        \le
        C\sum_{j=1}^{\bar{d}}N^{-j}\hn^{-d(j-1)}
        \le
        \frac{C}{N}
        =
        C\dn^2
        .
    \end{equation*}

    For the fourth central moment of an entry of $\hat{G}$, we represent each product of four centered summands by a graph that joins the indices within each of the four tuples.
    The expectation vanishes if one tuple is disjoint from all the others.
    In every remaining graph with $i$ vertices and $j'$ components, $j'\le2$.
    Expand the centered product, retaining $j$ of the summands and replacing the other $4-j$ with their expectations.
    Each replacement costs at most $C(1+M)^C$ and increases the number of components by at most $\bar{d}-1$, with isolated vertices counted as components.
    Each retained summand is bounded by $C(1+M)^C\hn^{-d(\bar{d}-1)}$ on the event that its covariates belong to one cell, and it vanishes elsewhere.
    Conditioning on one covariate in each remaining component bounds the probability of the joint event by $C\hn^{d\{i-j'-(4-j)(\bar{d}-1)\}}$.
    After normalization and counting of the choices of indices, each graph therefore contributes at most $C(1+M)^C$ times $N^{i-4\bar{d}}\hn^{d\{i-j'-4(\bar{d}-1)\}}\asymp N^{j'-4}\le N^{-2}$.
    Summing over the finitely many graphs and over the entries of the matrix, as in the proof of Lemma~\ref{lem:moments}, proves \eqref{eq:fourth}.
\end{proof}

\subsubsection{Error of the fitted functional}
Recall the event $\cG=\{\norm{\hat{G}-G}\le\dn^{1/4}\}$, and let $\hat{\coef}=\hat{G}^{-1}\hat{\Gamma}(\phi,Y)$ if $\hat{G}$ is invertible and $\hat{\coef}=0$ otherwise, as in Section~\ref{sec:upper}.
The next lemma converts the moment bounds into a bound for a single linear functional of the coefficient error, without a factor for the dimension of $\cP_M$.

\begin{lemma}[Linear functionals of the coefficients]
\label{lem:directional}
    Suppose that the conditions of Lemma~\ref{lem:moments} or of Lemma~\ref{lem:smoothmom} hold.
    Then, for all sufficiently large $N$, the matrix $\hat{G}$ is invertible on $\cG$, $\PP_\xi(\cG^{c})\le C(1+M)^{C}\dn^{3}$ and, for every deterministic vector $\dir$,
    \begin{equation}
    \label{eq:directionalgen}
        \EE_\xi\bigl[
            \1_{\cG}\bigl\{
                \dir^\top(\hat{\coef}-\coef_M)
            \bigr\}^2
        \bigr]
        \le
        C\bar{\delta}^2\norm{\dir}_2^2
        .
    \end{equation}
\end{lemma}

\begin{proof}[Proof of Lemma~\ref{lem:directional}]
    Markov's inequality and \eqref{eq:fourth} give $\PP_\xi(\cG^{c})\le\dn^{-1}\EE_\xi[\norm{\hat{G}-G}^4]\le C(1+M)^{C}\dn^{3}$.
    By \eqref{eq:momentbounds}, $\norm{G\dir}_2\ge\dir^\top G\dir\ge c$ for every unit vector $\dir$, so that $G$ is invertible with $\norm{G^{-1}}\le C$.
    On $\cG$, the smallest singular value of $\hat{G}$ is at least $c-\dn^{1/4}\ge c/2$ for large $N$, so that $\hat{G}$ is invertible with $\norm{\hat{G}^{-1}}\le C$ and $\hat{\coef}=\hat{G}^{-1}\hat{\Gamma}(\phi,Y)$.
    Since $\hat{G}(\hat{\coef}-\coef_M)=\hat{\Delta}$, we have on $\cG$
    \begin{equation*}
        \hat{\coef}-\coef_M
        =
        G^{-1}\hat{\Delta}
        +\hat{G}^{-1}(G-\hat{G})G^{-1}\hat{\Delta}
        .
    \end{equation*}
    Let $\dir$ be a unit vector.
    Applying \eqref{eq:momentbounds} in the direction $(G^{-1})^\top\dir$, whose norm is at most $C$, and then in the coordinate directions, we get
    \begin{equation*}
        \EE_\xi\bigl[
            (\dir^\top G^{-1}\hat{\Delta})^2
        \bigr]
        \le
        C\bar{\delta}^2
        ,\quad
        \EE_\xi\bigl[
            \norm{\hat{\Delta}}_2^2
        \bigr]
        \le
        C(1+M)^{d}\bar{\delta}^2
        .
    \end{equation*}
    On $\cG$, the second term of the decomposition has norm at most $C\dn^{1/4}\norm{\hat{\Delta}}_2$, and therefore
    \begin{equation*}
        \EE_\xi\bigl[
            \1_{\cG}\bigl\{
                \dir^\top(\hat{\coef}-\coef_M)
            \bigr\}^2
        \bigr]
        \le
        C\bar{\delta}^2+C\dn^{1/2}(1+M)^{d}\bar{\delta}^2
        \le
        C\bar{\delta}^2
        ,
    \end{equation*}
    because $M\le C\log N$.
    The general case follows by homogeneity.
\end{proof}

\begin{proof}[Proof of Lemma~\ref{lem:dir}]
    For the exact model, $Q_M$ is the projection of $\tau\circ Z^{-1}$ and $\bar{\delta}=\dn$.
    Taking $\varpi=1$ in Lemma~\ref{lem:directional} gives the stated event, and \eqref{eq:directionalgen} with $\bar{\delta}=\dn$ is the required error bound.
\end{proof}

\begin{remark}[Two ways of removing local trends]
\label{rem:smoothmom}
    In both moments, the bias at the true effect is the inner product of the residuals of $e$ and of $b$ from local polynomials, which is of order $\hn^{s_e+s_b}$ and not of the order of the larger of the two residuals.
    The moment \eqref{eq:projectmoment} computes these residuals in $L^2(\mu)$ and therefore requires $F|_D$, but it allows cells that contain no observation with high probability.
    The moment \eqref{eq:tuplemoment} computes them on the observed covariates, which requires no knowledge of $F$ but at least $\bar{d}$ observations in a cell, and hence $S\ge d/2$.
\end{remark}

\subsection{Proof of Lemma~\ref{lem:direct}}
\label{proof:direct}
The estimate \eqref{eq:weightedmeans} is a difference of two weighted sample means, and we bound its conditional mean and variance given the covariates and the group sizes.

\begin{proof}[Proof of Lemma~\ref{lem:direct}]
    Conditionally on $\boldsymbol{X}$ and on positive counts, each treatment group on $E$ is a simple random sample without replacement from the $N_E$ subjects in $E$, because the treatment probability is constant on $E$.
    Hence $\hat{\theta}_w$ is conditionally unbiased for $\pr[w\tau]$.
    For each group, the variance of the sample mean of the weighted regression values is at most twice their finite population second moment divided by $N_{E,j}$, and the regression functions are bounded by $L_b+B$ on $E$.
    After averaging over the assignments, the conditional variance of the weighted mean of the outcome errors in group $j$ is at most $\sigma^2N\norm{w}_N^2/(N_EN_{E,j})$.
    We therefore have
    \begin{equation*}
        \EE_\xi\bigl[
            (\hat{\theta}_w-\pr[w\tau])^2\mid\boldsymbol{X},N_{E,0},N_{E,1}
        \bigr]
        \lesssim
        \frac{N_E}{N}\norm{w}_N^2
        \sum_{j=0}^1\frac{1}{\max\{1,N_{E,j}\}}
        ,
    \end{equation*}
    where the case of an empty group follows from the Cauchy--Schwarz inequality.
    Given $\boldsymbol{X}$ with $N_E>0$, the count $N_{E,1}$ has a binomial distribution with $N_E$ trials and success probability $q_N$, so that
    \begin{equation*}
        \EE_\xi\Biggl[
            \frac{1}{\max\{1,N_{E,1}\}}
            \,\Biggm|\,
            \boldsymbol{X}
        \Biggr]
        \le
        2\,\EE_\xi\Biggl[
            \frac{1}{1+N_{E,1}}
            \,\Biggm|\,
            \boldsymbol{X}
        \Biggr]
        =
        \frac{2\{1-(1-q_N)^{N_E+1}\}}{(N_E+1)q_N}
        \le
        \frac{2}{N_Eq_N}
        .
    \end{equation*}
    The same bound holds for $N_{E,0}=N_E-N_{E,1}$, whose success probability $1-q_N$ is at least $q_N$.
    Averaging over the counts and the covariates therefore yields \eqref{eq:directweight}.
\end{proof}

\subsection{Proof of Lemma~\ref{lem:weights}}
\label{proof:weights}
We use the rectangular convention of Section~\ref{proof:integrate}, also when only one interval is restricted.
The density bounds hold on the entire cube and $\varpi=1$.
In particular, the weighted degree is $l(\bnu)=\sum_{i=1}^d\nu_i\log\lambda_i/\log\rho$, and the degree $M=j_{\dn}\asymp\log N$ is defined with $\rho$ in $\omega_j$, so that
\begin{equation}
\label{eq:windowdegree}
    \omega_M
    \asymp
    \dn
    ,\quad
    \dn\rho^{(1-\beta)M}
    \asymp
    Ma_N
    .
\end{equation}
Lemma~\ref{lem:windowweights} constructs the weights from the covariates in the second half of the sample, and Lemma~\ref{lem:weights} follows by bounding the linear functional that is extrapolated.

Write $\pr$ for the empirical average over the last $N$ observations and $\norm{w}_N^2=\pr[w^2]$ for vectors $w$ indexed by these observations, with products inside the average taken componentwise.
For a multi-index $\bnu$, define the normalized polynomial in the transformed coordinates
\begin{equation*}
    P_{\bnu}(x)
    =
    \rho^{-(1-\beta)l(\bnu)}\prod_{i=1}^dT_{\nu_i}(z_i(x_i))
    .
\end{equation*}
Since $\Lambda(z_i(x_i))\le\lambda_i^{1-\beta}$ by \eqref{eq:mainmap}, we have $|P_{\bnu}|_J\le1$.
The following lemma provides a single set of weights for all polynomials $P_{\bnu}$ of weighted degree near $M$, also when the minimum in \eqref{eq:beta} is attained in several coordinates.

\begin{lemma}[Weights for degrees near $M$]
\label{lem:windowweights}
    Suppose that the conditions of Theorem~\ref{thm:powers} hold and let $\ell_2,\ell_3>0$ be fixed.
    Then, for all sufficiently large $N$, there exist measurable weights $w$ that depend only on the covariates in the second half of the sample and on the specified model parameters, vanish on $D$, and satisfy $\norm{w}_N\le1$, $\norm{1-w}_N\le1$ and
    \begin{equation}
    \label{eq:windowweights}
        \EE_{F^N}[\norm{w}_N^2]
        \lesssim
        M^{-1}
        ,\quad
        \sup_{\bnu:\,|l(\bnu)-M|\le\ell_3\log M}
        |\pr[(1-w)P_{\bnu}]|
        \lesssim
        M^{-\ell_2}
        \quad\text{almost surely}.
    \end{equation}
\end{lemma}

\begin{proof}[Proof of Lemma~\ref{lem:windowweights}]
    \emph{Step 1. Coordinates near the endpoints.}
    For each coordinate $i$, consider the excess of the harmonic measure over its minimum,
    \begin{equation*}
        \zeta_i(x_i)
        =
        \{\beta_{I_i}(x_i)-\beta\}\log\rho
        =
        (1-\beta)\log\rho-\frac{\log\rho}{\log\lambda_i}\log\Lambda(z_i(x_i))
        \ge
        0
        ,
    \end{equation*}
    where the second expression follows from \eqref{eq:mainmap}.
    The only possible zeros of $\zeta_i$ are endpoints of $[-1,1]$ at which $\beta_{I_i}$ equals $\beta$, and at such an endpoint, the derivative of $\zeta_i$ is finite and nonzero by Lemma~\ref{lem:coordinate}.
    By compactness and the finite number of coordinates, we can fix $0<\zeta_0<(1-\beta)\log\rho$ so small that each nonempty set $\{\zeta_i\le\zeta_0\}$ consists of one or two disjoint intervals outside $I_i$, each containing an endpoint of $[-1,1]$, on which $\zeta_i$ ranges from zero to $\zeta_0$ and has a derivative bounded above and away from zero in absolute value.

    Partition the cube according to the set $\cI=\{i:\zeta_i(x_i)\le\zeta_0\}$ of active coordinates and the interval used in each active coordinate.
    On the piece with $\cI=\varnothing$, take $w=0$.
    On this piece, $|T_{\nu_i}(z_i(x_i))|\le\Lambda(z_i(x_i))^{\nu_i}$ and $\zeta_i>\zeta_0$ for every $i$, so that
    \begin{equation}
    \label{eq:inactive}
        |P_{\bnu}(x)|
        \le
        \exp\{-\zeta_0l(\bnu)\}
        .
    \end{equation}
    Every other piece lies in $E$.
    Subdivide it according to the index $i_0$ attaining the smallest $\zeta_i$ among the active coordinates, resolving ties by index, and use the coordinates
    \begin{equation*}
        \zeta
        =
        \zeta_{i_0}(x_{i_0})
        ,\quad
        y
        =
        \bigl(
            (\zeta_i(x_i)-\zeta)_{i\in\cI\setminus\{i_0\}},(x_i)_{i\notin\cI}
        \bigr)
        .
    \end{equation*}
    For fixed $y$, the range of $\zeta$ is $0\le\zeta\le\bar{\zeta}(y)$, where $\bar{\zeta}(y)=\zeta_0-\max_{i\in\cI}\{\zeta_i(x_i)-\zeta\}$.
    Here and below, we disregard boundary sets of probability zero.
    By the change of variables formula, the joint density of $(\zeta,y)$ is bounded above and away from zero on this set.
    For $d=1$, the transverse coordinate $y$ is absent, and its space is taken to have volume one.
    On the part with $\bar{\zeta}(y)<1/M$, take $w=1$.
    The mass of this part is $O(1/M)$, since $\zeta<1/M$ there.

    \emph{Step 2. Approximation of all polynomials by the same functions of $\zeta$.}
    Write $l_i=\nu_i\log\lambda_i/\log\rho$, so that $l(\bnu)=\sum_{i=1}^dl_i$.
    For $i\in\cI$, the identity $|T_{\nu_i}(y')|=\{\Lambda(y')^{\nu_i}+\Lambda(y')^{-\nu_i}\}/2$ for $|y'|\ge1$ gives, up to a fixed sign on the piece,
    \begin{equation*}
        \rho^{-(1-\beta)l_i}T_{\nu_i}(z_i(x_i))
        =
        \frac{1}{2}\bigl[
            \exp\{-l_i\zeta_i(x_i)\}
            +
            \exp\{-l_i(2(1-\beta)\log\rho-\zeta_i(x_i))\}
        \bigr]
        .
    \end{equation*}
    For $i\notin\cI$, the corresponding factor is bounded by $\exp(-\zeta_0l_i)$.
    Expand the product over the active coordinates.
    In each term of the expansion, let $l_-$ be the total weighted degree of the active coordinates in which the second exponential is used and $l_0$ the total weighted degree of the inactive coordinates.
    Since $\zeta_i(x_i)\le\zeta_0<(1-\beta)\log\rho$ for $i\in\cI$, the term is bounded by $\exp\{-\zeta_0(l_-+l_0)\}$.
    We discard the terms with $l_-+l_0>(\ell_2+1)(\log M)/\zeta_0$, at a uniform cost $O(M^{-\ell_2-1})$.

    Each remaining term has the form $c_{\bnu}(y)\exp(-\tilde{l}\zeta)$, with
    \begin{equation*}
        |c_{\bnu}(y)|
        \le
        1
        ,\quad
        \tilde{l}
        =
        l(\bnu)-l_0-2l_-
        =
        M+O(\log M)
        ,
    \end{equation*}
    uniformly over $|l(\bnu)-M|\le\ell_3\log M$.
    For a fixed integer $k>\ell_2+2$, Taylor expansion of the exponential function yields, uniformly for $\zeta\ge0$,
    \begin{equation*}
        \begin{split}
            \Biggl|
                \exp(-\tilde{l}\zeta)
                -
                \exp(-M\zeta)\sum_{j=0}^{k-1}
                \frac{\{(M-\tilde{l})\zeta\}^j}{j!}
            \Biggr|
            &\le
            C\exp(-M\zeta/2)(\zeta\log M)^k
            \\
            &\lesssim
            \Biggl(
                \frac{\log M}{M}
            \Biggr)^k
            .
        \end{split}
    \end{equation*}
    The amplitude $c_{\bnu}$ is the value of the term at $\zeta=0$, and it is Lipschitz in $y$ with constant $O((1+M)^2)$ on each piece.
    Indeed, the exponential factors have derivatives $O(M)$ with respect to $y$.
    For each inactive coordinate, the factor $\rho^{-(1-\beta)l_i}T_{\nu_i}\circ z_i$ is bounded by one on $[-1,1]$, so that Markov's polynomial inequality on the interval $z_i([-1,1])$ and the bounded derivative of $z_i$ give the stated constant.
    We may therefore partition the transverse region $\{\bar{\zeta}(y)\ge1/M\}$ by a regular grid into sets of diameter at most $M^{-k-2}$ and replace each amplitude with its value at one point of each set.
    The number of these sets is bounded by a polynomial in $M$.
    For each such set $\cK$, denote the corresponding cell by $\tilde{\cK}=\{(\zeta,y):y\in\cK,\ 0\le\zeta\le\bar{\zeta}(y)\}$.
    We have shown that, uniformly on these cells, each $P_{\bnu}$ in \eqref{eq:windowweights} is within $O(M^{-\ell_2})$ of a linear combination, with coefficients that may vary by cell, of the entries of
    \begin{equation*}
        \boldsymbol{p}_k(\zeta)
        =
        \exp(-M\zeta)\bigl(
            1,M\zeta,\ldots,(M\zeta)^{k-1}
        \bigr)^\top
        .
    \end{equation*}

    \emph{Step 3. Empirical projection.}
    Within each cell, project the vector of ones onto the span of the vectors formed by the entries of $\boldsymbol{p}_k(\zeta)$ at the observed points, and let $w$ be the vector of fitted values.
    We use the orthogonal projection also when these vectors are linearly dependent.
    It is measurable, as the limit of ridge regression fits when the penalty decreases to zero.
    Orthogonality gives $\norm{w}_N\le1$ and $\norm{1-w}_N\le1$, and $1-w$ is orthogonal on each cell to each of the approximants of Step 2.
    On the parts with $w=1$, we have $1-w=0$, and on the piece with $\cI=\varnothing$, the polynomials are exponentially small by \eqref{eq:inactive}.
    The Cauchy--Schwarz inequality therefore gives, uniformly over $|l(\bnu)-M|\le\ell_3\log M$,
    \begin{equation*}
        |\pr[(1-w)P_{\bnu}]|
        \lesssim
        \norm{1-w}_NM^{-\ell_2}+\exp\{-\zeta_0(M-\ell_3\log M)\}
        \lesssim
        M^{-\ell_2}
        ,
    \end{equation*}
    which is the second bound in \eqref{eq:windowweights}.

    \emph{Step 4. Second moment of the weights.}
    Consider a cell $\tilde{\cK}$ whose set $\cK$ has positive transverse volume $\vol(\cK)$, and let $\Sigma_{\cK}$ and $\boldsymbol{m}_{\cK}$ be the expectations of
    \begin{equation*}
        \hat{\Sigma}_{\cK}
        =
        \pr[\1_{\tilde{\cK}}\boldsymbol{p}_k\boldsymbol{p}_k^\top]
        ,\quad
        \hat{\boldsymbol{m}}_{\cK}
        =
        \pr[\1_{\tilde{\cK}}\boldsymbol{p}_k]
        .
    \end{equation*}
    Every segment $\{0\le\zeta\le\bar{\zeta}(y)\}$ with $y\in\cK$ contains $[0,1/M]$.
    Integrating over this interval with the substitution $x=M\zeta$ shows that the smallest eigenvalue of $\Sigma_{\cK}$ is at least $c\vol(\cK)/M$, because the Gram matrix of the functions $\exp(-x)(1,x,\ldots,x^{k-1})$ on $[0,1]$ is positive definite.
    Integrating over $\zeta\ge0$ gives $\norm{\boldsymbol{m}_{\cK}}_2\lesssim \vol(\cK)/M$ and bounds the variances of all entries of $\hat{\Sigma}_{\cK}$ and $\hat{\boldsymbol{m}}_{\cK}$ by $C\vol(\cK)/(MN)$.
    By Chebyshev's inequality, the smallest eigenvalue of $\hat{\Sigma}_{\cK}$ is therefore smaller than $c\vol(\cK)/(2M)$ with probability at most $CM/(N\vol(\cK))$.
    On the complementary event,
    \begin{equation*}
        \pr[\1_{\tilde{\cK}}w^2]
        =
        \hat{\boldsymbol{m}}_{\cK}^\top\hat{\Sigma}_{\cK}^{-1}\hat{\boldsymbol{m}}_{\cK}
        \le
        \frac{CM}{\vol(\cK)}\norm{\hat{\boldsymbol{m}}_{\cK}}_2^2
        ,
    \end{equation*}
    and the right-hand side has expectation $O(\vol(\cK)/M+1/N)$.
    On the exceptional event, we use $\pr[\1_{\tilde{\cK}}w^2]\le\pr[\1_{\tilde{\cK}}]$.
    The latter average has mean $O(\vol(\cK))$ and variance $O(\vol(\cK)/N)$.
    Splitting it into its mean and its centered part and applying the Cauchy--Schwarz inequality bounds its expectation on the exceptional event by
    \begin{equation*}
        C\vol(\cK)\frac{M}{N\vol(\cK)}
        +C\sqrt{\frac{\vol(\cK)}{N}\frac{M}{N\vol(\cK)}}
        \lesssim
        \frac{M}{N}
        .
    \end{equation*}
    The transverse volumes sum to a bounded constant.
    Summing over the polynomially many cells therefore gives a contribution $O(M^{-1})+O(M^C/N)=O(M^{-1})$.
    Adding the mass $O(1/M)$ of the parts with $w=1$ proves the first bound in \eqref{eq:windowweights}.
\end{proof}

The bounds for the individual polynomials $P_{\bnu}$ give the bound for the linear functional used for extrapolation, by dividing the degrees into three ranges.

\begin{proof}[Proof of Lemma~\ref{lem:weights}]
    \emph{Step 1. Expansion in the normalized polynomials.}
    Let $H\in\{J,E\}$, and let $w$ be weights that vanish on $D$ and satisfy $\norm{1-w}_N\le1$, so that $\norm{\1_H-w}_N\le1$.
    Let $P\in\cP_j$ with $\norm{P}_U\le1$.
    Each tensor Chebyshev coefficient of $P$ is bounded by $2^d|P|_J$, which is at most $C(1+j)^C$ by \eqref{eq:boxgrowth}, and the number of multi-indices with $l(\bnu)<j+1$ is also bounded by a polynomial in $1+j$.
    Hence there are coefficients $c_{\bnu}$ with
    \begin{equation}
    \label{eq:chebexpansion}
        P\circ Z
        =
        \sum_{\bnu:\,l(\bnu)<j+1}c_{\bnu}\rho^{(1-\beta)l(\bnu)}P_{\bnu}
        ,\quad
        \sum_{\bnu:\,l(\bnu)<j+1}|c_{\bnu}|
        \le
        C(1+j)^C
        .
    \end{equation}
    Since $|P_{\bnu}|_J\le1$ and $\norm{\1_H-w}_N\le1$, the Cauchy--Schwarz inequality gives $|\pr[(\1_H-w)P_{\bnu}]|\le1$, and therefore
    \begin{equation}
    \label{eq:crudefunctional}
        \norm{L_H}_j
        \lesssim
        (1+j)^C\rho^{(1-\beta)j}
        ,\quad
        j\ge0
        .
    \end{equation}
    The constants in \eqref{eq:chebexpansion} and \eqref{eq:crudefunctional} do not depend on the weights.

    \emph{Step 2. Degrees far above $M$.}
    For $j>M$,
    \begin{equation*}
        \frac{\omega_j\rho^{(1-\beta)j}}{\omega_M\rho^{(1-\beta)M}}
        =
        \sqrt{\frac{1+j}{1+M}}\,\rho^{-\beta(j-M)}
        .
    \end{equation*}
    By \eqref{eq:crudefunctional} and $\omega_M\asymp\dn$, there is a constant $C'$, which does not depend on the weights, such that
    \begin{equation*}
        \sum_{j:\,j>M+C'\log M}\omega_j\norm{L_H}_j
        \lesssim
        \dn\rho^{(1-\beta)M}M^{-\ell_1}
        .
    \end{equation*}

    \emph{Step 3. Choice of the weights.}
    Let $C''$ denote the exponent of $1+j$ in \eqref{eq:chebexpansion}.
    Fix $\ell_3>C'+2$ with $\ell_3(1-\beta)\log\rho\ge C''+\ell_1$ and $\ell_2\ge C''+C'(1-\beta)\log\rho+\ell_1$, and let $w$ be the weights of Lemma~\ref{lem:windowweights} for these constants.
    They depend only on $\boldsymbol{X}$ and on the model parameters, vanish on $D$, and satisfy $\norm{w}_N\le1$, $\norm{1-w}_N\le1$, and $\EE_{F^N}[\norm{w}_N^2]\lesssim M^{-1}$.

    \emph{Step 4. Degrees near $M$.}
    Let $M\le j\le M+C'\log M$.
    In the expansion \eqref{eq:chebexpansion}, the terms with $l(\bnu)<M-\ell_3\log M$ contribute at most $C(1+j)^C\rho^{(1-\beta)M}M^{-\ell_3(1-\beta)\log\rho}$ to $L_H(P)$.
    All other multi-indices satisfy $|l(\bnu)-M|\le\ell_3\log M$.
    For these, \eqref{eq:windowweights} gives $|\pr[(\1_H-w)P_{\bnu}]|\lesssim M^{-\ell_2}$, because $|P_{\bnu}|\le\rho^{-(1-\beta)l(\bnu)}$ on $D$.
    Consequently,
    \begin{equation*}
        \norm{L_H}_j
        \lesssim
        M^{C''}\rho^{(1-\beta)M}
        \bigl(
            M^{-\ell_3(1-\beta)\log\rho}+M^{C'(1-\beta)\log\rho-\ell_2}
        \bigr)
        .
    \end{equation*}
    By the choice of $\ell_2$ and $\ell_3$, this gives $\norm{L_H}_j\lesssim\rho^{(1-\beta)M}M^{-\ell_1}$ for $M\le j\le M+C'\log M$.
    Since $\dn+\sum_{j=M}^{\infty}\omega_j\lesssim\dn$, Steps 2 and 4 together give the bound of the lemma.
\end{proof}

\begin{remark}[A single set of weights]
\label{rem:window}
    A weight that is orthogonal only to the polynomials of weighted degree $M$ would not suffice, because the extrapolation error involves all degrees $j\ge M$, with coefficients that are unknown.
    The construction above uses the fact that, near an endpoint attaining \eqref{eq:beta}, all normalized polynomials of weighted degree $M+O(\log M)$ are perturbations of the same exponential function of $\zeta$.
    A fixed number of profiles per cell therefore removes all of them at once, while the weights carry mass of order $1/M$ only.
\end{remark}

\subsection{Proof of Theorem~\ref{thm:criterion}}
\label{proof:criterion}
The lower bound \eqref{eq:obstruction} compares the effect zero with a polynomial that is of order $u_{j_N}$ on a set of positive mass in $E$ and at most $u_0/N$ on $D$, and sufficiency follows from Theorem~\ref{thm:fixed}.

\begin{proof}[Proof of Theorem~\ref{thm:criterion}]
    \emph{Step 1. The lower bound \eqref{eq:obstruction}.}
    The first inequality in \eqref{eq:obstruction} holds because $\cT^{\mathrm{pol}}(u)\subseteq\cT(u)$.
    For the second, fix $x_0\in E$ and choose an integer $n_0$ so large that $P(x)=\{1-\norm{x-x_0}_2^2/(4d)\}^{n_0}$ is at most $1/4$ on $D$.
    The set $V=\{x\in J:P(x)\ge3/4\}$ has positive mass.
    For $k=\lceil8L\rceil$ and $j_N=\lceil C_1L\rceil$, where the fixed constant $C_1$ is chosen such that $j_N\ge2n_0k$ for $N\ge2$, define
    \begin{equation*}
        g(x)
        =
        u_{j_N}\sum_{i=\lceil k/2\rceil}^{k}
        \binom{k}{i}P(x)^i\{1-P(x)\}^{k-i}
        .
    \end{equation*}
    The sum is the probability of at least $k/2$ successes in $k$ Bernoulli trials with success probability $P(x)$.
    Hoeffding's inequality therefore gives $|g|_D\le u_{j_N}\exp(-k/8)\le u_0/N$ and $\inf_{x\in V}g(x)\ge(1-1/N)u_{j_N}$.
    The polynomial $g$ has degree at most $j_N$ and $0\le g\le u_{j_N}$ on $J$.
    Hence $E_j(g)\le u_{j_N}\le u_j$ for $j\le j_N$ and $E_j(g)=0$ for $j>j_N$, so that $g\in\cT^{\mathrm{pol}}(u)$.

    Take independent standard Gaussian errors and a common admissible propensity score.
    For the effects $0$ and $g$, take the control regressions $0$ and $-\1_Eeg$, respectively.
    The two distributions of an observation then differ only for treated subjects in $D$, so that $\KL(\QQ_1,\QQ_0)=NF[\1_Deg^2]\le u_0^2/N$ and $Fg\ge(1-1/N)F(V)u_{j_N}$.
    Pinsker's inequality and \eqref{eq:testmain} now give $\risk_N(\theta;\cT^{\mathrm{pol}}(u))\ge c\,u_{j_N}$ for all sufficiently large $N$, which is \eqref{eq:obstruction}.

    \emph{Step 2. Necessity.}
    Suppose that one of the two risks in \eqref{eq:obstruction} is $O(N^{-c})$ for some $c>0$.
    Then the risk over $\cT^{\mathrm{pol}}(u)$ is $O(N^{-c})$.
    Taking $N=\lfloor\exp(j/C_1)\rfloor$, for which $j_N\le j$, and using the monotonicity of $u$, we obtain $u_j\le u_{j_N}\lesssim\exp(-cj/C_1)$ for all large $j$.
    Hence $\limsup_{j\to\infty}u_j^{1/j}<1$.

    \emph{Step 3. Sufficiency.}
    If $\limsup_{j\to\infty}u_j^{1/j}<1$, then $u_j\le B\rho^{-j}$ for all $j\ge0$, for suitable fixed $B>0$ and $\rho>1$.
    Thus $\cT^{\mathrm{pol}}(u)\subseteq\cT(u)\subseteq\cT(B,\rho)$, and \eqref{ub:fixed} gives a polynomial rate over both classes.
\end{proof}

\subsection{Proof of Proposition~\ref{thm:general}}
\label{proof:general}
Throughout this section, $\vartheta=\vartheta(D,\cX)$.
Lemmas~\ref{lem:localgrowth} and~\ref{lem:sign} control a polynomial near its maximum on $D$, and Lemma~\ref{lem:localtests} gives the moments that compare treatments locally.
Lemmas~\ref{lem:genlfe} and~\ref{lem:genfit} then provide the effect used in the lower bound and the fit on $D$, from which the two parts of the proposition follow.

\subsubsection{Polynomial growth near the overlap region}
The polynomial comparison in \eqref{eq:vartheta} uses the supremum on $D$.
To control this supremum by treatment comparisons, we show that a polynomial near its maximum on $D$ retains its sign on a ball of appreciable probability.
Write $\ball_\infty(x,\varrho)=x+[-\varrho,\varrho]^d$, and denote by $|P|_{x,\varrho}$ the supremum of $|P|$ over the closed complex polydisk of radius $\varrho$ centered at $x$.
Choose $\varrho_1\in(0,\varrho_0]$ so small that all these polydisks of radius $\varrho_1$ centered in $J$ lie in $\cE$.
By \eqref{eq:thickness} and the upper bound on the density on $D$, there is a constant $0<c_D\le2^{-d}$ such that $D$ occupies at least a fraction $c_D$ of the volume of every cube $\ball_\infty(x,\varrho)$ with $x\in D$ and $0<\varrho\le\varrho_1$.
The following lemma propagates smallness on a set of this relative volume to a complex neighborhood.

\begin{lemma}[Propagation of smallness]
\label{lem:localgrowth}
    There exist constants $\varkappa,\vartheta_\ast\in(0,1)$ and $C>0$, depending only on $d$ and $c_D$, such that, for every polynomial $P$, every $x\in\RR^d$, every $\varrho>0$, and every measurable set $H$ occupying at least a fraction $c_D$ of $\ball_\infty(x,\varkappa\varrho)$,
    \begin{equation}
    \label{eq:propagate}
        |P|_{x,\varkappa\varrho}
        \le
        C|P|_H^{\vartheta_\ast}|P|_{x,\varrho}^{1-\vartheta_\ast}
        .
    \end{equation}
\end{lemma}

\begin{proof}[Proof of Lemma~\ref{lem:localgrowth}]
    \emph{Step 1. Polynomials of a given degree.}
    Let $\tilde{P}$ be a polynomial of degree at most $j\ge1$ and let $H'\subseteq J$ be a measurable set of relative volume at least $c_D$.
    From a maximizer of $|\tilde{P}|$ on $J$, some ray intersects $H'$ in a set of length at least $c>0$.
    Indeed, the radial factor in the polar integral for the volume is at most $(2\sqrt{d})^{d-1}$, and in dimension one, we take the longer intersection.
    Select $j+1$ points in the intersection with mutual distances at least $c/(4j)$, which is possible because each step excludes intervals of total length at most $c/2$.
    Ordering the points and using Lagrange interpolation along the ray at the maximizer gives
    \begin{equation*}
        |\tilde{P}|_J
        \le
        |\tilde{P}|_{H'}\sum_{i=0}^j
        \frac{(8j\sqrt{d}/c)^j}{i!(j-i)!}
        \le
        C^j|\tilde{P}|_{H'}
        ,
    \end{equation*}
    where the last step uses $j!\ge(j/\exp(1))^j$.
    At a complex argument of modulus at most one, interpolation at the equally spaced nodes $-1+2i/j$ for $0\le i\le j$ has a sum of absolute weights of at most $2^jj^j/j!$, by the same calculation.
    Applying this bound in each coordinate and rescaling gives
    \begin{equation}
    \label{eq:degreebound}
        |\tilde{P}|_{x,\varkappa\varrho}
        \le
        C_2^j|\tilde{P}|_H
    \end{equation}
    for the set $H$ of the lemma and a constant $C_2>1$ that does not depend on $\varkappa$.

    \emph{Step 2. General polynomials.}
    Choose $\varkappa$ such that $2\varkappa\le1/(2C_2)$, and let $\tilde{P}$ be the Taylor polynomial of $P$ at $x$ through total degree $j$.
    Cauchy's estimates give
    \begin{equation*}
        |P-\tilde{P}|_{x,\varkappa\varrho}
        \le
        |P|_{x,\varrho}\sum_{i=j+1}^{\infty}
        \binom{i+d-1}{d-1}\varkappa^i
        \le
        C(2C_2)^{-j}|P|_{x,\varrho}
        .
    \end{equation*}
    Applying \eqref{eq:degreebound} to $\tilde{P}$ therefore yields
    \begin{equation*}
        \begin{split}
            |P|_{x,\varkappa\varrho}
            &\le
            C_2^j|\tilde{P}|_H+|P-\tilde{P}|_{x,\varkappa\varrho}
            \\
            &\le
            C_2^j|P|_H+(C_2^j+1)|P-\tilde{P}|_{x,\varkappa\varrho}
            \\
            &\le
            C_2^j|P|_H+C2^{-j}|P|_{x,\varrho}
            ,
        \end{split}
    \end{equation*}
    where the second line uses $H\subseteq\ball_\infty(x,\varkappa\varrho)$.
    For $|P|_H>0$, choose $j\ge1$ within one of $\log\{|P|_{x,\varrho}/|P|_H\}/\log(2C_2)$.
    This gives \eqref{eq:propagate} with $\vartheta_\ast=\log2/\log(2C_2)$.
    For $|P|_H=0$, let $j\to\infty$.
\end{proof}

Applying Lemma~\ref{lem:localgrowth} along a segment gives a positive exponent in \eqref{eq:vartheta}, and applying it on nested cubes bounds the variation of a polynomial near its maximum.
These two consequences are stated in the following lemma.

\begin{lemma}[Sign near a maximizer]
\label{lem:sign}
    Suppose that Assumption~\ref{ass:mass} holds.
    Then $\vartheta=1$ if $D=\cX$ and $0<\vartheta<1$ if $D\subsetneq\cX$.
    Moreover, there exists $\ell_4>0$ such that, for every fixed $C'>0$ and all sufficiently small $\delta>0$, every polynomial $P$ with $|P|_{\cE}\le C'\cL(\delta)^d$ and $|P|_D\ge\delta$ satisfies
    \begin{equation}
    \label{eq:signball}
        \sup_{x:\,\norm{x-x_\ast}_2\le4\cL(\delta)^{-\ell_4}}
        |P(x)-P(x_\ast)|
        \le
        \frac{|P|_D}{2}
    \end{equation}
    at every maximizer $x_\ast$ of $|P|$ on $D$.
\end{lemma}

\begin{proof}[Proof of Lemma~\ref{lem:sign}]
    \emph{Step 1. The exponent.}
    Let $|P|_{\cE}\le1$.
    Join a fixed point of $D$ to any point of $\cX$ by a segment in $J$, and subdivide it into a uniformly bounded number of steps of length at most $\varkappa\varrho_1$.
    Apply \eqref{eq:propagate} with $\varrho=\varrho_1$ at the initial point $x$, taking $H=D\cap\ball_\infty(x,\varkappa\varrho_1)$.
    At each subsequent point, take $H$ to be the intersection of the current and the preceding cubes of radius $\varkappa\varrho_1$, whose relative volume is at least $2^{-d}$.
    Iteration gives $|P|_{\cX}\le C|P|_D^{\vartheta_0}$ for some $\vartheta_0>0$.
    Applying this inequality to $P^j$ and taking $j$th roots as $j\to\infty$ removes the constant, which proves $\vartheta\ge\vartheta_0$.
    For $D=\cX$, the two suprema in \eqref{eq:vartheta} coincide, so that $\vartheta=1$.
    For $x_0\in\cX\setminus D$, the polynomial $1-\norm{x-x_0}_2^2/(8d)$ has maximum one on $\cX$ and takes values in $[1/2,1)$ on the compact set $D$.
    Scaling its polynomial extension to have supremum $1/2$ on $\cE$ gives a ratio strictly below one in \eqref{eq:vartheta}, so that $\vartheta<1$.

    \emph{Step 2. Variation near a maximizer.}
    In \eqref{eq:propagate}, take $x=x_\ast$, $\varrho=\varkappa^{i-1}\varrho_1$, and $H=D\cap\ball_\infty(x_\ast,\varkappa^i\varrho_1)$ for $i\ge1$.
    Since $|P|_H\le|P|_D$, increasing $C$ to at least one and iterating gives
    \begin{equation*}
        \begin{split}
            \frac{|P|_{x_\ast,\varkappa^i\varrho_1}}{|P|_D}
            &\le
            C\Biggl(
                \frac{|P|_{x_\ast,\varkappa^{i-1}\varrho_1}}{|P|_D}
            \Biggr)^{1-\vartheta_\ast}
            \\
            &\le
            C^{1/\vartheta_\ast}\Biggl(
                \frac{C'\cL(\delta)^d}{\delta}
            \Biggr)^{(1-\vartheta_\ast)^i}
            ,
        \end{split}
    \end{equation*}
    where the second line uses $|P|_{x_\ast,\varrho_1}\le|P|_{\cE}\le C'\cL(\delta)^d$ and $|P|_D\ge\delta$.
    Let $i$ be the smallest positive integer such that $(1-\vartheta_\ast)^i\le1/\cL(\delta)$.
    For this $i$, the right-hand side stays bounded as $\delta\downarrow0$, and
    \begin{equation*}
        \varkappa^i\varrho_1
        \ge
        \varkappa\varrho_1\cL(\delta)^{-(\ell_4-1)}
        ,\quad
        \ell_4
        =
        1+\frac{\log(1/\varkappa)}{\log\{1/(1-\vartheta_\ast)\}}
        .
    \end{equation*}
    Cauchy's estimate on the polydisk of half this radius bounds the derivative of $P$ in each coordinate by $C|P|_D\cL(\delta)^{\ell_4-1}$, and the mean value theorem gives \eqref{eq:signball} for all sufficiently small $\delta$.
\end{proof}

\subsubsection{Local treatment comparisons}
We next construct moments on subsets of $D$ that estimate the error of a proposed effect.
Only the first $N$ observations are used.
For a measurable set $\cN\subseteq D$, a response vector $\boldsymbol{R}=(R_1,\ldots,R_N)^\top$, and known $e$, we use the moment
\begin{equation}
\label{eq:genknown}
    \hat{\Gamma}_{\cN}(\boldsymbol{R})
    =
    \frac{1}{N}\sum_{i=1}^N
    \1_{\cN}(X_i)\{A_i-e(X_i)\}R_i
    ,
\end{equation}
which is the moment \eqref{eq:knownmoment} with the indicator of $\cN$ in place of the polynomial.
For unknown $e$, we use the mesh $\hn$ defined in Section~\ref{sec:lower}.
Take a fixed maximal $\hn$-separated subset of $D$ and assign each point of $D$ to the nearest point of this subset, resolving ties by index.
Each resulting cell contains the part of $D$ within distance $\hn/3$ of its center and lies within distance $\hn$ of it.
By \eqref{eq:thickness} and the upper bound on the density, the probability of each cell is between $c\hn^d$ and $C\hn^d$.
For unknown $e$, the sets $\cN$ are unions of cells.

Let $\bar{k}=\max\{k_{s_b},k_{s_e}\}$ and $\bar{d}=1+\binom{\bar{k}+d}{d}$, which exceeds by one the dimension of the space of polynomials of degree at most $\bar{k}$ in $d$ variables.
If $S\ge d/2$ or $\max\{s_b,s_e\}\le1$, treatment comparisons can be made within tuples of $\bar{d}$ observations without using $F$.
Let $\cI$ be the set of ordered tuples $\boldsymbol{i}=(i_1,\ldots,i_{\bar{d}})$ of distinct indices in $\{1,\ldots,N\}$, and let $\1_{\boldsymbol{i},\cN}$ be the indicator of the event that the covariates $X_{i_1},\ldots,X_{i_{\bar{d}}}$ belong to a single cell contained in $\cN$.
On this event, let $\Pi^{\perp}_{\boldsymbol{i}}$ be the orthogonal projection in $\RR^{\bar{d}}$ onto the orthogonal complement of the vectors of values of polynomials of degree at most $\bar{k}$ at these covariates.
This projection is measurable, for example as the limit of the residual matrices of ridge regression when the penalty decreases to zero.
With $\boldsymbol{A}_{\boldsymbol{i}}$ and $\boldsymbol{R}_{\boldsymbol{i}}$ denoting the corresponding subvectors of treatments and responses, define
\begin{equation}
\label{eq:gentuple}
    \hat{\Gamma}_{\cN}(\boldsymbol{R})
    =
    \frac{\hn^{-d(\bar{d}-1)}}{|\cI|}
    \sum_{\boldsymbol{i}\in\cI}
    \1_{\boldsymbol{i},\cN}
    \boldsymbol{A}_{\boldsymbol{i}}^\top
    \Pi^{\perp}_{\boldsymbol{i}}\boldsymbol{R}_{\boldsymbol{i}}
    .
\end{equation}
For $\bar{k}=0$, the contrast $\boldsymbol{A}_{\boldsymbol{i}}^\top\Pi^{\perp}_{\boldsymbol{i}}\boldsymbol{R}_{\boldsymbol{i}}$ is half the product of the treatment difference and the response difference.

For $S<d/2$ and $\max\{s_b,s_e\}>1$, we use the supplied $F$.
Let $\Pi_{\hn}$ be the orthogonal projection in $L^2(F|_D)$ onto the functions that are polynomials of degree at most $\bar{k}$ on each cell, with no continuity constraint.
Write $\Pi_{\hn}(x,x')$ for its kernel with respect to $F|_D$, extended by zero unless $x$ and $x'$ belong to the same cell, and define
\begin{equation}
\label{eq:genproject}
    \begin{split}
        \hat{\Gamma}_{\cN}(\boldsymbol{R})
        &=
        \frac{1}{N}\sum_{i=1}^N\1_{\cN}(X_i)A_iR_i
        \\
        &\quad-
        \frac{1}{N(N-1)}
        \sum_{1\le i\ne i'\le N}
        \1_{\cN}(X_i)A_i\Pi_{\hn}(X_i,X_{i'})R_{i'}
        .
    \end{split}
\end{equation}
The kernel satisfies
\begin{equation}
\label{eq:kernelbound}
    |\Pi_{\hn}(x,x')|
    \le
    C\hn^{-d}
    .
\end{equation}
To see this, translate each cell to its center and divide the coordinates by $\hn$.
In the resulting unit ball, the conditional distribution given the cell has a density bounded above by a fixed constant.
The Gram matrix of the monomials of degree at most $\bar{k}$ under this conditional distribution has a smallest eigenvalue that is bounded below uniformly over the cells.
Otherwise, a sequence of polynomials with unit coefficient vectors would have conditional second moments tending to zero, and along a subsequence they would converge uniformly on the ball to a nonzero polynomial $P$.
Since the zero set of a nonzero polynomial has Lebesgue measure zero, there is $\varepsilon>0$ such that the conditional probability of $\{|P|\le\varepsilon\}$ is less than $1/2$ in every cell, which is a contradiction.
The bound \eqref{eq:kernelbound} follows by placing the inverse Gram matrix between the two vectors of monomial values and dividing by the probability of the cell.

For a bounded measurable function $g$ on $D$, put $\Gamma_{\cN}(g)=\EE_\xi[\hat{\Gamma}_{\cN}(Ag(X))]$, where $Ag(X)$ denotes the response vector with entries $A_ig(X_i)$.
The following lemma shows how these moments detect a function that retains its sign on $\cN$.
For known $e$, the term containing $\hn$ in \eqref{eq:genpower} is omitted.

\begin{lemma}[Local treatment comparisons]
\label{lem:localtests}
    Suppose that the design conditions of Proposition~\ref{thm:general}(a) hold with the effect class in \eqref{eq:relax}.
    Then, uniformly over the sets $\cN$ above,
    \begin{equation}
    \label{eq:genmoment}
        \begin{split}
            |\EE_\xi[\hat{\Gamma}_{\cN}(Y-A\tau(X))]|
            &\lesssim
            \dn
            ,\quad
            |\Gamma_{\cN}(g)|
            \lesssim
            |g|_D
            ,
            \\
            \Var_\xi[\hat{\Gamma}_{\cN}(\boldsymbol{R})]
            &\lesssim
            \dn^2
            \quad\text{for }\boldsymbol{R}=Y\text{ or }\boldsymbol{R}=Ag(X)\text{ with }|g|_D\le1
            .
        \end{split}
    \end{equation}
    If $g$ has a constant sign on $\cN$ and $|g|\ge|g|_D/2$ there, then
    \begin{equation}
    \label{eq:genpower}
        |\Gamma_{\cN}(g)|
        \ge
        |g|_D\Biggl(
            c\int_{\cN}v^2\,\dd F-C\hn^{\min\{1,s_e\}}
        \Biggr)
        .
    \end{equation}
\end{lemma}

\begin{proof}[Proof of Lemma~\ref{lem:localtests}]
    \emph{Step 1. Known propensity score.}
    Since $\EE_\xi[Y-A\tau(X)\mid X,A]=b(X)$, conditioning on $X$ in \eqref{eq:genknown} gives
    \begin{equation*}
        \EE_\xi[\hat{\Gamma}_{\cN}(Y-A\tau(X))]
        =
        0
        ,\quad
        \Gamma_{\cN}(g)
        =
        F[\1_{\cN}v^2g]
        .
    \end{equation*}
    These identities imply the two bounds on the means in \eqref{eq:genmoment} and the bound \eqref{eq:genpower} without the term in $\hn$.
    The variance bound follows by independence, because the conditional second moments of both responses are bounded on $D$, the only region that enters the moment.

    \emph{Step 2. Comparisons within tuples.}
    In the two other cases, $\hn^S\lesssim\dn$ and $N^{-1}\hn^{-d/2}\lesssim\dn$.
    For one tuple, suppress the index $\boldsymbol{i}$, write $X_1,\ldots,X_{\bar{d}}$ for its covariates, and for a function $g$, let $\boldsymbol{g}$ denote the vector of its values at these covariates.
    Conditionally on the covariates in a common cell, the mean of the contrast at $\boldsymbol{R}=Y-A\tau(X)$ is $\boldsymbol{e}^\top\Pi^{\perp}\boldsymbol{b}$.
    The Taylor polynomials of $e$ and $b$ of degree $\bar{k}$ at the center of the cell are annihilated by $\Pi^{\perp}$, so that
    \begin{equation*}
        |\boldsymbol{e}^\top\Pi^{\perp}\boldsymbol{b}|
        \le
        \norm{\Pi^{\perp}\boldsymbol{e}}_2\norm{\Pi^{\perp}\boldsymbol{b}}_2
        \lesssim
        \hn^{s_e}\hn^{s_b}
        =
        \hn^S
        .
    \end{equation*}
    Here, the Taylor remainders use the smooth extensions of Assumption~\ref{ass:nuisance}, and for smoothness orders at most one, the approximation by constants follows directly from the H\"older bounds.
    Given that $X_1$ lies in a cell contained in $\cN$, the remaining covariates lie in the same cell with probability comparable to $\hn^{d(\bar{d}-1)}$, which cancels the normalization in \eqref{eq:gentuple}.
    This proves the first bound in \eqref{eq:genmoment}.

    For the response $Ag(X)$, the conditional mean of the contrast is
    \begin{equation}
    \label{eq:tuplemean}
        \sum_{i=1}^{\bar{d}}\Pi^{\perp}_{ii}v(X_i)^2g(X_i)
        +
        (\Pi^{\perp}\boldsymbol{e})^\top
        \bigl(
            e(X_i)g(X_i)
        \bigr)_{i=1}^{\bar{d}}
        .
    \end{equation}
    It is bounded by $C|g|_D$, which gives the second bound in \eqref{eq:genmoment}, and its second term is at most $C\hn^{s_e}|g|_D$ in absolute value.
    For \eqref{eq:genpower}, suppose that $g\ge|g|_D/2$ on $\cN$, reversing the sign of $g$ if necessary.
    The projection $\Pi^{\perp}$ has nonnegative diagonal entries and trace at least one, and $v(X_i)^2\ge v(X_1)^2-C\hn^{\min\{1,s_e\}}$ within a cell.
    The first term of \eqref{eq:tuplemean} is therefore at least
    \begin{equation*}
        \frac{|g|_D}{2}\bigl(
            v(X_1)^2-C\hn^{\min\{1,s_e\}}
        \bigr)
        ,
    \end{equation*}
    and averaging over $X_1$ with the bounds on the probabilities of the cells gives \eqref{eq:genpower}.

    For the variance, consider two tuples that share $j\ge1$ indices.
    Both summands are nonzero only if their $2\bar{d}-j$ covariates belong to one cell, which has probability at most $C\hn^{d(2\bar{d}-j-1)}$.
    Each contrast has a bounded conditional second moment, because $\norm{\Pi^{\perp}\boldsymbol{A}}_2\le\sqrt{\bar{d}}$ and the conditional second moments of the responses are bounded.
    By the conditional Cauchy--Schwarz inequality, the expected absolute product of the two contrasts is at most $C\hn^{d(2\bar{d}-j-1)}$, and the same bound holds for the product of their means.
    Tuples without a common index are independent.
    Counting the $O(N^{2\bar{d}-j})$ pairs of tuples that share $j$ indices and restoring the normalization gives
    \begin{equation*}
        \Var_\xi[\hat{\Gamma}_{\cN}(\boldsymbol{R})]
        \lesssim
        \sum_{j=1}^{\bar{d}}N^{-j}\hn^{-d(j-1)}
        \lesssim
        \dn^2
        .
    \end{equation*}
    Indeed, $\hn^d\asymp N^{-1}$ for $S\ge d/2$, whereas $\bar{d}=2$ in the remaining case of \eqref{eq:gentuple}.

    \emph{Step 3. Comparisons using the covariate distribution.}
    In \eqref{eq:genproject}, the projection $\Pi_{\hn}$ commutes with multiplication by $\1_{\cN}$, because $\cN$ is a union of cells.
    Taking conditional expectations and using that $\Pi_{\hn}$ is an orthogonal projection in $L^2(F|_D)$, we obtain
    \begin{equation*}
        \begin{split}
            \EE_\xi[\hat{\Gamma}_{\cN}(Y-A\tau(X))]
            &=
            F[\1_{\cN}(e-\Pi_{\hn}e)(b-\Pi_{\hn}b)]
            ,
            \\
            \Gamma_{\cN}(g)
            &=
            F[\1_{\cN}v^2g]+F[\1_{\cN}(e-\Pi_{\hn}e)eg]
            .
        \end{split}
    \end{equation*}
    The Taylor approximations of Step 2 give $\norm{\1_D(e-\Pi_{\hn}e)}_F\lesssim\hn^{s_e}$ and $\norm{\1_D(b-\Pi_{\hn}b)}_F\lesssim\hn^{s_b}$, and the Cauchy--Schwarz inequality yields the bounds on the means and \eqref{eq:genpower}.
    For the variance, the first average in \eqref{eq:genproject} has variance $O(N^{-1})$.
    By \eqref{eq:kernelbound}, the summands of the second average are bounded in absolute value by $C\hn^{-d}|R_{i'}|$ times the indicator that $X_i$ and $X_{i'}$ belong to the same cell.
    The calculation of Step 2 for two tuples of size two, with the factor $\hn^{-d}$ included in the summands, bounds the variance of this average by $C(N^{-1}+N^{-2}\hn^{-d})\lesssim\dn^2$.
    This proves \eqref{eq:genmoment}.
\end{proof}

\subsubsection{Least favorable effect}
For the lower bound when $D\subsetneq\cX$, we construct an effect that is small on $D$ and has a comparatively large mean over $E$.
When $e$ is unknown, $S<d/2$, and Assumption~\ref{ass:overlap}(ii) holds, we use the polynomial $R_\ast$ of Section~\ref{sec:symbols}, rescaled so that $|R_\ast|_J\le\rho^{-\deg R_\ast}$.
In all other cases, we set $R_\ast=1$.
The following lemma gives the construction.

\begin{lemma}[An effect with a large mean outside the overlap region]
\label{lem:genlfe}
    Suppose that Assumptions~\ref{ass:mass} and~\ref{ass:overlap} hold with $D\subsetneq\cX$, and let $\varepsilon>0$ and $0<c'\le1/8$.
    Then there exist constants $\vartheta_\varepsilon<\min\{1,\vartheta+\varepsilon\}$, $c_\varepsilon>0$, and $C>0$, of which $\vartheta_\varepsilon$ and $C$ do not depend on $c'$, and nonnegative polynomials $g_\delta$ such that, for all sufficiently small $\delta>0$,
    \begin{equation}
    \label{eq:genlfe}
        E_j(g_\delta)
        \le
        Cc'\rho^{-j}
        \quad(j\ge0)
        ,\quad
        |g_\delta|_D
        \le
        c'\delta
        ,\quad
        F[\1_ER_\ast g_\delta]
        \ge
        c_\varepsilon\delta^{\vartheta_\varepsilon}
        .
    \end{equation}
    Moreover, when $e$ is unknown and $S<d/2$, the functions $R_\ast g_{\dn}$ and $e_0R_\ast g_{\dn}$ satisfy \eqref{eq:dirlip} with $Cc'$ in place of $c_1$ for all sufficiently large $N$.
\end{lemma}

\begin{proof}[Proof of Lemma~\ref{lem:genlfe}]
    \emph{Step 1. Construction.}
    Since $\vartheta<1$ by Lemma~\ref{lem:sign}, the definition \eqref{eq:vartheta} provides a real polynomial $P$ with $|P|_{\cE}\le1$ and $0<|P|_D<1$ and numbers $\vartheta'<\vartheta_\varepsilon$ such that
    \begin{equation*}
        \frac{\log(1/|P|_{\cX})}{\log(1/|P|_D)}
        <
        \vartheta'
        <
        \vartheta_\varepsilon
        <
        \min\{1,\vartheta+\varepsilon\}
        .
    \end{equation*}
    The set $V=\{x\in\cX:|P(x)|\ge|P|_D^{\vartheta'}\}$ has positive mass, because $|P|_{\cX}>|P|_D^{\vartheta'}$ and $P$ is continuous, and it is contained in $E$, because $|P|_D^{\vartheta'}>|P|_D$.
    For $0<\delta<1$, define
    \begin{equation*}
        k
        =
        \Biggl\lceil
            \frac{\log(1/\delta)}{2\log(1/|P|_D)}
        \Biggr\rceil
        ,\quad
        g_\delta
        =
        c'(1+k)^{-d}P^{2k}
        ,
    \end{equation*}
    so that $\delta|P|_D^2<|P|_D^{2k}\le\delta$.
    In particular, $g_\delta\ge0$ and $|g_\delta|_D\le c'\delta$.

    \emph{Step 2. Approximation bounds and the mean.}
    Since $|P^{2k}|_{\cE}\le1$, the second bound in \eqref{eq:chebcoef} gives $|c_{\bnu}(P^{2k})|\le2^d\rho^{-|\bnu|}$, and $P^{2k}$ has at most $(1+2k\deg P)^d$ nonzero coefficients.
    Truncating its expansion before degree $j$ therefore yields
    \begin{equation*}
        E_j(g_\delta)
        \le
        c'(1+k)^{-d}\sum_{\bnu:\,j\le|\bnu|\le2k\deg P}2^d\rho^{-|\bnu|}
        \le
        Cc'\rho^{-j}
        \quad(j\ge0)
        .
    \end{equation*}
    Since $R_\ast$ is positive $F$-almost everywhere, there are a constant $c>0$ and a subset of $V$ of positive mass on which $R_\ast\ge c$.
    On $V$, we have $P^{2k}\ge|P|_D^{2k\vartheta'}\ge(\delta|P|_D^2)^{\vartheta'}$, and hence
    \begin{equation*}
        F[\1_ER_\ast g_\delta]
        \ge
        c\,c'(1+k)^{-d}\delta^{\vartheta'}
        \ge
        c_\varepsilon\delta^{\vartheta_\varepsilon}
    \end{equation*}
    for all sufficiently small $\delta$, because $1+k\le C\log(1/\delta)$ and $\vartheta'<\vartheta_\varepsilon$.

    \emph{Step 3. Derivatives near $D$.}
    Let $\delta=\dn$, so that $k\le C\log N$ and $k\hn\to0$.
    On the set $D_{2\hn}$ of the points of $J$ within distance $2\hn$ of $D$, we have $|P|\le|P|_D+C\hn$.
    For every multi-index $\bnu$ with $|\bnu|\le k_{s_b}+1$, the product rule and the bounded derivatives of the fixed polynomial $P$ give
    \begin{equation*}
        \begin{split}
            |\partial^{\bnu}g_{\dn}|_{D_{2\hn}}
            &\le
            Cc'(1+k)^{|\bnu|-d}\bigl(
                |P|_D+C\hn
            \bigr)^{2k-|\bnu|}
            \\
            &\le
            Cc'(1+k)^{|\bnu|}|P|_D^{2k}\exp\Biggl(
                \frac{2Ck\hn}{|P|_D}
            \Biggr)
            \\
            &\le
            Cc'\dn\hn^{-|\bnu|}
            ,
        \end{split}
    \end{equation*}
    where the last line uses $|P|_D^{2k}\le\dn$ and $(1+k)\hn\to0$.
    Let $x,x'\in D_{\hn}$ and $|\bnu|=k_{s_b}$.
    If $\norm{x-x'}_2\le\hn$, the segment joining the two points lies in $D_{2\hn}$, and the bound for the derivatives of order $k_{s_b}+1$ applies along it.
    Otherwise, we use the bound for order $k_{s_b}$ at each point.
    In both cases,
    \begin{equation*}
        |\partial^{\bnu}g_{\dn}(x)-\partial^{\bnu}g_{\dn}(x')|
        \le
        Cc'\dn\hn^{-k_{s_b}}\min\Biggl\{
            1,\frac{\norm{x-x'}_2}{\hn}
        \Biggr\}
        \le
        Cc'\dn\hn^{-s_b}\norm{x-x'}_2^{s_b-k_{s_b}}
        .
    \end{equation*}
    This proves the bounds \eqref{eq:dirlip} for $g_{\dn}$, and hence for $e_0g_{\dn}$ when $e_0$ is constant.
    In the remaining case, $R_\ast$ is a fixed polynomial and, by the condition stated after Assumption~\ref{ass:overlap}, $R_\ast e_0$ has an extension whose derivatives through order $k_{s_b}$ are bounded and whose derivatives of order $k_{s_b}$ are H\"older continuous with exponent $s_b-k_{s_b}$.
    The product rule extends the bounds to $R_\ast g_{\dn}$ and $e_0R_\ast g_{\dn}$, where the increments of the derivatives of order $k_{s_b}$ of the fixed factors contribute at most $Cc'\dn\hn^{-k_{s_b}}\norm{x-x'}_2^{s_b-k_{s_b}}$.
\end{proof}

\subsubsection{Fit on a general region}
The bounds of this part are derived for the class $\cT_m(\epsilon_D,\epsilon_E)$ of \eqref{eq:relax}, with $\bar{\delta}=\dn+\epsilon_m$, because Section~\ref{proof:sensitivity} uses them in this form.
The exact model corresponds to $m=\infty$ and $\epsilon_D=\epsilon_E=0$, for which $\bar{\delta}=\dn$.
The estimator fits a polynomial with geometrically decreasing Chebyshev coefficients to the local moments of Lemma~\ref{lem:localtests} at several radii.
Put $M_N=\lceil\log(B/\dn)/\log\rho\rceil$, and let $\cQ_N$ be the set of real polynomials $P$ of degree less than $M_N$ such that $|c_{\bnu}(P)|\le2^{d+1}B\rho^{-|\bnu|}$ for all $\bnu$.
For each radius $\varrho=2^{-i}$ with $0\le i\le\lceil\log_2N\rceil$, cover $J$ by at most $C\varrho^{-d}$ Euclidean balls of radius $\varrho$.
To each center $x$ of this cover we associate the set $\cN=D\cap\ball(x,2\varrho)$ if $e$ is known, and the union $\cN$ of all cells that intersect $\ball(x,2\varrho)$ if $e$ is unknown.
Let $\cB_\varrho$ be the collection of these sets, so that $|\cB_\varrho|\le C\varrho^{-d}$.
Here and below, $\max_{\varrho,\cN}$ denotes the maximum over these radii $\varrho$ and over the sets $\cN\in\cB_\varrho$.
With the residual moment $\hat{\Delta}_{\cN}(P)=\hat{\Gamma}_{\cN}(Y-AP(X))$, let $\hat{P}$ be an element of $\cQ_N$ such that
\begin{equation}
\label{eq:genfit}
    \max_{\varrho,\cN}\varrho^d|\hat{\Delta}_{\cN}(\hat{P})|
    \le
    \inf_{P\in\cQ_N}\max_{\varrho,\cN}\varrho^d|\hat{\Delta}_{\cN}(P)|
    +\dn
    .
\end{equation}
For measurability, we take the first such element in a fixed enumeration of a countable dense subset of $\cQ_N$.
The fit uses the first $N$ observations, and for a region $H$, the mean of $\tau$ over $H$ is estimated by the average $\pr[\1_H\hat{P}]$ over the last $N$ observations.
Neither $\hat{P}$ nor this average depends on $m$, $\epsilon_D$, or $\epsilon_E$.

The analysis compares $\hat{P}$ with an approximation of the function $g$ in \eqref{eq:relax}.
For $\bar{\delta}<B$, put $\bar{M}=\lceil\log(B/\bar{\delta})/\log\rho\rceil$, so that $B\rho^{-\bar{M}}\le\bar{\delta}$ and, since $\bar{\delta}\ge\max\{\dn,B\rho^{-m}\}$, also $1\le\bar{M}\le\min\{m,M_N\}$.
Let $\bar{P}$ be a best uniform approximation of $g$ on $J$ among the polynomials of degree less than $\bar{M}$, let $\tilde{P}=\sum_{\bnu:\,|\bnu|<2\bar{M}}c_{\bnu}(\hat{P})T_{\bnu}$ be the truncation of $\hat{P}$, and put $\hat{g}=\tilde{P}-\bar{P}$.
Let $\bar{\varrho}$ be the radius of the form $2^{-i}$ with $\cL(\bar{\delta})^{-\ell_4}/2<\bar{\varrho}\le\cL(\bar{\delta})^{-\ell_4}$, where $\ell_4$ is the constant of Lemma~\ref{lem:sign}.
The degree $\bar{M}$ and the radius $\bar{\varrho}$ enter only the analysis.
The following lemma bounds the error of the fit on $D$.

\begin{lemma}[Fit on a general region]
\label{lem:genfit}
    Suppose that the fixed-gap conditions of Proposition~\ref{thm:general}(a) hold with the effect class $\cT_m(\epsilon_D,\epsilon_E)$.
    Then, for all sufficiently small $\bar{\delta}$,
    \begin{equation}
    \label{eq:genlocal}
        |\hat{g}|_{\cE}
        \le
        C\cL(\bar{\delta})^d
        ,\quad
        |\hat{P}-\tilde{P}|_J+|\tau-\bar{P}|_D
        \le
        C\bar{\delta}
        ,\quad
        \bigl\{
            \EE_\xi[|\hat{g}|_D^2]
        \bigr\}^{1/2}
        \le
        C\bar{\delta}\cL(\bar{\delta})^C
        .
    \end{equation}
\end{lemma}

\begin{proof}[Proof of Lemma~\ref{lem:genfit}]
    \emph{Step 1. The approximation $\bar{P}$ and the truncation.}
    Since $\bar{M}\le m$, \eqref{eq:relax} gives $|g-\bar{P}|_J=E_{\bar{M}}(g)\le B\rho^{-\bar{M}}\le\bar{\delta}$, and therefore
    \begin{equation*}
        |\tau-\bar{P}|_D
        \le
        |\tau-g|_D+|g-\bar{P}|_J
        \le
        \epsilon_D+\bar{\delta}
        \le
        2\bar{\delta}
        .
    \end{equation*}
    For $|\bnu|<\bar{M}$, the first bound in \eqref{eq:chebcoef} and the triangle inequality give
    \begin{equation*}
        |c_{\bnu}(\bar{P})|
        \le
        2^d\bigl\{
            E_{|\bnu|}(g)+|g-\bar{P}|_J
        \bigr\}
        \le
        2^d\bigl(
            B\rho^{-|\bnu|}+B\rho^{-\bar{M}}
        \bigr)
        \le
        2^{d+1}B\rho^{-|\bnu|}
        ,
    \end{equation*}
    so that $\bar{P}\in\cQ_N$.
    The coefficient bounds in $\cQ_N$ and $|T_{\bnu}|_J\le1$ give
    \begin{equation*}
        |\hat{P}-\tilde{P}|_J
        \le
        2^{d+1}B\sum_{j=2\bar{M}}^{\infty}\binom{j+d-1}{d-1}\rho^{-j}
        \le
        CB\rho^{-\bar{M}}
        \le
        C\bar{\delta}
        ,
    \end{equation*}
    which proves the second bound in \eqref{eq:genlocal}.
    The polynomial $\hat{g}$ has at most $(2\bar{M})^d$ nonzero coefficients, each bounded by $2^{d+2}B\rho^{-|\bnu|}$, and the third bound in \eqref{eq:chebcoef} yields $|\hat{g}|_{\cE}\le C\bar{M}^d\le C\cL(\bar{\delta})^d$.

    \emph{Step 2. Fluctuations of the moments.}
    Let
    \begin{equation*}
        \hat{\varepsilon}
        =
        \max_{\varrho,\cN}\varrho^d\sup_{P\in\cQ_N}
        \bigl|
            \hat{\Delta}_{\cN}(P)-\EE_\xi[\hat{\Delta}_{\cN}(P)]
        \bigr|
        .
    \end{equation*}
    By linearity, $\hat{\Delta}_{\cN}(P)=\hat{\Gamma}_{\cN}(Y)-\sum_{\bnu:\,|\bnu|<M_N}c_{\bnu}(P)\hat{\Gamma}_{\cN}(AT_{\bnu}(X))$.
    Since $|T_{\bnu}|_D\le1$, the triangle inequality in $L^2$ and the variance bounds in \eqref{eq:genmoment} give, for every set $\cN$,
    \begin{equation*}
        \Bigl\{
            \EE_\xi\Bigl[
                \sup_{P\in\cQ_N}
                \Bigl|
                    \hat{\Delta}_{\cN}(P)-\EE_\xi[\hat{\Delta}_{\cN}(P)]
                \Bigr|^2
            \Bigr]
        \Bigr\}^{1/2}
        \le
        C\dn\Biggl(
            1+2^{d+1}B\sum_{\bnu:\,|\bnu|<M_N}\rho^{-|\bnu|}
        \Biggr)
        \le
        C\dn
        .
    \end{equation*}
    Bounding the maximum of the squares by their sum, we obtain
    \begin{equation}
    \label{eq:genfluct}
        \EE_\xi[\hat{\varepsilon}^2]
        \le
        C\dn^2\sum_{i=0}^{\lceil\log_2N\rceil}2^{-2id}|\cB_{2^{-i}}|
        \le
        C\dn^2\sum_{i=0}^{\infty}2^{-id}
        \le
        C\dn^2
        .
    \end{equation}

    \emph{Step 3. Comparison with $\bar{P}$.}
    For a deterministic polynomial $P$, linearity and \eqref{eq:genmoment} give
    \begin{equation*}
        \EE_\xi[\hat{\Delta}_{\cN}(P)]
        =
        \EE_\xi[\hat{\Gamma}_{\cN}(Y-A\tau(X))]+\Gamma_{\cN}(\tau-P)
        ,\quad
        |\EE_\xi[\hat{\Delta}_{\cN}(\bar{P})]|
        \le
        C\dn+C|\tau-\bar{P}|_D
        \le
        C\bar{\delta}
        .
    \end{equation*}
    Hence, with the deterministic functional $\Gamma_{\cN}$ evaluated at the realized polynomial, for every radius $\varrho$ and every $\cN\in\cB_\varrho$,
    \begin{equation*}
        \begin{split}
            \varrho^d|\Gamma_{\cN}(\hat{P}-\bar{P})|
            &\le
            \varrho^d|\EE_\xi[\hat{\Delta}_{\cN}(\bar{P})]|
            +\varrho^d|\hat{\Delta}_{\cN}(\hat{P})|
            +\hat{\varepsilon}
            \\
            &\le
            C\bar{\delta}
            +\max_{\varrho,\cN}\varrho^d|\hat{\Delta}_{\cN}(\bar{P})|
            +\dn+\hat{\varepsilon}
            \\
            &\le
            C\bar{\delta}+\dn+2\hat{\varepsilon}
            ,
        \end{split}
    \end{equation*}
    where the first line uses the definition of $\hat{\varepsilon}$, the second \eqref{eq:genfit} with $P=\bar{P}$, and the third the definition of $\hat{\varepsilon}$ and the bound on the mean at $\bar{P}$.
    Since $|\Gamma_{\cN}(\hat{P}-\tilde{P})|\le C|\hat{P}-\tilde{P}|_J\le C\bar{\delta}$ by \eqref{eq:genmoment} and Step 1, we conclude that
    \begin{equation}
    \label{eq:gencontrast}
        \max_{\varrho,\cN}\varrho^d|\Gamma_{\cN}(\hat{g})|
        \le
        C\bar{\delta}+2\hat{\varepsilon}
        .
    \end{equation}

    \emph{Step 4. A comparison near a maximizer.}
    Suppose that $|\hat{g}|_D\ge\bar{\delta}$, and let $x_\ast$ be a maximizer of $|\hat{g}|$ on $D$.
    Since $\bar{\delta}\ge\dn\ge N^{-1/2}$, the radius $\bar{\varrho}$ is at least $c(1+\log N)^{-\ell_4}$, so that it is one of the radii of the fit and $\hn=o(\bar{\varrho})$.
    Choose $\cN\in\cB_{\bar{\varrho}}$ whose center is within $\bar{\varrho}$ of $x_\ast$.
    Since the cells have diameter at most $2\hn$,
    \begin{equation*}
        D\cap\ball(x_\ast,\bar{\varrho})
        \subseteq
        \cN
        \subseteq
        D\cap\ball(x_\ast,4\bar{\varrho})
        .
    \end{equation*}
    By Step 1 and Lemma~\ref{lem:sign}, \eqref{eq:signball} holds for $P=\hat{g}$ and $\delta=\bar{\delta}$, so that $\hat{g}$ has a constant sign on $\cN$ and $|\hat{g}|\ge|\hat{g}|_D/2$ there.
    We therefore obtain
    \begin{equation*}
        \begin{split}
            |\Gamma_{\cN}(\hat{g})|
            &\ge
            |\hat{g}|_D\Biggl(
                c\int_{D\cap\ball(x_\ast,\bar{\varrho})}v^2\,\dd F-C\hn^{\min\{1,s_e\}}
            \Biggr)
            \\
            &\ge
            |\hat{g}|_D\bigl(
                c\,\bar{\varrho}^{d+\gamma}-C\hn^{\min\{1,s_e\}}
            \bigr)
            \\
            &\ge
            c\,|\hat{g}|_D\,\bar{\varrho}^{d+\gamma}
            ,
        \end{split}
    \end{equation*}
    where the first line follows from \eqref{eq:genpower}, the second from \eqref{eq:thickness}, and the third from the fact that $\hn$ decreases polynomially in $N$ whereas $\bar{\varrho}$ decreases logarithmically.
    Combining this bound with \eqref{eq:gencontrast} at the radius $\bar{\varrho}$, and noting that the resulting inequality is trivial when $|\hat{g}|_D<\bar{\delta}$, we find
    \begin{equation*}
        |\hat{g}|_D
        \le
        C\bar{\varrho}^{-2d-\gamma}(\bar{\delta}+\hat{\varepsilon})
        \le
        C\cL(\bar{\delta})^{\ell_4(2d+\gamma)}(\bar{\delta}+\hat{\varepsilon})
        .
    \end{equation*}
    Taking second moments and using \eqref{eq:genfluct} proves the third bound in \eqref{eq:genlocal}.
\end{proof}

\subsubsection{Completion of the proof}
Part (a) follows from Lemmas~\ref{lem:genlfe} and~\ref{lem:genfit}.

\begin{proof}[Proof of Proposition~\ref{thm:general}(a)]
    \emph{Step 1. Upper bound.}
    Let $H\in\{J,E\}$ and $\tau\in\cT_m(\epsilon_D,\epsilon_E)$, and decompose
    \begin{equation*}
        \pr[\1_H\hat{P}]-\theta_H
        =
        (\pr-F)[\1_H\hat{P}]
        +F[\1_H(\hat{P}-\tilde{P})]
        +F[\1_H\hat{g}]
        +F[\1_H(\bar{P}-g)]
        +F[\1_H(g-\tau)]
        .
    \end{equation*}
    The coefficient bounds give $|\hat{P}|_J\le C$, so that the first term has conditional mean zero and conditional variance at most $C/N$ given the first half of the sample.
    The second and the fourth terms are at most $C\bar{\delta}$ by \eqref{eq:genlocal} and its proof, and the last term is at most $\epsilon_D+F(E)\epsilon_E\le\bar{\delta}+F(E)\epsilon_E$ by \eqref{eq:relax}.
    For the third term, the polynomial $\hat{g}$ divided by $2C\cL(\bar{\delta})^d$, with $C$ as in \eqref{eq:genlocal}, is admissible in \eqref{eq:vartheta} unless it vanishes on $D$, in which case it vanishes identically because $D$ has positive volume.
    The definition of $\vartheta$ therefore gives
    \begin{equation*}
        |F[\1_H\hat{g}]|
        \le
        |\hat{g}|_{\cX}
        \le
        \bigl\{
            2C\cL(\bar{\delta})^d
        \bigr\}^{1-\vartheta}|\hat{g}|_D^{\vartheta}
        .
    \end{equation*}
    Combining these bounds with $N^{-1/2}\le\dn$, Jensen's inequality and \eqref{eq:genlocal}, we obtain, for all sufficiently small $\bar{\delta}$,
    \begin{equation}
    \label{eq:genupper}
        \begin{split}
            \bigl\{
                \EE_\xi[(\pr[\1_H\hat{P}]-\theta_H)^2]
            \bigr\}^{1/2}
            &\le
            C\bar{\delta}+F(E)\epsilon_E
            +C\cL(\bar{\delta})^{d(1-\vartheta)}
            \bigl\{
                \EE_\xi[|\hat{g}|_D^2]
            \bigr\}^{\vartheta/2}
            \\
            &\le
            C\bar{\delta}^{\vartheta}\cL(\bar{\delta})^C+F(E)\epsilon_E
            .
        \end{split}
    \end{equation}
    In the exact model, this is the upper bound $N^{-\alpha\vartheta+o(1)}$ in \eqref{eq:generalrate}, for $\theta$ and for $\theta_E$.

    \emph{Step 2. Lower bound for $D\subsetneq\cX$.}
    Let $\varepsilon>0$, let $c_1$ be the constant of Lemma~\ref{lem:mixture}, and let $C$ be the constant in \eqref{eq:genlfe}, which does not depend on $c'$.
    Fix $0<c'\le\min\{1/8,c_1\}$ with $Cc'\le\min\{B,1/8,c_1\}$, let $g_{\dn}$ be the polynomial of Lemma~\ref{lem:genlfe} for this $c'$, and put $\tau_1=R_\ast g_{\dn}$.
    Since $E_j(R_\ast g)\le|R_\ast|_JE_{\max\{j-\deg R_\ast,0\}}(g)$ for every continuous $g$ and $|R_\ast|_J\le\rho^{-\deg R_\ast}$, \eqref{eq:genlfe} gives
    \begin{equation*}
        E_j(\tau_1)
        \le
        Cc'\rho^{-j}
        \quad(j\ge0)
        ,\quad
        |\tau_1|_J
        \le
        Cc'
        ,\quad
        |\tau_1|_D
        \le
        c'\dn
        .
    \end{equation*}
    By the choice of $c'$, the function $\tau_1$ therefore belongs to $\cT(B,\rho)$ and satisfies \eqref{eq:dirsize} and, when required, \eqref{eq:dirlip} with the constant $c_1$.
    That lemma provides mixtures $\QQ_0$ and $\QQ_1$ with effects $0$ and $\tau_1$ and $\TV(\QQ_0,\QQ_1)\le1/2$.
    Since $\tau_1\ge0$, Lemma~\ref{lem:testing} and \eqref{eq:genlfe} yield, for $H\in\{J,E\}$,
    \begin{equation*}
        \risk_N(\theta_H)
        \ge
        \frac{F[\1_H\tau_1]}{4}
        \ge
        \frac{F[\1_ER_\ast g_{\dn}]}{4}
        \ge
        c_\varepsilon\dn^{\vartheta_\varepsilon}
        \ge
        c_\varepsilon N^{-\alpha(\vartheta+\varepsilon)}
        .
    \end{equation*}
    Letting $\varepsilon\downarrow0$ and combining with Step 1 proves \eqref{eq:generalrate} for $\theta$ and for $\theta_E$.

    \emph{Step 3. The case $D=\cX$ and the range of the exponent.}
    If $D=\cX$, then $\vartheta=1$ by Lemma~\ref{lem:sign}, and Step 1 gives the upper bound $N^{-\alpha+o(1)}$.
    The effect $\tau_1=c'\dn R_\ast$ belongs to $\cT(B,\rho)$ and satisfies \eqref{eq:dirsize} and \eqref{eq:dirlip} for small $c'$, because $R_\ast$ and $R_\ast e_0$ have bounded derivatives of the required orders.
    Since $FR_\ast>0$, Lemmas~\ref{lem:mixture} and~\ref{lem:testing} give $\risk_N(\theta)\ge c\,\dn$.
    The assertions on the range of $\vartheta(D,\cX)$ are contained in Lemma~\ref{lem:sign}.
\end{proof}

In part (b), the two contributions in \eqref{eq:targets} may use different sources of information, and the lower bound must allow every estimator to use both.
The upper bounds combine the fit of Lemma~\ref{lem:genfit} on each region with the direct comparison of Lemma~\ref{lem:direct}, and the lower bounds use Lemmas~\ref{lem:raretest} and~\ref{lem:rarepoly}.

\begin{proof}[Proof of Proposition~\ref{thm:general}(b)]
    \emph{Step 1. Estimation from $D$.}
    Replace the treatment and the outcome with zero for every subject with $X\in E$.
    The resulting observations follow the fixed-gap model with overlap region $D$ and the same CATE, because on $E$, they agree with the potential outcomes $Y(0)=0$ and $Y(1)=\tau(X)$ under the deterministic treatment $A=0$.
    Since $\cX=J$, the bound \eqref{eq:genupper} in the exact model gives an estimator of $\theta_E$ with RMSE at most $CN^{-\alpha\vartheta_D}(1+\log N)^C$.
    For $\theta_D$, we average the same fit over $D$.
    With the notation of Lemma~\ref{lem:genfit} and $\bar{\delta}=\dn$,
    \begin{equation*}
        \begin{split}
            |\pr[\1_D\hat{P}]-\theta_D|
            &\le
            |(\pr-F)[\1_D\hat{P}]|
            +|\hat{P}-\tilde{P}|_J+|\hat{g}|_D+|\bar{P}-\tau|_D
            \\
            &\le
            |(\pr-F)[\1_D\hat{P}]|+C\dn+|\hat{g}|_D
            ,
        \end{split}
    \end{equation*}
    and \eqref{eq:genlocal} bounds the RMSE of $\pr[\1_D\hat{P}]$ by $C\dn(1+\log N)^C$.
    When $F$ is not supplied, Proposition~\ref{thm:density} gives the same bounds under its conditions.

    \emph{Step 2. Direct comparison on $E$.}
    The proof of Lemma~\ref{lem:direct} uses only the constant treatment probability $q_N$ on $E$ and the bounds on the outcomes there, and therefore applies to the present regions.
    For $r>0$, the estimator $\hat{\theta}_{\1_E}$ of \eqref{eq:weightedmeans} with $w=\1_E$ satisfies
    \begin{equation*}
        \bigl\{
            \EE_\xi[(\hat{\theta}_{\1_E}-\theta_E)^2]
        \bigr\}^{1/2}
        \lesssim
        (Nq_N)^{-1/2}+N^{-1/2}
        \lesssim
        N^{-r}
        ,
    \end{equation*}
    as in the proof of \eqref{ub:powers}.
    For $r=0$, the estimator zero has the same property.

    \emph{Step 3. Extrapolation from $E$ to $D$.}
    We reduce to a fixed-gap model in which the roles of the two regions are exchanged.
    Let $N'=\lfloor\min\{N_{E,0},N_{E,1}\}/2\rfloor$, where $N_{E,j}$ is the number of subjects in the second half of the sample with $X\in E$ and $A=j$.
    For $1\le i\le2N'$, form a record from the covariate $X_i$ of the first half as follows.
    If $X_i\in D$, the record consists of $X_i$ with treatment and outcome equal to zero.
    If $X_i\in E$, draw an independent fair coin with values in $\{0,1\}$, and let the record be the first observation of the second half with covariate in $E$ and treatment equal to the value of the coin that has not yet been used.
    At most $2N'$ observations are taken from each group, so that the records use distinct observations.
    Because the treatment probability is constant on $E$, both groups have covariate distribution $F(\cdot\mid E)$.
    Conditionally on $N_{E,0}$ and $N_{E,1}$, the $2N'$ records are therefore independent with covariate distribution $F$, and they follow a fixed-gap model with the same CATE, known propensity score equal to $1/2$ on $E$ and to zero on $D$, and overlap region $\overline{E}$ up to a null set.
    On $D$, this model uses the potential outcomes $Y(0)=0$ and $Y(1)=\tau(X)$.

    Assumptions~\ref{ass:mass} and~\ref{ass:overlap}(i) hold for this model by the conditions of Section~\ref{sec:general}, and $\vartheta(\overline{E},J)=\vartheta_E$.
    Applying the estimator of Step 1 of the proof of Proposition~\ref{thm:general}(a) to the records, with $N'$ in place of $N$ and a known propensity score, we obtain an estimator of $\theta$ whose conditional RMSE is at most $C(N')^{-\vartheta_E/2}(1+\log N')^C$ by \eqref{eq:genupper}.
    We clip this estimator at $B$ and set it to zero if $N'=0$.
    By \eqref{eq:rareprob}, both counts have binomial distributions with means of order at least $N^{2r}$, and Chebyshev's inequality gives $\PP_\xi(N'<cN^{2r})\lesssim N^{-2r}$ for a small constant $c>0$.
    The unconditional RMSE is therefore at most $CN^{-r\vartheta_E}(1+\log N)^C$.
    By Jensen's inequality, averaging over the coins given the data does not increase the mean squared error.
    Subtracting $\hat{\theta}_{\1_E}$ gives an estimator of $\theta_D$ with the same bound, because $N^{-r}\le N^{-r\vartheta_E}$.

    \emph{Step 4. Upper bounds.}
    Choosing the better of the two estimators for each contribution, we obtain
    \begin{equation*}
        \begin{split}
            \risk_N^{(r)}(\theta_D)
            &\lesssim
            \min\{N^{-\alpha},N^{-r\vartheta_E}\}(1+\log N)^C
            ,
            \\
            \risk_N^{(r)}(\theta_E)
            &\lesssim
            \min\{N^{-r},N^{-\alpha\vartheta_D}(1+\log N)^C\}
            .
        \end{split}
    \end{equation*}
    These are the upper bounds in \eqref{eq:rareexp} for $\theta_D$ and $\theta_E$, and adding the two estimators gives the upper bound for $\theta$.

    \emph{Step 5. Lower bounds.}
    Let $H$ be the region with the larger direct exponent $\bar{r}=\max\{\alpha,r\}$ and $H'$ the other region, with direct exponent $\underline{r}=\min\{\alpha,r\}$, breaking ties arbitrarily.
    Then $\nu_H=\bar{r}$ and $\nu_{H'}=\max\{\underline{r},\bar{r}\vartheta_H\}=\min\{\nu_D,\nu_E\}$.
    The constant effect $g_N=cN^{-\bar{r}}$ satisfies \eqref{eq:dirsize} and, when required, \eqref{eq:dirlip} for small $c$.
    Since $\sqrt{Nq_N}\lesssim N^r$, the right-hand side of \eqref{eq:raretv} is at most $3/4$ for sufficiently small $c$.
    Lemma~\ref{lem:testing} therefore gives a lower bound of order $N^{-\bar{r}}$ for $\theta_D$, $\theta_E$, and $\theta$, which proves all the lower bounds if $\bar{r}=\underline{r}$ and the lower bound for $\theta_H$ in general.

    For $\bar{r}>\underline{r}$, fix $r'$ with $\bar{r}\vartheta_H<r'<\bar{r}$ and $r'\ge\underline{r}$.
    Take $g_N=c\,\tilde{g}_N$, where $\tilde{g}_N$ is the polynomial of Lemma~\ref{lem:rarepoly} for the exponents $r'$ and $r''=\bar{r}$.
    The bounds of that lemma on $J$ and on the neighborhood $\cN$ of $\overline{H}$ give
    \begin{equation*}
        |g_N|_D
        \lesssim
        cN^{-\alpha}
        ,\quad
        N^r\norm{\1_Eg_N}_F
        \lesssim
        c
        ,\quad
        Fg_N
        \ge
        F[\1_{H'}g_N]
        \gtrsim
        cN^{-r'}
        .
    \end{equation*}
    In particular, \eqref{eq:dirsize} holds for small $c$.
    When \eqref{eq:dirlip} is required, recall that $e_0=1/2$.
    If $H=D$, Cauchy's estimates on $\cN$ bound all derivatives of any fixed order by $O(cN^{-\bar{r}-\varepsilon})$ on $D_{2\hn}$ for large $N$.
    If $H'=D$, then $r'\ge\alpha$ and repeated applications of Markov's polynomial inequality on $J$ give
    \begin{equation*}
        |\partial^{\bnu}g_N|_J
        \lesssim
        cN^{-r'}(1+\log N)^{2|\bnu|}
        \lesssim
        c\,\dn\hn^{-|\bnu|}
        ,\quad
        0\le|\bnu|\le\lceil s_b\rceil
        .
    \end{equation*}
    In either case, for $x,x'\in D_{\hn}$ and $|\bnu|=k_{s_b}$,
    \begin{equation*}
        |\partial^{\bnu}g_N(x)-\partial^{\bnu}g_N(x')|
        \lesssim
        c\,\dn\hn^{-|\bnu|}\min\Biggl\{
            1,\frac{\norm{x-x'}_2}{\hn}
        \Biggr\}
        ,
    \end{equation*}
    as in Step 3 of the proof of Lemma~\ref{lem:genlfe}.
    This verifies \eqref{eq:dirlip} after decreasing $c$.
    Lemmas~\ref{lem:raretest} and~\ref{lem:testing} now give lower bounds of order $N^{-r'}$ for $\theta_{H'}$ and $\theta$.
    Taking $r'$ arbitrarily close to $\max\{\underline{r},\bar{r}\vartheta_H\}$ proves \eqref{eq:rareexp}.
    If $\underline{r}>\bar{r}\vartheta_H$, the choice $r'=\underline{r}$ gives the bound without a logarithmic loss.
\end{proof}

\begin{remark}[Local comparisons at a logarithmic radius]
\label{rem:genfit}
    The estimator controls the supremum of the fitted error on $D$ through a single comparison near a maximizer, without a lower bound on $v$ at any given point.
    The radius $\bar{\varrho}$ at which Lemma~\ref{lem:sign} guarantees a constant sign is a power of $1/\cL(\bar{\delta})$, so that the loss $\bar{\varrho}^{-2d-\gamma}$ affects only the logarithmic factor.
    Since $\bar{\varrho}$ depends on the unknown tolerances, the fit uses all dyadic radii simultaneously, and the weights $\varrho^d$ make the sum in \eqref{eq:genfluct} converge.
\end{remark}

\subsection{Proof of Proposition~\ref{thm:rate} and of Corollary~\ref{cor:explicit}}
\label{proof:rate}
The upper bounds follow from Lemma~\ref{lem:upper}, which bounds the risk of the estimator in the single-interval convention over the class $\cT_m(\epsilon_D,\epsilon_E)$, and the lower bounds combine the effect of Lemma~\ref{lem:direction} with the mixtures of Lemma~\ref{lem:mixture}.

\subsubsection{Risk of the estimator}
The estimator of $\theta_H$ for $H\in\{J,E\}$ is the estimator \eqref{eq:thetahat}, formed with the weighted moments of Section~\ref{proof:dir}, with either choice of degree, and with the weights for limited overlap.
The degree is $M=j_{\dn}$ and $\phi$ is the basis of $\cP_M$ of Section~\ref{proof:dir}.
The matrix $\hat{G}$ and the vector $\hat{\Gamma}(\phi,Y)$ in \eqref{eq:normal} are formed on the first half of the sample.
They use the moment \eqref{eq:knownmoment} if $e$ is known, \eqref{eq:pairmoment} if $e$ is unknown and $\max\{s_b,s_e\}\le1$, \eqref{eq:tuplemoment} if $e$ is unknown, $\max\{s_b,s_e\}>1$, and $S\ge d/2$, and \eqref{eq:projectmoment} if $e$ is unknown, $\max\{s_b,s_e\}>1$, $S<d/2$, and $F|_D$ is supplied.
When $F|_D$ is not supplied in the last case, they use the moment \eqref{eq:densitymoment} under \eqref{eq:thirdcondition} or \eqref{eq:densitydiff} under \eqref{eq:diffcondition}.
Let $\hat{\coef}$ be the coefficient estimator of Section~\ref{proof:dir}, and let $\bar{\phi}_H$ be computed from $O_{N+1},\ldots,O_{2N}$ by \eqref{eq:phibar}.
With the constant $C_\ast$ of Section~\ref{proof:integrate} in the corresponding convention, the estimator is
\begin{equation}
\label{eq:estimateS}
    \hat{\theta}_H
    =
    \Biggl[
        \sum_{j=0}^{M}
        \bigl[
            \bar{\phi}_{H,[j]}^\top\hat{\coef}_{[j]}
        \bigr]_{C_\ast\omega_j\norm{\bar{\phi}_{H,[j]}}_2}
    \Biggr]_{2B}
    ,\quad
    H\in\{J,E\}
    .
\end{equation}
It is set to zero if $\dn\ge B$ or if the sample is too small to form the required tuples.
The estimator uses $B$, $\rho$, $D$, the propensity score $e$ or the indices $s_b$ and $s_e$, and the locations and orders of any zeros in \eqref{eq:powerzero} or \eqref{eq:boxzero}.
For $H=D$, let $\hat{\theta}_D=[\bar{\phi}_D^\top\hat{\coef}]_{2B}$ with $\bar{\phi}_D$ defined by \eqref{eq:phibar}.
The single-interval convention yields the following bound for arbitrary distributions outside $D$.

\begin{lemma}[Risk of the estimator]
\label{lem:upper}
    Suppose that Assumption~\ref{ass:interval} holds, together with Assumption~\ref{ass:nuisance} if the propensity score is unknown.
    There is a constant $\delta_0>0$ such that, for $H\in\{J,E\}$ and uniformly over $N$, $m$, $\epsilon_D$, and $\epsilon_E$ with $\bar{\delta}\le\delta_0$ and over $\tau\in\cT_m(\epsilon_D,\epsilon_E)$,
    \begin{equation}
    \label{eq:upperbound}
        \bigl\{
            \EE_\xi\bigl[
                (\hat{\theta}_H-\theta_H)^2
            \bigr]
        \bigr\}^{1/2}
        \le
        C\bigl\{
            \Psi(\bar{\delta})+F(E)\,\epsilon_E
        \bigr\}
        .
    \end{equation}
    Under Assumption~\ref{ass:overlap}(i) and for $\tau\in\cT(B,\rho)$, moreover, $\{\EE_\xi[(\hat{\theta}_D-\theta_D)^2]\}^{1/2}\le C\dn$.
\end{lemma}

\begin{proof}[Proof of Lemma~\ref{lem:upper}]
    Let $H\in\{J,E\}$ and write $\hat{\theta}_{H,[j]}$ for the clipped term of index $j$ in \eqref{eq:estimateS}.
    Since $\theta_H=F[\1_H\tau]$ and $|\theta_H|\le2B$, the final clipping does not increase the error, and we decompose
    \begin{equation}
    \label{eq:errordecomp}
        \begin{split}
            \sum_{j=0}^{M}\hat{\theta}_{H,[j]}-\theta_H
            &=
            \sum_{j=0}^{M}\bigl\{
                \hat{\theta}_{H,[j]}-\bar{\phi}_{H,[j]}^\top\coef_{M,[j]}
            \bigr\}
            +\bigl\{
                \bar{\phi}_H^\top\coef_M-F[\1_H\,Q_M\circ Z]
            \bigr\}
            \\
            &\quad
            +F[\1_H\,(Q_M-\tilde{g})\circ Z]
            +F[\1_H\,(P_m-\tau)]
            ,
        \end{split}
    \end{equation}
    where we used that $\tilde{g}\circ Z=P_m$ on $J$.

    \emph{Clipped terms.}
    The basis polynomials with indices in $[j]$ are orthogonal to $\cP_{j-1}$ in $L^2(\varpi^2\,\dd U)$, so that $\coef_{M,[j]}$ is also the vector of the corresponding coefficients of $Q_M-Q_{j-1}$.
    Since $0\le\varpi\le1$ on $J$ and $Q_M-Q_{j-1}$ is the projection of $\tilde{g}-Q_{j-1}$ onto $\cP_M$ in $L^2(U)$, Lemma~\ref{lem:transfer} gives
    \begin{equation*}
        \norm{\coef_{M,[j]}}_2
        \le
        \norm{\varpi(Q_M-Q_{j-1})}_U
        \le
        \norm{\tilde{g}-Q_{j-1}}_U
        \le
        C_\ast\omega_j
        .
    \end{equation*}
    Hence $\bar{\phi}_{H,[j]}^\top\coef_{M,[j]}$ lies in the clipping interval of index $j$.
    Clipping therefore does not increase the distance to this value, and it bounds this distance by $2C_\ast\omega_j\norm{\bar{\phi}_{H,[j]}}_2$.
    Since the two halves of the sample are independent, \eqref{eq:directionalgen} applies conditionally on the second half in the direction that equals $\bar{\phi}_{H,[j]}$ on the coordinates in $[j]$ and zero elsewhere.
    Combining the two bounds, we obtain
    \begin{equation}
    \label{eq:blockerror}
        \bigl\{
            \EE_\xi\bigl[
                \1_{\cG}\bigl(
                    \hat{\theta}_{H,[j]}-\bar{\phi}_{H,[j]}^\top\coef_{M,[j]}
                \bigr)^2
            \bigr]
        \bigr\}^{1/2}
        \le
        C\min\{\bar{\delta},\omega_j\}
        \bigl\{
            \EE_\xi\bigl[
                \norm{\bar{\phi}_{H,[j]}}_2^2
            \bigr]
        \bigr\}^{1/2}
        .
    \end{equation}
    The norm of $\EE_\xi[\bar{\phi}_{H,[j]}]$ is the supremum of $|F[\1_H\,P_{\dir}\circ Z]|$ over the unit vectors $\dir$ supported on $[j]$, which is at most $CF[\Lz^{j}]$ by \eqref{eq:envelope}.
    Each coordinate of $\bar{\phi}_{H,[j]}$ is an average of $N$ independent variables bounded by $C(1+M)^{C}\bar{\lambda}^{j}$ by Lemma~\ref{lem:growth}(i).
    Hence
    \begin{equation}
    \label{eq:phinorm}
        \bigl\{
            \EE_\xi\bigl[
                \norm{\bar{\phi}_{H,[j]}}_2^2
            \bigr]
        \bigr\}^{1/2}
        \le
        C\,F[\Lz^{j}]+C(1+M)^{C}N^{-1/2}\bar{\lambda}^{M}
        \le
        C\,F[\Lz^{j}]
        ,
    \end{equation}
    because $F[\Lz^{j}]\ge1$ and, by \eqref{eq:jdelta}, $\bar{\lambda}^{M}\le C(\log N)^{C}N^{\alpha\log\bar{\lambda}/\log\lambda}$ with $\alpha\le1/2$ and $\bar{\lambda}<\lambda$.

    \emph{Remaining terms.}
    The second term of \eqref{eq:errordecomp} is a centered average of $N$ independent variables bounded by $|Q_M|_{Z(J)}\le C$, so that its root mean squared value is at most $CN^{-1/2}$.
    By Lemma~\ref{lem:growth}(ii) and (iii), and since $\omega_j<\dn\le\bar{\delta}$ for $j>M$,
    \begin{equation*}
        \bigl|
            F[\1_H\,(Q_M-\tilde{g})\circ Z]
        \bigr|
        \le
        \sum_{j=M+1}^{\infty}F\bigl[
            |(Q_j-Q_{j-1})\circ Z|
        \bigr]
        \le
        C\sum_{j=M+1}^{\infty}\min\{\bar{\delta},\omega_j\}\,F[\Lz^{j}]
        .
    \end{equation*}
    Finally, $|P_m-\tau|\le B\rho^{-m}+\epsilon_D$ on $D$ and $|P_m-\tau|\le B\rho^{-m}+\epsilon_E$ on $E$, so that the last term of \eqref{eq:errordecomp} is at most $\epsilon_m+F(E)\,\epsilon_E$.

    \emph{Conclusion.}
    On $\cG^{c}$, the error is at most $4B$, and $\PP_\xi(\cG^{c})\le C(1+M)^{C}\dn^{3}$ by Lemma~\ref{lem:directional}.
    Collecting the bounds and applying \eqref{eq:integratedsum}, we obtain
    \begin{equation*}
        \begin{split}
            \bigl\{
                \EE_\xi\bigl[
                    (\hat{\theta}_H-\theta_H)^2
                \bigr]
            \bigr\}^{1/2}
            &\le
            C\sum_{j=0}^{\infty}\min\{\bar{\delta},\omega_j\}\,F[\Lz^{j}]
            +CN^{-1/2}
            \\
            &\quad
            +\epsilon_m+F(E)\,\epsilon_E
            +C(1+M)^{C}\dn^{3/2}
            \\
            &\le
            C\bigl\{
                \Psi(\bar{\delta})+F(E)\,\epsilon_E
            \bigr\}
            ,
        \end{split}
    \end{equation*}
    where the last step uses $\Psi(\bar{\delta})\ge c\bar{\delta}$, which follows from the term $j=0$ of \eqref{eq:integratedsum}.

    \emph{The overlap region.}
    Let $H=D$, $\varpi=1$, and $\tau\in\cT(B,\rho)$, so that $\bar{\delta}=\dn$.
    By the Cauchy--Schwarz inequality and \eqref{eq:wdensity}, $\norm{\EE_\xi[\bar{\phi}_D]}_2=\sup\{|F[\1_D\,P_{\dir}\circ Z]|:\norm{\dir}_2=1\}\le C$.
    Each coordinate of $\bar{\phi}_D$ is an average of independent variables bounded by $C(1+M)^{C}$, so that $\EE_\xi[\norm{\bar{\phi}_D}_2^2]\le C$.
    Applying \eqref{eq:directionalgen} conditionally on the second half in the direction $\bar{\phi}_D$ gives
    \begin{equation*}
        \bigl\{
            \EE_\xi\bigl[
                \1_{\cG}\bigl(
                    \bar{\phi}_D^\top\hat{\coef}-\bar{\phi}_D^\top\coef_M
                \bigr)^2
            \bigr]
        \bigr\}^{1/2}
        \le
        C\dn
        .
    \end{equation*}
    Moreover, $\bar{\phi}_D^\top\coef_M$ estimates $F[\1_D\,Q_M\circ Z]$ with root mean squared error at most $CN^{-1/2}$, and $|F[\1_D\,Q_M\circ Z]-\theta_D|\le\norm{\1_D(\tau-Q_M\circ Z)}_F\le C\dn$ by \eqref{eq:fiterror}.
    The contribution of $\cG^{c}$ is bounded as before, which proves the last assertion.
\end{proof}

\subsubsection{Completion of the proofs}
The proposition follows from Lemma~\ref{lem:upper} and from the testing bounds of Lemmas~\ref{lem:testing} and~\ref{lem:mixture}.

\begin{proof}[Proof of Proposition~\ref{thm:rate}]
    \emph{Upper bounds.}
    The model $\cT(B,\rho)$ is the class $\cT_m(\epsilon_D,\epsilon_E)$ with $m=\infty$ and $\epsilon_D=\epsilon_E=0$, for which $\bar{\delta}=\dn$.
    Lemma~\ref{lem:upper} therefore gives $\risk_N(\theta_H;\cT(B,\rho))\le C\Psi(\dn)$ for $H\in\{J,E\}$ and, under strong overlap, $\risk_N(\theta_D)\le C\dn$.

    \emph{Lower bounds in \eqref{eq:sharp}.}
    Fix $c_1$ from Lemma~\ref{lem:mixture} and put $\delta=c_1\dn$.
    When the propensity score is unknown and $S<d/2$, the product $e_0\tau_\delta$ in the control regressions may be less smooth than $\tau_\delta$ at the zero of $e_0$ or $1-e_0$.
    To retain the required smoothness without changing the order of the population average, define
    \begin{equation}
    \label{eq:mixfactor}
        R_\ast(x_1)
        =
        \Biggl(
            \frac{x_1-\iota_\ast}{2\rho}
        \Biggr)^{2\lceil s_b\rceil}
    \end{equation}
    under limited overlap in this case, and use $R_\ast=1$ otherwise.
    Take $\tau_1=R_\ast\tau_\delta$.
    Since $|R_\ast|_J\le\rho^{-\deg R_\ast}$, Lemma~\ref{lem:direction} implies
    \begin{equation*}
        E_i(\tau_1)
        \le
        \rho^{-\deg R_\ast}E_{\max\{0,i-\deg R_\ast\}}(\tau_\delta)
        \le
        \frac{B}{2}\rho^{-i}
        \quad(i\ge0)
        .
    \end{equation*}
    The same lemma gives \eqref{eq:dirsize} for large $N$.
    In its proof, the bound on $F\tau_\delta$ uses only the set $\{\Lz\ge \lambda_\ast\}$, on which $R_\ast$ is bounded below by a positive constant.
    Thus $F\tau_1\gtrsim\Psi(\delta)$.

    We verify \eqref{eq:dirlip} when it is needed.
    For $x\in J$ within distance $\hn$ of $D$, we have $|z(x_1)|\le1+C\hn$ and $\log\Lambda(z(x_1))\le C'\sqrt{\hn}$.
    On the interval $[-1-C\hn,1+C\hn]$, the supremum of $|T_n|$ is therefore bounded by $\exp(C'n\sqrt{\hn})=O(1)$ since $n=O(\log N)$.
    Repeated Markov inequalities on this interval bound its derivatives of order $i$ by $C_i(1+n)^{2i}$.
    Both $R_\ast$ and $e_0R_\ast$ have extensions with bounded derivatives through order $\lceil s_b\rceil$.
    In fact, when the extra factor is used, $e_0R_\ast$ or $(1-e_0)R_\ast$ is proportional to $|x_1-\iota_\ast|^{\gamma+2\lceil s_b\rceil}$.
    The chain and product rules in \eqref{eq:lfe} now give, throughout the neighborhood, for $g=\tau_1$ or $g=e_0\tau_1$,
    \begin{equation*}
        |\partial^{\bnu}g(x)|
        \le
        C_{\bnu} c_\ast\delta(1+n)^{2|\bnu|}
        \quad(0\le|\bnu|\le\lceil s_b\rceil)
        .
    \end{equation*}
    The neighborhood is convex and $\hn(1+n)^2\to0$.
    Hence \eqref{eq:interp} with $s=s_b$ gives \eqref{eq:dirlip} after choosing $c_\ast$ sufficiently small in Lemma~\ref{lem:direction}.
    The same argument applies to $c\dn R_\ast q_I$ for sufficiently small fixed $c>0$, using only the bounded derivatives of the fixed factors.
    Lemma~\ref{lem:mixture} with $\cT'=\cT(B,\rho)$ thus provides sets $\cM_0$ and $\cM_1$ and mixtures $\QQ_0$ and $\QQ_1$ with $\TV(\QQ_0,\QQ_1)\le1/2$ such that, for $H\in\{J,E\}$, $\theta_H(\cM_0)=0$ and $\theta_H(\cM_1)=F[\1_H\tau_1]$.
    Since $\tau_1\ge0$, \eqref{eq:lfelist}, \eqref{eq:psiratio}, and \eqref{eq:gain} give, for large $N$,
    \begin{equation*}
        \begin{split}
            F\tau_1
            &\ge
            F[\1_E\tau_1]
            \\
            &\ge
            F\tau_1-c_1\dn
            \\
            &\ge
            c\,\Psi(c_1\dn)-c_1\dn
            \\
            &\ge
            c\,\Psi(\dn)
            .
        \end{split}
    \end{equation*}
    Lemma~\ref{lem:testing} then yields, for $H\in\{J,E\}$,
    \begin{equation*}
        \risk_N(\theta_H;\cT(B,\rho))
        \ge
        \frac{F[\1_H\tau_1]}{4}
        \ge
        c\,\Psi(\dn)
        .
    \end{equation*}

    \emph{Lower bound in \eqref{eq:inrate}.}
    Let $\tau_1=c_1\dn q_I$ with $q_I$ as in \eqref{eq:lfe}.
    This polynomial of degree four satisfies $E_i(\tau_1)\le|\tau_1|_J\le B\rho^{-4}$ for $i\le4$ and large $N$, and $E_i(\tau_1)=0$ for $i\ge5$, so that $\tau_1\in\cT(B,\rho)$.
    The bound $|q_I|_D\le1$ gives \eqref{eq:dirsize}, and the derivative argument following \eqref{eq:mixfactor} gives \eqref{eq:dirlip} for large $N$ after decreasing the multiplier if necessary.
    The density lower bound yields $F[\1_D\tau_1]\gtrsim\dn$.
    Lemmas~\ref{lem:mixture} and~\ref{lem:testing} yield $\risk_N(\theta_D)\ge c\dn$.

    \emph{Submodels.}
    All the effects used in the lower bounds depend on $x$ only through $x_1$, and the covariate distribution is the same under all hypotheses.
    The lower bounds therefore hold when $F$ is known and $\tau$ is known to depend on $x$ only through $x_1$.
\end{proof}

The corollary follows by evaluating $\Psi(\dn)$ in the two cases.

\begin{proof}[Proof of Corollary~\ref{cor:explicit}]
    For $0<\delta\le B/\exp(1)$, we have $\cL(\delta)\ge2$, and hence
    \begin{equation*}
        \frac{\cL(\delta)}{2}
        \le
        \log\frac{B}{\delta}+\frac{1}{2}\log\cL(\delta)
        \le
        2\cL(\delta)
        .
    \end{equation*}
    Since the integrand of \eqref{eq:profile} equals $B(\delta/B)^{\beta}\cL(\delta)^{(1-\beta)/2}$ multiplied by the exponential of $-\{\beta_I(x_1)-\beta\}\{\log(B/\delta)+\log\cL(\delta)/2\}$, it follows that
    \begin{equation}
    \label{eq:psibounds}
        \begin{split}
            &\int_{[-1,1]}\exp\bigl\{
                -2\{\beta_I(x_1)-\beta\}\cL(\delta)
            \bigr\}F_1(\dd x_1)
            \\
            &\quad\le
            \frac{\Psi(\delta)}{B(\delta/B)^{\beta}\cL(\delta)^{(1-\beta)/2}}
            \\
            &\quad\le
            \int_{[-1,1]}\exp\Biggl\{
                -\frac{\{\beta_I(x_1)-\beta\}\cL(\delta)}{2}
            \Biggr\}F_1(\dd x_1)
            .
        \end{split}
    \end{equation}

    \emph{Part (a).}
    Let $x_1^\ast\in\{-1,1\}$ be a point at which $\beta_I$ attains its minimum.
    By Lemma~\ref{lem:coordinate}, on each component of $[-1,1]\setminus I$ the function $\beta_I$ is continuously differentiable with a derivative that is bounded away from zero.
    Hence $\beta_I(x_1)-\beta\ge c\min\{|x_1+1|,|x_1-1|\}$ for $x_1\in[-1,1]\setminus I$, whereas $\beta_I-\beta=1-\beta$ on $I$, and there is a number $\varrho'>0$ such that $\beta_I(x_1)-\beta\le C|x_1-x_1^\ast|$ whenever $|x_1-x_1^\ast|\le\varrho'$.
    Since the density of $F_1$ is bounded above and below, the upper bound in \eqref{eq:psibounds} is at most
    \begin{equation*}
        C\int_0^{\infty}\exp\Biggl\{
            -\frac{c\,\varrho\,\cL(\delta)}{2}
        \Biggr\}\dd\varrho
        +C\exp\Biggl\{
            -\frac{(1-\beta)\cL(\delta)}{2}
        \Biggr\}
        \le
        \frac{C}{\cL(\delta)}
        ,
    \end{equation*}
    and the lower bound in \eqref{eq:psibounds} is at least
    \begin{equation*}
        c\int_0^{\varrho'}\exp\bigl\{
            -2C\varrho\,\cL(\delta)
        \bigr\}\dd\varrho
        \ge
        \frac{c}{\cL(\delta)}
        .
    \end{equation*}
    Consequently, uniformly in $0<\delta\le B/\exp(1)$,
    \begin{equation}
    \label{eq:psidensity}
        \Psi(\delta)
        \asymp
        B\Biggl(
            \frac{\delta}{B}
        \Biggr)^{\beta}\cL(\delta)^{-(1+\beta)/2}
        .
    \end{equation}
    At $\delta=\dn=N^{-\alpha}$, we have $(\dn/B)^{\beta}\asymp N^{-\alpha\beta}$ and $\cL(\dn)\asymp\log N$, and \eqref{eq:fullrate} follows from \eqref{eq:sharp}.

    \emph{Part (b).}
    Let $x_1^\ast$ be a point with $\beta_I(x_1^\ast)=\beta$ and $F_1(\{x_1^\ast\})>0$.
    The lower bound in \eqref{eq:psibounds} is at least $F_1(\{x_1^\ast\})$, and the upper bound is at most one because $\beta_I\ge\beta$.
    Consequently, $\Psi(\delta)\asymp B(\delta/B)^{\beta}\cL(\delta)^{(1-\beta)/2}$ as $\delta\downarrow0$, and \eqref{eq:atomrate} follows from \eqref{eq:sharp} at $\delta=\dn$.
\end{proof}

\subsection{Proof of Proposition~\ref{thm:box}}
\label{proof:box}
We use the spaces $\cP_j$, the weight $\varpi$, and the bounds of Section~\ref{proof:integrate} in the convention for rectangles, in which $\omega_j=B\sqrt{1+j}\,\rho^{-j}$ and $K_j=\rho^{(1-\beta)j}/(1+j)$.
The upper bound is proved for the class $\cT_m(\epsilon_D,\epsilon_E)$ of \eqref{eq:relax}, with $\bar{\delta}=\dn+\epsilon_m$, so that it can also be used in Section~\ref{proof:sensitivity}.

\begin{proof}[Proof of Proposition~\ref{thm:box}]
    \emph{Step 1. The fit.}
    We use the estimator \eqref{eq:estimateS} with $M=j_{\dn}$ and the orthonormal basis $\phi$ of $\cP_M$ in $L^2(\varpi^2\,\dd U)$, ordered in blocks according to $j\le l(\bnu)<j+1$.
    The preliminary bounds of Section~\ref{proof:dir} hold in the present setting.
    Indeed, the density of $Z(X)$ on $J=Z(D)$ is bounded above and away from zero by the Jacobian formula, which gives \eqref{eq:wdensity}.
    The approximation bound \eqref{eq:boxapprox} gives \eqref{eq:fiterror}, the first inequality in \eqref{eq:boxgrowth} and Markov's polynomial inequality give \eqref{eq:polybounds}, and \eqref{eq:vweight} was verified in Section~\ref{proof:dir} for products of power functions.
    Moreover, the maps $z_i$ and their inverses have bounded derivatives of every fixed order on the real intervals used for the fit, and the projection increments are summable on $Z(J)$ by \eqref{eq:boxgrowth}, so that $|Q_M|_{Z(J)}\le C$.
    Lemmas~\ref{lem:moments}, \ref{lem:smoothmom}, and~\ref{lem:directional} therefore apply and give $\PP_\xi(\cG^{c})\le C(1+M)^C\dn^3$ and \eqref{eq:directionalgen}.

    \emph{Step 2. Averages of the basis.}
    Let $H\in\{J,E\}$ and $0\le j\le M$.
    The norm of $\EE_\xi[\bar{\phi}_{H,[j]}]$ is the supremum of $|F[\1_H\,P_{\dir}\circ Z]|$ over the unit vectors $\dir$ supported on $[j]$, which is at most $CK_j$ by the third bound in \eqref{eq:boxgrowth}.
    Each coordinate of $\bar{\phi}_{H,[j]}$ is an average of $N$ independent variables that are bounded by $C(1+M)^C\rho^{(1-\beta)M}$ by the second bound in \eqref{eq:boxgrowth}.
    Hence
    \begin{equation}
    \label{eq:boxphinorm}
        \bigl\{
            \EE_\xi\bigl[
                \norm{\bar{\phi}_{H,[j]}}_2^2
            \bigr]
        \bigr\}^{1/2}
        \le
        CK_j+C(1+M)^CN^{-1/2}\rho^{(1-\beta)M}
        \le
        CK_j
        ,
    \end{equation}
    where the second inequality uses $\inf_{j\ge0}K_j>0$, $\rho^{M}\le B\sqrt{1+M}/\dn$, $\dn\ge N^{-1/2}$, and $\beta>0$.

    \emph{Step 3. Error decomposition.}
    We decompose the error as in \eqref{eq:errordecomp} and bound the four terms as in the proof of Lemma~\ref{lem:upper}.
    Weighted orthogonality and the nesting of the unweighted projections give
    \begin{equation*}
        \norm{\coef_{M,[j]}}_2
        \le
        \norm{\varpi(Q_M-Q_{j-1})}_U
        \le
        \norm{\tilde{g}-Q_{j-1}}_U
        \le
        C_\ast\omega_j
        ,
    \end{equation*}
    so that clipping, \eqref{eq:directionalgen} applied conditionally on the second half of the sample, and \eqref{eq:boxphinorm} bound the root mean square of the term of index $j$ on $\cG$ by $C\min\{\bar{\delta},\omega_j\}K_j$.
    The average $\bar{\phi}_H^\top\coef_M$ estimates $F[\1_H\,Q_M\circ Z]$ with RMSE at most $CN^{-1/2}$.
    The increments $Q_j-Q_{j-1}$ with $j>M$ satisfy $\norm{\varpi(Q_j-Q_{j-1})}_U\le C_\ast\omega_j$, and the third bound in \eqref{eq:boxgrowth} shows that they contribute at most $C\sum_{j=M+1}^{\infty}\omega_jK_j$.
    The residual in \eqref{eq:relax} contributes at most $\epsilon_m+F(E)\epsilon_E$, and the event $\cG^{c}$ contributes at most $C(1+M)^C\dn^{3/2}$.
    Since $\omega_j<\dn\le\bar{\delta}$ for $j>M$, we obtain
    \begin{equation*}
        \bigl\{
            \EE_\xi[(\hat{\theta}_H-\theta_H)^2]
        \bigr\}^{1/2}
        \lesssim
        \bar{\delta}+F(E)\epsilon_E
        +\sum_{j=0}^{\infty}\min\{\bar{\delta},\omega_j\}K_j
        .
    \end{equation*}

    \emph{Step 4. Evaluation of the sum.}
    As in \eqref{eq:jdelta}, $\bar{\delta}\le\omega_{j_{\bar{\delta}}}<\rho\bar{\delta}$ and $1+j_{\bar{\delta}}\asymp\cL(\bar{\delta})$.
    The definitions of $\omega_j$ and $K_j$ give
    \begin{equation*}
        \frac{K_j}{K_{j_{\bar{\delta}}}}
        \le
        (1+j_{\bar{\delta}}-j)\rho^{-(1-\beta)(j_{\bar{\delta}}-j)}
        \quad(j\le j_{\bar{\delta}})
        ,\quad
        \frac{\omega_jK_j}{\omega_{j_{\bar{\delta}}}K_{j_{\bar{\delta}}}}
        \le
        \rho^{-\beta(j-j_{\bar{\delta}})}
        \quad(j>j_{\bar{\delta}})
        .
    \end{equation*}
    Summing the two geometric series, we find
    \begin{equation*}
        \sum_{j=0}^{\infty}\min\{\bar{\delta},\omega_j\}K_j
        \asymp
        \bar{\delta}K_{j_{\bar{\delta}}}
        \asymp
        \bar{\delta}^{\beta}\cL(\bar{\delta})^{-(1+\beta)/2}
        ,
    \end{equation*}
    and therefore, for $H\in\{J,E\}$ and all sufficiently small $\bar{\delta}$,
    \begin{equation}
    \label{eq:boxupper}
        \bigl\{
            \EE_\xi[(\hat{\theta}_H-\theta_H)^2]
        \bigr\}^{1/2}
        \lesssim
        \bar{\delta}^{\beta}\cL(\bar{\delta})^{-(1+\beta)/2}+F(E)\epsilon_E
        .
    \end{equation}
    In the exact model, this is the upper bound in \eqref{eq:boxrate}.
    Under Assumption~\ref{ass:overlap}(i) and in the exact model, the last step of the proof of Lemma~\ref{lem:upper} applies without change and gives the upper bound in \eqref{eq:inrate}.

    \emph{Step 5. Uniformity in the rectangle.}
    For Section~\ref{proof:unknown}, we note that the preceding bounds are locally uniform in the endpoints of the intervals, with the exponent $\beta$ evaluated at the rectangle used for the fit.
    The construction in Lemma~\ref{lem:coordinate} is continuous up to a full interval, where the automorphism of the disk tends to the identity and $\lambda_i\to\rho$.
    The series \eqref{eq:diskmap} and the inverse function theorem give uniform bounds for the derivatives of the maps and of their inverses on the compact intervals used above, with first derivatives bounded away from zero.
    The weighted degrees thus remain comparable to the total degree, and $\beta$ remains bounded away from zero and one because the limiting rectangle has a proper side.
    In particular, $\lambda_i^{1-\beta}$ remains bounded away from one for every $i$, which keeps \eqref{eq:boxone} and the geometric sums uniform.
    For a known zero and a smaller rectangle, each $\iota_{\ast i}$ can be replaced with its nearest point in the smaller interval before the new map $z_i$ is applied.
    Since this replacement decreases the distance to every point of that interval, \eqref{eq:vweight} still holds on the region used for the fit.

    \emph{Step 6. Lower bounds.}
    Choose a coordinate $i$ with a proper side that attains the minimum in \eqref{eq:beta}, and let $\tau_\delta$ be the effect of Lemma~\ref{lem:direction} for the interval $I_i$, regarded as a function of $x_i$.
    The marginal density of the $i$th coordinate is bounded above and away from zero on $[-1,1]$, so that \eqref{eq:lfelist} and \eqref{eq:psidensity} apply to this coordinate.
    Since $D$ is a subset of $\{x\in J:x_i\in I_i\}$ and $\tau_\delta\ge0$,
    \begin{equation}
    \label{eq:boxlfe}
        |\tau_\delta|_D
        \le
        \delta
        ,\quad
        F[\1_E\tau_\delta]
        \ge
        F\tau_\delta-\delta
        \ge
        c\,\delta^{\beta}\cL(\delta)^{-(1+\beta)/2}
    \end{equation}
    for all sufficiently small $\delta$.
    Take $\delta=c_1\dn$ and $\tau_1=R_\ast\tau_\delta$, where
    \begin{equation*}
        R_\ast(x)
        =
        \prod_{i'\in\cA}
        \Biggl(
            \frac{x_{i'}-\iota_{\ast i'}}{2\rho}
        \Biggr)^{2\lceil s_b\rceil}
    \end{equation*}
    if $e$ is unknown, $S<d/2$, and Assumption~\ref{ass:overlap}(ii) holds, and $R_\ast=1$ otherwise.
    As in the proof of Proposition~\ref{thm:rate}, the bound $|R_\ast|_J\le\rho^{-\deg R_\ast}$ preserves the approximation bounds in \eqref{eq:lfelist}.
    The multiplier also preserves the order of the mean in \eqref{eq:boxlfe}.
    Indeed, the proof of Lemma~\ref{lem:direction} uses only values of $x_i$ at a fixed positive distance from $I_i$, where the factor of $R_\ast$ in the $i$th coordinate, if present, is bounded below.
    The remaining factors have positive Lebesgue integrals, and the density of $F$ is bounded above and away from zero on $J$.

    When \eqref{eq:dirlip} is required, the derivative bounds in the proof of Proposition~\ref{thm:rate} apply on $D_{\hn}$, which is contained in the corresponding neighborhood of $\{x\in J:x_i\in I_i\}$.
    Under Assumption~\ref{ass:overlap}(i), we have $e_0=1/2$.
    Under Assumption~\ref{ass:overlap}(ii), either $e_0R_\ast$ or $(1-e_0)R_\ast$ is a constant multiple of the product of $|x_{i'}-\iota_{\ast i'}|^{\gamma_{i'}+2\lceil s_b\rceil}$ over $i'\in\cA$, so that $R_\ast$ and $e_0R_\ast$ have bounded derivatives through order $\lceil s_b\rceil$.
    The product rule then gives the same bounds as for a single interval.
    Lemmas~\ref{lem:mixture} and~\ref{lem:testing} yield, for $H\in\{J,E\}$,
    \begin{equation*}
        \risk_N(\theta_H)
        \ge
        \frac{F[\1_H\tau_1]}{4}
        \ge
        c\,\dn^{\beta}\cL(\dn)^{-(1+\beta)/2}
        ,
    \end{equation*}
    which is the lower bound in \eqref{eq:boxrate}.
    Under Assumption~\ref{ass:overlap}(i), the constant effect $c_1\dn$ and $F(D)>0$ give the lower bound in \eqref{eq:inrate} in the same way.

    \emph{Step 7. The exponent.}
    The exponent $\vartheta(D,J)$ depends only on $D$, $J$, and $\rho$.
    Taking $F$ uniform on $J$ and a known propensity score equal to $1/2$ on $D$, and comparing the powers of $N$ in \eqref{eq:boxrate} and \eqref{eq:generalrate}, we obtain $\vartheta(D,J)=\beta$.
\end{proof}

\subsection{Proof of Proposition~\ref{thm:density}}
\label{proof:density}

The projection in \eqref{eq:projectmoment} removes a product of two regression functions, and replacing the distribution that defines this projection with an estimate can introduce a bias of first order.
For example, suppose that Assumption~\ref{ass:overlap}(i) holds with $F(D)<1$, that $\tau=0$, and that $e$ and $b$ are constant on $D$.
If the density on $D$ is replaced with $1+\varepsilon$ times its true value, with the change in mass offset on $E$, the projection kernel is divided by $1+\varepsilon$.
Since the true projection reproduces constants, the expectation of the moment \eqref{eq:projectmoment} with a constant test function becomes
\begin{equation*}
    F[\1_Deb]-\frac{F[\1_Deb]}{1+\varepsilon}
    =
    \frac{\varepsilon}{1+\varepsilon}F[\1_Deb]
    ,
\end{equation*}
whereas it vanishes for $\varepsilon=0$.
Lemmas~\ref{lem:densitythird} and~\ref{lem:densitydiff} give two ways of controlling this bias.
The first centers the two factors before the projection is applied, as in the analysis of the third-order remainder in \citet[Remark~11]{kennedy2024minimax}.
The second uses differences between subjects and a projection with respect to Lebesgue measure.

\subsubsection{Common construction}
We first fix the notation that is shared by the two constructions.
We use the original coordinates on $D$ for the general regions of Proposition~\ref{thm:general}(a), and the transformed coordinates on $J=Z(D)$ for the intervals and rectangles of Propositions~\ref{thm:rate} and~\ref{thm:box}.
Write $H$ for the region of the fit in the chosen coordinates and $\mu$ for the image of $F|_D$, without renormalization.
Throughout this section, $X$ denotes the covariate in these coordinates, $f$ is the density of $\mu$ on $H$, and $e$, $b$, and $\tau$ are expressed in the same coordinates.
Single summands and summands indexed by pairs are set to zero if one of their arguments lies outside $H$.
The inverse of $Z$ is analytic on a neighborhood of $J$ with a Jacobian determinant that is bounded above and away from zero, so that $f$ retains its bounds and its smoothness order, as in the proof of Lemma~\ref{lem:smoothmom}.

Let $N'=\lfloor N/4\rfloor$.
The estimating equations use the observations $O_1,\ldots,O_{N'}$, and the remaining observations of the first half of the sample are divided into three samples of size $N'$ for preliminary estimates.
Let $\cH$ denote these three samples.
The second half of the sample is reserved for averaging.
Let $\cC$ be the partition of $H$ into the cells defined before Lemma~\ref{lem:localtests} if $H=D$, and into the cubes of side $2\hn$ of Section~\ref{proof:dir} if $H=J$.
Each cell $\cK\in\cC$ has a center $x_{\cK}\in\cK$, a diameter of at most $C\hn$, and a volume $\vol(\cK)\asymp\mu(\cK)\asymp\hn^d$.
Since $S<d/2$ and $N'\asymp N$,
\begin{equation}
\label{eq:densityscales}
    \hn^S
    \asymp
    \frac{1}{N'\hn^{d/2}}
    \asymp
    \dn
    ,\quad
    N'\hn^d
    \longrightarrow
    0
    ,\quad
    (N')^2\hn^d
    \longrightarrow
    \infty
    .
\end{equation}

For a function $\tilde{f}$ on $H$ with values between two fixed positive constants, let $\Pi_{\tilde{f}}$ denote the orthogonal projection in $L^2(\tilde{f}\,\dd x)$ onto the functions that are polynomials of degree at most $2\lceil S+s_f+1\rceil$ on each cell.
With $\boldsymbol{p}_{\cK}(x)$ denoting the vector of the monomials of this degree in $(x-x_{\cK})/\hn$, its kernel with respect to $\tilde{f}\,\dd x$ is
\begin{equation*}
    \Pi_{\tilde{f}}(x,x')
    =
    \boldsymbol{p}_{\cK}(x)^\top\Sigma_{\cK}(\tilde{f})^{-1}\boldsymbol{p}_{\cK}(x')
    ,\quad
    \Sigma_{\cK}(\tilde{f})
    =
    \int_{\cK}\boldsymbol{p}_{\cK}\boldsymbol{p}_{\cK}^\top\tilde{f}\,\dd x
    ,\quad
    x,x'\in\cK
    ,
\end{equation*}
and $\Pi_{\tilde{f}}(x,x')=0$ if $x$ and $x'$ belong to different cells.
Since the covariates are sampled from $\mu$, the moments below involve the integral operator with this kernel under $\mu$, which we denote by $\tilde{\Pi}_{\tilde{f}}g=\int_H\Pi_{\tilde{f}}(\cdot,x')g(x')\,\mu(\dd x')$ and which coincides with the projection $\Pi_{\tilde{f}}$ when $\tilde{f}=f$.
By the argument for \eqref{eq:kernelbound}, the eigenvalues of $\Sigma_{\cK}(\tilde{f})$ are comparable to $\hn^d$, so that
\begin{equation}
\label{eq:densitykernel}
    |\Pi_{\tilde{f}}(x,x')|
    \le
    C\hn^{-d}
    ,\quad
    |\tilde{\Pi}_{\tilde{f}}g|_H
    \le
    C|g|_H
\end{equation}
for every bounded function $g$ on $H$.
We use $\tilde{f}=f$, for which $\Pi_f$ is the orthogonal projection in $L^2(\mu)$, an estimate $\tilde{f}=\hat{f}$, and $\tilde{f}=1$.
Inner products $\langle\cdot,\cdot\rangle_\mu$ are taken in $L^2(\mu)$.

The moments are indexed by test functions $\psi$ on $H$.
For $H=D$, these are the indicators $\psi=\1_{\cN}$ of the sets $\cN\in\cB_\varrho$ of Section~\ref{proof:general}, and for $H=J$, they are the functions $\psi=\varpi P_{\dir}$ with $\norm{\dir}_2=1$, as in \eqref{eq:momentbounds}.
All these functions satisfy $\norm{\psi}_\mu\le C$, and on each cell, their derivatives of every fixed order are bounded by $C(1+\log N)^C$, by \eqref{eq:polybounds} and Markov's polynomial inequality.
Let $\bar{Q}$ denote the polynomial $\bar{P}$ of Lemma~\ref{lem:genfit} if $H=D$ and the polynomial $Q_M$ if $H=J$, and put $\bar{g}=\tau-\bar{Q}$ on $H$.
By Step 1 of the proof of Lemma~\ref{lem:genfit} and by \eqref{eq:fiterror},
\begin{equation}
\label{eq:densityapprox}
    |\bar{Q}|_H
    \le
    C
    ,\quad
    \norm{\bar{g}}_\mu
    \le
    C\bar{\delta}
    .
\end{equation}

\subsubsection{Centering before projection}
The first construction is used under \eqref{eq:thirdcondition}.
For $s>0$, put $\varrho_s=(N')^{-1/(2s+d)}$, so that $\varrho_s^s$ is the usual rate for a regression function of smoothness $s$ and $\hn=o(\varrho_s)$.
The three samples in $\cH$ are used for the following estimates.
The first sample gives a local polynomial estimate $\hat{e}$ of $e$ \citep[Section~1.6]{tsybakov2009introduction}.
On each cell $\cK$, it is the least squares fit of a polynomial of degree $k_{s_e}$ to the treatments of the subjects with covariates in $H\cap\ball(x_{\cK},\varrho_{s_e})$, evaluated on $\cK$.
The fit is set to zero if an eigenvalue of its normalized Gram matrix lies outside a fixed compact subinterval of $(0,\infty)$ that contains the eigenvalues of the population Gram matrix in its interior.
Such an interval exists by \eqref{eq:thickness} and the argument for \eqref{eq:kernelbound}.
The second sample gives a regression estimate of the same form with $s_b$ in place of $s_e$.
It is linear in the responses, and we write $\hat{\EE}[\boldsymbol{R}\mid x]$ for its value at $x$ when it is applied to a response vector $\boldsymbol{R}$.
The third sample gives a density estimate $\hat{f}$, defined as the local polynomial projection of the empirical distribution of degree $k_{s_f}$ on $H\cap\ball(x,\varrho_{s_f})$, evaluated at $x$ and clipped to the known bounds on the density.
On each cell, $\hat{e}$ and $\hat{\EE}[\boldsymbol{R}\mid\cdot]$ are polynomials of degree at most $\max\{k_{s_e},k_{s_b}\}$.

With these estimates, the moment for a test function $\psi$ and a response vector $\boldsymbol{R}$ is
\begin{equation}
\label{eq:densitymoment}
    \begin{split}
        \hat{\Gamma}_\psi(\boldsymbol{R})
        &=
        \frac{1}{N'}\sum_{i=1}^{N'}\psi(X_i)\{A_i-\hat{e}(X_i)\}\{R_i-\hat{\EE}[\boldsymbol{R}\mid X_i]\}
        \\
        &\quad-
        \frac{1}{N'(N'-1)}
        \sum_{1\le i\ne i'\le N'}
        \psi(X_i)\{A_i-\hat{e}(X_i)\}\Pi_{\hat{f}}(X_i,X_{i'})\{R_{i'}-\hat{\EE}[\boldsymbol{R}\mid X_{i'}]\}
        .
    \end{split}
\end{equation}
The errors of the three estimates are
\begin{equation*}
    \varepsilon_e
    =
    e-\hat{e}
    ,\quad
    \varepsilon_b
    =
    b+e\bar{g}-\hat{\EE}[Y-A\bar{Q}(X)\mid\cdot]
    ,\quad
    \varepsilon_f(\cK)
    =
    \frac{1}{\vol(\cK)}\int_{\cK}|\hat{f}-f|\,\dd x
    ,
\end{equation*}
where $b+e\bar{g}$ is the regression of the response $Y-A\bar{Q}(X)$ on $X$.
The following lemma shows that the bias of \eqref{eq:densitymoment} involves only products of these errors.
In its statement, $\Gamma_\psi(g)=\langle\psi,v^2g\rangle_\mu$ for a bounded function $g$ on $H$.

\begin{lemma}[Moments with an estimated density]
\label{lem:densitythird}
    Suppose that the conditions of Proposition~\ref{thm:density} hold with \eqref{eq:thirdcondition}.
    Then, for the moment \eqref{eq:densitymoment} and all sufficiently large $N$,
    \begin{equation}
    \label{eq:densitybias}
        \Bigl\{
            \EE_\xi\Bigl[
                \sup_{\psi}
                \bigl|
                    \EE_\xi[\hat{\Gamma}_\psi(Y-A\bar{Q}(X))\mid\cH]
                \bigr|^2
            \Bigr]
        \Bigr\}^{1/2}
        \le
        C\bar{\delta}
        ,
    \end{equation}
    where the supremum is taken over the test functions.
    Moreover, there is an event determined by $\cH$, of probability at least $1-CN^{-2}$, on which
    \begin{equation}
    \label{eq:densitymatrix}
        \bigl|
            \EE_\xi[\hat{\Gamma}_\psi(AP(X))\mid\cH]-\Gamma_\psi(P)
        \bigr|
        \le
        CN^{-c}|P|_H
    \end{equation}
    for every test function $\psi$ and every polynomial $P$.
    Finally, for $\boldsymbol{R}=Y$ and for $\boldsymbol{R}=AP(X)$ with a deterministic polynomial $P$ such that $|P|_H\le1$,
    \begin{equation}
    \label{eq:densityvar}
        \EE_\xi\bigl[
            \Var_\xi[\hat{\Gamma}_\psi(\boldsymbol{R})\mid\cH]
        \bigr]
        \le
        C\Biggl\{
            \frac{1}{N'}+\frac{1}{(N')^2\hn^d}
        \Biggr\}
        \le
        C\dn^2
        .
    \end{equation}
\end{lemma}

\begin{proof}[Proof of Lemma~\ref{lem:densitythird}]
    \emph{Step 1. The conditional mean.}
    Denote the residual of a function from its projection $\Pi_f$ by a superscript $\perp$.
    Since $\EE_\xi[Y-A\tau(X)\mid X,A]=b(X)$, the conditional covariance of $A$ and $Y-A\bar{Q}(X)$ given $X$ is $v^2\bar{g}$.
    Conditioning on the covariates and using the independence of distinct observations, we obtain
    \begin{equation}
    \label{eq:densitymean}
        \begin{split}
            \EE_\xi[\hat{\Gamma}_\psi(Y-A\bar{Q}(X))\mid\cH]
            &=
            \langle\psi,v^2\bar{g}+\varepsilon_e\varepsilon_b\rangle_\mu
            -\langle\psi\varepsilon_e,\tilde{\Pi}_{\hat{f}}\varepsilon_b\rangle_\mu
            \\
            &=
            \langle\psi,v^2\bar{g}\rangle_\mu
            +\langle(\psi\varepsilon_e)^\perp,\varepsilon_b^\perp\rangle_\mu
            +\langle\psi\varepsilon_e,(\Pi_f-\tilde{\Pi}_{\hat{f}})\varepsilon_b\rangle_\mu
            ,
        \end{split}
    \end{equation}
    where the second line uses that $\Pi_f=\tilde{\Pi}_f$ is an orthogonal projection in $L^2(\mu)$.
    The first term is at most $\norm{\psi}_\mu\norm{\bar{g}}_\mu\le C\bar{\delta}$ by \eqref{eq:densityapprox}.

    \emph{Step 2. The projection residuals.}
    We show that
    \begin{equation}
    \label{eq:densityperp}
        \norm{(\psi\varepsilon_e)^\perp}_\mu
        \le
        C\hn^{s_e}
        ,\quad
        \norm{\varepsilon_b^\perp}_\mu
        \le
        C\hn^{s_b}+\norm{\bar{g}}_\mu
        .
    \end{equation}
    For the first bound, let $\tilde{e}$ and $\tilde{\psi}$ be the functions that on each cell $\cK$ equal the Taylor polynomials at $x_{\cK}$ of $e$ of degree $k_{s_e}$ and of $\psi$ of degree $\lceil s_e\rceil$.
    The product $\tilde{\psi}(\tilde{e}-\hat{e})$ belongs to the range of $\Pi_f$, and
    \begin{equation*}
        \begin{split}
            \norm{(\psi\varepsilon_e)^\perp}_\mu
            &\le
            \norm{\psi(e-\tilde{e})}_\mu+\norm{(\psi-\tilde{\psi})(\tilde{e}-\hat{e})}_\mu
            \\
            &\le
            C\hn^{s_e}\norm{\psi}_\mu+C\hn^{\lceil s_e\rceil+1}(1+\log N)^C
            \\
            &\le
            C\hn^{s_e}
            ,
        \end{split}
    \end{equation*}
    where the second line uses the H\"older bound on $e$, the bounds on the derivatives of $\psi$, and the boundedness of $\tilde{e}$ and $\hat{e}$.
    For the second bound, the projection reproduces $\hat{\EE}[Y-A\bar{Q}(X)\mid\cdot]$, so that $\varepsilon_b^\perp=b^\perp+(e\bar{g})^\perp$, and the Taylor approximation of $b$ gives $\norm{b^\perp}_\mu\le C\hn^{s_b}$.
    By \eqref{eq:densityperp}, \eqref{eq:densityapprox}, and \eqref{eq:densityscales}, the second term of \eqref{eq:densitymean} is at most $C\hn^{s_e}(\hn^{s_b}+\bar{\delta})\le C\bar{\delta}$.

    \emph{Step 3. The preliminary estimates.}
    For $x$ in a cell $\cK$,
    \begin{equation}
    \label{eq:densityprelim}
        \begin{split}
            \EE_\xi[\varepsilon_e(x)^2]
            &\le
            C\varrho_{s_e}^{2s_e}
            ,\quad
            \EE_\xi[\varepsilon_f(\cK)^2]
            \le
            C\varrho_{s_f}^{2s_f}
            ,
            \\
            \EE_\xi[\varepsilon_b(x)^2]
            &\le
            C\varrho_{s_b}^{2s_b}+C\bar{g}(x)^2
            +\frac{C}{\varrho_{s_b}^{d}}\int_{H\cap\ball(x_{\cK},\varrho_{s_b})}\bar{g}^2\,\dd\mu
            .
        \end{split}
    \end{equation}
    These are the usual bounds for local polynomial estimators \citep[Section~1.6.1]{tsybakov2009introduction}.
    Indeed, by Bernstein's inequality, the Gram matrix of a fit with radius $\varrho_s$ lies in the prescribed range except on an event of probability at most $C\exp(-cN'\varrho_s^d)$.
    On this event, the fit reproduces polynomials of degree $k_s$ \citep[Proposition~1.12]{tsybakov2009introduction}, each of its weights is at most $C/(N'\varrho_s^d)$ in absolute value, and at most $CN'\varrho_s^d$ weights are nonzero.
    The Taylor approximation of $e$ and $b$ then gives a bias of order $\varrho_s^s$, and the bound on the weights gives a variance of order $1/(N'\varrho_s^d)=\varrho_s^{2s}$.
    The contribution of $e\bar{g}$ to $\varepsilon_b(x)^2$ is bounded by $C\bar{g}(x)^2$ plus a constant times the average of $\bar{g}^2$ with the absolute weights, whose expectation is the integral in \eqref{eq:densityprelim}.
    For the density estimate, the expectation before clipping is a local projection of $f$ with respect to Lebesgue measure, which is bounded in the supremum norm, so that the bias is of order $\varrho_{s_f}^{s_f}$ and the variance of order $1/(N'\varrho_{s_f}^d)$.
    Clipping does not increase the error, and Jensen's inequality gives the bound for $\varepsilon_f(\cK)$.
    Applying Bernstein's inequality to the sums that define $\hat{e}$ on each cell, and taking a union bound over the $O(\hn^{-d})$ cells, we also obtain
    \begin{equation}
    \label{eq:densitygood}
        \PP_\xi\Bigl\{
            |\varepsilon_e|_H>C\varrho_{s_e}^{s_e}\sqrt{\log N}
        \Bigr\}
        \le
        CN^{-2}
        .
    \end{equation}

    \emph{Step 4. The third-order remainder.}
    The resolvent identity and the bounds on the eigenvalues of the Gram matrices give, for $x,x'\in\cK$,
    \begin{equation*}
        \begin{split}
            |\Pi_f(x,x')-\Pi_{\hat{f}}(x,x')|
            &=
            \bigl|
                \boldsymbol{p}_{\cK}(x)^\top\Sigma_{\cK}(\hat{f})^{-1}
                \{\Sigma_{\cK}(\hat{f})-\Sigma_{\cK}(f)\}
                \Sigma_{\cK}(f)^{-1}\boldsymbol{p}_{\cK}(x')
            \bigr|
            \\
            &\le
            C\hn^{-d}\varepsilon_f(\cK)
            .
        \end{split}
    \end{equation*}
    Applying the Cauchy--Schwarz inequality to the inner integral of the last term of \eqref{eq:densitymean} on each cell and then to the sum over the cells, we obtain
    \begin{equation*}
        \sup_{\psi:\,\norm{\psi}_\mu\le1}
        \bigl|
            \langle\psi\varepsilon_e,(\Pi_f-\tilde{\Pi}_{\hat{f}})\varepsilon_b\rangle_\mu
        \bigr|^2
        \le
        C\sum_{\cK\in\cC}\varepsilon_f(\cK)^2
        \Biggl(
            \int_{\cK}\varepsilon_e^2\,\dd\mu
        \Biggr)
        \frac{1}{\mu(\cK)}\int_{\cK}\varepsilon_b^2\,\dd\mu
        .
    \end{equation*}
    The three factors of each summand are independent, because they are computed from different samples.
    Taking expectations, using \eqref{eq:densityprelim}, and summing over the cells with Fubini's theorem, we find
    \begin{equation}
    \label{eq:densitythird}
        \Bigl\{
            \EE_\xi\Bigl[
                \sup_{\psi:\,\norm{\psi}_\mu\le1}
                \bigl|
                    \langle\psi\varepsilon_e,(\Pi_f-\tilde{\Pi}_{\hat{f}})\varepsilon_b\rangle_\mu
                \bigr|^2
            \Bigr]
        \Bigr\}^{1/2}
        \le
        C\varrho_{s_f}^{s_f}\varrho_{s_e}^{s_e}\bigl(
            \varrho_{s_b}^{s_b}+\norm{\bar{g}}_\mu
        \bigr)
        \le
        C\bar{\delta}
        ,
    \end{equation}
    where the last inequality follows from \eqref{eq:thirdcondition}, which is equivalent to $\varrho_{s_f}^{s_f}\varrho_{s_e}^{s_e}\varrho_{s_b}^{s_b}\le(N')^{-\alpha}$.
    Steps 1, 2, and 4 together prove \eqref{eq:densitybias}.

    \emph{Step 5. Responses for the matrix.}
    For the response $AP(X)$, whose regression on $X$ is $eP$ and whose conditional covariance with $A$ is $v^2P$, the calculation of Step 1 gives
    \begin{equation*}
        \begin{split}
            \bigl|
                \EE_\xi[\hat{\Gamma}_\psi(AP(X))\mid\cH]-\Gamma_\psi(P)
            \bigr|
            &=
            \bigl|
                \bigl\langle
                    \psi\varepsilon_e,(\mathrm{Id}-\tilde{\Pi}_{\hat{f}})
                    \bigl(
                        eP-\hat{\EE}[AP(X)\mid\cdot]
                    \bigr)
                \bigr\rangle_\mu
            \bigr|
            \\
            &\le
            C|\varepsilon_e|_H|P|_H
            ,
        \end{split}
    \end{equation*}
    where $\mathrm{Id}$ denotes the identity, and the second line uses \eqref{eq:densitykernel} and the bounded sums of the absolute weights of the regression estimate.
    Since $\varrho_{s_e}^{s_e}\sqrt{\log N}\le CN^{-c}$, \eqref{eq:densitygood} gives \eqref{eq:densitymatrix}.

    \emph{Step 6. The variance.}
    Averaged over $\cH$, the factors $R_i-\hat{\EE}[\boldsymbol{R}\mid X_i]$ have bounded conditional second moments given the covariates, because the responses have this property and the sums of the absolute weights are bounded.
    The first average in \eqref{eq:densitymoment} therefore contributes at most $C/N'$.
    For the second average, \eqref{eq:densitykernel} bounds each summand by $C\hn^{-d}$ times $|\psi(X_i)|$, the absolute value of the last factor, and the indicator that $X_i$ and $X_{i'}$ belong to the same cell.
    Conditionally on $\cH$, summands with disjoint pairs of indices are independent.
    A squared summand has expectation at most $C\hn^{-2d}\hn^{d}$, and the product of two summands that share one index has expectation at most $C$, as in Step 2 of the proof of Lemma~\ref{lem:localtests}.
    Counting the two kinds of pairs gives \eqref{eq:densityvar}, and the last inequality there is \eqref{eq:densityscales}.
\end{proof}

\subsubsection{Projection of differences}
The second construction is used under \eqref{eq:diffcondition} and requires no preliminary estimates, so that $\cH$ is empty.
For $x\in H$, let $\cK(x)$ denote the cell that contains $x$.
The moment for a test function $\psi$ and a response vector $\boldsymbol{R}$ is
\begin{equation}
\label{eq:densitydiff}
    \hat{\Gamma}_\psi(\boldsymbol{R})
    =
    \frac{1}{2N'(N'-1)}
    \sum_{1\le i\ne i'\le N'}
    \psi(x_{\cK(X_i)})\Pi_1(X_i,X_{i'})(A_i-A_{i'})(R_i-R_{i'})
    ,
\end{equation}
where $\Pi_1$ is the kernel of the projection with respect to Lebesgue measure.
The function $x\mapsto\psi(x_{\cK(x)})$ differs from $\psi$ by at most $C\hn(1+\log N)^C$, and it coincides with $\psi$ if $H=D$.
The following lemma gives the counterpart of Lemma~\ref{lem:densitythird}, in which $\Gamma_\psi(g)=\langle\psi,fv^2g\rangle_\mu$ for a bounded function $g$ on $H$.

\begin{lemma}[Moments of projected differences]
\label{lem:densitydiff}
    Suppose that the conditions of Proposition~\ref{thm:density} hold with \eqref{eq:diffcondition}.
    Then, for the moment \eqref{eq:densitydiff}, all sufficiently large $N$, every test function $\psi$, and every bounded function $g$ on $H$,
    \begin{equation}
    \label{eq:diffbias}
        \begin{split}
            \bigl|
                \EE_\xi[\hat{\Gamma}_\psi(Y-A\tau(X))]
            \bigr|
            &\le
            C\dn
            ,\quad
            \bigl|
                \EE_\xi[\hat{\Gamma}_\psi(Ag(X))]
            \bigr|
            \le
            C\norm{g}_\mu
            ,
            \\
            \bigl|
                \EE_\xi[\hat{\Gamma}_\psi(Ag(X))]-\Gamma_\psi(g)
            \bigr|
            &\le
            CN^{-c}|g|_H
            .
        \end{split}
    \end{equation}
    Moreover, \eqref{eq:densityvar} holds for this moment without conditioning.
\end{lemma}

\begin{proof}[Proof of Lemma~\ref{lem:densitydiff}]
    On a cell $\cK$, write $\Pi_{\cK}$ for the projection $\Pi_1$ restricted to $\cK$, $\langle\cdot,\cdot\rangle_{\cK}$ and $\norm{\cdot}_{\cK}$ for the inner product and the norm of $L^2(\cK,\dd x)$, and denote the residual of a function from $\Pi_{\cK}$ by a superscript $\perp$.
    Put $e_{\cK}=e-e(x_{\cK})$ and $b_{\cK}=b-b(x_{\cK})$, so that $|e_{\cK}|_{\cK}\le C\hn^{\min\{1,s_e\}}$ and $|b_{\cK}|_{\cK}\le C\hn^{\min\{1,s_b\}}$.

    \emph{Step 1. The mean at the true effect.}
    For the response $R=Y-A\tau(X)$, the conditional mean of $(A_i-A_{i'})(R_i-R_{i'})$ given the covariates is $\{e(X_i)-e(X_{i'})\}\{b(X_i)-b(X_{i'})\}$, which is unchanged when $e$ and $b$ are replaced with $e_{\cK}$ and $b_{\cK}$.
    Expanding this product and using the symmetry of the kernel, we obtain
    \begin{equation*}
        \begin{split}
            \EE_\xi[\hat{\Gamma}_\psi(Y-A\tau(X))]
            &=
            \sum_{\cK\in\cC}\psi(x_{\cK})
            \bigl\{
                \langle fe_{\cK}b_{\cK},\Pi_{\cK}f\rangle_{\cK}
                -\langle fe_{\cK},\Pi_{\cK}(fb_{\cK})\rangle_{\cK}
            \bigr\}
            \\
            &=
            \sum_{\cK\in\cC}\psi(x_{\cK})
            \bigl\{
                \langle(fe_{\cK})^\perp,(fb_{\cK})^\perp\rangle_{\cK}
                -\langle(fe_{\cK}b_{\cK})^\perp,f^\perp\rangle_{\cK}
            \bigr\}
            ,
        \end{split}
    \end{equation*}
    where the second line holds because the two inner products without projections coincide.
    Replacing the factors successively with their Taylor polynomials at $x_{\cK}$ of degrees $k_{s_e}$, $k_{s_b}$, and $k_{s_f}$, whose products belong to the range of $\Pi_{\cK}$, we find
    \begin{equation*}
        \begin{split}
            \vol(\cK)^{-1/2}\norm{(fe_{\cK})^\perp}_{\cK}
            &\le
            C\bigl(
                \hn^{s_e}+\hn^{s_f+\min\{1,s_e\}}
            \bigr)
            ,
            \\
            \vol(\cK)^{-1/2}\norm{(fb_{\cK})^\perp}_{\cK}
            &\le
            C\bigl(
                \hn^{s_b}+\hn^{s_f+\min\{1,s_b\}}
            \bigr)
            ,
            \\
            \vol(\cK)^{-1/2}\norm{(fe_{\cK}b_{\cK})^\perp}_{\cK}
            &\le
            C\bigl(
                \hn^{s_e+\min\{1,s_b\}}+\hn^{s_b+\min\{1,s_e\}}+\hn^{s_f+\min\{1,s_e\}+\min\{1,s_b\}}
            \bigr)
            ,
            \\
            \vol(\cK)^{-1/2}\norm{f^\perp}_{\cK}
            &\le
            C\hn^{s_f}
            .
        \end{split}
    \end{equation*}
    Here, the Taylor polynomials of the two centered functions retain the bounds on $|e_{\cK}|_{\cK}$ and $|b_{\cK}|_{\cK}$.
    Condition \eqref{eq:diffcondition} implies $s_f+\min\{1,s_e\}\ge s_e$ and $s_f+\min\{1,s_b\}\ge s_b$, so that each of the two inner products of residuals is at most $C\vol(\cK)\hn^{S}$.
    Since $\sum_{\cK\in\cC}|\psi(x_{\cK})|\,\vol(\cK)\le C$ and $\hn^S\asymp\dn$, the first bound in \eqref{eq:diffbias} follows.

    \emph{Step 2. The mean for a response $Ag(X)$.}
    Since $A_i^2=A_i$, the conditional mean of $(A_i-A_{i'})\{A_ig(X_i)-A_{i'}g(X_{i'})\}$ given the covariates is $e(X_i)g(X_i)\{1-e(X_{i'})\}+e(X_{i'})g(X_{i'})\{1-e(X_i)\}$.
    The symmetry of the kernel therefore gives
    \begin{equation*}
        \EE_\xi[\hat{\Gamma}_\psi(Ag(X))]
        =
        \sum_{\cK\in\cC}\psi(x_{\cK})\int_{\cK}
        feg\,\Pi_{\cK}[f(1-e)]\,\dd x
        .
    \end{equation*}
    The second bound in \eqref{eq:diffbias} follows from the Cauchy--Schwarz inequality and \eqref{eq:densitykernel}.
    Since $\Pi_{\cK}$ reproduces constants and is bounded in the supremum norm, $\Pi_{\cK}[f(1-e)]$ differs from $f(1-e)$ by at most $C\hn^{\min\{1,s_f,s_e\}}$ on $\cK$.
    Replacing also $\psi(x_{\cK})$ with $\psi$ changes the expectation by at most $C\hn(1+\log N)^C|g|_H$, which proves the third bound in \eqref{eq:diffbias}.

    \emph{Step 3. The variance.}
    The summands of \eqref{eq:densitydiff} are bounded by $C\hn^{-d}|\psi(x_{\cK(X_i)})|\,|R_i-R_{i'}|$ times the indicator that $X_i$ and $X_{i'}$ belong to the same cell, and the responses have bounded conditional second moments.
    The counting argument of Step 6 of the proof of Lemma~\ref{lem:densitythird} therefore gives \eqref{eq:densityvar}.
\end{proof}

\subsubsection{Completion of the proof}
In both constructions, $\Gamma_\psi(g)$ is at least a constant multiple of $\langle\psi,v^2g\rangle_\mu$ when $\psi g\ge0$, by the lower bound on the density.

\begin{proof}[Proof of Proposition~\ref{thm:density}]
    Use the moment \eqref{eq:densitymoment} under \eqref{eq:thirdcondition} and the moment \eqref{eq:densitydiff} under \eqref{eq:diffcondition}, in which case no density estimate is needed.
    By linearity, \eqref{eq:densityvar} extends to the response $Y-A\bar{Q}(X)$, and by \eqref{eq:diffbias} and \eqref{eq:densityapprox}, the bound \eqref{eq:densitybias} also holds for the second construction.

    \emph{Step 1. Intervals and rectangles.}
    Let $H=J$, and form $\hat{G}$ and $\hat{\Gamma}(\phi,Y)$ as in \eqref{eq:normal} with $\hat{\Gamma}(P,\boldsymbol{R})=\hat{\Gamma}_{\varpi P}(\boldsymbol{R})$.
    Let $G_{\cH}=\EE_\xi[\hat{G}\mid\cH]$, and let $\bar{G}$ be the deterministic matrix with $\dir^\top\bar{G}\dir'=\Gamma_{\varpi P_{\dir}}(P_{\dir'})$ for all vectors $\dir$ and $\dir'$.
    For $\norm{\dir}_2=1$, the lower bound on the density, \eqref{eq:vweight}, and \eqref{eq:wdensity} give
    \begin{equation*}
        \dir^\top\bar{G}\dir
        \ge
        c\int_J\varpi^2P_{\dir}^2\,\dd U
        =
        c
        .
    \end{equation*}
    The entries of $\hat{G}$ are moments of responses of the form $AP_{\dir}(X)$, for which the regression estimate uses no outcomes.
    By \eqref{eq:polybounds}, the single summands and the summands indexed by pairs are bounded, up to powers of $1+\log N$, by one and by $\hn^{-d}$ times the indicator of a common cell, respectively.
    The fourth moment calculation in the proof of Lemma~\ref{lem:moments} therefore applies conditionally on $\cH$.
    In that calculation, a product of four centered summands indexed by pairs that involves $i$ distinct observations in $j\le2$ connected groups, with $i\ge2j$, contributes at most
    \begin{equation*}
        (N')^{i-8}\hn^{d(i-j-4)}
        =
        \frac{(N'\hn^d)^{i-2j}\{(N')^2\hn^d\}^{j-2}}{(N')^4\hn^{2d}}
        \le
        C\dn^4
        ,
    \end{equation*}
    by \eqref{eq:densityscales}.
    Hence $\EE_\xi[\norm{\hat{G}-G_{\cH}}^4\mid\cH]\le C(1+\log N)^C\dn^4$.
    Let $\cG_{\cH}$ be the intersection of the event $\{\norm{\hat{G}-G_{\cH}}\le\dn^{1/4}\}$ with the event of \eqref{eq:densitymatrix}, which is the whole sample space for the second construction.
    Its complement has probability at most $C(1+\log N)^C\dn^3+CN^{-2}$.
    On $\cG_{\cH}$, \eqref{eq:densitymatrix} or \eqref{eq:diffbias} gives $\norm{G_{\cH}-\bar{G}}\le CN^{-c}(1+\log N)^C$, so that $\hat{G}$ is invertible and $\norm{\hat{G}^{-1}-\bar{G}^{-1}}\le CN^{-c}$ for large $N$.

    The residual vector $\hat{\Delta}=\hat{\Gamma}(\phi,Y)-\hat{G}\coef_M$ satisfies $\dir^\top\hat{\Delta}=\hat{\Gamma}_{\varpi P_{\dir}}(Y-AQ_M(X))$, and \eqref{eq:densitybias} and \eqref{eq:densityvar} give $\EE_\xi[(\dir^\top\hat{\Delta})^2]\le C\bar{\delta}^2\norm{\dir}_2^2$ for every deterministic vector $\dir$.
    Since $\hat{\coef}-\coef_M=\hat{G}^{-1}\hat{\Delta}$ on $\cG_{\cH}$, we obtain, as in the proof of Lemma~\ref{lem:directional},
    \begin{equation*}
        \begin{split}
            \EE_\xi\bigl[
                \1_{\cG_{\cH}}
                \bigl\{
                    \dir^\top(\hat{\coef}-\coef_M)
                \bigr\}^2
            \bigr]
            &\le
            2\,\EE_\xi\bigl[
                (\dir^\top\bar{G}^{-1}\hat{\Delta})^2
            \bigr]
            +CN^{-2c}\norm{\dir}_2^2\,\EE_\xi\bigl[
                \norm{\hat{\Delta}}_2^2
            \bigr]
            \\
            &\le
            C\bar{\delta}^2\norm{\dir}_2^2\bigl\{
                1+N^{-2c}(1+\log N)^C
            \bigr\}
            \\
            &\le
            C\bar{\delta}^2\norm{\dir}_2^2
            ,
        \end{split}
    \end{equation*}
    where the second line applies the bound on $\dir^\top\hat{\Delta}$ in the direction $(\bar{G}^{-1})^\top\dir$ and in each coordinate direction.
    This is \eqref{eq:directionalgen} with $\cG_{\cH}$ in place of $\cG$.
    The averaging steps in the proofs of Lemma~\ref{lem:upper} and Proposition~\ref{thm:box} use the fit only through this bound and the probability of the complement of the event, and therefore give the upper bounds of Theorem~\ref{thm:fixed} and of Propositions~\ref{thm:rate}, \ref{thm:box}, and~\ref{thm:sensitivity}, including the rate for $\theta_D$ under strong overlap in the exact model.

    \emph{Step 2. General regions.}
    Let $H=D$, and define $\hat{P}$ by \eqref{eq:genfit} with the moments $\hat{\Gamma}_{\cN}=\hat{\Gamma}_{\1_{\cN}}$ of the present section.
    We follow the proof of Lemma~\ref{lem:genfit}, replacing expectations with conditional expectations given $\cH$.
    Let $\hat{\varepsilon}$ be defined as in Step 2 of that proof with this centering, and let $\hat{\varepsilon}_{\cH}$ be the supremum over the test functions of $|\EE_\xi[\hat{\Gamma}_\psi(Y-A\bar{P}(X))\mid\cH]|$.
    By \eqref{eq:densityvar} and the argument for \eqref{eq:genfluct}, and by \eqref{eq:densitybias},
    \begin{equation*}
        \EE_\xi[\hat{\varepsilon}^2]
        \le
        C\dn^2
        ,\quad
        \EE_\xi[\hat{\varepsilon}_{\cH}^2]
        \le
        C\bar{\delta}^2
        .
    \end{equation*}
    The comparison of Step 3 of that proof gives, with the conditional mean evaluated at the realized polynomial,
    \begin{equation*}
        \max_{\varrho,\cN}\varrho^d
        \Bigl|
            \EE_\xi[\hat{\Gamma}_{\cN}(AP(X))\mid\cH]\big|_{P=\hat{g}}
        \Bigr|
        \le
        C\bar{\delta}+2\hat{\varepsilon}_{\cH}+2\hat{\varepsilon}
        .
    \end{equation*}
    Suppose that $|\hat{g}|_D\ge\bar{\delta}$, and let $\cN$ be the set chosen in Step 4 of the proof of Lemma~\ref{lem:genfit}, on which $\hat{g}$ has a constant sign and $|\hat{g}|\ge|\hat{g}|_D/2$.
    Then $|\Gamma_{\1_{\cN}}(\hat{g})|\ge c\,|\hat{g}|_D\,\bar{\varrho}^{d+\gamma}$ by \eqref{eq:thickness}.
    On the event of \eqref{eq:densitymatrix}, the conditional mean differs from $\Gamma_{\1_{\cN}}(\hat{g})$ by at most $CN^{-c}|\hat{g}|_D$, which is negligible because $\bar{\varrho}$ decreases only logarithmically.
    On the complement of this event, $|\hat{g}|_D\le C$ by the bounds on the coefficients.
    Consequently,
    \begin{equation*}
        \bigl\{
            \EE_\xi[|\hat{g}|_D^2]
        \bigr\}^{1/2}
        \le
        C\bar{\varrho}^{-2d-\gamma}\bigl\{
            \bar{\delta}
            +\bigl(
                \EE_\xi[\hat{\varepsilon}_{\cH}^2]
            \bigr)^{1/2}
            +\bigl(
                \EE_\xi[\hat{\varepsilon}^2]
            \bigr)^{1/2}
        \bigr\}
        +CN^{-1}
        \le
        C\bar{\delta}\cL(\bar{\delta})^C
        ,
    \end{equation*}
    which is the third bound in \eqref{eq:genlocal}.
    The first two bounds there do not depend on the moments, and Step 1 of the proof of Proposition~\ref{thm:general}(a) gives the upper bounds of that proposition and of \eqref{eq:generalsens}.

    \emph{Step 3. Uniformity.}
    All the constants above depend on $F$ only through the common bounds of the family $\cF$, so that the upper bounds hold uniformly over $\cF$.
    The estimators do not use $F$, and under \eqref{eq:diffcondition}, they use no estimate of the density.
\end{proof}

The lower bounds of Propositions~\ref{thm:general}(a), \ref{thm:rate}, \ref{thm:box}, and~\ref{thm:sensitivity} use a single covariate distribution in each test.
They therefore remain valid for the risk \eqref{eq:familyrisk}, which together with Proposition~\ref{thm:density} gives \eqref{eq:familyprofile}.

\begin{remark}[Three estimation errors]
\label{rem:densitythird}
    In \eqref{eq:densitymean}, the density estimate enters only through the term $\langle\psi\varepsilon_e,(\Pi_f-\tilde{\Pi}_{\hat{f}})\varepsilon_b\rangle_\mu$, which is a product of the errors of three estimates computed from independent samples.
    Its mean square is controlled cell by cell in \eqref{eq:densitythird}, and no uniform bound on the error of the density estimate is required.
    The centering by $\hat{e}$ and by the regression estimate is what removes the first-order bias of the example at the beginning of this section.
\end{remark}

\subsection{Proof of Proposition~\ref{thm:unknown}}
\label{proof:unknown}

A pair of nearby subjects who receive different treatments can occur in the overlap region, but also at a boundary between two deterministic treatment rules.
Lemma~\ref{lem:select} therefore selects the region of the fit by requiring that such pairs cover an entire neighborhood.
For intervals and rectangles, Lemma~\ref{lem:zeros} uses a further sample to estimate where the treatment variance vanishes within the selected region.

\subsubsection{Selection of a subset of the overlap region}
We first describe the selection and state its properties.
The estimator uses independent samples of sizes proportional to $N$ for the selection of the region, for the estimation of the zeros when it is required, and for each stage of the fit and of the averaging, which changes the bounds by constant factors only.
Let $N'$ denote the size of the samples used for the selection and for the zeros.
The final estimate is clipped to $[-2B,2B]$, and it is set to zero if a selection is empty.
We call an event negligible if its probability is $o(N^{-C})$ for every fixed $C>0$.
Since $|\theta|\le2B$, negligible events do not affect the rates.

The selection uses the three scales
\begin{equation*}
    \varrho_N
    =
    \exp\bigl\{
        -(\log N)^{1/2}
    \bigr\}
    ,\quad
    \varrho_N'
    =
    \exp\bigl\{
        -(\log N)^{1/4}
    \bigr\}
    ,\quad
    \varrho_N''
    =
    (\varrho_N')^{1/2}
    ,
\end{equation*}
which satisfy $\varrho_N=o((\varrho_N')^{\kappa})$ for every fixed $\kappa$.
In the first sample, consider all pairs of subjects who receive different treatments and whose covariates are at distance at most $\varrho_N$, and let $\cS_N$ be the set of the midpoints of their covariates.
Partition $J$ into congruent closed cubes of side between $\varrho_N'/2$ and $\varrho_N'$.
A cube $\cK$ is retained if
\begin{equation*}
    \sup_{x\in J:\,\dist(x,\cK)\le\varrho_N'}\dist(x,\cS_N)
    \le
    2\varrho_N
    ,
\end{equation*}
where the distance to the empty set is infinite.
Let $\hat{D}$ be the union of the retained cubes.
The following lemma shows that $\hat{D}$ is a subset of $D$ that retains the local properties of $D$ at all radii that are large relative to $\varrho_N'$.

\begin{lemma}[Selected region]
\label{lem:select}
    Suppose that the conditions of Section~\ref{sec:unknown} hold.
    Then $\hat{D}\subseteq D$ almost surely for all sufficiently large $N$.
    Moreover, there are constants $C',c>0$ such that, outside a negligible event,
    \begin{equation}
    \label{eq:innervariance}
        \sup_{x\in D}\dist(x,\hat{D})
        \le
        C'\varrho_N'
        ,\quad
        \inf_{x\in D}\int_{\hat{D}\cap\ball(x,\varrho)}v^2\,\dd F
        \ge
        c\varrho^{d+\gamma}
        \quad(C'\varrho_N'\le\varrho\le c)
        .
    \end{equation}
\end{lemma}

\begin{proof}[Proof of Lemma~\ref{lem:select}]
    \emph{Step 1. Pairs cover the overlap region.}
    Cover $D$ by $O(\varrho_N^{-d})$ balls of radius $\varrho_N/4$ centered in $D$.
    Since $e$ and $1-e$ are both at least $v^2$, \eqref{eq:thickness} shows that a subject lies in a given ball and receives a given treatment with probability at least $c\varrho_N^{d+\gamma}$.
    If both treatments occur in a ball, the ball contains a point of $\cS_N$.
    Hence
    \begin{equation}
    \label{eq:onesidecover}
        \PP_\xi\Bigl\{
            \sup_{x\in D}\dist(x,\cS_N)>\varrho_N
        \Bigr\}
        \le
        C\varrho_N^{-d}\exp\bigl(
            -cN'\varrho_N^{d+\gamma}
        \bigr)
        ,
    \end{equation}
    so that this event is negligible.
    This bound does not exclude points of $\cS_N$ far from $D$.

    \emph{Step 2. No cube that meets $E$ is retained.}
    Let $\cK$ be a cube that contains a point $x\in E$.
    By \eqref{eq:pure} with $\varrho=\varrho_N'$, there is a ball $\ball(x',c_\kappa(\varrho_N')^{\kappa})\subseteq E\cap\ball(x,\varrho_N')$ on which a single treatment is received almost surely.
    If $\dist(x',\cS_N)\le2\varrho_N$, the two subjects of the corresponding pair have covariates within $5\varrho_N/2$ of $x'$, and hence in this ball for large $N$, which has probability zero.
    Since $\dist(x',\cK)\le\varrho_N'$ and there are finitely many cubes, almost surely no cube that meets $E$ is retained, which proves $\hat{D}\subseteq D$.

    \emph{Step 3. Interior cubes are retained.}
    On the complement of the event in \eqref{eq:onesidecover}, a cube that contains a point $x\in D$ with $\dist(x,E)>(2+\sqrt{d})\varrho_N'$ is retained, because every point of $J$ within $\varrho_N'$ of this cube belongs to $D$.
    Let $x\in D$ and $C'\varrho_N'\le\varrho\le c$, where $c\le\min\{\varrho_\kappa,\varrho_0\}$.
    By the first condition of Section~\ref{sec:unknown}, $D\cap\ball(x,\varrho)$ contains a ball of radius $c_\kappa\varrho$, and the concentric ball of half this radius is contained in $\hat{D}$ if $C'$ is sufficiently large.
    This proves the first bound in \eqref{eq:innervariance}, and \eqref{eq:thickness} at the center of this ball proves the second.
\end{proof}

We condition on a selection that satisfies \eqref{eq:innervariance}.
Since the set of possible unions of cubes is finite for each $N$, all coverings and partitions used below can be fixed in advance for each possible value of $\hat{D}$.

\subsubsection{Estimation of the zeros}
For intervals and rectangles, we also select the sides and estimate the zeros of the reference probability.
For each coordinate, take the smallest closed interval that contains the projection of $\hat{D}$, and replace it with $[-1,1]$ if both of its endpoints are within $\varrho_N''$ of the endpoints of $[-1,1]$.
Let $\hat{I}_i$ denote the resulting intervals and $\hat{D}'$ their product.
By \eqref{eq:innervariance}, for large $N$ the replacement is made exactly for the unrestricted coordinates, so that $\hat{D}'\subseteq D$ and
\begin{equation}
\label{eq:endpoints}
    \hat{I}_i
    \subseteq
    I_i
    \subseteq
    \bigl\{
        x_i\in[-1,1]:\dist(x_i,\hat{I}_i)\le C'\varrho_N'
    \bigr\}
    \quad(1\le i\le d)
    .
\end{equation}
Let $\cA$ be the set of coordinates with a zero in \eqref{eq:boxzero}, with $\cA=\{1\}$, $\gamma_1=\gamma$, and $\iota_{\ast1}=\iota_\ast$ in the setting of \eqref{eq:powerzero} and $\cA=\varnothing$ under Assumption~\ref{ass:overlap}(i).
Write $X^{(i)}$ for the $i$th coordinate of $X$.
Divide each $\hat{I}_i$ into disjoint intervals of equal length between $\varrho_N''$ and $2\varrho_N''$.
For such an interval $\cK_\iota$ with midpoint $\iota$ and length $\len(\cK_\iota)$, let $\hat{e}_i(\iota)$ be the smaller of the two normalized treatment frequencies in a second sample of size $N'$,
\begin{equation*}
    \hat{e}_i(\iota)
    =
    \min_{j\in\{0,1\}}
    \frac{1}{N'\len(\cK_\iota)}
    \sum_{i'=1}^{N'}
    \1\{X_{i'}\in\hat{D}',\ X_{i'}^{(i)}\in\cK_\iota,\ A_{i'}=j\}
    ,
\end{equation*}
and let $\hat{e}_i$ denote the minimum of $\hat{e}_i(\iota)$ over the midpoints $\iota$ of the $i$th coordinate.
Define
\begin{equation*}
    \hat{\cA}
    =
    \bigl\{
        i:\hat{e}_i\le(\varrho_N'')^{1/2}
    \bigr\}
    ,\quad
    \hat{\gamma}_i
    =
    \Biggl\lceil
        \frac{\log\hat{e}_i}{\log\varrho_N''}
    \Biggr\rceil+1
    \quad
    (i\in\hat{\cA})
    ,
\end{equation*}
and for $i\in\hat{\cA}$, let $\hat{\iota}_i$ be the smallest midpoint at which $\hat{e}_i(\iota)$ attains its minimum.
A selection with $\hat{e}_i=0$ for some $i$ is treated as empty.
The following lemma shows that these estimates identify the coordinates with a zero and approximate its location and its order.

\begin{lemma}[Estimated zeros]
\label{lem:zeros}
    Suppose that the conditions of Section~\ref{sec:unknown} hold for a rectangle or an interval, and that \eqref{eq:endpoints} holds.
    Then, outside a negligible event and for all sufficiently large $N$,
    \begin{equation}
    \label{eq:zerobounds}
        \hat{\cA}
        =
        \cA
        ,\quad
        |\hat{\iota}_i-\iota_{\ast i}|
        \le
        C\varrho_N''
        ,\quad
        \gamma_i\le\hat{\gamma}_i\le\gamma_i+3
        \quad(i\in\cA)
        .
    \end{equation}
\end{lemma}

\begin{proof}[Proof of Lemma~\ref{lem:zeros}]
    Let $\bar{e}_i(\iota)$ denote the smaller of the two expectations of the normalized frequencies in the definition of $\hat{e}_i(\iota)$, given the selected intervals.

    \emph{Step 1. Population frequencies.}
    We show that
    \begin{equation}
    \label{eq:binorders}
        \bar{e}_i(\iota)
        \asymp
        \begin{cases}
            (|\iota-\iota_{\ast i}|+\varrho_N'')^{\gamma_i} & \text{if }i\in\cA,\\
            1 & \text{if }i\notin\cA.
        \end{cases}
    \end{equation}
    By the bounds on the density on $D$ and by \eqref{eq:boxzero}, the probability of one treatment is comparable to the product in \eqref{eq:boxzero}, and the probability of the other is bounded below.
    The factors of this product for the coordinates other than $i$ have integrals over the selected intervals that are bounded above and away from zero.
    For $i\in\cA$, we average $|x_i-\iota_{\ast i}|^{\gamma_i}$ over $\cK_\iota$.
    This average is at most a constant multiple of the first line of \eqref{eq:binorders}.
    If $|\iota-\iota_{\ast i}|\ge2\varrho_N''$, the distance to $\iota_{\ast i}$ on $\cK_\iota$ is at least half its value at the midpoint.
    Otherwise, at least half of $\cK_\iota$ is at distance at least $\varrho_N''/4$ from $\iota_{\ast i}$.
    This proves the lower bound, also for a zero that lies outside $\hat{I}_i$.

    \emph{Step 2. Empirical frequencies.}
    Let $\gamma_{\max}=\max(\{0\}\cup\{\gamma_i:i\in\cA\})$.
    By \eqref{eq:binorders}, each of the counts in the definition of $\hat{e}_i(\iota)$ has expectation at least $cN'(\varrho_N'')^{1+\gamma_{\max}}$.
    A multiplicative Chernoff bound and a union bound over the $O(1/\varrho_N'')$ counts show that, outside an event of probability at most
    \begin{equation*}
        \frac{C}{\varrho_N''}\exp\bigl\{
            -cN'(\varrho_N'')^{1+\gamma_{\max}}
        \bigr\}
        ,
    \end{equation*}
    which is negligible, all counts are within a factor two of their expectations.
    On the complement of this event, $\hat{e}_i(\iota)\asymp\bar{e}_i(\iota)$ for all $i$ and $\iota$.
    By \eqref{eq:endpoints}, some midpoint is within $2\varrho_N''$ of each zero, so that \eqref{eq:binorders} gives $\hat{e}_i\asymp(\varrho_N'')^{\gamma_i}$ for $i\in\cA$ and $\hat{e}_i\asymp1$ for $i\notin\cA$.

    \emph{Step 3. Conclusion.}
    Since $\gamma_i\ge1$, the preceding bounds give $\hat{\cA}=\cA$ for large $N$.
    For $i\in\cA$, the minimizing midpoint satisfies $(|\hat{\iota}_i-\iota_{\ast i}|+\varrho_N'')^{\gamma_i}\le C(\varrho_N'')^{\gamma_i}$ by \eqref{eq:binorders}, which is the second bound in \eqref{eq:zerobounds}.
    Finally, $\log\hat{e}_i/\log\varrho_N''$ differs from $\gamma_i$ by $O(1/|\log\varrho_N''|)$, which gives the third bound for large $N$.
\end{proof}

\subsubsection{Completion of the proof}
The estimators of the preceding sections retain their properties when they are formed on the selected region, and an example shows that consistency can fail without \eqref{eq:pure}.

\begin{proof}[Proof of Proposition~\ref{thm:unknown}]
    We condition on selections that satisfy \eqref{eq:innervariance} and, for intervals and rectangles, \eqref{eq:endpoints} and \eqref{eq:zerobounds}.
    By Lemmas~\ref{lem:select} and~\ref{lem:zeros}, the complement of this event is negligible.

    \emph{Step 1. General regions.}
    We use the estimator of Section~\ref{proof:general} with $\hat{D}$ in place of $D$ in the fit.
    For every mesh $h=o(\varrho_N')$, a ball of radius $h/3$ centered in $\hat{D}$ contains a ball of radius $ch$ in a retained cube.
    The density of $F|_D$ is bounded below almost everywhere on $D$ by Assumption~\ref{ass:mass} and Lebesgue's differentiation theorem.
    The cells defined before Lemma~\ref{lem:localtests}, formed on $\hat{D}$, therefore have probabilities comparable to $h^d$, and the Gram matrices in the argument for \eqref{eq:kernelbound} satisfy the same bounds.
    The same holds at the radii $\varrho_s$ of Section~\ref{proof:density}, which decrease polynomially, with $\hat{D}$ in place of $H$ in the preliminary estimates.
    If $F$ is supplied, it can be restricted to $\hat{D}$.
    The smoothness conditions on $D$ hold on every subset of $D$.
    Hence Lemma~\ref{lem:localtests}, and Lemmas~\ref{lem:densitythird} and~\ref{lem:densitydiff} when $F$ is not supplied, hold with $\hat{D}$ in place of $D$, and so do the first three steps of the proof of Lemma~\ref{lem:genfit}.

    Step 4 of that proof, in which Lemma~\ref{lem:sign} is applied on $D$ itself, is adapted as follows.
    The radius $\bar{\varrho}$ is at least $c(1+\log N)^{-\ell_4}$, so that $\varrho_N'=o(\bar{\varrho})$.
    Suppose that $|\hat{g}|_D\ge\bar{\delta}$, let $x_\ast$ be a maximizer of $|\hat{g}|$ on $D$, and let $\cN$ be the union of the cells of $\hat{D}$ that intersect the ball of radius $2\bar{\varrho}$ around a center of the cover within $\bar{\varrho}$ of $x_\ast$.
    Then
    \begin{equation*}
        \hat{D}\cap\ball(x_\ast,\bar{\varrho})
        \subseteq
        \cN
        \subseteq
        D\cap\ball(x_\ast,4\bar{\varrho})
        ,\quad
        \int_{\cN}v^2\,\dd F
        \ge
        c\,\bar{\varrho}^{d+\gamma}
        ,
    \end{equation*}
    where the inclusions use $h=o(\bar{\varrho})$ and the inequality follows from \eqref{eq:innervariance}.
    By \eqref{eq:signball}, $\hat{g}$ has a constant sign on $\cN$ and $|\hat{g}|\ge|\hat{g}|_D/2\ge|\hat{g}|_{\hat{D}}/2$ there.
    The bound \eqref{eq:genpower}, or its counterpart in Step 2 of the proof of Proposition~\ref{thm:density}, therefore gives $|\Gamma_{\cN}(\hat{g})|\ge c\,|\hat{g}|_D\,\bar{\varrho}^{d+\gamma}$.
    Hence \eqref{eq:genlocal} holds, and Step 1 of the proof of Proposition~\ref{thm:general}(a) gives the upper bound of \eqref{eq:generalsens} for $\theta$.

    \emph{Step 2. Stability of the coordinate maps.}
    For intervals and rectangles, we first record the effect of the errors \eqref{eq:endpoints} on the maps of Lemma~\ref{lem:coordinate}.
    Recall the conformal maps $\varphi_{\rho_1}$ from $\cE_{\rho_1}$ onto $\UD$ used in the proof of that lemma, and that $\cJ(\rho_1)=(\rho_1+\rho_1^{-1})/2$ is the larger semiaxis of $\cE_{\rho_1}$.
    For $\rho_2>\rho_1>1$, a comparison of the semiaxes gives $\{\cJ(\rho_2)/\cJ(\rho_1)\}\cE_{\rho_1}\subseteq\cE_{\rho_2}$.
    Applying Schwarz's lemma to the map $\zeta\mapsto\varphi_{\rho_2}(\{\cJ(\rho_2)/\cJ(\rho_1)\}\varphi_{\rho_1}^{-1}(\zeta))$ at $\zeta=\varphi_{\rho_1}(\cJ(\rho_1)/\cJ(\rho_2))$, we obtain, locally uniformly in $\rho_1$,
    \begin{equation*}
        \varphi_{\rho_1}(1)-\varphi_{\rho_2}(1)
        \ge
        \varphi_{\rho_1}(1)-\varphi_{\rho_1}\Biggl(
            \frac{\cJ(\rho_1)}{\cJ(\rho_2)}
        \Biggr)
        \ge
        c(\rho_2-\rho_1)
        ,
    \end{equation*}
    where the last inequality holds because the derivatives of $\rho_1\mapsto\cJ(\rho_1)$ and of $\varphi_{\rho_1}$ on the real segment are positive and continuous.
    The inverse of $\rho_1\mapsto\varphi_{\rho_1}(1)$ is therefore locally Lipschitz.
    The series \eqref{eq:diskmap} and its derivatives converge uniformly on compact neighborhoods of the real segments used in the construction.
    Applying the inverse function theorem to the maps of the disk, we find that the parameter $\hat{\lambda}$ and the map $\hat{z}$ of Lemma~\ref{lem:coordinate} for a selected interval $\hat{I}$ and those for the corresponding interval $I$ satisfy
    \begin{equation}
    \label{eq:mapstability}
        |\hat{\lambda}-\lambda|+|\hat{z}-z|_{[-1,1]}
        \le
        C\varrho_N'
        ,\quad
        |\beta_{\hat{I}}-\beta_I|_{[-1,1]}
        \le
        C\varrho_N''
        ,
    \end{equation}
    where the second bound uses \eqref{eq:planar} and the H\"older continuity of $\log\Lambda$ with exponent $1/2$ on compact real intervals.
    Since $\varrho_N''\log N\to0$, the ratio of the integrands of \eqref{eq:profile} for $\hat{I}$ and for $I$ tends to one uniformly in $\dn\le\delta\le B$.
    Taking minima over the coordinates gives the same conclusion for the rate in \eqref{eq:boxsens}.

    \emph{Step 3. The estimated weight.}
    Let $Z$ be the map with coordinates $\hat{z}_i$ constructed on the selected intervals, with the identity on unrestricted coordinates, and define
    \begin{equation*}
        \hat{\varpi}(y)
        =
        \prod_{i\in\hat{\cA}}
        \Biggl(
            \frac{y_i-\hat{z}_i(\hat{\iota}_i)}{2}
        \Biggr)^{2\hat{\gamma}_i}
        ,
    \end{equation*}
    where the empty product is one.
    By \eqref{eq:zerobounds} and the bounds on the derivatives of $\hat{z}_i$, each factor at $y=Z(x)$ with $x\in\hat{D}'$ is at most $C(|x_i-\iota_{\ast i}|^{\gamma_i}+\varrho_N'')$.
    Expanding the product and using \eqref{eq:boxzero}, we obtain
    \begin{equation*}
        0
        \le
        \hat{\varpi}(Z(x))
        \le
        C\bigl\{
            v(x)^2+\varrho_N''
        \bigr\}
        \quad(x\in\hat{D}')
        .
    \end{equation*}
    The term $\varrho_N''$ allows for a positive weight at a zero of $v$.
    Let $\mu$ be the image of $F|_{\hat{D}'}$ under $Z$, whose density is bounded above and away from zero on $J$, and let $P$ be a polynomial in the space of the fit with $\norm{\hat{\varpi}P}_U=1$.
    Successive applications of \eqref{eq:remez} in the coordinates in $\hat{\cA}$ give $\norm{P}_U^2\le C(1+\log N)^C$, uniformly in the estimated locations, because the integers $\hat{\gamma}_i$ are bounded.
    Since $0\le\hat{\varpi}\le1$ on $J$,
    \begin{equation}
    \label{eq:integratedweight}
        \begin{split}
            \int_J\hat{\varpi}\,(v^2\circ Z^{-1})P^2\,\dd\mu
            &\ge
            c\norm{\hat{\varpi}P}_U^2-C\varrho_N''\norm{P}_U^2
            \\
            &\ge
            c-C\varrho_N''(1+\log N)^C
            \\
            &\ge
            \frac{c}{2}
        \end{split}
    \end{equation}
    for all sufficiently large $N$.

    \emph{Step 4. Intervals and rectangles.}
    We use the estimator \eqref{eq:estimateS} with the maps $\hat{z}_i$, the weight $\hat{\varpi}$, and the fit on $\hat{D}'$.
    The bound \eqref{eq:integratedweight} replaces \eqref{eq:vweight} in the lower bounds for the matrix $G$.
    Indeed, in \eqref{eq:paircond}, the second evaluation of the polynomial can be replaced with the first at a cost of $O(\hn(1+\log N)^C)$ by \eqref{eq:polybounds}, after which the two coefficients sum to at least the treatment variance at the first point.
    In \eqref{eq:tuplemoment}, the same replacement leaves the diagonal entries of the projection multiplied by the treatment variances, plus a nonnegative term, and the projection has trace at least one, whereas the variances differ by $O(\hn^{\min\{1,s_e\}})$ within a cell.
    With the lower bound in \eqref{eq:cellprob}, both moments give a constant multiple of the integral in \eqref{eq:integratedweight}, up to $o(1)$.
    For \eqref{eq:projectmoment}, this integral is the leading term by the proof of Lemma~\ref{lem:smoothmom}, and for the two constructions of Section~\ref{proof:density}, the leading term is this integral or the same integral with an additional factor $f$, which is bounded below.
    The remaining bounds of Sections~\ref{proof:dir} and~\ref{proof:density} hold conditionally, because the maps $\hat{z}_i$ and their inverses have uniformly bounded derivatives of every fixed order on the relevant intervals, as in Step 5 of the proof of Proposition~\ref{thm:box}.
    The same uniformity applies to Lemma~\ref{lem:growth} and to \eqref{eq:boxgrowth}, in which each factor of $\hat{\varpi}$ is bounded below at a fixed positive distance outside $[-1,1]$, uniformly in $\hat{\iota}_i$, as required for \eqref{eq:boxone}.
    The separated mass of Assumption~\ref{ass:interval} remains separated from the smaller interval.

    The bounds of Lemma~\ref{lem:directional} and the averaging steps in the proofs of Lemma~\ref{lem:upper} and Proposition~\ref{thm:box} therefore apply with the selected intervals and the estimated weight.
    In the class \eqref{eq:relax}, the fit on $\hat{D}'$ uses the tolerance $\epsilon_D$, and the average over the population of the residual is at most $\epsilon_D+F(E)\epsilon_E$, including the part on $D\setminus\hat{D}'$.
    By \eqref{eq:mapstability}, the resulting bounds for the selected intervals are of the same order as the bounds for the intervals $I_i$.
    This gives the upper bounds for $\theta$ in the settings of Theorem~\ref{thm:fixed} and of Propositions~\ref{thm:rate}, \ref{thm:box}, and~\ref{thm:sensitivity}.

    \emph{Step 5. Failure of consistency without \eqref{eq:pure}.}
    Let $d=1$, let $F$ be the uniform distribution on $[-1,1]$, and let $D_0=[-1,0]$ and $D_1=[0,1]$.
    In experiment $j\in\{0,1\}$, the overlap region is $D_j$, the effect is the constant $\tau=jc$ with a fixed $0<c<\min\{B,1/8\}$, and $e=b=1/2$ on $D_j$.
    Divide each of the two intervals into $N^4$ cells of equal length.
    On the interval other than $D_j$, draw an independent fair value of $e$ in $\{0,1\}$ for each cell and put $b=1/2+e(1-2j)c$.
    The potential outcomes are conditionally independent Bernoulli variables with means $b$ and $b+jc$, independent of the treatment given $X$.
    Every realization satisfies the smoothness conditions on its overlap region.

    The probability that two of the $2N$ subjects have covariates in the same cell is at most $\binom{2N}{2}/(2N^4)=O(N^{-2})$.
    Let $\QQ_j$ denote the mixture of the sample distributions in experiment $j$ over the values of $e$, and let $\boldsymbol{X}$ denote the covariates.
    Given covariates in distinct cells, integrating out the values of $e$ gives independent pairs $(A_i,Y_i)$ with
    \begin{equation*}
        \QQ_j(A_i=1\mid\boldsymbol{X})
        =
        \frac{1}{2}
        ,\quad
        \EE_{\QQ_j}[Y_i\mid\boldsymbol{X},A_i]
        =
        \frac{1}{2}+cA_i\1\{X_i>0\}
    \end{equation*}
    in both experiments.
    Indeed, on the interval with deterministic treatment, the observed mean is $1/2+A_i(1-j)c$, and on $D_j$, it is $1/2+A_ijc$.
    Hence $\TV(\QQ_0,\QQ_1)=O(N^{-2})$, whereas the values of $\theta$ in the two experiments differ by $c$.
    Lemma~\ref{lem:testing} gives a lower bound of $c/4$ for the worst-case RMSE over the two experiments for large $N$, so that no estimator is uniformly consistent.
\end{proof}

\subsection{Proof of Propositions~\ref{thm:sensitivity} and~\ref{prop:allsens} and of Corollary~\ref{cor:orders}}
\label{proof:sensitivity}
The upper bounds were obtained in Sections~\ref{proof:general}, \ref{proof:rate}, and~\ref{proof:box}.
Each lower bound combines the statistical lower bound in the exact model with two effects that vanish on the overlap region, one for each kind of misspecification.
For an effect that vanishes on $D$, the following lemma gives a lower bound that does not depend on $N$, in which $\cT'$ denotes any class of bounded measurable effects containing zero.

\begin{lemma}[Effects that vanish on the overlap region]
\label{lem:equivalent}
    In the fixed-gap experiment, if $\tau_1\in\cT'$ vanishes on $D$, then, for $H\in\{J,E\}$ and every $N\ge1$,
    \begin{equation*}
        \risk_N(\theta_H;\cT')
        \ge
        \frac{|F\tau_1|}{2\sqrt{2}}
        ,
    \end{equation*}
    and $\theta$ is not identified in $\cM(\cT')$ if $F\tau_1\ne0$.
\end{lemma}

\begin{proof}[Proof of Lemma~\ref{lem:equivalent}]
    Fix a common admissible propensity score, using the given score when it is known.
    For $\tau=0$ and $\tau=\tau_1$, take $Y(j)=(j-e(X))\tau(X)+\varepsilon_j$ for $j=0,1$, where $\varepsilon_0$ and $\varepsilon_1$ are independent standard Gaussian errors that are independent of $(X,A)$.
    The control regression $-e\tau$ vanishes on $D$, and $Y=\varepsilon_A$ almost surely since the effect is zero on $D$ and $A=e(X)$ off $D$.
    The two distributions therefore induce the same distribution of $O$, whereas the values of $\theta_H$ are $0$ and $F[\1_H\tau_1]=F\tau_1$.
    This proves the last assertion, and Lemma~\ref{lem:testing} with $\TV(\QQ_0,\QQ_1)=0$ gives the bound on the risk.
\end{proof}

\begin{proof}[Proof of Propositions~\ref{thm:sensitivity} and~\ref{prop:allsens}]
    Throughout the proof, $H\in\{J,E\}$.
    We use two facts that hold in all three settings.
    First, $\cT(B,\rho)\subseteq\cT_m(\epsilon_D,\epsilon_E)$, so that the risk over the relaxed class is at least the risk in the exact model.
    Second, the function $\epsilon_E\1_E$ belongs to $\cT_m(\epsilon_D,\epsilon_E)$, as one sees by taking $g=0$ in \eqref{eq:relax}, and it vanishes on $D$, so that Lemma~\ref{lem:equivalent} gives
    \begin{equation}
    \label{eq:lowout}
        \risk_N(\theta_H;\cT_m(\epsilon_D,\epsilon_E))
        \ge
        \frac{F(E)\epsilon_E}{2\sqrt{2}}
        .
    \end{equation}

    \emph{Step 1. General regions.}
    The upper bound in \eqref{eq:generalsens} is \eqref{eq:genupper}.
    For the lower bound, let $\varepsilon>0$.
    If $\epsilon_m\le\dn$, then $\bar{\delta}\le2\dn$, and Step 2 of the proof of Proposition~\ref{thm:general}(a) gives a lower bound of $c_\varepsilon\dn^{\vartheta_\varepsilon}\ge c_\varepsilon\bar{\delta}^{\vartheta+\varepsilon}$.
    If $\epsilon_m>\dn$, let $g_{\epsilon_m}$ be the polynomial of Lemma~\ref{lem:genlfe} at $\delta=\epsilon_m$, with $c'$ so small that $E_j(g_{\epsilon_m})\le(B/2)\rho^{-j}$ for all $j\ge0$, and define
    \begin{equation*}
        g
        =
        g_{\epsilon_m}-\frac{B\rho^{-m}}{\epsilon_m}\min\Biggl\{
            g_{\epsilon_m},\frac{\epsilon_m}{2}
        \Biggr\}
        ,\quad
        \tau_1
        =
        g-\frac{\epsilon_D}{\epsilon_m}\1_D\min\Biggl\{
            g_{\epsilon_m},\frac{\epsilon_m}{2}
        \Biggr\}
        .
    \end{equation*}
    The function $g$ is continuous and satisfies $E_j(g)\le(B/2)\rho^{-j}+(B/2)\rho^{-m}\le B\rho^{-j}$ for $0\le j\le m$, whereas $|\tau_1-g|_D\le\epsilon_D$ and $\tau_1=g$ on $E$, so that $\tau_1\in\cT_m(\epsilon_D,\epsilon_E)$.
    On $D$, we have $g_{\epsilon_m}\le\epsilon_m/2$ and hence $\tau_1=g_{\epsilon_m}\{1-(B\rho^{-m}+\epsilon_D)/\epsilon_m\}=0$.
    On $E$, we have $\tau_1\ge g_{\epsilon_m}-\epsilon_m/2$.
    Since $0\le R_\ast\le1$ on $J$, Lemma~\ref{lem:equivalent} and \eqref{eq:genlfe} give
    \begin{equation*}
        \risk_N(\theta_H;\cT_m(\epsilon_D,\epsilon_E))
        \ge
        \frac{F[\1_Eg_{\epsilon_m}]-\epsilon_m/2}{2\sqrt{2}}
        \ge
        c_\varepsilon\epsilon_m^{\vartheta_\varepsilon}
        \ge
        c_\varepsilon\bar{\delta}^{\vartheta+\varepsilon}
        ,
    \end{equation*}
    where the second inequality uses $\vartheta_\varepsilon<1$ and the third uses $\bar{\delta}\le2\epsilon_m$ and $\vartheta_\varepsilon<\vartheta+\varepsilon$.
    Since the maximum of two lower bounds is at least half their sum, combining the two cases with \eqref{eq:lowout} proves \eqref{eq:generalsens}.

    \emph{Step 2. Intervals.}
    The upper bound in \eqref{eq:sens} is \eqref{eq:upperbound} for the estimator \eqref{eq:estimateS}, which does not depend on $m$, $\epsilon_D$, or $\epsilon_E$.
    For the lower bound, the inclusion of the exact model and Proposition~\ref{thm:rate} give
    \begin{equation}
    \label{eq:lowstat}
        \risk_N(\theta_H;\cT_m(\epsilon_D,\epsilon_E))
        \ge
        c\,\Psi(\dn)
        .
    \end{equation}
    Suppose next that $\epsilon_m>0$, let $\tau_\delta$ be the effect of Lemma~\ref{lem:direction} at $\delta=\epsilon_m/2$, and define
    \begin{equation*}
        g
        =
        \tau_\delta-\frac{B\rho^{-m}}{\epsilon_m}\min\{\tau_\delta,\delta\}
        ,\quad
        \tau_1
        =
        g-\frac{\epsilon_D}{\epsilon_m}\1_D\min\{\tau_\delta,\delta\}
        .
    \end{equation*}
    The function $g$ is continuous and, by \eqref{eq:lfelist} and $0\le\min\{\tau_\delta,\delta\}\le\delta$,
    \begin{equation*}
        E_j(g)
        \le
        \frac{B}{2}\rho^{-j}+\frac{B\rho^{-m}}{\epsilon_m}\,\delta
        =
        \frac{B}{2}\rho^{-j}+\frac{B}{2}\rho^{-m}
        \le
        B\rho^{-j}
    \end{equation*}
    for all integers $0\le j\le m$.
    Moreover, $|\tau_1-g|_D\le\epsilon_D\delta/\epsilon_m\le\epsilon_D$ and $\tau_1=g$ on $E$, so that $\tau_1\in\cT_m(\epsilon_D,\epsilon_E)$.
    On $D$, we have $\tau_\delta\le\delta$ and hence $\tau_1=\tau_\delta\{1-(B\rho^{-m}+\epsilon_D)/\epsilon_m\}=0$, whereas $\tau_1\ge\tau_\delta-\delta$ on $E$.
    By \eqref{eq:lfelist}, \eqref{eq:psiratio}, and \eqref{eq:gain},
    \begin{equation*}
        F\tau_1
        =
        F[\1_E\tau_1]
        \ge
        F\tau_\delta-2\delta
        \ge
        c\,\Psi(\delta)-2\delta
        \ge
        c\,\Psi(\epsilon_m)
        ,
    \end{equation*}
    and Lemma~\ref{lem:equivalent} gives
    \begin{equation}
    \label{eq:lowin}
        \risk_N(\theta_H;\cT_m(\epsilon_D,\epsilon_E))
        \ge
        c\,\Psi(\epsilon_m)
        .
    \end{equation}
    By \eqref{eq:psiratio}, $\Psi(\dn+\epsilon_m)\le C\max\{\Psi(\dn),\Psi(\epsilon_m)\}$, and the lower bound in \eqref{eq:sens} follows from \eqref{eq:lowstat}, \eqref{eq:lowout}, and \eqref{eq:lowin}.

    \emph{Step 3. Rectangles.}
    The upper bound in \eqref{eq:boxsens} is \eqref{eq:boxupper}, for the same estimator.
    For the lower bound, we repeat Step 2 with the effect $\tau_\delta$ of Step 6 of the proof of Proposition~\ref{thm:box}.
    The inclusion of the exact model and \eqref{eq:boxrate} give a lower bound of order $\dn^{\beta}\cL(\dn)^{-(1+\beta)/2}$.
    If $\epsilon_m>0$, the function $\tau_1$ defined as in Step 2 with $\delta=\epsilon_m/2$ belongs to $\cT_m(\epsilon_D,\epsilon_E)$ and vanishes on $D$, and \eqref{eq:boxlfe} gives
    \begin{equation*}
        F\tau_1
        \ge
        F[\1_E\tau_\delta]-\delta
        \ge
        c\,\epsilon_m^{\beta}\cL(\epsilon_m)^{-(1+\beta)/2}
    \end{equation*}
    for all sufficiently small $\epsilon_m$, so that Lemma~\ref{lem:equivalent} gives a lower bound of this order.
    Since $\bar{\delta}\le2\max\{\dn,\epsilon_m\}$ and the function $\delta\mapsto\delta^{\beta}\cL(\delta)^{-(1+\beta)/2}$ is increasing, these two bounds and \eqref{eq:lowout} prove the lower bound in \eqref{eq:boxsens}.
    Under Assumption~\ref{ass:design}(i), the conditions of Proposition~\ref{thm:box} hold with Assumption~\ref{ass:overlap}(i), which proves Proposition~\ref{thm:sensitivity}.
\end{proof}

The corollary follows by evaluating the bound of Proposition~\ref{prop:allsens} at $\epsilon_m=B\rho^{-m_N}$.

\begin{proof}[Proof of Corollary~\ref{cor:orders}]
    Let $\delta_0$ be the constant of Proposition~\ref{prop:allsens}, which we may assume to be at most $B/\exp(1)$, and let $\bar{\delta}=\dn+B\rho^{-m_N}$.

    \emph{Proof of \eqref{eq:orderprofile}.}
    If $\bar{\delta}\le\delta_0$, then Proposition~\ref{prop:allsens} and \eqref{eq:psidensity} give
    \begin{equation*}
        \risk_N(\theta;\cT_{m_N}(0,0))
        \asymp
        \Psi(\bar{\delta})
        \asymp
        B\Biggl(
            \frac{\bar{\delta}}{B}
        \Biggr)^{\beta}\cL(\bar{\delta})^{-(1+\beta)/2}
        .
    \end{equation*}
    Since $\bar{\delta}\asymp\max\{N^{-\alpha},\rho^{-m_N}\}$ and $\cL(\bar{\delta})\asymp1+\min\{\log N,m_N\}$, this is \eqref{eq:orderprofile}.
    If $\bar{\delta}>\delta_0$ and $N$ is large, then $B\rho^{-m_N}>\delta_0/2$, so that $m_N$ is bounded and the right-hand side of \eqref{eq:orderprofile} is bounded above and below by positive constants.
    The risk is at most $B$, because the estimator $\hat{\theta}=0$ has error $|\theta|\le B$.
    For a lower bound, let $m'$ be the smallest integer with $B\rho^{-m'}\le\delta_0/2$, so that $m'>m_N$ and $B\rho^{-m'}>\delta_0/(2\rho)$.
    The classes $\cT_m(0,0)$ decrease as $m$ increases, and Proposition~\ref{prop:allsens} with \eqref{eq:psiratio} gives
    \begin{equation*}
        \risk_N(\theta;\cT_{m_N}(0,0))
        \ge
        \risk_N(\theta;\cT_{m'}(0,0))
        \ge
        c\,\Psi(\dn+B\rho^{-m'})
        \ge
        c\,\Psi\Biggl(
            \frac{\delta_0}{2\rho}
        \Biggr)
        .
    \end{equation*}
    Hence \eqref{eq:orderprofile} holds in both cases.

    \emph{Proof of (i).}
    The right-hand side of \eqref{eq:orderprofile} tends to zero if and only if $\rho^{-m_N}\to0$, that is, if and only if $m_N\to\infty$.

    \emph{Proof of (ii).}
    If $m_N\ge c\log N$ for large $N$, then $\rho^{-m_N}\le N^{-c\log\rho}$ and the right-hand side of \eqref{eq:orderprofile} is $O(N^{-\beta\min\{\alpha,c\log\rho\}})$.
    Conversely, if the risk is $O(N^{-c})$, then \eqref{eq:orderprofile} and $1+\min\{\log N,m_N\}\le1+\log N$ give
    \begin{equation*}
        \rho^{-\beta m_N}
        \le
        CN^{-c}(1+\log N)^{(1+\beta)/2}
        \le
        CN^{-c/2}
        ,
    \end{equation*}
    so that $\liminf_{N\to\infty}m_N/\log N\ge c/(2\beta\log\rho)>0$.

    \emph{Proof of (iii).}
    By \eqref{eq:psidensity}, $\Psi(\dn)\asymp N^{-\alpha\beta}(\log N)^{-(1+\beta)/2}$, and by \eqref{eq:orderprofile},
    \begin{equation*}
        \frac{\risk_N(\theta;\cT_{m_N}(0,0))}{\Psi(\dn)}
        \asymp
        \max\bigl\{
            1,N^{\alpha}\rho^{-m_N}
        \bigr\}^{\beta}
        \Biggl(
            \frac{\log N}{1+\min\{\log N,m_N\}}
        \Biggr)^{(1+\beta)/2}
        .
    \end{equation*}
    Both factors on the right-hand side are bounded below by positive constants.
    If $\alpha\log N/\log\rho-m_N$ is bounded above, then $N^{\alpha}\rho^{-m_N}$ is bounded and $m_N\ge c\log N$ for large $N$, so that both factors are bounded and the risk is of order $\Psi(\dn)$.
    Conversely, if the risk is of order $\Psi(\dn)$, then $N^{\alpha}\rho^{-m_N}$ is bounded, which means that $\alpha\log N/\log\rho-m_N$ is bounded above.
\end{proof}

For the rectangle in Remark~\ref{rem:orders}, use \eqref{eq:boxsens} in place of \eqref{eq:psidensity} in the same argument, with $a_N$ in place of $\Psi(\dn)$.

\subsection{Proof of Theorem~\ref{thm:raresens}}
\label{proof:raresens}
We compare an estimate based on extrapolation with a direct estimate of the same contribution $\theta_E$.
For the lower bound in \eqref{eq:adaptiveE}, we apply the constrained risk argument of \citet{brown1996constrained} to deviations supported on $E$.
We give the calculation in full, because the relevant information depends on $q_N$.
Throughout, the CATE is written as $\tau=g+g_E$ with $g\in\cT(B,\rho)$, $g_E=0$ on $D$, and $|g_E|_E\le\epsilon_E$, so that $|\tau|_J\le2B$.

\begin{proof}[Proof of Theorem~\ref{thm:raresens}]
    \emph{Step 1. Upper bound in \eqref{eq:oracleE}.}
    The estimator $\hat{\theta}_D$ of \eqref{eq:thetaD} uses only the observations on $D$, where $\tau=g$, and its error has root mean square $O(\dn)$.
    Suppose first that $c_N=o(b_N)$.
    Let $\tilde{\theta}_E$ denote the estimator \eqref{eq:thetahat} with $H=E$ if $c_N\asymp a_N$, and the estimator \eqref{eq:jointestimate} with $H=E$ and $\ell_0\ge\ell$ otherwise, which is the case $\ell>0$ of the second parametrization.
    In the first case, the data used for fitting are unchanged, and the target changes by at most $F(E)\epsilon_E$.
    In the second case, the direct estimate $\hat{\theta}_w$ still satisfies \eqref{eq:directweight}, with a larger constant since $|\tau|_J\le2B$.
    Before the final clipping, we have
    \begin{equation*}
        \hat{\theta}_w+L_E(\hat{\coef}^{\top}\phi)-\pr[\1_Eg]
        =
        \bigl\{
            \hat{\theta}_w-\pr[w\tau]
        \bigr\}
        +
        \bigl\{
            L_E(\hat{\coef}^{\top}\phi)-\pr[(\1_E-w)g]
        \bigr\}
        +
        \pr[wg_E]
        ,
    \end{equation*}
    and $|\pr[wg_E]|\le\norm{w}_N\norm{g_E}_N\le\epsilon_E$.
    The first two terms obey the bounds in the proof of \eqref{ub:counts}, and clipping at $B$ does not increase the distance to $\pr[\1_Eg]$.
    The exceptional event $\cG^c$ and the difference between $\pr[\1_Eg]$ and $F[\1_Eg]$ are also bounded as in that proof.
    Since $|F[\1_Eg]-\theta_E|\le F(E)\epsilon_E$, in both cases
    \begin{equation}
    \label{eq:tildebound}
        \bigl\{
            \EE_\xi[(\tilde{\theta}_E-\theta_E)^2]
        \bigr\}^{1/2}
        \le
        C(c_N+\epsilon_E)
        .
    \end{equation}
    Taking $w=\1_E$ in \eqref{eq:weightedmeans} gives a direct estimate of $\theta_E$ with RMSE at most $Cb_N$, again because $|\tau|_J\le2B$.
    For a given tolerance, use $\tilde{\theta}_E$ when $c_N=o(b_N)$ and $c_N+\epsilon_E\le b_N$, and the direct estimate otherwise.
    The mass $F(E)$ is bounded below, and $\dn\le\min\{c_N,b_N\}$ for large $N$.
    Adding $\hat{\theta}_D$ therefore gives the upper bound in \eqref{eq:oracleE}.

    \emph{Step 2. Lower bound in \eqref{eq:oracleE}.}
    The model with $\epsilon_E=0$ is contained in every model considered, so that Theorem~\ref{thm:powers}(a) or (c) gives a lower bound of order $c_N$.
    For a second bound, fix $F$ and a common admissible propensity score, and take $b=1/2$ throughout $J$.
    For $0\le\varepsilon\le\min\{\epsilon_E,1/4\}$, use Bernoulli potential outcomes with the effects $0$ and $\varepsilon\1_E$, drawn independently of each other and of the treatment given $X$.
    Both effects belong to $\cT_\infty(0,\epsilon_E)$.
    Write $\QQ_0$ and $\QQ_\varepsilon$ for the two distributions of the sample.
    Only treated observations on $E$ contribute factors different from one to the likelihood ratio $\dd\QQ_\varepsilon/\dd\QQ_0$, and these factors equal $1+2\varepsilon$ or $1-2\varepsilon$ with equal conditional probability under $\QQ_0$.
    Independence of the $2N$ observations therefore yields
    \begin{equation}
    \label{eq:likelihoodE}
        \EE_{\QQ_0}\Biggl[
            \Biggl(
                \frac{\dd\QQ_\varepsilon}{\dd\QQ_0}
            \Biggr)^2
        \Biggr]
        =
        \{1+4q_NF(E)\varepsilon^2\}^{2N}
        \le
        \exp\{C(\varepsilon/b_N)^2\}
        ,
    \end{equation}
    where the inequality uses $b_N\asymp(Nq_N)^{-1/2}$.
    Take $\varepsilon=c\min\{\epsilon_E,b_N\}$ for a small fixed $c>0$.
    By the Cauchy--Schwarz inequality,
    \begin{equation*}
        \TV(\QQ_0,\QQ_\varepsilon)
        \le
        \frac{1}{2}\Biggl\{
            \EE_{\QQ_0}\Biggl[
                \Biggl(
                    \frac{\dd\QQ_\varepsilon}{\dd\QQ_0}
                \Biggr)^2
            \Biggr]-1
        \Biggr\}^{1/2}
        \le
        \frac{1}{2}
        ,
    \end{equation*}
    and Lemma~\ref{lem:testing} gives a lower bound of order $F(E)\min\{\epsilon_E,b_N\}$.
    The maximum of the two lower bounds is of the order of the right-hand side of \eqref{eq:oracleE}.

    \emph{Step 3. Lower bound in \eqref{eq:adaptiveE}.}
    Suppose that $c_N=o(b_N)$, so that $b_N=o(t_N)$ and $t_N\to0$.
    For $\epsilon_E\le b_N$, the bound \eqref{eq:oracleE} already gives the lower bound in \eqref{eq:adaptiveE}.
    For $\epsilon_E>b_N$, take $\varepsilon=c\min\{\epsilon_E,t_N\}$ in Step 2.
    For $c$ sufficiently small, the right-hand side of \eqref{eq:likelihoodE} is at most $b_N/c_N$, by the definition of $t_N$.
    Let $\hat{\theta}$ be an estimator with $\Err(\hat{\theta},0)\le C_0c_N$.
    Since $\theta=0$ under $\QQ_0$, we have $\EE_{\QQ_0}[\hat{\theta}^2]\le C_0^2c_N^2$, and therefore
    \begin{equation*}
        \begin{split}
            |\EE_{\QQ_\varepsilon}[\hat{\theta}]|
            &\le
            \Biggl\{
                \EE_{\QQ_0}[\hat{\theta}^2]\,
                \EE_{\QQ_0}\Biggl[
                    \Biggl(
                        \frac{\dd\QQ_\varepsilon}{\dd\QQ_0}
                    \Biggr)^2
                \Biggr]
            \Biggr\}^{1/2}
            \\
            &\le
            C_0\sqrt{c_Nb_N}
            \\
            &=
            o(b_N)
            ,
        \end{split}
    \end{equation*}
    where the first line is the Cauchy--Schwarz inequality.
    Since $\theta=F(E)\varepsilon$ under $\QQ_\varepsilon$, Jensen's inequality gives
    \begin{equation*}
        \Err(\hat{\theta},\epsilon_E)
        \ge
        F(E)\varepsilon-|\EE_{\QQ_\varepsilon}[\hat{\theta}]|
        \gtrsim
        \min\{\epsilon_E,t_N\}
        ,
    \end{equation*}
    which is the lower bound in \eqref{eq:adaptiveE} for $\epsilon_E>b_N$.

    \emph{Step 4. One estimator for all tolerances.}
    We need a direct estimate that rarely changes a sufficiently accurate extrapolation, and we use the median of independent estimates on blocks, as in \citet{lugosi2019mean}.
    For a constant $C'>2/\log2$, take an odd integer $k$ between $C'\log(b_N/c_N)$ and $C'\log(b_N/c_N)+2$, and divide the sample into $k$ disjoint blocks of size $2\lfloor N/k\rfloor$.
    Within each block, use its first half for the two outcome means on $E$ and its second half for the fraction of subjects in $E$, and return zero if either treatment group is empty.
    The proof of Lemma~\ref{lem:direct}, with a block size of order $N/k$ and the same probability $q_N$, bounds the mean squared error of each block estimate by $Ckb_N^2$.
    Let $\check{\theta}_E$ be the median of the block estimates.
    If its absolute error exceeds $y$, then at least half of the block errors exceed $y$ in absolute value.
    A union bound over the subsets of blocks, independence, and Chebyshev's inequality give, for $y^2\ge Ckb_N^2$,
    \begin{equation*}
        \PP_\xi(|\check{\theta}_E-\theta_E|>y)
        \le
        2^k\Biggl(
            \frac{Ckb_N^2}{y^2}
        \Biggr)^{k/2}
        .
    \end{equation*}
    Put $\bar{t}_N=C''b_N\sqrt{k}$ with $C''\ge4\sqrt{C}$, so that the right-hand side is at most $2^{-k}(\bar{t}_N/y)^k$ for all $y\ge\bar{t}_N$.
    Writing $(y)_+=\max\{y,0\}$ and using $k>2$ for large $N$, we obtain
    \begin{equation}
    \label{eq:medianexcess}
        \begin{split}
            \EE_\xi\bigl[
                (|\check{\theta}_E-\theta_E|-\bar{t}_N)_+^2
            \bigr]
            &\le
            2^{1-k}\int_{\bar{t}_N}^{\infty}y\Biggl(
                \frac{\bar{t}_N}{y}
            \Biggr)^k\dd y
            \\
            &=
            \frac{2^{1-k}\bar{t}_N^2}{k-2}
            \\
            &\lesssim
            c_N^2
            ,
        \end{split}
    \end{equation}
    where the last line follows from $2^{-k}\le(c_N/b_N)^{C'\log2}$ and $C'\log2>2$.

    With the clipping notation of Section~\ref{sec:upper}, define
    \begin{equation*}
        \hat{\theta}_E^{\mathrm{ad}}
        =
        \check{\theta}_E+\bigl[
            \tilde{\theta}_E-\check{\theta}_E
        \bigr]_{\bar{t}_N}
        ,
    \end{equation*}
    which is the projection of $\tilde{\theta}_E$ onto the interval $[\check{\theta}_E-\bar{t}_N,\check{\theta}_E+\bar{t}_N]$.
    This projection is nonexpansive, it moves $\theta_E$ by $(|\check{\theta}_E-\theta_E|-\bar{t}_N)_+$, and the interval has length $2\bar{t}_N$.
    Hence
    \begin{equation*}
        |\hat{\theta}_E^{\mathrm{ad}}-\theta_E|
        \le
        \min\{|\tilde{\theta}_E-\theta_E|,2\bar{t}_N\}
        +
        (|\check{\theta}_E-\theta_E|-\bar{t}_N)_+
        ,
    \end{equation*}
    and no independence between $\tilde{\theta}_E$ and $\check{\theta}_E$ is needed.
    Since $\bar{t}_N\asymp t_N$, the bounds \eqref{eq:tildebound} and \eqref{eq:medianexcess} give
    \begin{equation*}
        \Bigl\{
            \EE_\xi[(\hat{\theta}_E^{\mathrm{ad}}-\theta_E)^2]
        \Bigr\}^{1/2}
        \lesssim
        \min\{c_N+\epsilon_E,t_N\}
        .
    \end{equation*}
    The estimator $\hat{\theta}_E^{\mathrm{ad}}+\hat{\theta}_D$ does not depend on $\epsilon_E$.
    It attains the upper bound in \eqref{eq:adaptiveE} uniformly over $0\le\epsilon_E\le B$, and at $\epsilon_E=0$, its risk is at most $C_0c_N$ for a sufficiently large fixed $C_0$.
\end{proof}

\subsection{Proofs of the claims in Remarks~\ref{rem:mean}, \ref{rem:tie}, and~\ref{rem:id}}
\label{proof:remarks}
The claims in Remarks~\ref{rem:mean} and~\ref{rem:tie} follow from the lemmas of Section~\ref{sec:proofs}, and the claim in Remark~\ref{rem:id} follows from Lemma~\ref{lem:equivalent}.

\begin{proof}[Proof of the claim in Remark~\ref{rem:mean}]
    Subtract the constant $F[\1_Dg_N]/F(D)$ from the effect $g_N$ of Lemma~\ref{lem:extreme}.
    This correction is $O(\dn)=o(a_N)$, it leaves every approximation error of positive order unchanged, and for $c$ sufficiently small in \eqref{eq:extrememain}, the conditions of Lemma~\ref{lem:hide} are preserved.
    The lower bound \eqref{lb:fixed} therefore holds over the distributions with $\theta_D=0$.
\end{proof}

\begin{proof}[Proof of the claims in Remark~\ref{rem:tie}]
    Take $\mu_N\asymp a_N^{-2}$ and keep all covariates and treatment indicators.
    When only the outcomes on $D$ are available, the comparison leading to \eqref{lb:fixed} still applies, since the assignments on $E$ have the same distribution under the two hypotheses.
    With only the outcomes on $E$, take a common propensity score, zero control regression, independent standard Gaussian errors, and the constant effects $0$ and $c/\sqrt{Nq_N}$.
    The Kullback--Leibler divergence is then at most $c^2F(E)$, and the change in $\theta_E$ is $cF(E)/\sqrt{Nq_N}\asymp a_N$.
    The matching upper bounds in the two restricted experiments follow from \eqref{ub:fixed} and from Lemma~\ref{lem:direct} with $w=\1_E$, and the bound for the full experiment is \eqref{ub:counts}.
\end{proof}

\begin{proof}[Proof of the claim in Remark~\ref{rem:id}]
    Let $g$ be a nonnegative infinitely differentiable function that is supported in a ball disjoint from $D$ and positive at some point of $E$, so that $Fg>0$.
    The function $x\mapsto g(\cos\pi x_1,\ldots,\cos\pi x_d)$ is infinitely differentiable and even and periodic in each coordinate.
    Let $k$ be an integer with $2k>s+d$.
    Integrating by parts $2k$ times with respect to a coordinate $x_i$ for which $\nu_i$ is largest in the definition of the coefficients preceding \eqref{eq:chebcoef}, we obtain $|c_{\bnu}(g)|\le C(1+|\bnu|)^{-2k}$ for all $\bnu$.
    The expansion of $g$ in the polynomials $T_{\bnu}$ therefore converges uniformly on $J$, and truncating it before total degree $j$ gives
    \begin{equation*}
        E_j(g)
        \le
        C\sum_{i=j}^{\infty}\binom{i+d-1}{d-1}(1+i)^{-2k}
        \le
        Cj^{d-2k}
        \le
        Cj^{-s}
        \quad(j\ge1)
        .
    \end{equation*}
    Since $\inf_{j\ge1}j^su_j>0$ and $u_0>0$, the function $cg$ belongs to $\cT(u)$ for a sufficiently small constant $c>0$.
    It vanishes on $D$ and has a positive mean, so that $\theta$ is not identified by Lemma~\ref{lem:equivalent}.
\end{proof}

\end{document}